\documentclass[11pt]{article}
\usepackage[margin=1.1in]{geometry}
\usepackage{amsmath,amssymb,amsthm,mathtools,bm}
\usepackage[authoryear,round]{natbib}
\usepackage{hyperref}
\hypersetup{colorlinks=true, citecolor=blue, linkcolor=black, urlcolor=blue}
\usepackage{algorithm}
\usepackage{algpseudocode}
\floatname{algorithm}{Procedure}
\makeatletter
\renewcommand*{\NAT@nmfmt}[1]{{\normalcolor #1}}
\makeatother

\allowdisplaybreaks

\theoremstyle{plain}
\newtheorem{theorem}{Theorem}

\newtheorem{proposition}{Proposition}
\newtheorem{corollary}{Corollary}
\newtheorem{lemmaA}{Lemma}[section]
\theoremstyle{definition}
\newtheorem{assumption}{Assumption}
\theoremstyle{remark}
\newtheorem{remark}{Remark}

\DeclareMathOperator*{\argmin}{arg\,min}
\DeclareMathOperator*{\argmax}{arg\,max}
\DeclareMathOperator{\supp}{supp}

\newcommand{\E}{\mathbb{E}}
\newcommand{\Prob}{\mathbb{P}}
\newcommand{\R}{\mathbb{R}}
\newcommand{\eqdef}{\triangleq}
\newcommand{\kfn}{\varsigma_\star}
\newcommand{\astar}{a_\star}

\newcommand{\Ncal}{\mathcal{N}}
\newcommand{\Fcal}{\mathcal{F}}
\newcommand{\Gcal}{\mathcal{G}}
\newcommand{\Ecal}{\mathcal{E}}

\newcommand{\hSig}{\widehat\Sigma}
\newcommand{\hgam}{\widehat\gamma}
\newcommand{\hth}{\widehat\theta}
\newcommand{\hw}{\widehat w}
\newcommand{\ty}{\widetilde y}
\newcommand{\dg}{\delta_\gamma}
\newcommand{\dt}{\delta_\theta}
\newcommand{\hA}{\widehat A}
\newcommand{\hGt}{\widehat G_\theta}
\newcommand{\hGg}{\widehat G_\gamma}
\newcommand{\hH}{\widehat H}
\newcommand{\hJ}{\widehat J_\theta}
\newcommand{\maxnorm}[1]{\left\|#1\right\|_{\max}}
\newcommand{\opnorm}[1]{\left\|#1\right\|_{\mathrm{op}}}
\newcommand{\tnorm}[1]{\left|\!\left|\!\left|#1\right|\!\right|\!\right|}

\usepackage{booktabs}
\theoremstyle{plain}
\newtheorem{theoremA}[lemmaA]{Theorem}
\newtheorem{propositionA}[lemmaA]{Proposition}
\newtheorem{corollaryA}[lemmaA]{Corollary}
\theoremstyle{definition}
\newtheorem{definitionA}[lemmaA]{Definition}
\theoremstyle{plain}
\newcommand{\dto}{\xrightarrow{d}}
\newcommand{\pto}{\xrightarrow{p}}
\DeclareMathOperator{\Cov}{Cov}
\DeclareMathOperator{\Var}{Var}
\DeclareMathOperator{\sd}{sd}
\DeclareMathOperator{\arccosh}{arccosh}
\newcommand{\rR}{r_R}
\newcommand{\Ccal}{\mathcal{C}}
\newcommand{\go}{\gamma^{\circ}}
\newcommand{\hR}{\widehat R}
\newcommand{\hS}{\widehat S}
\newcommand{\hc}{\widehat c}
\newcommand{\cp}{c^{+}}
\newcommand{\cl}{\underline c}
\newcommand{\mg}{m_{\mathrm g}}
\newcommand{\Eone}{E_1}
\title{\LARGE \bf Inference for sparse autoregressive conditional\\
	duration models with possibly infinite mean}

\author{
	Jonas Striaukas\thanks{Copenhagen Business School, Department of Finance, Center for Statistics. Corresponding author email: jost.fi@cbs.dk. We thank Johannes Lederer, Yoshimasa Uematsu, participants at EcoSta 2026 in Kyoto, and seminar participants at the University of Kansas for their helpful comments and suggestions. We used Claude Fable 5.2 (Anthropic) to review proofs. All remaining errors are our own.}
	\qquad
	Jan Gabriel Roth\thanks{Copenhagen Business School, Department of Finance.}
}

\date{December 28, 2026}

\begin{document}
\maketitle

\begin{abstract}
\noindent
We develop estimation and inference methods for autoregressive conditional duration models with a high-dimensional vector of covariates and sparse coefficients. Exploiting a log-linear representation of the model, we propose two estimation procedures under distinct exogeneity conditions. The first combines least-squares LASSO with quasi-maximum likelihood estimation, while the second alternates between these two steps to accommodate dependence between covariates and the latent state. We establish convergence rates for the resulting estimators in a high-dimensional setting and develop a de-biased inference procedure for individual covariate effects that accounts for estimation of the autoregressive conditional duration parameters. These results require only a fractional moment of the durations and therefore cover durations with infinite mean. Under calendar-time sampling, where the number of observed durations is random, we provide a conservative confidence interval that requires no condition on the limiting behaviour of this number, and show that the usual interval is valid under such a condition, including in regimes with infinite mean durations. Apart from those for calendar-time sampling, the results apply to other positive processes that follow the same model, such as price ranges and squared returns.

\medskip
\noindent\textbf{Keywords:} autoregressive conditional duration, de-biased LASSO, heavy tails,
high-dimensional inference, infinite mean, multiplicative error models.
\end{abstract}

\section{Introduction}
\label{sec:intro}

In the context of modelling duration processes, the autoregressive conditional duration (ACD) model of \citet{engle1998autoregressive} has enjoyed considerable popularity among practitioners and academic researchers. The ACD model belongs to the general class of parametric multiplicative error models, in which a non-negative process is represented as the product of a scale measurable with respect to the past and an innovation with unit conditional mean. Thus far, the conditional mean has mainly been modelled without incorporating covariate information, even though modern datasets often contain hundreds, if not thousands, of variables that may explain durations. In financial applications, for instance, potential covariates include quoted depth and imbalance, recent order flow, realised volatility, and the macroeconomic news, among many other predictors, any of which may be relevant for explaining the time between events.

\smallskip

We therefore consider a duration process $x_i$ generated by
\begin{equation*}
	x_i=\exp(z_{i-1}^\top\gamma)\varepsilon_i,
	\qquad
	\varepsilon_i=g_i\eta_i,
	\qquad
	g_i=\theta_0+\theta_1\varepsilon_{i-1}+\theta_2g_{i-1},
\end{equation*}
where $z_{i-1}\in\R^{p}$ is an observed covariate vector before the $i$th event, $\gamma\in\R^{p}$ is a sparse high-dimensional parameter, $\theta=(\theta_0,\theta_1,\theta_2)$ is a three-dimensional parameter governing the ACD dynamics, and the innovation $\eta_i$ has unit conditional mean given the past and the contemporaneous covariates. We refer to the model as the autoregressive conditional duration model with covariates (henceforth, ACDC).

\smallskip

Our main interest lies in estimation of a high-dimensional parameter vector $\gamma$ and inference of its low-dimensional components, while $\theta$ is treated as a low-dimensional nuisance parameter. The sparsity of $\gamma$ naturally suggests the use of $\ell_1$ norm regularisation. Therefore, we rely on the LASSO estimator. A direct approach to estimation would be to construct a penalised quasi-maximum likelihood estimator over the joint parameter space of $(\gamma,\theta)$. However, such an approach couples the estimation of high-dimensional $\gamma$ with a non-linear recursive dynamics governed by low-dimensional $\theta$, resulting in a non-convex optimisation problem which is difficult to handle in practice. Instead, we exploit the multiplicative error structure of the model to separate the estimation of the covariate effects and the ACD dynamics. This leads to computationally tractable estimation procedures while retaining the dependence structure induced by the latent state component. We establish convergence rates for the resulting estimators and subsequently develop a de-biasing procedure that accounts for the estimation of the nuisance parameter $\theta$, thereby we establish asymptotically valid inference for individual components of $\gamma$. These results require only a fractional moment of the durations and therefore cover durations with infinite mean. For the model without covariates, the limit theory of the quasi-maximum likelihood estimator of the ACD parameters depends on whether the mean duration is finite \citep{cavaliere2024tail,cavaliere2026beyond}, and \citet{cavaliere2026beyond} test for an infinite mean. We show that inference on $\gamma$ does not require knowledge of this regime.

\smallskip

Specifically, the paper makes three contributions. First, we propose two procedures for estimating high-dimensional multiplicative error models (MEMs) and establish statistical guarantees for both under standard regularity conditions. To the best of our knowledge, this is the first paper to develop estimation methods and asymptotic theory for MEMs with a high-dimensional log-linear component. A key to our approach is a modification of the constrained estimation procedure of \citet{loh2015}, originally developed for non-convex high-dimensional M-estimation. In contrast to \citet{loh2015}, we use it to control the feedback between estimation errors in the high-dimensional parameter and the recursively computed latent component. As a result, this allows us to establish convergence rates for our proposed alternating estimation procedure.

\smallskip

We note that our asymptotic theory is specialised to the ACDC model, while the estimation methods apply to other high-dimensional MEMs with continuous and strictly positive outcomes. Specific examples include the CARR model of \citet{chou2005carr} for the daily high--low range, the spline-GARCH model of \citet{engle2008spline}, the GARCH-MIDAS model of \citet{engle2013garchmidas}, the variance decomposition of \citet{amado2013variance}, and the semiparametric multiplicative volatility model of \citet{walsh2023locally}. In these models, however, the multiplicative component is low-dimensional, if explicitly specified as a function of covariates, whereas our framework allows it to depend on a sparse combination of predictors drawn from a high-dimensional set. Section~\ref{sec:othermodels} states which of our results apply to such models without change and which steps of the proofs depend on the recursion of the ACD model.

\smallskip

Our second contribution is a de-biased estimator for individual coordinates of the high-dimensional vector $\gamma$, together with an asymptotic normality result which yields valid confidence intervals and significance tests without requiring correct support recovery. The construction differs from the usual de-biased inference in the linear model in three ways (cf.\ \citealp{zhang2014,vdg2014debias,javanmard2014,babii2024high}). First, the de-biasing direction solves a different programme. This is needed because the ACD component is latent and its parameters $\theta$ are estimated alongside the high-dimensional coefficient $\gamma$. As a result, the matrix to be approximately inverted is square but generally asymmetric, and we refer to this matrix as the \emph{effective Jacobian}. We obtain the direction from a CLIME-type linear programme applied to its transpose \citep{cai2011clime}. Second, the estimation error of $\theta$ enters the asymptotic variance, but not the bias correction. The first-order condition of the $\theta$-step sets the sample average of the $\theta$-score to zero. Therefore, no plug-in adjustment for $\widehat\theta$ is needed. The asymptotic variance nonetheless has a second component from the estimation of $\theta$. Third, the effective Jacobian is evaluated at $(\widehat\theta,\widehat\gamma)$, since the ACD component is not observed. The first-stage error then enters both the tolerance of the linear programme and the second-order remainder, and the sparsity level appears squared in our rate condition rather than linearly \citep{neykov2018}.

\smallskip

The third contribution concerns estimation and inference under calendar-time sampling. Durations are observed over a fixed calendar horizon $T$, rather than for a pre-specified number of events, so that the effective sample size $n(T)$ is itself random and is determined by the durations. The convergence rate results extend to this random index, with penalties and rates that are larger by logarithmic factors. The argument does not condition on $n(T)$: the underlying bounds hold simultaneously for all sample sizes beyond a deterministic threshold and are evaluated at $n(T)$. Only a fractional moment of the durations is used, so that neither a finite mean duration nor a limit distribution for $n(T)$ is required. The same argument gives a linear representation of the de-biased estimator and the consistency of its variance estimator at the random sample size. The distributional theory is more delicate, because $n(T)$ depends on the past of the martingale that determines the limit distribution, and a central limit theorem at deterministic sample sizes need not hold at $n(T)$. We give two results. The first is a confidence interval that is asymptotically valid, although conservative, without any condition on $n(T)$. It is wider than the usual interval by a logarithmic factor. The second shows that the usual interval, computed from the first $n(T)$ events, attains its nominal asymptotic coverage under a condition on the limiting behaviour of $n(T)$, which depends on the tail behaviour of the duration process. Let $\kappa_0$ denote the tail index of the multiplicative error $\varepsilon_i$ defined in Section~\ref{sec:transformation}. When $\kappa_0>1$, durations have a finite mean, $n(T)$ satisfies a law of large numbers, and the normalisation is asymptotically deterministic. When $\kappa_0<1$, the mean duration is infinite and no such law of large numbers need hold. The same is true for $\kappa_0=1$ if the covariates are independent of $\varepsilon_i$. We then require that $n(T)/g(T)\dto\Lambda$ for some deterministic sequence $g(T)\to\infty$ and a positive, possibly non-degenerate, random variable $\Lambda$, that this convergence holds jointly with that of the partial sums of the influence function of the de-biased estimator, and that $\Lambda$ is independent of their Gaussian limit. Convergence in distribution of $n(T)/g(T)$ alone is not sufficient. We verify the condition for durations with regenerative cycles of infinite mean. Under it, the random index affects the convergence rate of the estimator through the random scale factor $\Lambda$, but the same factor enters its standard error and therefore cancels under studentisation. \citet{cavaliere2026beyond} establish the analogous random-index result for the model without covariates. We provide corresponding results for the high-dimensional setting, for both the high-dimensional estimator and the de-biased statistic used for inference.

\smallskip

The paper is organised as follows. Section~\ref{sec:estimation} presents the model in logarithmic form, records the tail behaviour of the duration process, states the identification and regularity conditions, describes the two estimation procedures and gives their rates. Section~\ref{sec:inference} constructs the de-biased estimator, defines the effective Jacobian and establishes asymptotic normality and valid coverage. Section~\ref{sec:implementation} describes the choice of the tuning parameters and discusses other multiplicative error models. Section~\ref{sec:conclusion} concludes. Proofs are reported in the appendix.

\smallskip

\paragraph{Notation.} For an integer $N\in\mathbb N$, $[N]=\{1,\dots,N\}$. The transpose of a matrix $A$ is $A^\top$, $\maxnorm{A}=\max_{i,j}|A_{ij}|$ is its largest absolute entry, $\|A\|_{L_1}=\max_j\sum_i|A_{ij}|$ its maximum absolute column sum and $\opnorm{A}$ its largest singular value. If $A$ is symmetric, $\lambda_{\min}(A)$ and $\lambda_{\max}(A)$ are its smallest and largest eigenvalues. For real $a,b$, $a\vee b$ is the maximum and $a\wedge b$ the minimum. For a real-valued random variable $Z$ and $g>0$ we write $\tnorm{Z}_g=\E[|Z|^{g}]^{1/g}$, and for a $d$-dimensional random vector $Z$, $\tnorm{Z}_g=\sup_{u\in\R^{d}:\,\|u\|_2\le1}\tnorm{u^\top Z}_g$. We write $S=\supp(\gamma)$ and $s=|S|\ge1$ for the support of $\gamma$ and its cardinality. Sums without limits run over the $n$ events used for estimation, and $\hSig=n^{-1}\sum_iz_{i-1}z_{i-1}^\top$ and $\bar z=n^{-1}\sum_iz_{i-1}$ denote the sample second-moment matrix and the sample mean of the covariates. Unless stated otherwise, constants do not depend on $n$ or on the dimension $p=p_n$.

\section{Estimation}
\label{sec:estimation}

Let $T_i$ denote the calendar time of the $i$th event and let the duration process be defined as $x_i = T_i - T_{i-1}$. We then consider the estimation of the parameters for the following model for $x_i$,
\begin{align}
	x_i &= \exp(z_{i-1}^\top\gamma)\,\varepsilon_i,
	\label{eq:duration}\\
	\varepsilon_i &= g_i\eta_i,
	\qquad
	g_i=\theta_0+\theta_1\varepsilon_{i-1}+\theta_2 g_{i-1},
	\label{eq:acd}
\end{align}
where $\gamma\in\R^p$ is high-dimensional and sparse while $\theta=(\theta_0,\theta_1,\theta_2)^\top$ is low-dimensional. We develop two estimation procedures, corresponding to two different exogeneity conditions stated below. To state them, define the filtration
\begin{equation*}
	\Fcal_{i-1}\eqdef\sigma\big(\{\varepsilon_j\}_{j\le i-1}\big),
	\qquad
	\Gcal_{i-1}\eqdef\Fcal_{i-1}\vee
	\sigma\big(\{z_j\}_{j\le i-1}\big).
\end{equation*}
Thus, $\Fcal_{i-1}$ contains the innovation history up to event $i-1$, whereas $\Gcal_{i-1}$ additionally contains the covariate history.
Iterating the recursion in \eqref{eq:acd} gives the stationary representation
\begin{equation}\label{eq:volterra}
	g_i
	=\frac{\theta_0}{1-\theta_2}
	+\theta_1\sum_{m\ge0}\theta_2^{\,m}\varepsilon_{i-1-m}.
\end{equation}
By the expansion in \eqref{eq:volterra}, $g_i$ is $\Fcal_{i-1}$-measurable, while $z_{i-1}$ is $\Gcal_{i-1}$-measurable by construction. Hence, both $g_i$ and $z_{i-1}$ are known conditional on $\Gcal_{i-1}$. Moreover, since $g_i$ is a measurable function of $\{\eta_j\}_{j<i}$ and $\eta_i=\varepsilon_i/g_i$, the sequences $\{\varepsilon_i\}$ and $\{\eta_i\}$ generate the same filtration. Accordingly, $\Fcal_{i-1}$ may equivalently be defined in terms of either innovation sequence.

\paragraph{Quasi-likelihood.}
For candidate values $t=(t_0,t_1,t_2)^\top$ and $d\in\R^p$ of $\theta$ and $\gamma$, define the residual durations, the associated conditional duration recursion and the exponential quasi-log-likelihood by
\begin{align}
 \varepsilon_i(d)&=x_i\exp(-z_{i-1}^\top d),\qquad
 g_i(t,d)=t_0+t_1\varepsilon_{i-1}(d)+t_2g_{i-1}(t,d),\label{eq:pseudodefs}\\
 \ell_i(t,d)&=-\log g_i(t,d)-\frac{\varepsilon_i(d)}{g_i(t,d)},\qquad
 \ell_n(t,d)=\frac1n\sum_i\ell_i(t,d),\notag
\end{align}
so that $\varepsilon_i(\gamma)=\varepsilon_i$ and $g_i(\theta,\gamma)=g_i$. For a given $d$, $\ell_n(\cdot,d)$ is the exponential quasi-log-likelihood of the ACD model \eqref{eq:acd} for the residual durations $\varepsilon_i(d)$. As in \eqref{eq:volterra}, the stationary solution of the recursion is
\begin{equation*}
 g_i(t,d)=\frac{t_0}{1-t_2}
       +t_1\sum_{m\ge0}t_2^m\varepsilon_{i-1-m}(d).
\end{equation*}
Since $x_j=\exp(z_{j-1}^\top\gamma)\varepsilon_j$, the $\sigma$-field $\Gcal_{i-1}$ is also generated by the observations $\{(x_j,z_j)\}_{j\le i-1}$, so that $g_i(t,d)$ and its derivatives are $\Gcal_{i-1}$-measurable for every $(t,d)$. The theory is developed for the stationary solution. Lemma~\ref{lem:initialize} shows that the effect of starting the recursion from a fixed initial value is asymptotically negligible after a burn-in period of logarithmic length.

\subsection{Transformed model, exogeneity and identification}
\label{sec:transformation}

Taking logarithms in \eqref{eq:duration} and substituting $\varepsilon_i=g_i\eta_i$ gives two representations for $y_i\eqdef\log x_i$,
\begin{align}
	y_i&= m_1 + z_{i-1}^\top\gamma+u_i,&& u_i\eqdef\log\varepsilon_i-m_1,\label{eq:logmodel1}\\
	y_i&= m_2 + z_{i-1}^\top\gamma+\log g_i+\nu_i,&& \nu_i\eqdef\log\eta_i-m_2,\label{eq:logmodel2}
\end{align}
where $m_1=\E[\log\varepsilon_i]$ and $m_2=\E[\log\eta_i]$. The first representation treats the entire multiplicative error as the regression error term, while the second separates the predictable component $\log g_i$ from the innovation $\log\eta_i$. Both estimation procedures which we describe below include an intercept.

\begin{assumption}[Exogeneity]\label{ass:exog}
	One of the following holds.
	\begin{itemize}
		\item[\textup{(A1)}] $\E\big[z_{i-1}u_i\big]=0$ for all $i$.
		\item[\textup{(A2)}] $\E\big[\nu_i \bigm| \Gcal_{i-1}\big]=0$ for all $i$.
	\end{itemize}
\end{assumption}
Condition \textup{(A2)} allows covariates $\{z_j\}_{j<i}$ to be correlated with past innovations $\{\eta_j\}_{j<i}$, and hence with the predictable state $g_i$, while imposing a conditional mean restriction on the contemporaneous log-innovation. In particular, since $z_{i-1}$ is $\Gcal_{i-1}$-measurable, \textup{(A2)} implies
\begin{equation*}
	\E[\nu_i\mid z_{i-1}]
	=\E[\log\eta_i\mid z_{i-1}]-\E[\log\eta_i]=0.
\end{equation*}
Using
$u_i=\log g_i-\E[\log g_i]+\nu_i$, we obtain
\begin{equation*}
	\E[u_i\mid z_{i-1}]
	=\E[\log g_i\mid z_{i-1}]-\E[\log g_i],
\end{equation*}
which need not vanish when the covariates are related to the state. Thus, under \textup{(A2)}, the population linear projection slope in \eqref{eq:logmodel1} is
\begin{equation*}
	\gamma+\Sigma^{-1}\E[z_{i-1}\log g_i],
\end{equation*}
whereas the population linear projection in \eqref{eq:logmodel2} has slope $\gamma$ by Proposition~\ref{prop:ident}\textup{(ii)}. Procedure~1 therefore generally suffers from omitted-state bias, while Procedure~2 controls explicitly for $\log g_i$. Moreover, \textup{(A2)} implies that $\{\nu_i\}$ is a martingale difference sequence with respect to $\{\Gcal_i\}$. The distinction between \textup{(A1)} and \textup{(A2)} is therefore a distinction between moment restrictions rather than independence restrictions. The results of this section use \textup{(A2)} only through its implication $\E[z_{i-1}\nu_i]=0$. The martingale difference property is used for inference in Section~\ref{sec:inference}. Condition \textup{(A2)} restricts the conditional mean of $\log\eta_i$, whereas Assumption~\ref{ass:norm}\textup{(ii)} below restricts that of $\eta_i$. Neither restriction implies the other, and both hold when $\eta_i$ is independent of $\Gcal_{i-1}$ and has mean one. The joint quasi-likelihood criterion described in Section~\ref{sec:intro} is based on the second restriction alone, and \textup{(A2)} is the additional condition under which the slope can be estimated by a least-squares regression.

Before stating the identification result, we make the following assumptions.

\begin{assumption}[The observed process]\label{ass:process}
	Assume the following holds.
	\begin{enumerate}
		\item[(i)] The sample consists of $n$ consecutive events with $n$ non-random, and
		$\{(y_i,z_i)\}_{i\in\mathbb Z}$, with $y_i=\log x_i$ as in \eqref{eq:logmodel1}, is strictly
		stationary and $\tau$-mixing with polynomially decaying coefficients,
		\begin{equation*}
			\tau(k)\ \le\ C_\tau k^{-a}\qquad\text{for all }k\ge1,
		\end{equation*}
		for a constant $C_\tau>0$ and an exponent $a\ >\ \Big(\frac{\varsigma-1}{\varsigma-2}\Big)^{2}$.
		\item[(ii)] $\eta_i>0$ almost surely, and $\eta_i$ and $\log\eta_i$ both have sub-exponential tails:
		for some $C_\eta,c_\eta>0$,
		\begin{equation*}
			\Prob\big(\eta_i>u\big)\le C_\eta e^{-c_\eta u},
			\qquad
			\Prob\big(|\log\eta_i|>u\big)\le C_\eta e^{-c_\eta u},
			\qquad u\ge0 .
		\end{equation*}
		\item[(iii)] There exists $\sigma_0>0$, however small, with
		$\E\big[\varepsilon_i^{\,\sigma_0}\big]<\infty$.
	\end{enumerate}
\end{assumption}
In Assumption~\ref{ass:process}\textup{(i)}, $\tau(k)$ is the $\tau$-mixing coefficient of \citet{dedecker2004,dedecker2005new}, i.e., the supremum of $q^{-1}\E[\sup_{f\in\operatorname{Lip}_1}|\E\{f(V)\mid(y_j,z_j),\,j\le t\}-\E f(V)|]$ over $t\in\mathbb Z$, $q\ge1$ and all vectors $V$ of $q$ observations $(y_i,z_i)$ with distinct indices $i\ge t+k$, where $\operatorname{Lip}_1$ is the set of functions that are Lipschitz with constant one for the $\ell_1$ norm (see \eqref{eq:taudef}). Throughout we take $\varsigma=8$, so that Assumption~\ref{ass:process}\textup{(i)} requires $a>(7/6)^2$, and we define
\begin{equation*}
 \astar=6a/7>7/6,\qquad
 \kfn=\frac{(\astar+1)\varsigma-1}{\astar+\varsigma-1}>2.
\end{equation*}
Here $\astar$ is the decay exponent of the $\tau$-mixing coefficients of the summands that enter our concentration bounds (Lemma~\ref{lem:inherit}), and $\kfn$ is the polynomial order in the Fuk--Nagaev inequality that we apply to them (Lemma~\ref{lem:fuknagaev}).

\begin{assumption}[Design]\label{ass:design} Assume the following holds.
	Write $\Sigma\eqdef\E\big(z_{i-1}z_{i-1}^\top\big)$. By Assumption~\ref{ass:process}\textup{(i)}, the
	law of $z_{i-1}$, and hence each quantity below, does not depend on $i$.
	\begin{enumerate}
		\item[(i)] $\E z_{i-1}=0$, and there exists $\kappa_1>0$ such that $\lambda_{\min}(\Sigma)>\kappa_1$.
		\item[(ii)] There exists $C_z>0$ such that $\Prob\big(|z_{i-1,k}|>u\big)\le2e^{-u^{2}/C_z^{2}}$ for
		all $u\ge0$ and $k\in[p]$.
		\item[(iii)] For Procedure~2, there exists $C_{z,4}>0$ such that
		\begin{equation*}
			\tnorm{z_{i-1}}_4<C_{z,4} .
		\end{equation*}
	\end{enumerate}
	All three constants are independent of $n$ and $p$.
\end{assumption}

\begin{assumption}[Parameter space and normalisation]\label{ass:norm} Assume the following holds.
	\begin{enumerate}
		\item[(i)] The regressor vector $z_{i-1}$ contains no constant coordinate, and the intercept in the
		$\gamma$-step is a free parameter that is not a component of $\gamma$.
		\item[(ii)] $\E[\eta_i\mid\Gcal_{i-1}]=1$.
		\item[(iii)] $\theta$ lies in the interior of
		\begin{equation*}
			\Theta\eqdef\Big\{t\in\R^3:\ t_0>0,\ t_1>0,\ t_2>0,\ t_2<1,\
			\E\big[\log(t_1\eta_i+t_2)\big]<0\Big\},
		\end{equation*}
		and $\eta_i$ admits a strictly positive density on a neighbourhood of the origin.
		\item[(iv)] $\|\gamma\|_\infty\le C_\gamma$ for a constant $C_\gamma$ that does not depend on $n$ or $p$.
	\end{enumerate}
\end{assumption}
Part (iv) holds automatically for Procedure~2, which requires a fixed bound on $\|\gamma\|_1$. It ensures that $\log\varepsilon_i=y_i-z_{i-1}^\top\gamma$ is a Lipschitz function of $(y_i,z_{i-1})$ with a constant that does not depend on $p$, so that the dependence condition of Assumption~\ref{ass:process}\textup{(i)} carries over to the quantities that enter the estimators (Lemma~\ref{lem:inherit}).

\begin{proposition}[Identification]\label{prop:ident}
	Suppose Assumptions~\ref{ass:process}, \ref{ass:design}\textup{(i)--(ii)} and \ref{ass:norm} hold.
	\begin{enumerate}
		\item[(i)] Under \textup{(A1)}, $\gamma$ is the unique slope minimising
		\begin{equation*}
			(b,d)\ \mapsto\ \E\big[(y_i-b-z_{i-1}^\top d)^2\big].
		\end{equation*}
		\item[(ii)] Under \textup{(A2)}, $\gamma$ is the unique slope minimising
		\begin{equation*}
			(b,d)\ \mapsto\ \E\big[(y_i-\log g_i-b-z_{i-1}^\top d)^2\big].
		\end{equation*}
		\item[(iii)] Given $\gamma$, the map $t\mapsto\E[\ell_i(t,\gamma)]$ is well defined with values in
		$[-\infty,\infty)$, is finite at $t=\theta$, and is uniquely maximised over $\Theta$ at $\theta$.
	\end{enumerate}
\end{proposition}
The qualification in (iii) is needed because $\E[\varepsilon_i/g_i(t,\gamma)]$ may be infinite for $t\ne\theta$ when the tail index $\kappa_0$ defined below is small. This is immaterial: the criterion is finite at the truth and strictly smaller elsewhere, which is all that identification requires.

\paragraph{On the tail behaviour of the duration process.}\label{sec:tails}
At the true parameters, the conditional duration state satisfies $g_i=\theta_0+\Pi_i g_{i-1}$, where $\Pi_i=\theta_1\eta_{i-1}+\theta_2$. For independent and identically distributed (i.i.d.)\ innovations $\{\eta_i\}$, define the tail index
\begin{equation*}
	\kappa_0=\inf\{r>0:\E\Pi_i^r\ge1\},\qquad \inf\varnothing=\infty.
\end{equation*}
Under the regularity conditions of Lemma~\ref{lem:moments}, if $\kappa_0<\infty$, the stationary state is regularly varying with index $\kappa_0$:
\begin{equation*}
	\Prob(g_i>x)\sim c_gx^{-\kappa_0},\qquad \E\varepsilon_i^r<\infty\iff 0<r<\kappa_0.
\end{equation*}
For the durations, $\E x_i^r<\infty$ for $r<\kappa_0$ and $\E x_i^r=\infty$ for $r>\kappa_0$, whatever the dependence between the covariates and the state (Lemma~\ref{lem:moments}). At the boundary $r=\kappa_0$ the two moments can differ. When $\kappa_0=1$, Lemma~\ref{lem:moments} gives a covariate for which $\E x_i<\infty$, although $\E\varepsilon_i=\infty$. Thus, the model accommodates heavy-tailed durations, including cases with infinite unconditional mean. The characterisation follows from \citet{goldie1991} and \citet{breiman1965} and is specific to i.i.d.\ innovations $\{\eta_i\}$. Our estimation and inference results do not rely on this tail characterisation or innovation independence, requiring instead only a finite positive fractional moment of $\varepsilon_i$. We will further discuss the implications of heavy-tailed durations for the convergence rates of our estimators and the validity of inference.

\subsection{Estimation procedures}\label{sec:procedures}

We consider two estimation procedures for \eqref{eq:duration}--\eqref{eq:acd}. Let $K_\theta\subset\operatorname{int}(\Theta)$ be a compact convex set containing $\theta$ in its interior. Since $K_\theta$ is compact, there exist constants $c_0,c_1,c_2,C_0,C_1>0$ and $\bar t_2<1$ such that
\begin{equation}\label{eq:compact}
	0<c_0\le t_0\le C_0,\qquad
	0<c_1\le t_1\le C_1,\qquad
	0<c_2\le t_2\le\bar t_2<1,
	\qquad t\in K_\theta.
\end{equation}
Consequently, the criterion and its derivatives are defined on an open neighbourhood of $K_\theta$.

\paragraph{Procedure 1 (under A1).}
Compute
\begin{equation*}
	\begin{split}
		(\widehat b,\hgam)&\in\argmin_{b\in\R,\,d\in\R^p}
		\left\{\frac1{2n}\sum_i(y_i-b-z_{i-1}^\top d)^2+\lambda_n\|d\|_1\right\},\\
		\hth&\in\argmax_{t\in K_\theta}\ell_n(t,\hgam).
	\end{split}
\end{equation*}
The first step is valid under \textup{(A1)} because $z_{i-1}$ is uncorrelated with $u_i$, so the population projection of $y_i$ on $(1,z_{i-1})$ has slope $\gamma$ by Proposition~\ref{prop:ident}\textup{(i)}. The second is the standard exponential quasi-maximum likelihood estimator (QMLE) for \eqref{eq:acd}, applied to estimated rather than observed standardised durations. The same two-step construction, with smooth backfitting in place of the LASSO, is used by \citet{walsh2023locally} for a semiparametric multiplicative volatility model with a fixed number of regressors.

\paragraph{Procedure 2 (under A2).}
Choose a fixed $R\ge\|\gamma\|_1$, set $\hgam^{[0]}=0$, and compute $\hth^{[0]}\in\argmax_{t\in K_\theta}\ell_n(t,0)$. For $k\ge1$, set $\widetilde y_i^{[k]}=y_i-\log g_i(\hth^{[k-1]},\hgam^{[k-1]})$ and for $k=1,\dots,K$ iteratively compute
\begin{equation*}
	\begin{split}
		(\widehat b^{[k]},\hgam^{[k]})&\in\argmin_{b\in\R,\,\|d\|_1\le R}
		\left\{\frac1{2n}\sum_i(\widetilde y_i^{[k]}-b-z_{i-1}^\top d)^2
		+\lambda_n\|d\|_1\right\},\\
		\hth^{[k]}&\in\argmax_{t\in K_\theta}\ell_n(t,\hgam^{[k]}).
	\end{split}
\end{equation*}
Under \textup{(A2)}, the covariates may be correlated with the predictable state $g_i$, so the regression must account for $\log g_i$. Procedure~2 alternates between LASSO estimation of $\gamma$ using state-adjusted log durations and exponential QMLE estimation of $\theta$. Consequently, the constraint $\|d\|_1\le R$ controls the feedback between the two steps and ensures that all slope iterates remain in a fixed neighbourhood of $\gamma$, cf.\ \citet{loh2015}.

Before describing our asymptotic results, we define additional quantities and events as well as the population curvature condition. Write $\Ncal_\gamma=\{d:\|d-\gamma\|_1\le c_\gamma\}$ and $\Ncal=K_\theta\times\Ncal_\gamma$, where $c_\gamma>0$ is fixed and $c_\gamma=2R$ for Procedure~2. Set
\begin{equation*}
	h_i(t,d)=\nabla_t\log g_i(t,d),\qquad
	q_i(t,d)=\nabla_d\log g_i(t,d),\qquad
	\phi_i(t,d)=\nabla_t\ell_i(t,d),
\end{equation*}
and define the population matrices
\begin{equation}\label{eq:transmaps}
	\begin{aligned}
		G_\theta(t,d)&=\E[z_{i-1}h_i(t,d)^\top],&
		G_\gamma(t,d)&=\E[z_{i-1}q_i(t,d)^\top],\\
		H(t,d)&=-\E[\nabla_d\phi_i(t,d)],&
		J_\theta(t,d)&=-\E[\nabla_t\phi_i(t,d)].
	\end{aligned}
\end{equation}
When the arguments $(t,d)$ are omitted, these quantities are evaluated at $(\theta,\gamma)$.
Let $\bar g_\theta$, $\bar h$ and $\bar g_\gamma$ bound the operator norms over $\Ncal$ of $G_\theta$, $H$ and $G_\gamma$ respectively, and let $h_\infty$ bound the Euclidean
norms of the columns of $H$. The operator bounds are used only for Procedure~2. The entrywise bounds suffice for Procedure~1. Lemma~\ref{lem:transmission} establishes the finiteness of these constants under the ratio condition \eqref{eq:nbhd}. Coordinatewise bounds and the column bounds for $H$ follow from coordinatewise sub-Gaussianity. The operator-norm bounds additionally use Assumption~\ref{ass:design}\textup{(iii)}. An upper bound may be zero. Accordingly, deviations are never absorbed into a multiple of a possibly zero population quantity.

\begin{assumption}[Ratio moments and population curvature]\label{ass:uniform}
	The ratio $R_i(t,d)=g_i(\theta,\gamma)/g_i(t,d)$ satisfies, for a constant $\rR\ge16$,
	\begin{equation}\label{eq:nbhd}
		\sup_n\sup_{(t,d)\in\Ncal}\E R_i(t,d)^{\rR}\le C_R<\infty,
	\end{equation}
	and there is a constant $j_\theta>0$, independent of $n$ and $p$, such that
	\begin{equation}\label{eq:population-curvature}
		\inf_{(t,d)\in\Ncal}\lambda_{\min}\{J_\theta(t,d)\}\ge2j_\theta.
	\end{equation}
\end{assumption}
The curvature condition concerns the population criterion, i.e., not a sample supremum. Lemma~\ref{lem:population-neighbourhood} verifies it on a fixed sufficiently small neighbourhood from a uniformly positive information matrix at the truth.

Let $\Ecal_n$ denote the event comprising the following inequalities, with deterministic tolerances $d_{\Sigma,n}$ and $d_n$ specified in Proposition~\ref{prop:uniform-estimation}:
\begin{align}
	\maxnorm{\hSig-\Sigma}&\le d_{\Sigma,n},\label{eq:gram-event}\\
	-\nabla_t^2\ell_n(t,d)&\succeq j_\theta I_3
	\quad\text{for all }(t,d)\in\Ncal,\label{eq:concave}\\
	\sup_\Ncal\max_l\left\|
	\left[\frac1n\sum_iz_{i-1} h_i(t,d)^\top-G_\theta(t,d)\right]_{l\cdot}
	\right\|_2&\le d_n,\label{eq:uniftheta}\\
	\sup_\Ncal\maxnorm{\frac1n\sum_iz_{i-1} q_i(t,d)^\top-G_\gamma(t,d)}
	&\le d_n,\label{eq:unifgamma}\\
	\sup_\Ncal\max_l\left\|
	[\nabla_d\nabla_t\ell_n(t,d)+H(t,d)]_{\cdot l}
	\right\|_2&\le d_n.\label{eq:unifmixed}
\end{align}
The event also includes
\begin{equation}\label{eq:score-event}
	\left\|\frac1n\sum_iz_{i-1}\xi_i\right\|_\infty
	+\|\bar z\|_\infty\left\{\frac{c_\gamma}2\|\bar z\|_\infty
	+\sup_{(t,d)\in\Ncal}\left|\frac1n\sum_i\{\xi_i+\log R_i(t,d)\}\right|\right\}
	\le\frac{\lambda_n}4,
\end{equation}
where $\xi_i=u_i$ under \textup{(A1)} and $\xi_i=\nu_i$ under \textup{(A2)}. The first term is the score of the least-squares step. The second term accounts for the intercept, which enters the bounds for the slope only through $\bar z$, multiplied by the sample mean of the regression errors or by the $\ell_1$ error of the slope (Lemma~\ref{lem:oracle}). The regression errors are $\xi_i$ in Procedure~1 and $\xi_i+\log R_i(t,d)$ in Procedure~2, when the state is evaluated at $(t,d)$. Since $\E z_{i-1}=0$, $\|\bar z\|_\infty$ is of the same order as the first term. Procedure~1 uses only \eqref{eq:gram-event}, \eqref{eq:concave}, \eqref{eq:unifmixed} and \eqref{eq:score-event}. The uniform inequalities are proved on the full fixed neighbourhood, i.e., their proof does not localise the estimators using rates that depend on these same inequalities.

\subsection{Tuning parameters and the feedback condition}\label{sec:rates}
The penalty and the tolerances of the event $\Ecal_n$ are calibrated by a Fuk--Nagaev inequality for $\tau$-mixing sequences (Lemma~\ref{lem:fuknagaev}). For a number $M$ of coordinates and $\delta\in(0,1)$, let
\begin{equation*}
 L_n(M,\delta)=C_{\rm FN}\left[
 \left\{\frac{M}{\delta n^{\kfn-1}}\right\}^{1/\kfn}
 \vee\sqrt{\frac{\log(8M/\delta)}n}\right],
\end{equation*}
where $C_{\rm FN}$ is the constant of Lemma~\ref{lem:fuknagaev}. The second term is the usual rate for the maximum of $M$ averages with sub-Gaussian tails, and the first arises from the polynomial moment and mixing conditions under which the inequality is applied. For a sequence $\delta_n\downarrow0$ we set
\begin{equation*}
 a_n=L_n(p,\delta_n),\qquad b_n=L_n(p^2,\delta_n),\qquad
 \lambda_n\ge C_{\lambda}a_n,
\end{equation*}
where the constant $C_{\lambda}$ accounts for the finite number of averages that are bounded in \eqref{eq:score-event}. The level $a_n$ applies to averages indexed by the $p$ coordinates of $z_{i-1}$, and $b_n$ to averages indexed by pairs of coordinates. The following proposition shows that $\Ecal_n$ has probability tending to one for tolerances of this order.

\begin{proposition}\label{prop:uniform-estimation}
Suppose Assumptions~\ref{ass:process}--\ref{ass:uniform} hold with $c_\gamma=O(1)$, and $b_n\to0$. Let
\begin{equation*}
 \vartheta_a=\frac{7a}{8(2a+1)},\qquad
 v_n=n^{-\vartheta_a+\epsilon},\qquad
 0<\epsilon<\vartheta_a.
\end{equation*}
Then there exist constants $C$ and $C_{\lambda}$ such that, with
\begin{equation*}
 d_{\Sigma,n}=Cb_n,\qquad d_n=Cv_n,
\end{equation*}
and $\lambda_n\ge C_{\lambda}a_n$, we have $\Prob(\Ecal_n)\to1$ under \textup{(A1)} and under \textup{(A2)}, with the corresponding choice of $\xi_i$ in \eqref{eq:score-event}. Moreover, $-\nabla_t^2\ell_n(t,d)-J_\theta(t,d)\to0$ in probability, uniformly over $(t,d)\in\Ncal$.
\end{proposition}
The proof is given in Appendix~\ref{sec:uniform-estimation-proof}. The condition $b_n\to0$ implies $\log p=O(\log n)$, and no further restriction on the dimension is needed. The term $v_n$ is the price for uniformity over the neighbourhood $\Ncal$. It does not depend on $p$ and, since $a>(7/6)^2$ implies $\vartheta_a>1/4$, it satisfies $\sqrt n\,v_n^2\to0$ for $\epsilon<\vartheta_a-1/4$, which is used for inference in Section~\ref{sec:inference}.

\begin{assumption}[Tuning parameters]\label{ass:rate}
Assume the following holds.
\begin{enumerate}
\item[(i)] $\lambda_n\ge C_{\lambda}a_n$ for the constant $C_{\lambda}$ of Proposition~\ref{prop:uniform-estimation}, and $b_n\to0$, $\lambda_n\to0$, $s\lambda_n\to0$ and $s\,d_{\Sigma,n}\to0$.
\item[(ii)] The tolerances $d_{\Sigma,n}$ and $d_n$ are those of Proposition~\ref{prop:uniform-estimation}, or larger deterministic sequences tending to zero.
\item[(iii)] The constants in Assumption~\ref{ass:uniform} do not depend on $n$ or $p$.
\end{enumerate}
\end{assumption}

For Procedure~2 an additional condition controls the interaction between the two steps. Let $\alpha=1+\sqrt2$, $\kappa_2=\kappa_1/2$ and
\begin{equation*}
 \beta=\frac{\bar g_\theta\bar h}{j_\theta}+\bar g_\gamma,\qquad
 \chi=\frac\beta{\kappa_2},\qquad D_\theta=\operatorname{diam}(K_\theta).
\end{equation*}
An error in the slope at one iteration affects the regression at the next iteration directly, through the state, and indirectly, through the estimate of $\theta$. The constants $\bar g_\gamma$ and $\bar g_\theta\bar h/j_\theta$ bound these two effects, and $\chi$ compares their sum with the curvature $\kappa_2$ of the least-squares criterion.

\begin{assumption}[Feedback and penalty for Procedure 2]\label{ass:feedback}
Assume the following holds.
\begin{enumerate}
\item[(i)] $\chi\le\chi_0$ for a constant $\chi_0<1$.
\item[(ii)] $\lambda_n$ satisfies
\begin{equation}\label{eq:small}
 \omega_n=\frac{\lambda_n}{4}+R d_{\Sigma,n}+(D_\theta+2R)d_n
       \le\frac{\lambda_n}{\alpha}.
\end{equation}
\end{enumerate}
\end{assumption}
Part (i) is a contraction condition: the feedback between the two steps has to be weak relative to the curvature of the least-squares step, and this cannot be achieved through the choice of the tuning parameters. It is a sufficient condition, in which $\beta$ bounds the direct and the indirect effect separately and uniformly over $\Ncal$. Part (ii) holds for any penalty satisfying
\begin{equation*}
 \lambda_n\ge C_{\lambda}a_n\ \vee\
 \frac{R d_{\Sigma,n}+(D_\theta+2R)d_n}
      {\alpha^{-1}-1/4}.
\end{equation*}
Since $d_{\Sigma,n}$ is of the order of $b_n$, which is defined over $p^2$ coordinates, such a penalty can be of larger order than $a_n$. For $c\ge1$,
\begin{equation*}
 1\le\frac{L_n(p^c,\delta_n)}{L_n(p,\delta_n)}
 \le p^{(c-1)/\kfn}\vee\sqrt c .
\end{equation*}
The rates below are therefore stated in terms of the penalty $\lambda_n$ that is used.

Proposition~\ref{prop:ident} identifies $\gamma$ when the state is known and $\theta$ when $\gamma$ is known. Under \textup{(A2)} the state depends on both parameters. The following result shows that Assumption~\ref{ass:feedback}\textup{(i)} identifies them jointly on the set over which Procedure~2 is computed.

\begin{proposition}[Joint identification]\label{prop:joint}
Suppose \textup{(A2)}, Assumptions~\ref{ass:process}--\ref{ass:uniform} with $c_\gamma=2R$ and Assumption~\ref{ass:feedback}\textup{(i)} hold, and $\|\gamma\|_1\le R$. Let $t\in K_\theta$ and $d\in\R^p$ with $\|d\|_1\le R$ be such that $t$ maximises $\E[\ell_i(\cdot,d)]$ over $K_\theta$ and, for some $b\in\R$, $(b,d)$ minimises
\begin{equation*}
 (b',d')\ \mapsto\ \E\big[\{y_i-\log g_i(t,d)-b'-z_{i-1}^\top d'\}^2\big]
\end{equation*}
over $b'\in\R$ and $\|d'\|_1\le R$. Then $(t,d)=(\theta,\gamma)$.
\end{proposition}
Thus $(\theta,\gamma)$ is the only fixed point of the population version of Procedure~2 in $K_\theta\times\{d:\|d\|_1\le R\}$. The proposition does not concern parameter values outside this set. The effective Jacobian $A$ of Section~\ref{sec:jacobian} is, up to its sign, the derivative of the population moment of the regression step along the solution of the $\theta$-step, and Proposition~\ref{prop:scope} shows that it is invertible under a condition of the same form.

\subsection{Asymptotic theory}
The bounds for Procedure~2 are stated on the event $\Ecal_n$ and involve the score of the $\theta$-step at the true parameters through
\begin{equation*}
 \zeta_n=\left\|\frac1n\sum_i\phi_i\right\|_2=O_p(n^{-1/2}),
\end{equation*}
where the order follows because $\{\phi_i\}$ is a martingale difference sequence with bounded second moments under Assumption~\ref{ass:norm}\textup{(ii)}.

\begin{theorem}\label{thm:proc1}
	Under \textup{(A1)}, Assumptions~\ref{ass:process}--\ref{ass:norm}, the relevant
	parts of Assumption~\ref{ass:uniform}, and Assumption~\ref{ass:rate},
	\begin{equation*}
		\|\hgam-\gamma\|_2=O_p(\sqrt{s}\lambda_n),\qquad
		\|\hgam-\gamma\|_1=O_p(s\lambda_n),\qquad
		\|\hth-\theta\|_2=O_p(n^{-1/2}+s\lambda_n).
	\end{equation*}
	For the slope, on $\Ecal_n$ and for all sufficiently large $n$,
	\begin{equation*}
		\|\hgam-\gamma\|_2\le\frac{2\sqrt2\sqrt{s}\lambda_n}{\kappa_2},
		\qquad
		\|\hgam-\gamma\|_1\le\frac{(4+4\sqrt2)s\lambda_n}{\kappa_2}.
	\end{equation*}
\end{theorem}

\begin{theorem}\label{thm:proc2}
	Suppose \textup{(A2)} and Assumptions~\ref{ass:process}--\ref{ass:feedback} hold, and $\|\gamma\|_1\le R$. Write
	$e_k=\|\hgam^{[k]}-\gamma\|_2$, $e_0=\|\gamma\|_2$, and
	\begin{equation*}
		F_n=\frac{\bar g_\theta}{j_\theta}(\zeta_n+2R d_n),\qquad
		B_n=\frac{\sqrt2\sqrt{s}\lambda_n+F_n}{\kappa_2}.
	\end{equation*}
	On the single event $\Ecal_n$, simultaneously for every $k\ge1$,
	\begin{align}
		e_k&\le\chi e_{k-1}+B_n
		\le\chi^k e_0+\frac{1-\chi^k}{1-\chi}B_n,\label{eq:pathrate}\\
		\|\hgam^{[k]}-\gamma\|_1
		&\le\left\{(1+\alpha)\sqrt{s}
		+\frac{\beta e_{k-1}+F_n}{(1-\alpha^{-1})\lambda_n}\right\}e_k,
		\label{eq:l1path}\\
		\|\hth^{[k]}-\theta\|_2
		&\le j_\theta^{-1}(\zeta_n+\bar h e_k+2R d_n).\label{eq:thetapath}
	\end{align}
\end{theorem}

\begin{corollary}\label{cor:rate}
	Under the assumptions of Theorem~\ref{thm:proc2}, after any iteration $k_n$ with
	$\chi^{k_n}\|\gamma\|_2\le\lambda_n$,
	\begin{equation}\label{eq:reported}
		\|\hgam^{[k_n]}-\gamma\|_1=O_p(s\lambda_n),\qquad
		\|\hgam^{[k_n]}-\gamma\|_2=O_p(\sqrt{s}\lambda_n),\qquad
		\|\hth^{[k_n]}-\theta\|_2=O_p(n^{-1/2}+\sqrt{s}\lambda_n).
	\end{equation}
	For $0<\chi<1$, take $k_n\ge\max\{1,\lceil\log^+(\|\gamma\|_2/\lambda_n)/\log(1/\chi)\rceil\}$. One iteration suffices when $\chi=0$. A deterministic bound replaces $\|\gamma\|_2$ by $R$ and $\chi$ by a known $0<\chi_0<1$. Moreover, \eqref{eq:reported} holds after any iteration $k_n\ge1$, possibly selected from the data, at which $\|\hgam^{[k_n]}-\hgam^{[k_n-1]}\|_2\le\lambda_n$.
\end{corollary}

Theorem~\ref{thm:proc1} shows that, under \textup{(A1)}, the LASSO estimator in the log-linear model \eqref{eq:logmodel1} attains the same rates as in a linear regression, and that the estimation error of $\gamma$ enters the rate of $\hth$ through its $\ell_1$ norm. For Procedure~2, \eqref{eq:pathrate} shows that the error of the slope contracts geometrically at rate $\chi$ towards $B_n/(1-\chi)$, which is of order $\sqrt s\lambda_n$ in probability, so that a number of iterations of order $\log(\|\gamma\|_2/\lambda_n)$ suffices (Corollary~\ref{cor:rate}). The bounds hold for every iterate. They do not imply that the iterates converge as $k\to\infty$ in a given sample, and the two steps do not optimise a common criterion. The last part of Corollary~\ref{cor:rate} covers the rule that stops the alternation when the slope changes by at most $\lambda_n$ in the Euclidean norm. No moment condition on the durations beyond Assumption~\ref{ass:process}\textup{(iii)} is used, so that both results cover durations with infinite mean.

\subsection{Data-driven choice of the radius}\label{sec:radius}

Procedure~2 requires a radius $R\ge\|\gamma\|_1$, which is not known in practice. The radius also enters Theorem~\ref{thm:proc2} through the neighbourhood $\Ncal$, for which $c_\gamma=2R$, and through the penalty condition \eqref{eq:small}, so that an unnecessarily large value is costly. In this section we construct a radius $\hR$ from the data and show that, for a fixed constant $\bar R$, $\|\gamma\|_1\le\hR\le\bar R$ with probability tending to one, so that the conclusions of Theorem~\ref{thm:proc2} remain valid for Procedure~2 with $R=\hR$. Proofs are given in Appendix~\ref{app:radius}.

Since $\E z_{i-1}=0$, $\Sigma$ is the covariance matrix of $z_{i-1}$. For $b\in\R^p$ we write $\|b\|_\Sigma=(b^\top\Sigma b)^{1/2}$ for the standard deviation of $z_{i-1}^\top b$, and we let $\bar\sigma_z^2=\max_{k\in[p]}\Sigma_{kk}$. The construction rests on two observations. First, since $\gamma$ has $s$ non-zero coordinates and $\lambda_{\min}(\Sigma)>\kappa_1$,
\begin{equation}\label{eq:radius-l1}
 \|\gamma\|_1\le\sqrt s\,\|\gamma\|_2\le(s/\kappa_1)^{1/2}\|\gamma\|_\Sigma ,
\end{equation}
so that it suffices to bound the standard deviation of the index $z_{i-1}^\top\gamma$. Second, let
\begin{equation*}
 \go=\Sigma^{-1}\Cov(z_{i-1},y_i)=\gamma+\Sigma^{-1}\E[z_{i-1}\log g_i]
\end{equation*}
denote the slope of the population linear projection of $y_i$ on $z_{i-1}$, where the second equality holds under \textup{(A2)} (see Section~\ref{sec:transformation}). By the triangle inequality,
\begin{equation*}
 \|\gamma\|_\Sigma\le\|\go\|_\Sigma+\|\go-\gamma\|_\Sigma .
\end{equation*}
The first term on the right-hand side is the standard deviation of the linear projection of $y_i$ on $z_{i-1}$ and can be estimated by a least-squares regression. The second term is the omitted-state bias of that regression, measured in the norm $\|\cdot\|_\Sigma$. It equals the standard deviation of the linear projection of $\log g_i$ on $z_{i-1}$ and cannot be estimated without an estimate of the state. The procedure therefore requires an upper bound $\bar\sigma_g$ for this term. Explicit bounds, which depend on the parameter set $K_\theta$ and, when available, on information about the innovations and the covariates, are given at the end of this section.

In high dimensions the projection of $y_i$ on all covariates cannot be estimated by least squares, and we use the covariates selected by two preliminary LASSO regressions. Let $\bar y=n^{-1}\sum_iy_i$ and $\widehat v=n^{-1}\sum_iz_{i-1}(y_i-\bar y)$. For a non-empty set $I\subseteq[p]$, let $z_{i-1,I}$ and $\widehat v_I$ denote the corresponding sub-vectors of $z_{i-1}$ and $\widehat v$, let $\widehat\Sigma_I$ be the sub-matrix of $\hSig$ with rows and columns in $I$, and let
\begin{equation*}
 \widehat\sigma_y(I)^2=\widehat v_I^\top\widehat\Sigma_I^{-1}\widehat v_I,\qquad
 \hc(I)^2=\min\Big\{\sum_{k,l\in I}\big|(\widehat\Sigma_I^{-1})_{kl}\big|,\ \frac{|I|}{\lambda_{\min}(\widehat\Sigma_I)}\Big\}.
\end{equation*}
Thus $\widehat\sigma_y(I)^2$ is the mean square of the fitted values of the least-squares regression of $y_i-\bar y$ on $z_{i-1,I}$, and estimates the variance of the linear projection of $y_i$ on $z_{i-1,I}$. The factor $\hc(I)$ bounds the $\ell_1$ norm of a coefficient vector supported on $I$ by a multiple of the root mean square of the corresponding index, and plays the role of $(s/\kappa_1)^{1/2}$ in \eqref{eq:radius-l1}.

\paragraph{Procedure 3 (radius for Procedure 2).}
Let $p_0\ge1$ be an integer and let $\bar\sigma_g>0$.
\begin{enumerate}
\item Compute $\hth^{[0]}$ and $\widetilde y_i^{[1]}=y_i-\log g_i(\hth^{[0]},0)$ as in Procedure~2.
\item Compute the slopes $\widetilde\gamma$ and $\widetilde\gamma^{\circ}$ of two LASSO regressions, each with an intercept and without the constraint $\|d\|_1\le R$:
\begin{equation*}
\begin{aligned}
 (\widetilde b,\widetilde\gamma)&\in\argmin_{b\in\R,\,d\in\R^p}
 \left\{\frac1{2n}\sum_i(\widetilde y_i^{[1]}-b-z_{i-1}^\top d)^2+\lambda_n\|d\|_1\right\},\\
 (\widetilde b^{\circ},\widetilde\gamma^{\circ})&\in\argmin_{b\in\R,\,d\in\R^p}
 \left\{\frac1{2n}\sum_i(y_i-b-z_{i-1}^\top d)^2+\lambda_n^{\circ}\|d\|_1\right\}.
\end{aligned}
\end{equation*}
\item Let $\widetilde S$ be the support of $\widetilde\gamma$ if it has at least $p_0$ elements. Otherwise, add to the support the covariates that enter the LASSO path of this regression next as the penalty is decreased, until $\widetilde S$ has $p_0$ elements. Define $\widetilde S^{\circ}$ in the same way from $\widetilde\gamma^{\circ}$, and let $\hS=\widetilde S\cup\widetilde S^{\circ}$.
\item Set
\begin{equation}\label{eq:Rhat}
 \hR=\hc(\hS)\big\{\widehat\sigma_y(\hS)+\bar\sigma_g\big\}.
\end{equation}
\item Run Procedure~2 with $R=\hR$.
\end{enumerate}
Thus $\widetilde\gamma$ is the first iterate of Procedure~2 computed without the constraint, and $\widetilde\gamma^{\circ}$ is an estimator of $\go$.

\begin{assumption}[Radius]\label{ass:radius}
Assume the following holds.
\begin{enumerate}
\item[(i)] $\|\go-\gamma\|_\Sigma\le\bar\sigma_g-\delta_g$ for a constant $\delta_g>0$.
\item[(ii)] The quantities $\|\hSig-\Sigma\|_{\max}$, $\|\widehat v-\Cov(z_{i-1},y_i)\|_\infty$ and $n^{-1}\sum_i(y_i-\bar y)^2-\Var(y_i)$ tend to zero in probability.
\item[(iii)] There is an integer $p_1\ge p_0$, independent of $n$, such that the supports of $\widetilde\gamma$ and $\widetilde\gamma^{\circ}$ have at most $p_1$ elements with probability tending to one.
\item[(iv)] One of the following conditions holds:
 \begin{enumerate}
 \item[(a)] $\|\widetilde\gamma^{\circ}-\go\|_\Sigma\to0$ in probability and $p_0\ge s\bar\sigma_z^2/\kappa_1$.
 \item[(b)] There is a constant $\varrho\in[0,1)$ such that $\Prob\{\|\widetilde\gamma-\gamma\|_\Sigma\le\varrho\|\gamma\|_\Sigma\}\to1$ and $p_0\ge s\bar\sigma_z^2/\{\kappa_1(1-\varrho^2)\}$.
 \item[(c)] $\Prob(S\subseteq\hS)\to1$.
 \end{enumerate}
\end{enumerate}
\end{assumption}
Part (i) is discussed below. Part (ii) is a law of large numbers for the second moments of $(y_i,z_{i-1})$ in the maximum norm. For the first quantity, it holds under Assumptions~\ref{ass:process}--\ref{ass:norm} when $b_n\to0$, by \eqref{eq:finite-gram}. Part (iii) restricts the number of covariates selected by the two preliminary regressions. Part (iv) requires only one of the two regressions to be informative about the index $z_{i-1}^\top\gamma$. Condition (a) requires the LASSO regression of $y_i$ on $z_{i-1}$ to be consistent for the projection slope $\go$ in the norm $\|\cdot\|_\Sigma$. This holds without sparsity of $\go$ if $\|\go\|_1$ is bounded and the penalty $\lambda_n^{\circ}$ tends to zero and dominates the score of this regression (Lemma~\ref{r:lem:slow}). Condition (b) requires the first iterate of Procedure~2 to have a relative error bounded away from one (see Proposition~\ref{r:prop:firststep}). Condition (c) is a screening property, under which no restriction on $p_0$ is needed. In each case the number $s$ of non-zero coefficients is bounded, since $s<p_0$ under (a) and (b), and $s\le2p_1$ for all sufficiently large $n$ under (c).

\begin{theorem}\label{r:thm:R}
Suppose \textup{(A2)} and Assumptions~\ref{ass:process}--\ref{ass:norm} and~\ref{ass:radius} hold, and let $\hR$ be given by \eqref{eq:Rhat}. Then, for every constant $\bar R>(2p_1/\kappa_1)^{1/2}\{\sup_n\Var(y_i)^{1/2}+\bar\sigma_g\}$,
\begin{equation*}
 \Prob\big(\|\gamma\|_1\le\hR\le\bar R\big)\to1 .
\end{equation*}
\end{theorem}

\begin{corollary}\label{r:cor:proc2}
Suppose the assumptions of Theorem~\ref{r:thm:R} hold, and the assumptions of Theorem~\ref{thm:proc2} hold with the radius $\bar R$, that is, with $\Ncal$ and $\Ecal_n$ defined with $c_\gamma=2\bar R$. Then, with probability tending to one, \eqref{eq:pathrate}--\eqref{eq:thetapath} hold for the iterates of Procedure~2 with $R=\hR$, with $\bar R$ in place of $R$ in $\omega_n$ and $F_n$, and \eqref{eq:reported} holds after any iteration $k_n$ with $\chi^{k_n}\|\gamma\|_2\le\lambda_n$.
\end{corollary}
Thus the radius can be chosen from the data at the cost of specifying the constant $\bar\sigma_g$. If, in addition, $\max_k\|\hgam^{[k]}\|_1<\hR$ for the computed iterates, then the constraint is not binding and the iterates coincide with those of the alternating procedure without a constraint.

\paragraph{Choice of $\bar\sigma_g$.}
By Lemma~\ref{r:lem:proj}, $\|\go-\gamma\|_\Sigma$ is the standard deviation of the linear projection of $\log g_i$ on $z_{i-1}$ and is therefore at most the standard deviation of $\log g_i$. If $t_1+t_2<1$ for all $t\in K_\theta$, then
\begin{equation*}
 \Var(\log g_i)^{1/2}\le\arccosh\Big[\Big\{1+\frac{C_1}{1-\bar m}\Big\}^{1/2}\Big],\qquad \bar m=\max_{t\in K_\theta}(t_1+t_2),
\end{equation*}
where $C_1$ is the upper bound for $t_1$ in \eqref{eq:compact} (Proposition~\ref{r:prop:Bany}). This bound requires no assumption on the dependence between the covariates and past innovations or on the distribution of the innovations, and any $\bar\sigma_g$ larger than it satisfies Assumption~\ref{ass:radius}\textup{(i)}. Smaller constants are available under additional information. If the innovations are i.i.d.\ and $z_{i-1}$ depends on the innovation sequence only through $\eta_{i-1},\dots,\eta_{i-L}$ (Definition~\ref{r:def:FL}), then $\|\go-\gamma\|_\Sigma\le\sqrt L\,\arccosh\{(1+C_1/c_2)^{1/2}\}$, where $c_2$ is the lower bound for $t_2$ in \eqref{eq:compact}. This bound does not require $t_1+t_2<1$ (Proposition~\ref{r:prop:Bfm}). Further improvements are available when the distribution of the innovations is known, or is dominated by the unit exponential distribution in the convex order, which is the case for Weibull and gamma innovations with shape parameter at least one. These constants are derived in Appendix~\ref{app:radius} and collected in Table~\ref{r:tab:B}.

\subsection{Calendar-time sampling}\label{sec:calendar-estimation}

The preceding results are stated for a deterministic number $n$ of events. In applications the durations are typically observed over a calendar window $[0,T]$. Let $T_0=0$, so that the window starts at an event and the $m$th event occurs at time $T_m=\sum_{i=1}^mx_i$. The number of completed durations,
\begin{equation*}
 n(T)=\max\{m\ge0:\ T_m\le T\},
\end{equation*}
is then random and depends on the durations themselves. A window that starts between two events, so that the first duration is left-censored, requires a separate treatment and is not considered here. In this section we show that the rates of Theorems~\ref{thm:proc1} and~\ref{thm:proc2} carry over to the estimators computed from the first $n(T)$ durations, i.e., the duration in progress at time $T$ is not used. The argument does not condition on $n(T)$. Instead, we establish versions of the bounds of Section~\ref{sec:rates} that hold simultaneously for all sample sizes beyond a deterministic threshold, and evaluate them at $n(T)$. As a consequence, neither a finite mean duration nor a limit distribution for $n(T)$ is required. Proofs are given in Appendix~\ref{app:calendar-estimation}.

We consider a sequence of models indexed by $T$. For each $T$ the data are generated by \eqref{eq:duration}--\eqref{eq:acd}, with a dimension $p=p_T$ and parameters that may depend on $T$ but are held fixed as the number $m$ of events varies. The index $T$ is suppressed in the notation. All stationarity and dependence conditions are imposed on the sequence of events and not in calendar time.

\begin{assumption}[Event-time process]\label{e:base}
Assume the following holds for every $T$, with constants that do not depend on $T$.
\begin{enumerate}
\item[(i)] $\{(y_i,z_i)\}_{i\in\mathbb Z}$ is strictly stationary, ergodic and $\tau$-mixing with $\tau(k)\le C_\tau k^{-a}$ for all $k\ge1$, for an exponent $a>\{(\varsigma-1)/(\varsigma-2)\}^2$.
\item[(ii)] $\eta_i>0$ almost surely, $\Prob(\eta_i>v)+\Prob(|\log\eta_i|>v)\le C_\eta e^{-c_\eta v}$ for all $v\ge0$, and $\E\varepsilon_i^{\sigma_0}\le C$ for some $\sigma_0>0$.
\item[(iii)] Assumptions~\ref{ass:design} and~\ref{ass:norm} hold.
\item[(iv)] \textup{(A1)} holds for Procedure~1 and \textup{(A2)} holds for Procedure~2.
\end{enumerate}
\end{assumption}

For a sample of $m$ events, let $\ell_m(t,d)=m^{-1}\sum_{i\le m}\ell_i(t,d)$. The neighbourhood $\Ncal$ and the population quantities of Section~\ref{sec:procedures} are defined as before.

\begin{assumption}[Uniform regularity]\label{e:reg}
The set $K_\theta$ does not depend on $T$, the distance from $\theta$ to its boundary is bounded away from zero, and $c_\gamma=O(1)$. Assumption~\ref{ass:uniform} holds for every $T$, with the exponent $\rR$ and the bound $C_R$ in \eqref{eq:nbhd}, the constant $j_\theta$ and the bounds $\bar g_\theta$, $\bar h$, $\bar g_\gamma$ and $h_\infty$ independent of $T$.
\end{assumption}
By Lemma~\ref{lem:ratio}, the moment condition \eqref{eq:nbhd} holds with $C_R$ independent of $T$ if
\begin{equation*}
 \sup_{t\in K_\theta}\theta_2^{2\rR}t_2^{\sigma-2\rR}\le\rho
\end{equation*}
for a constant $\rho<1$, where $\sigma=\min(\sigma_0/2,1)$. This is the case if $t_2\ge t_2^->\theta_2^{2\rR/(2\rR-\sigma)}$ on $K_\theta$, with a margin that does not depend on $T$. This restricts $K_\theta$ to values of $t_2$ that are not much smaller than $\theta_2$, and is compatible with an infinite mean duration. The curvature condition \eqref{eq:population-curvature} is a separate requirement.

For each $m\ge1$, let $(\hgam_m,\hth_m)$ denote the estimators of Procedure~1 and $(\hgam_m^{[k]},\hth_m^{[k]})$, $k\ge0$, the iterates of Procedure~2 with a fixed radius $R\ge\|\gamma\|_1$, so that $c_\gamma=2R$, computed from the first $m$ events with the criterion $\ell_m$ and a penalty $\lambda_m$. The estimators available at time $T$ are those with $m=n(T)$.

The tolerances of Section~\ref{sec:rates} are replaced by sequences that are valid simultaneously in $m$. Let $\delta_T\in(0,1)$ be deterministic, let
\begin{equation*}
 \varpi_m=\big\{(\lfloor\log_2m\rfloor+1)(\lfloor\log_2m\rfloor+2)\big\}^{-1},
\end{equation*}
and let $a_m$, $b_m$, $v_m$ and $c_m=C\{m\delta_T\varpi_m\}^{-1/2}$ be the sequences defined in \eqref{e:levels}. They are the analogues of $a_n$, $b_n$, $v_n$ and $n^{-1/2}$, respectively, inflated by powers of $\log m$ and by a factor depending on $\delta_T$. Let $d_{\Sigma,m}=Cb_m$, $d_m=Cv_m$ and $\zeta_m=\|m^{-1}\sum_{i\le m}\phi_i\|_2$. Lemma~\ref{e:event} shows that there is an event $\Ecal_T$ with $\Prob(\Ecal_T)\ge1-\delta_T$ on which, simultaneously for all $m$, $\zeta_m\le c_m$ and the analogues of \eqref{eq:gram-event} and \eqref{eq:uniftheta}--\eqref{eq:unifmixed} hold with these tolerances, the analogue of \eqref{eq:concave} holds if $Cv_m\le j_\theta$, and the left-hand side of the analogue of \eqref{eq:score-event} is at most $Ca_m$ if $a_m$ and $v_m$ are at most one. For Procedure~2 we maintain the contraction condition $\chi\le\chi_0<1$ of Assumption~\ref{ass:feedback} and require the penalty to satisfy the analogue of \eqref{eq:small},
\begin{equation}\label{e:penalty}
\lambda_m\ge C_{\lambda}a_m\vee c_m,\qquad \frac{\lambda_m}{4}+Rd_{\Sigma,m}+(D_\theta+2R)d_m\le\frac{\lambda_m}{\alpha},
\end{equation}
which holds, for example, for $\lambda_m$ equal to the maximum of $C_{\lambda}a_m$, $c_m$ and $\{Rd_{\Sigma,m}+(D_\theta+2R)d_m\}/(\alpha^{-1}-1/4)$.

\begin{theorem}\label{e:estimation}
Suppose Assumptions~\ref{e:base} and~\ref{e:reg} hold, $n(T)<\infty$ almost surely, and $m_T\to\infty$ is a deterministic sequence with $\Prob(n(T)<m_T)\to0$. Suppose further that $\delta_T\to0$ and that $a_m$, $b_m$, $v_m$, $\lambda_m$, $s\lambda_m$ and $s\,d_{\Sigma,m}$ tend to zero uniformly over $m\ge m_T$ as $T\to\infty$.
\begin{enumerate}
\item[(i)] For Procedure~1 with $\lambda_m\ge C_{\lambda}a_m\vee c_m$,
\begin{equation*}
\begin{gathered}
\|\hgam_{n(T)}-\gamma\|_1=O_p(s\lambda_{n(T)}),\qquad \|\hgam_{n(T)}-\gamma\|_2=O_p(\sqrt{s}\lambda_{n(T)}),\\
\|\hth_{n(T)}-\theta\|_2=O_p(c_{n(T)}+s\lambda_{n(T)}).
\end{gathered}
\end{equation*}
\item[(ii)] For Procedure~2, suppose in addition that $\|\gamma\|_1\le R$, $\chi\le\chi_0<1$ and \eqref{e:penalty} holds, and let $e_{m,k}=\|\hgam_m^{[k]}-\gamma\|_2$. Then, for all sufficiently large $T$, on the event $\Ecal_T$, simultaneously for all $m\ge m_T$ and all $k\ge1$,
\begin{equation*}
\begin{aligned}
e_{m,k}&\le\chi e_{m,k-1}+B_m\le\chi^k\|\gamma\|_2+\frac{1-\chi^k}{1-\chi}B_m,\\
\|\hgam_m^{[k]}-\gamma\|_1&\le\left\{(1+\alpha)\sqrt{s}+\frac{\beta e_{m,k-1}+F_m}{(1-\alpha^{-1})\lambda_m}\right\}e_{m,k},\\
\|\hth_m^{[k]}-\theta\|_2&\le j_\theta^{-1}(\zeta_m+\bar h e_{m,k}+2Rd_m),
\end{aligned}
\end{equation*}
where $F_m=(\bar g_\theta/j_\theta)(\zeta_m+2Rd_m)$ and $B_m=(\sqrt2\sqrt{s}\lambda_m+F_m)/\kappa_2$. Consequently, for any iteration $k$ with $\chi^k\|\gamma\|_2\le\lambda_{n(T)}$, the rates in (i) hold for $(\hgam^{[k]}_{n(T)},\hth^{[k]}_{n(T)})$, with $\|\hth^{[k]}_{n(T)}-\theta\|_2=O_p(c_{n(T)}+\sqrt{s}\lambda_{n(T)})$.
\end{enumerate}
Here $X_T=O_p(r_{n(T)})$ means that $X_T/r_{n(T)}$ is bounded in probability.
\end{theorem}
The rates are those of Theorems~\ref{thm:proc1} and~\ref{thm:proc2} evaluated at the random sample size, with $n^{-1/2}$ replaced by $c_{n(T)}$ and with penalties that are larger by logarithmic factors, which is the price for uniformity over the sample size. The threshold $m_T$ can be of polynomial order in $T$ whatever the tail of the durations: if $\|\gamma\|_1$ is bounded, then $\Prob(n(T)<m_T)\to0$ for $m_T=\lfloor T^{\sigma_x}/\log(eT)\rfloor$ with $\sigma_x=\min(\sigma_0/2,1)$, by Lemma~\ref{e:clocklemma}. As in Corollary~\ref{cor:rate}, replacing $\|\gamma\|_2$ by $R$ and $\chi$ by $\chi_0$ gives a deterministic number of iterations.

\section{Inference}
\label{sec:inference}

We now turn to inference on an individual coefficient $\gamma_j$, $j\in[p]$. As in the linear model, the LASSO estimators of Section~\ref{sec:estimation} are biased by the penalty and do not have a tractable limiting distribution, and we correct the bias by a one-step update along an estimated direction \citep[cf.][]{zhang2014,vdg2014debias,javanmard2014}. In our model the state $g_i$ is latent and depends on both $\theta$ and $\gamma$, so that the moment condition of the regression step depends on the slope also through the state, and on the estimator of $\theta$. Section~\ref{sec:jacobian} derives the matrix that replaces $\Sigma$ in the bias correction, which we call the effective Jacobian. Section~\ref{sec:debias} defines the de-biased estimator, Sections~\ref{sec:infassumptions} and~\ref{sec:infasymptotics} state the assumptions and the asymptotic distribution, and Section~\ref{sec:calendar} treats calendar-time sampling. Throughout this section \textup{(A2)} holds.

\subsection{The effective Jacobian}\label{sec:jacobian}

Let $a_i(t,d)=\varepsilon_i(d)/g_i(t,d)$ denote the standardised residual durations, so that $a_i(\theta,\gamma)=\eta_i$. Differentiating $\ell_i(t,d)$ gives the score of the $\theta$-step and its derivatives,
\begin{equation*}
\begin{aligned}
	\phi_i(t,d)&=(a_i(t,d)-1)h_i(t,d),\\
	\nabla_t\phi_i&=-a_i h_ih_i^\top+(a_i-1)\nabla_t^2\log g_i,\\
	\nabla_d\phi_i&=-a_i h_i(z_{i-1}+q_i)^\top
	+(a_i-1)\nabla_d\nabla_t\log g_i,
\end{aligned}
\end{equation*}
where the arguments $(t,d)$ are omitted in the last two lines. At the true parameters, $h_i$, $q_i$ and the second derivatives of $\log g_i$ are $\Gcal_{i-1}$-measurable and $\E[\eta_i\mid\Gcal_{i-1}]=1$, so that the matrices $J_\theta$ and $H$ in \eqref{eq:transmaps} satisfy
\begin{equation}\label{eq:H}
	J_\theta=\E h_i h_i^\top,\qquad
	H=\E[h_i(z_{i-1}+q_i)^\top]=G_\theta^\top+\E[h_iq_i^\top].
\end{equation}
These identities use only the conditional mean restriction on $\eta_i$. In particular, the information matrix equality $\E[\phi_i\phi_i^\top]=J_\theta$, which holds when $\Var(\eta_i\mid\Gcal_{i-1})=1$, is not imposed. The derivatives of the state are obtained by differentiating the recursion in \eqref{eq:pseudodefs},
\begin{equation*}
	\begin{split}
		\nabla_tg_i&=(1,\varepsilon_{i-1}(d),g_{i-1})^\top+t_2\nabla_tg_{i-1},\\
		\nabla_dg_i&=-t_1\varepsilon_{i-1}(d)z_{i-2}+t_2\nabla_dg_{i-1},
	\end{split}
\end{equation*}
with the derivatives of the initial value determined by the initialisation of the recursion.

Consider the population moment of the regression step, $\E[z_{i-1}\{y_i-m_2-z_{i-1}^\top d-\log g_i(t,d)\}]$. At $(\theta,\gamma)$ its derivatives with respect to $d$ and $t$ are $-(\Sigma+G_\gamma)$ and $-G_\theta$, respectively. Since $\hth$ solves the score equation of the $\theta$-step at the estimated slope, a perturbation of the slope changes the estimator of $\theta$ by $-J_\theta^{-1}H$ times the perturbation, to first order. The derivative of the regression moment with respect to the slope, taking this response into account, is therefore $-A$, where
\begin{equation*}
	A=\Sigma+G_\gamma-G_\theta J_\theta^{-1}H.
\end{equation*}
We refer to $A$ as the effective Jacobian. With $\widetilde z_{i-1}=z_{i-1}-G_\theta J_\theta^{-1}h_i$, it can be written as
\begin{equation}\label{eq:Aalt}
	A=\E\{\widetilde z_{i-1}(\widetilde z_{i-1}+q_i)^\top\}.
\end{equation}
In contrast to $\Sigma$, the matrix $A$ is in general not symmetric.

\begin{proposition}\label{prop:scope}
Suppose \textup{(A2)} and Assumption~\ref{ass:norm}\textup{(ii)} hold, the population moments $\E[z_{i-1}\{y_i-m_2-z_{i-1}^\top d-\log g_i(t,d)\}]$ and $\E\phi_i(t,d)$ are continuously differentiable in a neighbourhood of $(\theta,\gamma)$, and $J_\theta$ is invertible. Then the derivative at $d=\gamma$ of the first moment, evaluated along the solution $t(d)$ of $\E\phi_i(t(d),d)=0$, equals $-A$, and \eqref{eq:Aalt} holds. The same is true for any differentiable $\Gcal_{i-1}$-measurable state recursion in place of \eqref{eq:pseudodefs}. Moreover, under Assumption~\ref{ass:design}\textup{(i)},
\begin{equation*}
 \sigma_{\min}(A)\ge\kappa_1-
 \{\opnorm{G_\gamma}+\opnorm{G_\theta}\opnorm{J_\theta^{-1}}\opnorm H\}.
\end{equation*}
\end{proposition}
The lower bound shows that $A$ is invertible when the dependence of the state on the covariates is weak relative to $\kappa_1$. It does not imply that the columns of $A^{-1}$ are sparse or bounded in $\ell_1$ norm, which is assumed in Section~\ref{sec:infassumptions}.

\subsection{The de-biased estimator}\label{sec:debias}

Let $(\hth,\hgam)$ denote the estimators of Procedure~1 or the final iterates of Procedure~2, and write $\widehat h_i$, $\widehat q_i$ and $\widehat\phi_i$ for $h_i$, $q_i$ and $\phi_i$ evaluated at $(\hth,\hgam)$. The blocks of $A$ are estimated by
\begin{equation*}
\begin{aligned}
 \hGt&=\frac1n\sum_iz_{i-1}\widehat h_i^\top,&
 \hGg&=\frac1n\sum_iz_{i-1}\widehat q_i^\top,\\
 \hJ&=-\nabla_t^2\ell_n(\hth,\hgam),&
 \hH&=\frac1n\sum_i\widehat h_i(z_{i-1}+\widehat q_i)^\top .
\end{aligned}
\end{equation*}
The estimator $\hH$ is the sample analogue of the expression $\E[h_i(z_{i-1}+q_i)^\top]$ for $H$ in \eqref{eq:H}. It differs from the sample cross-derivative $-\nabla_d\nabla_t\ell_n(\hth,\hgam)$, which appears in the expansion of the score of the $\theta$-step, by a term that has mean zero at the true parameters. Lemma~\ref{lem:block} bounds the difference. The estimator of the effective Jacobian and the de-biasing direction for $\gamma_j$ are
\begin{equation}\label{eq:Ahat}
\begin{gathered}
 \hA=\hSig+\hGg-\hGt\hJ^{-1}\hH,\\
 \hw_j\in\argmin_{w\in\R^p}\|w\|_1
 \quad\text{subject to}\quad(\hA^\top w)_j=1,\quad
 \max_{k\ne j}|(\hA^\top w)_k|\le\mu_n,
\end{gathered}
\end{equation}
where $\hSig=n^{-1}\sum_iz_{i-1}z_{i-1}^\top$ and $\mu_n>0$ is a tolerance specified in Assumption~\ref{ass:rate2}. The programme is of CLIME type \citep{cai2011clime} and is applied to $\hA^\top$ because $A$ is not symmetric. Its constraints relax the equation $A^\top w=e_j$, where $e_j$ is the $j$th unit vector, in every coordinate except the $j$th. If the $j$th coordinate were relaxed as well, to $\|\hA^\top w-e_j\|_\infty\le\mu_n$, then by Lemma~\ref{lem:direction}\textup{(i)} the estimator $\check\gamma_j$ in \eqref{eq:est} would be replaced by $(1-\mu_n)\check\gamma_j+\mu_n\hgam_j$, where $\check\gamma_j$ is computed with the tolerance $\mu_n/(1-\mu_n)$, and would thus retain the fraction $\mu_n$ of the first-stage error $\hgam_j-\gamma_j$. The intercept and the residuals are recomputed at $(\hth,\hgam)$, and the de-biased estimator $\check\gamma_j$ of $\gamma_j$ is defined by
\begin{equation}\label{eq:est}
\begin{aligned}
 \widehat m_2&=\frac1n\sum_i\{y_i-z_{i-1}^\top\hgam-\log g_i(\hth,\hgam)\},\\
 \widehat\nu_i&=y_i-z_{i-1}^\top\hgam-\log g_i(\hth,\hgam)-\widehat m_2,\\
 \check\gamma_j&=\hgam_j+\hw_j^\top\frac1n\sum_i z_{i-1}\widehat\nu_i.
\end{aligned}
\end{equation}
The asymptotic variance of $\check\gamma_j$ is estimated by
\begin{equation}\label{eq:varest}
 \widehat\Omega_j=\frac1n\sum_i\widehat W_i^2,\qquad
 \widehat W_i=\hw_j^\top z_{i-1}\widehat\nu_i
          -\hw_j^\top\hGt\hJ^{-1}\widehat\phi_i .
\end{equation}
The second term of $\widehat W_i$ accounts for the estimation of $\theta$. If $\hJ$ is singular or the programme in \eqref{eq:Ahat} has no solution, $\check\gamma_j$ and $\widehat\Omega_j$ may be defined arbitrarily. Under the assumptions below, this occurs with probability tending to zero.

\subsection{Assumptions}\label{sec:infassumptions}

\begin{assumption}[Effective Jacobian]\label{ass:ident2}
Assume the following holds, with constants that do not depend on $n$ or $p$.
\begin{enumerate}
\item[(i)] The entries of $J_\theta$, $G_\theta$, $G_\gamma$ and $H$ are bounded, and $\lambda_{\min}(J_\theta)\ge j_0>0$.
\item[(ii)] $A$ is invertible and $\|A^{-1}\|_{L_1}\le C_A$.
\item[(iii)] $w_j=A^{-\top}e_j$ satisfies $\|w_j\|_1\le C_w$, and we write $s_j=\|w_j\|_0$.
\end{enumerate}
\end{assumption}

\begin{assumption}[Rates and score of the $\theta$-step]\label{ass:rate2}
Assume the following holds.
\begin{enumerate}
\item[(i)] $\|\hgam-\gamma\|_1=O_p(r_{\gamma,n})$ and $\|\hth-\theta\|_2=O_p(r_{\theta,n})$ for deterministic sequences $r_{\gamma,n},r_{\theta,n}\to0$, and we write $D_n=r_{\gamma,n}+r_{\theta,n}$.
\item[(ii)] The score of the $\theta$-step satisfies
\begin{equation*}
 \left\|\frac1n\sum_i\phi_i(\hth,\hgam)\right\|_2=o_p(n^{-1/2}).
\end{equation*}
\item[(iii)] The tolerance in \eqref{eq:Ahat} is
\begin{equation*}
 \mu_n=C_{\mu,n}\rho_n,\qquad \rho_n=b_n+D_n,\qquad C_{\mu,n}\longrightarrow\infty,
\end{equation*}
and
\begin{align*}
 \rho_n&\to0,\qquad s_j\mu_n\to0,\qquad
 \sqrt n\,D_n^2\to0,\\
 \sqrt n\mu_n r_{\gamma,n}&\to0,\qquad
 \sqrt n\,s_j\mu_n a_n\to0.
\end{align*}
\end{enumerate}
\end{assumption}
By Theorem~\ref{thm:proc1} and Corollary~\ref{cor:rate}, part (i) holds with $r_{\gamma,n}=s\lambda_n$ and $r_{\theta,n}=n^{-1/2}+s\lambda_n$, and for Procedure~2 also with $r_{\theta,n}=n^{-1/2}+\sqrt s\lambda_n$. Part (ii) holds when $\hth$ maximises $\ell_n(\cdot,\hgam)$ in the interior of $K_\theta$, which occurs with probability tending to one because $\theta$ is an interior point of $K_\theta$ and $\hth$ is consistent. If the recursion is started from a fixed initial value, the score changes by $o_p(n^{-1/2})$ by Lemma~\ref{lem:initialize}. With $S_n=s\vee s_j\vee(b_n/\lambda_n)\vee1$, the rate conditions in part (iii) are implied by
\begin{equation*}
 C_{\mu,n}S_n^2\sqrt n\lambda_n^2\longrightarrow0 .
\end{equation*}
Thus the sparsity levels $s$ and $s_j$ enter the rate condition quadratically, and not linearly as for the de-biased LASSO in the linear model. This is because the effective Jacobian is evaluated at the estimated parameters, so that the first-stage error enters both the tolerance $\mu_n$ and the remainder of the expansion. For example, if $p^2\le\delta_nn^{\kfn/2-1}$, then $a_n$ and $b_n$ are of the order $\{\log(p/\delta_n)/n\}^{1/2}$, and for Procedure~1 with a penalty of this order the condition reads $C_{\mu,n}(s\vee s_j)^2\log(p/\delta_n)/\sqrt n\to0$. For Procedure~2 the penalty has to satisfy Assumption~\ref{ass:feedback}\textup{(ii)}. With $\lambda_n$ of the order $n^{-\vartheta_a+\epsilon}$ of the tolerance $d_n$ of Proposition~\ref{prop:uniform-estimation}, the condition reads $C_{\mu,n}(s\vee s_j)^2n^{1/2-2\vartheta_a+2\epsilon}\to0$, which can hold because $\vartheta_a>1/4$.

Let $j=j_n\in[p]$ be a deterministic sequence of coordinates, and define the influence function and its variance by
\begin{equation}\label{eq:influence}
 W_i=w_j^\top z_{i-1}\nu_i
         -w_j^\top G_\theta J_\theta^{-1}\phi_i,
 \qquad \Omega_j=\E W_i^2,
\end{equation}
which depend on $n$ through the model and the coordinate $j$.
Under \textup{(A2)} and Assumption~\ref{ass:norm}\textup{(ii)}, $\{W_i\}$ is a martingale difference sequence with respect to $\{\Gcal_i\}$.

\begin{assumption}[Non-degenerate variance]\label{ass:clt}
$\liminf_{n\to\infty}\Omega_j>0$.
\end{assumption}
The convergence of the conditional variance of the martingale, which is required for the central limit theorem, is not assumed. It is established in Lemma~\ref{lem:oracle-variance-law}. Similarly, the proof requires the derivatives of the criterion to be bounded in probability, uniformly over a shrinking neighbourhood of $(\theta,\gamma)$. This is established in Lemmas~\ref{lem:local-K1} and~\ref{lem:local-K2}.

\paragraph{A design with feedback.}
The feedback condition of Assumption~\ref{ass:feedback}\textup{(i)} and Assumptions~\ref{ass:ident2} and~\ref{ass:clt} are conditions on the joint law of the covariates and the state. The following design shows that they can hold together when \textup{(A1)} fails. Let $\{\eta_i\}$ be i.i.d., let $\{v_i\}$ be i.i.d.\ centred random vectors in $\R^p$ with covariance matrix $\Sigma_v$ that are independent of $\{\eta_i\}$, and let
\begin{equation*}
 z_i=v_i+\delta\,b\,f(\eta_i),
\end{equation*}
where $\delta\in[-1,1]$, $b\in\R^p$ is a fixed vector with $\|b\|_2\le1$, and $f$ is a bounded and non-decreasing function such that $\E f(\eta_i)=0$ and $\sigma_f^2=\E f(\eta_i)^2>0$. The covariates observed before the $i$th event thus depend on the innovation of the preceding duration, and $\delta$ determines the strength of this dependence.

\begin{proposition}[A design with feedback]\label{prop:design}
Suppose the covariates are of this form, $\E\eta_i=1$, Assumptions~\ref{ass:process}\textup{(ii)} and~\ref{ass:norm}\textup{(iii)} hold, the vectors $v_i$ satisfy parts \textup{(ii)} and \textup{(iii)} of Assumption~\ref{ass:design}, $\lambda_{\min}(\Sigma_v)>\kappa_1$ and $\|\gamma\|_1\le R$. Suppose further that Assumption~\ref{ass:uniform} holds with $c_\gamma=2R$ and with constants that do not depend on $p$ and $\delta$. Then the following holds, with constants $C$, $c_f$, $c_A$, $\rho<1$, $\delta_0>0$ and $c_\Omega>0$ that do not depend on $p$ and $\delta$.
\begin{enumerate}
\item[(i)] \textup{(A2)} and Assumptions~\ref{ass:process}--\ref{ass:norm} hold, and $\tau(k)\le C\rho^{k-1}$ for all $k\ge1$.
\item[(ii)] $\E[z_{i-1}u_i]=\delta c_fb$ with $c_f=\E[f(\eta_{i-1})\log g_i]>0$. Hence \textup{(A1)} fails if $\delta\ne0$ and $b\ne0$, and the slope of the population projection of $y_i$ on $(1,z_{i-1})$ is $\gamma+\delta c_f\Sigma^{-1}b$.
\item[(iii)] For all $(t,d)\in\Ncal$, $G_\theta(t,d)=\delta\,b\,a_\theta(t,d)^\top$ and $G_\gamma(t,d)=\delta\,b\,a_\gamma(t,d)^\top$, where $a_\theta(t,d)=\E[f(\eta_{i-1})h_i(t,d)]$ and $a_\gamma(t,d)=\E[f(\eta_{i-1})q_i(t,d)]$ satisfy $\|a_\theta(t,d)\|_2+\|a_\gamma(t,d)\|_2\le C$. Consequently, Assumption~\ref{ass:feedback}\textup{(i)} holds for $|\delta|\le\delta_0$.
\item[(iv)] $A=\Sigma_v+\delta^2c_Abb^\top$ with $|c_A|\le C$. If $\delta^2|c_A|\le\kappa_1/2$, then $A$ is invertible and
\begin{equation*}
 w_j=\Sigma_v^{-1}e_j-\frac{\delta^2c_A\,b^\top\Sigma_v^{-1}e_j}{1+\delta^2c_A\,b^\top\Sigma_v^{-1}b}\,\Sigma_v^{-1}b.
\end{equation*}
If, in addition, $\|\Sigma_v^{-1}\|_{L_1}$ and $\|\Sigma_v^{-1}b\|_1$ are bounded, then Assumption~\ref{ass:ident2} holds, with $s_j\le\|\Sigma_v^{-1}e_j\|_0+\|\Sigma_v^{-1}b\|_0$.
\item[(v)] If $\delta^2|c_A|\le\kappa_1/2$, then $\Omega_j\ge c_\Omega$ for every $j\in[p]$, so that Assumption~\ref{ass:clt} holds.
\end{enumerate}
\end{proposition}
Thus, for $0<|\delta|\le\delta_0$ and $b\ne0$ the regression of Procedure~1 has an omitted-state bias, while \textup{(A2)}, Assumptions~\ref{ass:process}--\ref{ass:norm} and the feedback condition of Theorem~\ref{thm:proc2} hold, and the effective Jacobian is a rank-one perturbation of $\Sigma_v$ along $b$. When $\Sigma_v=I_p$, it is the identity matrix outside the support of $b$, so that under the condition of part \textup{(iv)} $w_j=e_j$ for every $j$ outside this support. Under the conditions of part \textup{(iv)}, the assumptions of Theorem~\ref{thm:debias} other than the rate conditions of Assumption~\ref{ass:rate2} hold. Sufficient conditions for Assumption~\ref{ass:uniform} in terms of $K_\theta$ and $R$ are given in Lemmas~\ref{lem:ratio} and~\ref{lem:population-neighbourhood}. The proof is given in Appendix~\ref{app:inference}.

\subsection{Asymptotic normality}\label{sec:infasymptotics}

\begin{theorem}\label{thm:debias}
Suppose \textup{(A2)}, Assumptions~\ref{ass:process}--\ref{ass:norm} and
\ref{ass:ident2}--\ref{ass:clt} hold. Then the programme in \eqref{eq:Ahat} is feasible with
probability tending to one and
\begin{equation*}
 \sqrt{\frac n{\Omega_j}}(\check\gamma_j-\gamma_j)
 =\frac1{\sqrt{n\Omega_j}}\sum_iW_i+o_p(1)
 \ \dto\ N(0,1),\qquad
 \frac{\widehat\Omega_j}{\Omega_j}\pto1.
\end{equation*}
Consequently, for every fixed $\alpha'\in(0,1)$, the interval $\check\gamma_j\pm z_{1-\alpha'/2}\sqrt{\widehat\Omega_j/n}$ has asymptotic coverage $1-\alpha'$, where $z_{1-\alpha'/2}$ is the $1-\alpha'/2$ quantile of the standard normal distribution.
\end{theorem}
Theorem~\ref{thm:debias} applies to the estimators of Procedure~2, and to those of Procedure~1 when \textup{(A1)} and \textup{(A2)} both hold. The estimation of $\theta$ does not require a correction of $\check\gamma_j$, because $\hth$ solves the score equation of the $\theta$-step, but it contributes the second term of $W_i$ to the asymptotic variance. Since $\{W_i\}$ is a martingale difference sequence, the variance estimator \eqref{eq:varest} does not involve a long-run variance. Convergence of the iterations of Procedure~2 is not required: the theorem applies to any iterate $(\hth^{[k]},\hgam^{[k]})$ that satisfies Assumption~\ref{ass:rate2}, including one selected from the data. Finally, no moment condition on the durations beyond Assumption~\ref{ass:process}\textup{(iii)} is imposed, so that the result covers durations with infinite mean.

Under \textup{(A1)} alone, Theorem~\ref{thm:debias} does not apply, but inference on $\gamma_j$ can be based on the regression \eqref{eq:logmodel1}, which does not involve the state. A de-biased LASSO estimator of $\gamma_j$ in this regression \citep[cf.][]{zhang2014,vdg2014debias,javanmard2014} is obtained from \eqref{eq:est} by replacing $\widehat\nu_i$ with the residual $y_i-\widehat b-z_{i-1}^\top\hgam$ of the first step of Procedure~1, and $\hA$ with $\hSig$ in \eqref{eq:Ahat}. It uses neither \textup{(A2)} nor the ACD model \eqref{eq:acd}. Its influence function is $e_j^\top\Sigma^{-1}z_{i-1}u_i$, which in general is not a martingale difference sequence, because $u_i=\log g_i-\E[\log g_i]+\nu_i$ inherits the serial dependence of the state. The asymptotic variance is therefore the long-run variance
\begin{equation*}
 \sum_{k\in\mathbb Z}\E\big[(e_j^\top\Sigma^{-1}z_{-1}u_0)(e_j^\top\Sigma^{-1}z_{k-1}u_k)\big],
\end{equation*}
which has to be estimated by a heteroskedasticity and autocorrelation consistent (HAC) estimator. \citet{babii2024high} prove a central limit theorem for a de-biased estimator of this type and analyse a HAC estimator of its long-run variance for $\tau$-mixing data. When \textup{(A1)} and \textup{(A2)} both hold, either estimator can be used, and \eqref{eq:est} does not require the estimation of a long-run variance.

\subsection{Inference under calendar-time sampling}\label{sec:calendar}

We now consider the de-biased estimator computed from the first $n(T)$ events, in the framework of Section~\ref{sec:calendar-estimation}. We give two results. The first is a confidence interval that is asymptotically valid, although conservative, without any assumption on the behaviour of $n(T)$, and in particular when the mean duration is infinite. The second shows that the interval of Theorem~\ref{thm:debias} is valid when $n(T)$, suitably normalised, is asymptotically deterministic, or converges jointly with the partial sums of the influence function to a limit with independent components. Proofs are given in Appendix~\ref{app:calendar-inference}.

For each $T$, the model, the dimension $p_T$ and the coordinate of interest $j=j_T\in[p_T]$ are held fixed as the number $m$ of events varies. In particular, $j$ is not selected from the data. For $m\ge1$, let $\widehat A_m$, $\widehat w_{j,m}$, $\widehat m_{2,m}$, $\widehat\nu_{i,m}$, $\check\gamma_{j,m}$, $\widehat W_{i,m}$ and $\widehat\Omega_{j,m}$ denote the quantities \eqref{eq:Ahat}--\eqref{eq:varest} computed from the first $m$ events at $(\hth_m,\hgam_m)$, with a tolerance $\mu_m$ specified in Assumption~\ref{i:rates}. The influence function $W_i$ and its variance $\Omega_j$ are defined in \eqref{eq:influence} and depend on $T$ through the model.

Let $a_m$, $b_m$, $c_m$ and $\varpi_m$ be as in Section~\ref{sec:calendar-estimation}, and let $m_T$ be a deterministic sequence of positive integers. For random variables $Z_m$ and positive numbers $r_m$, we write $Z_m=O_p^{\mathrm u}(r_m)$ if $\sup_{m\ge m_T}|Z_m|/r_m=O_p(1)$ as $T\to\infty$, and $Z_m=o_p^{\mathrm u}(r_m)$ if this supremum is $o_p(1)$.

\begin{assumption}[Uniform rates]\label{i:rates}
Assume the following holds, where $\delta_T\to0$ and $m_T\to\infty$ satisfies $\Prob(n(T)<m_T)\to0$.
\begin{enumerate}
\item[(i)] $\|\hgam_m-\gamma\|_1=O_p^{\mathrm u}(r_{\gamma,m})$ and $\|\hth_m-\theta\|_2=O_p^{\mathrm u}(r_{\theta,m})$ for deterministic positive sequences $r_{\gamma,m}$ and $r_{\theta,m}$.
\item[(ii)] With $D_m=r_{\gamma,m}+r_{\theta,m}$, $\rho_m=b_m+D_m$ and $\mu_m=C_{\mu,T}\rho_m$, where $C_{\mu,T}\to\infty$, we have
\begin{equation}\label{i:rates1}
\sup_{m\ge m_T}(a_m+b_m+c_m+D_m+s_j\mu_m)\to0,\quad \sup_{m\ge m_T}m^{-1/2}\Big\|\sum_{i\le m}\phi_i(\hth_m,\hgam_m)\Big\|_2=o_p(1),
\end{equation}
\begin{equation}\label{i:rates2}
\sup_{m\ge m_T}\sqrt m\left\{D_m^2+\mu_mr_{\gamma,m}+s_j\mu_ma_m+(s_j\mu_m+b_m)c_m+a_mc_m\right\}\longrightarrow0.
\end{equation}
\item[(iii)] There are deterministic convex sets $\mathcal U_m\subset\Ncal$ which contain $(\theta,\gamma)$ and, with probability tending to one, $(\hth_m,\hgam_m)$ for all $m\ge m_T$ simultaneously, and which are contained in
\begin{equation}\label{i:localradius}
\|t-\theta\|_2\le\bar r_{\theta,m},\qquad\|d-\gamma\|_1\le\bar r_{\gamma,m},\qquad \sup_{m\ge m_T}\Big\{\bar r_{\theta,m}\log\frac{emp}{\delta_T}+\bar r_{\gamma,m}\log^{1/2}\frac{emp}{\delta_T}\Big\}<\infty,
\end{equation}
for deterministic radii $\bar r_{\theta,m}$ and $\bar r_{\gamma,m}$ that are constant on each block $2^l\le m<2^{l+1}$, $l\ge0$.
\end{enumerate}
\end{assumption}
By Theorem~\ref{e:estimation}, part (i) holds with $r_{\gamma,m}=Cs\lambda_m$ and $r_{\theta,m}=C(c_m+s\lambda_m)$, and for Procedure~2 also with $r_{\theta,m}=C(c_m+\sqrt s\lambda_m)$. If $\hth_m$ maximises $\ell_m(\cdot,\hgam_m)$ in the interior of $K_\theta$, then the score in \eqref{i:rates1} is zero. Compared with Assumption~\ref{ass:rate2}, the conditions \eqref{i:rates1} and \eqref{i:rates2} involve $c_m$ in place of $m^{-1/2}$, which reflects the uniformity over the sample size. Part (iii) holds if $\sup_{m\ge m_T}\{r_{\theta,m}^*\log(emp/\delta_T)+r_{\gamma,m}^*\log^{1/2}(emp/\delta_T)\}\to0$, where $r_{\theta,m}^*$ and $r_{\gamma,m}^*$ denote the maxima of $r_{\theta,m'}$ and $r_{\gamma,m'}$ over the block $2^l\le m'<2^{l+1}$ that contains $m$: the sets $\mathcal U_m$ can then be taken to be the sets in \eqref{i:localradius} with radii equal to slowly diverging multiples of $r_{\theta,m}^*$ and $r_{\gamma,m}^*$.

\begin{theorem}\label{i:linear}
Suppose \textup{(A2)}, Assumptions~\ref{e:base}, \ref{e:reg} and~\ref{i:rates} hold, Assumption~\ref{ass:ident2} holds with constants that do not depend on $T$, and $\inf_T\Omega_j>0$. Then
\begin{equation}\label{i:uniformlinear}
\sup_{m\ge m_T}\left|\sqrt m(\check\gamma_{j,m}-\gamma_j)-m^{-1/2}\sum_{i\le m}W_i\right|\pto0.
\end{equation}
In particular, \eqref{i:uniformlinear} holds with $m$ replaced by $n(T)$.
\end{theorem}

\begin{theorem}\label{i:fittedvar}
Under the assumptions of Theorem~\ref{i:linear},
\begin{equation*}
\sup_{m\ge m_T}m^{-1}\sum_{i\le m}(\widehat W_{i,m}-W_i)^2\pto0,\qquad \sup_{m\ge m_T}|\widehat\Omega_{j,m}/\Omega_j-1|\pto0.
\end{equation*}
In particular, $\widehat\Omega_{j,n(T)}/\Omega_j\pto1$.
\end{theorem}
Theorems~\ref{i:linear} and~\ref{i:fittedvar} reduce inference at the random sample size to the behaviour of the martingale $\sum_{i\le m}W_i$ evaluated at $m=n(T)$. They do not determine its limiting distribution, because $n(T)$ depends on the durations and hence on the past of the martingale. The next result avoids this difficulty by a bound that holds simultaneously for all sample sizes.

\begin{theorem}\label{i:robust}
Suppose the assumptions of Theorem~\ref{i:linear} hold. For $\alpha'\in(0,1)$ and $m\ge1$, let
\begin{equation*}
\mathrm{cv}_m(\alpha')=\sqrt{\frac{2}{\alpha'\varpi_m}},\qquad \mathrm{CI}_m(\alpha')=\left[\check\gamma_{j,m}\ \pm\ \mathrm{cv}_m(\alpha')\sqrt{\widehat\Omega_{j,m}/m}\right].
\end{equation*}
Then
\begin{equation*}
\liminf_{T\to\infty}\Prob\{\gamma_j\in \mathrm{CI}_m(\alpha')\text{ for every }m\ge m_T\}\ge1-\alpha'.
\end{equation*}
In particular, the interval $\mathrm{CI}_{n(T)}(\alpha')$ has asymptotic coverage at least $1-\alpha'$, and its length is $O_p(\log\{e\,n(T)\}/\sqrt{n(T)})$.
\end{theorem}
The interval of Theorem~\ref{i:robust} requires neither a limit distribution for $n(T)$, nor independence between $n(T)$ and the influence function, nor a finite mean duration. It is wider than the interval of Theorem~\ref{thm:debias} by a factor of order $\log n(T)$. For example, $\mathrm{cv}_m(0.05)=66.3$ for $m=1000$, against the normal quantile $1.96$.

The interval of Theorem~\ref{thm:debias} is valid under a condition on $n(T)$. For a deterministic sequence $g(T)\to\infty$, let
\begin{equation*}
\mathcal M_T(u)=\frac1{\sqrt{g(T)\Omega_j}}\sum_{i=1}^{\lfloor g(T)u\rfloor}W_i,\qquad u\ge0,
\end{equation*}
denote the normalised partial-sum process of the influence function.

\begin{assumption}[Sample size]\label{i:clock}
There is a deterministic sequence $g(T)\to\infty$ such that one of the following conditions holds:
\begin{enumerate}
\item[(i)] The normalised sample size converges to a constant,
\begin{equation*}
n(T)/g(T)\pto1.
\end{equation*}
\item[(ii)] The partial-sum process and the normalised sample size converge jointly,
\begin{equation}\label{i:clockjoint}
(\mathcal M_T(\cdot),n(T)/g(T))\ \Rightarrow\ (\mathbb B(\cdot),\Lambda),
\end{equation}
where $\mathbb B$ is a standard Brownian motion, $\Lambda$ is a random variable with $0<\Lambda<\infty$ almost surely that is independent of $\mathbb B$, and the convergence of the first component is in $D[0,K]$ for every $K>0$.
\end{enumerate}
\end{assumption}
Lemma~\ref{i:fclt} shows that $\mathcal M_T\Rightarrow\mathbb B$ for every $g(T)\to\infty$, so that part (ii) is a condition on the joint behaviour of the partial sums and the sample size. Marginal convergence of $n(T)/g(T)$ is not sufficient. The independence of $\mathbb B$ and $\Lambda$ can be replaced by any joint limit for which $\mathbb B(\Lambda)/\sqrt\Lambda$ is standard normal.

\begin{theorem}\label{i:wald}
Suppose the assumptions of Theorem~\ref{i:linear} and Assumption~\ref{i:clock} hold. Then
\begin{equation*}
\frac{\sqrt{n(T)}(\check\gamma_{j,n(T)}-\gamma_j)}{\sqrt{\widehat\Omega_{j,n(T)}}}\dto N(0,1),
\end{equation*}
so that the interval $\check\gamma_{j,n(T)}\pm z_{1-\alpha'/2}\sqrt{\widehat\Omega_{j,n(T)}/n(T)}$ has asymptotic coverage $1-\alpha'$ for every fixed $\alpha'\in(0,1)$. Under \eqref{i:clockjoint}, moreover,
\begin{equation*}
\left(\frac{\sqrt{g(T)}(\check\gamma_{j,n(T)}-\gamma_j)}{\sqrt{\Omega_j}},\frac{n(T)}{g(T)}\right)\dto\left(\frac{\mathbb B(\Lambda)}\Lambda,\Lambda\right).
\end{equation*}
\end{theorem}
Under part (ii) of Assumption~\ref{i:clock} the estimator normalised by the deterministic rate $\sqrt{g(T)}$ has a mixed normal limit, whereas the statistic studentised with the observed sample size is asymptotically standard normal: the random factor $\Lambda$ enters the estimation error and its standard error in the same way and cancels.

Part (i) of Assumption~\ref{i:clock} holds with $g(T)=T/\E x_i$ when the mean duration is finite and the law of the process does not depend on $T$, by the ergodic theorem. An infinite mean does not exclude a deterministic normalisation: \citet[Lemma~2.1]{cavaliere2026beyond} obtain one for the integrated ACD model without covariates, although their result does not extend automatically to the model \eqref{eq:duration} with dependent covariates. When $n(T)/g(T)$ has a non-degenerate limit, part (ii) is needed. Proposition~\ref{i:stable} derives it from the joint convergence of $\mathcal M_T$ and the normalised partial sums of the durations to a Brownian motion and an independent stable subordinator, and Theorem~\ref{i:regen} verifies this convergence for durations with regenerative cycles of infinite mean, allowing for dependence between the durations and the influence function within a cycle. Proposition~\ref{i:mark} gives an example in which the partial sum of the influence function at $n(T)$ is asymptotically normal without a limit distribution for $n(T)$.

\section{Implementation and scope}\label{sec:implementation}

\subsection{Tuning parameters}

The conditions of Sections~\ref{sec:estimation} and~\ref{sec:inference} on the penalty, the radius and the tolerance of the de-biasing direction involve constants that are not available in closed form. We use the following choices. Those for Procedure~2 and for the tolerance are of smaller order than the sufficient conditions of Theorems~\ref{thm:proc2} and~\ref{thm:debias}, as explained below. The LASSO regressions of Procedures~1 to~3 are computed with the penalty $\lambda_n=\widehat\sigma\sqrt{2\log(p)/n}$, where $\widehat\sigma^2$ is the mean squared residual of the regression at this penalty. The LASSO solution and $\widehat\sigma$ are computed jointly, as in the scaled LASSO of \citet{sunzhang2012}, and in Procedure~2 they are recomputed at every iteration. This is the usual penalty level of the LASSO, scaled by the estimated standard deviation of the regression error. When $p\le\delta_nn^{\kfn/2-1}$ and $\log(1/\delta_n)=O(\log p)$, the level $a_n$ is of the order $\{\log(p)/n\}^{1/2}$, so that for Procedure~1 the penalty has the order required by Assumption~\ref{ass:rate}\textup{(i)}. For Procedure~2, Assumption~\ref{ass:feedback}\textup{(ii)} requires in addition a penalty of at least the order of the tolerance $d_n$, which is $n^{-\vartheta_a+\epsilon}$ in Proposition~\ref{prop:uniform-estimation} and thus of larger order than $\{\log(p)/n\}^{1/2}$. The radius of Procedure~2 is $\hR$ of Procedure~3, in which each of the two preliminary regressions contributes at least $p_0=10$ covariates, with $\bar\sigma_g$ equal to the bound of Table~\ref{r:tab:B} that corresponds to the available information on the innovations. The alternation is started at $\hgam^{[0]}=0$ and run for $K=50$ iterations, where Corollary~\ref{cor:rate} requires $\chi^K\|\gamma\|_2\le\lambda_n$. If $\max_k\|\hgam^{[k]}\|_1<\hR$, the constraint is not active and the estimates do not depend on the radius. The direction $\hw_j$ in \eqref{eq:Ahat} is computed with the tolerance $\mu_n=\sqrt{2\log(p)/n}$, that is, the level $\sqrt{\log(p^2)/n}$ for the $p^2$ entries of $\hA$. Assumption~\ref{ass:rate2}\textup{(iii)} requires a tolerance of larger order than $b_n+D_n$, and larger multiples of this level can be used in the same way. The programme in \eqref{eq:Ahat} is a linear programme. We solve it without forming the $p\times p$ matrix $\hA$, on a set of coordinates and constraints that is enlarged until the solution satisfies all constraints and no further coordinate lowers the objective.

\subsection{Other multiplicative error models}\label{sec:othermodels}

The model \eqref{eq:duration}--\eqref{eq:acd} is a multiplicative error model for a positive variable. Only the results for calendar-time sampling in Sections~\ref{sec:calendar-estimation} and~\ref{sec:calendar} use that $x_i$ is a duration: there the number of observations is determined by the partial sums of the $x_i$. The other results of Sections~\ref{sec:estimation} and~\ref{sec:inference} apply without change to any positive process that satisfies \eqref{eq:duration}--\eqref{eq:acd} and the assumptions. One example is the daily price range: with $\gamma=0$, \eqref{eq:duration}--\eqref{eq:acd} is the CARR(1,1) model of \citet{chou2005carr}. Another is the squared return, $x_i=r_i^2$, where $r_i$ has conditional mean zero given $\Gcal_{i-1}$. Then \eqref{eq:duration}--\eqref{eq:acd} and Assumption~\ref{ass:norm}\textup{(ii)} state that the conditional variance of $r_i$ is the product of $\exp(z_{i-1}^\top\gamma)$ and a GARCH(1,1) component. This is a multiplicative decomposition of the kind considered by \citet{engle2008spline}, \citet{engle2013garchmidas} and \citet{amado2013variance}, here with a component that is log-linear in stationary covariates. The innovation $\eta_i$ is the squared standardised return, and for given $d$ the criterion $\ell_n(\cdot,d)$ is, up to a positive factor and an additive constant, the Gaussian quasi-log-likelihood of a GARCH(1,1) model for the rescaled returns $r_i\exp(-z_{i-1}^\top d/2)$. Assumption~\ref{ass:process}\textup{(ii)} holds, for example, for Gaussian standardised returns.

For a state recursion other than \eqref{eq:acd} the arguments have the same structure, but some of them depend on the recursion. The bounds of Theorems~\ref{thm:proc1} and~\ref{thm:proc2} and of Corollary~\ref{cor:rate} are derived on the event $\Ecal_n$ from the inequalities that define it, and Proposition~\ref{prop:scope} holds for any differentiable $\Gcal_{i-1}$-measurable state recursion. The form of the recursion is used in the parameter space of Assumption~\ref{ass:norm}\textup{(iii)} and the identification of $\theta$ (Proposition~\ref{prop:ident}\textup{(iii)}), and in the proof that $\Ecal_n$ has probability tending to one (Proposition~\ref{prop:uniform-estimation}), through the properties of the stationary solution $g_i(t,d)$ and of its derivatives in Lemmas~\ref{lem:moments}--\ref{lem:inherit} and~\ref{lem:uniform-fixed}. It is also used in the local bounds for the derivatives of the criterion in Lemma~\ref{lem:local-K1}, on which Theorem~\ref{thm:debias} rests, in their counterparts for calendar-time sampling (Theorem~\ref{e:uniformmax} and Lemma~\ref{i:local}), and in the bounds for $\bar\sigma_g$ of Section~\ref{sec:radius}. These steps have to be carried out anew for a different recursion.

\section{Conclusion}
\label{sec:conclusion}

This paper develops estimation and inference for autoregressive conditional duration models with a high-dimensional, sparse vector of covariate effects. The log-linear representation of the model separates the covariate effects from the duration dynamics and leads to two procedures under distinct exogeneity conditions: a LASSO regression followed by quasi-maximum likelihood estimation, and an alternation of the two steps, constrained to an $\ell_1$ ball. We establish convergence rates for both. For inference on individual coefficients we construct a de-biased estimator based on the effective Jacobian, which accounts for the latent state and for the estimation of the ACD parameters, and show that it is asymptotically normal, with a variance estimator that does not involve a long-run variance. These results do not require a finite mean duration. The rates and the linear representation of the de-biased estimator carry over to calendar-time sampling, where the number of durations is random, and the confidence intervals remain valid under conditions that allow for an infinite mean duration. Apart from those for calendar-time sampling, the results apply to other positive processes that follow the same model, and the arguments have the same structure for other recursions (Section~\ref{sec:othermodels}). Simultaneous inference on a growing number of coefficients is left for future research.

\clearpage

\appendix

\begin{center}
	\Large\bf Appendix
\end{center}
\section{Proofs for Section~\ref{sec:estimation}}
\label{app:estimation}

\subsection{Stationary filters and weighted past bounds}
Fix $\sigma=\min(\sigma_0/2,1)$, so that $\E\varepsilon_i^{2\sigma}<\infty$. Unless stated otherwise, all bounds are uniform over fixed parameter values in $\Ncal$.

\begin{lemmaA}\label{lem:moments}
	Under Assumptions~\ref{ass:process}--\ref{ass:norm}, $\E g_i^{\sigma_0}<\infty$, and $u_i$, $\log g_i$, and $\nu_i$ have moments of every finite order, with $\log g_i$ bounded below. For $0<\sigma\le\sigma_0/2$,
	\begin{equation}\label{eq:frac-pseudo}
		\sup_{d\in\Ncal_\gamma}\E\varepsilon_i(d)^\sigma<\infty.
	\end{equation}
	With i.i.d.\ $\{\eta_i\}$, the relations $\Prob(g_i>x)\sim c_gx^{-\kappa_0}$ and $\E\varepsilon_i^r<\infty\iff0<r<\kappa_0$ of Section~\ref{sec:transformation} hold when $\kappa_0<\infty$. When $\kappa_0=\infty$, all positive moments of $g_i$ and $\varepsilon_i$ are finite. Moreover, $\E x_i^r<\infty$ for $0<r<\kappa_0$, with all positive moments finite when $\kappa_0=\infty$, and $\E x_i^r=\infty$ for $r>\kappa_0$ when $\kappa_0<\infty$. If $\kappa_0<\infty$ and $z_{i-1}$ is independent of $\varepsilon_i$, then
	\begin{equation*}
		\Prob(x_i>x)\sim \E\exp(\kappa_0z_{i-1}^\top\gamma)\,\E\eta_i^{\kappa_0}\,c_gx^{-\kappa_0}.
	\end{equation*}
	Without this independence the mean of $x_i$ can be finite when $\kappa_0=1$. This is the case for $p=1$, $\gamma>0$ and $z_{i-1}=\E\psi(g_i)-\psi(g_i)$ with $\psi(g)=(\log^+g)^{1/2}$, a covariate that is centred, $\Gcal_{i-1}$-measurable and sub-Gaussian, whereas $\E\varepsilon_i=\infty$.
\end{lemmaA}

\begin{proof}
	By \eqref{eq:volterra}, Minkowski's inequality for $r\ge1$ and subadditivity for $0<r\le1$ give
	\begin{equation*}
		\tnorm{g_i}_r\le\frac{\theta_0}{1-\theta_2}+\theta_1\sum_{m\ge0}\theta_2^m\tnorm{\varepsilon_{i-1-m}}_r<\infty,\qquad 1\le r\le\sigma_0,
	\end{equation*}
	and
	\begin{equation*}
		\E g_i^r\le\left(\frac{\theta_0}{1-\theta_2}\right)^r+\theta_1^r\sum_{m\ge0}\theta_2^{mr}\E\varepsilon_{i-1-m}^r<\infty,\qquad 0<r\le\sigma_0\wedge1.
	\end{equation*}
	Thus $\E g_i^{\sigma_0}<\infty$. Since $g_i\ge\theta_0/(1-\theta_2)>0$ and $|\log x|^q\le C_{q,r}(1+x^r)$ for $x\ge\theta_0/(1-\theta_2)$, for every $q>0$ and $0<r\le\sigma_0$,
	\begin{equation*}
		\E|\log g_i|^q\le C_{q,r}(1+\E g_i^r)<\infty.
	\end{equation*}
	The innovation-tail assumption implies $\E|\log\eta_i|^q<\infty$ for every $q>0$. Since
	\begin{equation*}
		u_i=\log g_i-\E\log g_i+\nu_i,\qquad
		\nu_i=\log\eta_i-\E\log\eta_i,
	\end{equation*}
	the preceding bounds imply
	\begin{equation*}
		\E|u_i|^q+\E|\nu_i|^q<\infty,\qquad q>0.
	\end{equation*}
	For $0<\sigma\le\sigma_0/2$, we have $2\sigma\le\sigma_0$. By Cauchy--Schwarz and coordinatewise sub-Gaussianity of $z_{i-1}$,
	\begin{equation*}
		\begin{aligned}
			\sup_{d\in\Ncal_\gamma}\E\varepsilon_i(d)^\sigma
			&=\sup_{\|d-\gamma\|_1\le c_\gamma}\E\left[\varepsilon_i^\sigma\exp\{-\sigma z_{i-1}^\top(d-\gamma)\}\right]\\
			&\le(\E\varepsilon_i^{2\sigma})^{1/2}\sup_{\|d-\gamma\|_1\le c_\gamma}\left\{\E\exp[-2\sigma z_{i-1}^\top(d-\gamma)]\right\}^{1/2}\\
			&\le(\E\varepsilon_i^{2\sigma})^{1/2}\exp(C\sigma^2c_\gamma^2)<\infty.
		\end{aligned}
	\end{equation*}
	The last inequality follows from $\tnorm{z_{i-1}^\top v}_{\psi_2}\le C\|v\|_1$, by the triangle inequality for the $\psi_2$ norm, while no independence among the coordinates of $z_{i-1}$ is required.

	Suppose now that $\{\eta_i\}_{i\in\mathbb Z}$ is i.i.d. Then $\{\Pi_i\}$ is i.i.d., $\Pi_i=\theta_1\eta_{i-1}+\theta_2$ is independent of $g_{i-1}$, and
	\begin{equation*}
		\E\log\Pi_i<0,\qquad \E\Pi_i^r<\infty\quad\text{for every }r>0.
	\end{equation*}
	If $\Prob(\Pi_i>1)>0$, let $m(r)=\E\Pi_i^r$. Since $m(0)=1$, $m'(0)=\E\log\Pi_i<0$, and $\lim_{r\to\infty}m(r)=\infty$, strict convexity implies the existence of a unique $\kappa_0>0$ satisfying
	\begin{equation*}
		m(\kappa_0)=1,\qquad m(r)<1\quad(0<r<\kappa_0).
	\end{equation*}
	Moreover, for every $\delta>0$,
	\begin{equation*}
		\E[\Pi_i^{\kappa_0}\log^+\Pi_i]\le\frac{\E\Pi_i^{\kappa_0+\delta}}{\delta e}<\infty,\qquad \E\theta_0^{\kappa_0}=\theta_0^{\kappa_0}<\infty.
	\end{equation*}
	By Assumption~\ref{ass:norm}\textup{(iii)}, the law of $\eta_i$ has a positive density on an interval. Since $\theta_1>0$ and $\theta_2>0$, the law of $\log\Pi_i$ has a nontrivial absolutely continuous component and is therefore non-arithmetic. Furthermore, for every $r\in\R$,
	\begin{equation*}
		\Prob(\Pi_i r+\theta_0=r)<1,
	\end{equation*}
	because $\theta_0>0$ and $\Pi_i$ is non-degenerate. Thus the conditions of Theorem~4.1 of \citet{goldie1991} are satisfied for the stationary solution of $g_i=\theta_0+\Pi_i g_{i-1}$, yielding
	\begin{equation*}
		\Prob(g_i>x)\sim c_gx^{-\kappa_0},\qquad c_g>0.
	\end{equation*}
	The positivity of $c_g$ follows from the strictly positive additive term $\theta_0$ and $\Prob(\Pi_i>1)>0$.

	For completeness, the stationary solution admits the representation
	\begin{equation*}
		g_i=\theta_0\sum_{m=0}^\infty\prod_{j=0}^{m-1}\Pi_{i-j},
	\end{equation*}
	where the empty product equals one. For $0<r<\kappa_0$, independence of the multipliers and $m(r)<1$ give, when $0<r\le1$,
	\begin{equation*}
		\E g_i^r\le\theta_0^r\sum_{m=0}^\infty m(r)^m=\frac{\theta_0^r}{1-m(r)}<\infty,
	\end{equation*}
	and, when $r>1$, Minkowski's inequality gives
	\begin{equation*}
		\tnorm{g_i}_r\le\theta_0\sum_{m=0}^\infty m(r)^{m/r}=\frac{\theta_0}{1-m(r)^{1/r}}<\infty.
	\end{equation*}
	Conversely, the tail equivalence implies, for $r\ge\kappa_0$,
	\begin{equation*}
		\E g_i^r=r\int_0^\infty x^{r-1}\Prob(g_i>x)\,dx=\infty.
	\end{equation*}
	Hence
	\begin{equation*}
		\E g_i^r<\infty\quad\Longleftrightarrow\quad 0<r<\kappa_0.
	\end{equation*}
	Since $g_i$ is measurable with respect to past innovations, $g_i$ and $\eta_i$ are independent. Moreover, $\E\eta_i^{\kappa_0+\delta}<\infty$ for every $\delta>0$. The product-tail result of \citet{breiman1965}, with the extension to arbitrary positive tail indices in \citet{cline1994subexponentiality}, therefore gives
	\begin{equation*}
		\Prob(\varepsilon_i>x)=\Prob(g_i\eta_i>x)\sim\E\eta_i^{\kappa_0}c_gx^{-\kappa_0}.
	\end{equation*}
	Since $\E\eta_i^{\kappa_0}>0$, integration of the tail yields
	\begin{equation*}
		\E\varepsilon_i^r<\infty\quad\Longleftrightarrow\quad 0<r<\kappa_0.
	\end{equation*}
	If $\Prob(\Pi_i>1)=0$, then $\Pi_i\le1$ almost surely and, since $\E\log\Pi_i<0$, $\Prob(\Pi_i<1)>0$. Consequently,
	\begin{equation*}
		\E\Pi_i^r<1\quad\text{for every }r>0,\qquad \kappa_0=\infty.
	\end{equation*}
	The preceding perpetuity bounds then imply
	\begin{equation*}
		\E g_i^r<\infty,\qquad \E\varepsilon_i^r=\E g_i^r\,\E\eta_i^r<\infty,\qquad r>0.
	\end{equation*}
	Finally, let $0<r<\kappa_0$, with arbitrary $r>0$ when $\kappa_0=\infty$, and choose $q>1$ such that $rq<\kappa_0$, with $q'=q/(q-1)$. Since $x_i=\exp(z_{i-1}^\top\gamma)\varepsilon_i$, H\"older's inequality gives
	\begin{equation*}
		\E x_i^r\le(\E\varepsilon_i^{rq})^{1/q}\left\{\E\exp(rq'z_{i-1}^\top\gamma)\right\}^{1/q'}<\infty.
	\end{equation*}
	The second factor is finite by coordinatewise sub-Gaussianity and $\|\gamma\|_1<\infty$, without requiring independence between $z_{i-1}$ and $\varepsilon_i$.
	Suppose now that $\kappa_0<\infty$ and $r>\kappa_0$. By coordinatewise sub-Gaussianity and $\|\gamma\|_1<\infty$, there is a constant $C>0$ such that $\Prob(z_{i-1}^\top\gamma<-M)\le2\exp(-M^2/C^2)$ for all $M\ge0$. For $x>1$ put $M_x=C\{(\kappa_0+1)\log x\}^{1/2}$. Since $x_i\ge e^{-M_x}\varepsilon_i$ on the event $\{z_{i-1}^\top\gamma\ge-M_x\}$,
	\begin{equation*}
		\Prob(x_i>x)\ge\Prob(\varepsilon_i>xe^{M_x})-\Prob(z_{i-1}^\top\gamma<-M_x)
		\ge\Prob(\varepsilon_i>xe^{M_x})-2x^{-\kappa_0-1}.
	\end{equation*}
	Let $0<\delta<\min\{1,r-\kappa_0\}$. Since $M_x/\log x\to0$ as $x\to\infty$, the tail equivalence for $\varepsilon_i$ gives $\Prob(\varepsilon_i>xe^{M_x})\ge2cx^{-\kappa_0-\delta}$ for a constant $c>0$ and all sufficiently large $x$. Hence $\Prob(x_i>x)\ge cx^{-\kappa_0-\delta}$ for all sufficiently large $x$, and
	\begin{equation*}
		\E x_i^r=r\int_0^\infty x^{r-1}\Prob(x_i>x)\,dx=\infty,
	\end{equation*}
	again without requiring independence between $z_{i-1}$ and $\varepsilon_i$.
	If $\kappa_0<\infty$ and $z_{i-1}$ is independent of $\varepsilon_i$, then $\exp(z_{i-1}^\top\gamma)$ is independent of $\varepsilon_i$ and, for every $\delta>0$,
	\begin{equation*}
		\E\exp\{(\kappa_0+\delta)z_{i-1}^\top\gamma\}<\infty.
	\end{equation*}
	A second application of the product-tail result of \citet{breiman1965} and \citet{cline1994subexponentiality} therefore yields
	\begin{equation*}
		\Prob(x_i>x)\sim\E\exp(\kappa_0z_{i-1}^\top\gamma)\,\E\eta_i^{\kappa_0}\,c_gx^{-\kappa_0},
	\end{equation*}
	which proves the tail equivalence.

	Finally, let $\kappa_0=1$, $p=1$, $\gamma>0$ and $z_{i-1}=\E\psi(g_i)-\psi(g_i)$ with $\psi(g)=(\log^+g)^{1/2}$. Since $\Prob(g_i>x)\sim c_gx^{-1}$, there is a constant $C$ such that $\Prob(g_i>x)\le C/x$ for all $x\ge1$. Hence
	\begin{equation*}
		\Prob\{\psi(g_i)>u\}=\Prob(g_i>e^{u^2})\le Ce^{-u^2},\qquad u\ge0,
	\end{equation*}
	so that $\psi(g_i)$ is integrable and $z_{i-1}$ is centred and sub-Gaussian, and $z_{i-1}$ is $\Gcal_{i-1}$-measurable because $g_i$ is. Since $\eta_i$ is independent of $g_i$ and $\E\eta_i=1$,
	\begin{equation*}
		\E x_i=\E\big[e^{\gamma z_{i-1}}g_i\eta_i\big]
		=e^{\gamma\E\psi(g_i)}\,\E\big[g_ie^{-\gamma\psi(g_i)}\big].
	\end{equation*}
	Put $L=\log g_i$ and $\varphi(l)=\exp(l-\gamma\sqrt l)$ for $l\ge0$, so that $g_ie^{-\gamma\psi(g_i)}\le1$ on $\{L\le0\}$ and $g_ie^{-\gamma\psi(g_i)}=\varphi(L)$ on $\{L>0\}$. Since $\varphi(0)=1$ and $\varphi'(l)\le\varphi(l)$ for $l>0$, we have $\varphi(L)\le1+\int_0^L\varphi(l)\,dl$ on $\{L>0\}$, and therefore
	\begin{equation*}
		\E\big[\varphi(L)\mathbf 1_{\{L>0\}}\big]
		\le1+\int_0^\infty\varphi(l)\Prob(L>l)\,dl
		\le1+C\int_0^\infty e^{-\gamma\sqrt l}\,dl
		=1+\frac{2C}{\gamma^2}.
	\end{equation*}
	Consequently $\E x_i<\infty$, whereas $\E\varepsilon_i=\infty$ because $\kappa_0=1$.
\end{proof}

\begin{lemmaA}\label{lem:ratio}
	Suppose Assumptions~\ref{ass:process}--\ref{ass:norm} and
	\eqref{eq:compact} hold, with $\theta\in K_\theta$. Put
	$\sigma=\min(\sigma_0/2,1)$ and suppose, for some $r\ge1$ and
	$\rho\in(0,1)$,
	\begin{equation}\label{eq:ratio-margin}
		\sup_{t\in K_\theta}\theta_2^{2r}t_2^{\sigma-2r}\le\rho.
	\end{equation}
	Then
	\begin{equation*}
		\sup_{(t,d)\in\Ncal}\E R_i(t,d)^r\le C_R<\infty,
	\end{equation*}
	where $C_R$ is independent of $i,n,p$. In particular, $r=\rR$
	yields \eqref{eq:nbhd}. Moreover, since $2r/(2r-\sigma)>1$,
	any
	\begin{equation*}
		t_2^-\in\left(\theta_2^{2r/(2r-\sigma)},\theta_2\right)
	\end{equation*}
	ensures \eqref{eq:ratio-margin} whenever $t_2\ge t_2^-$ on
	$K_\theta$, with
	\begin{equation*}
		\rho=
		\left(\frac{\theta_2^{2r/(2r-\sigma)}}{t_2^-}\right)^{2r-\sigma}
		<1.
	\end{equation*}
\end{lemmaA}

\begin{proof}
	Fix $(t,d)\in\Ncal$ and put $\Delta=d-\gamma$. Throughout, $C,c>0$
	denote constants independent of $i,n,p,t,d$, which may change
	from line to line. By \eqref{eq:compact},
	\begin{equation*}
		c_3:=\min\left\{\frac{c_0}{C_0},\frac{c_1}{C_1}\right\}>0,
		\qquad \frac{\theta_1}{\theta_0}\le\frac{C_1}{c_0}.
	\end{equation*}
	Define
	\begin{equation*}
		s_m=\theta_0+\theta_1\varepsilon_{i-1-m},\qquad
		S=\sum_{m\ge0}t_2^ms_m,\qquad
		v_m=\frac{t_2^ms_m}{S},\qquad
		\Xi_m=e^{|z_{i-2-m}^\top\Delta|}.
	\end{equation*}
	Then $\sum_{m\ge0}v_m=1$ and, by \eqref{eq:volterra},
	\begin{equation*}
		g_i(\theta,\gamma)=SU,\qquad
		U=\sum_{m\ge0}\left(\frac{\theta_2}{t_2}\right)^mv_m.
	\end{equation*}
	The compact parameter bounds give
	\begin{equation*}
		\begin{aligned}
			g_i(t,d)
			&=\sum_{m\ge0}t_2^m
			\left\{t_0+t_1\varepsilon_{i-1-m}
			e^{-z_{i-2-m}^\top\Delta}\right\}\\
			&\ge c_3S\sum_{m\ge0}\frac{v_m}{\Xi_m}
			\ge\frac{c_3S}{V},\qquad
			V=\sum_{m\ge0}v_m\Xi_m,
		\end{aligned}
	\end{equation*}
	where the last inequality follows from Jensen's inequality for
	$x\mapsto1/x$. Consequently,
	\begin{equation*}
		R_i(t,d)\le c_3^{-1}UV,\qquad
		\E R_i(t,d)^r
		\le c_3^{-r}(\E U^{2r})^{1/2}(\E V^{2r})^{1/2}.
	\end{equation*}
	Since $S\ge\theta_0$ and $0\le v_m\le1$,
	\begin{equation*}
		\begin{aligned}
			v_m
			&\le1\wedge t_2^m
			\left(1+\frac{\theta_1}{\theta_0}\varepsilon_{i-1-m}\right)\\
			&\le t_2^{\sigma m}
			\left\{1+\left(\frac{\theta_1}{\theta_0}\right)^\sigma
			\varepsilon_{i-1-m}^\sigma\right\}.
		\end{aligned}
	\end{equation*}
	Thus, by stationarity and $\E\varepsilon_i^\sigma<\infty$,
	\begin{equation*}
		\E v_m^2\le\E v_m\le Ct_2^{\sigma m}.
	\end{equation*}
	Coordinatewise sub-Gaussianity and $\|\Delta\|_1\le c_\gamma$
	imply
	\begin{equation*}
		\|z_j^\top\Delta\|_{\psi_2}\le Cc_\gamma,\qquad
		\E e^{b|z_j^\top\Delta|}\le Ce^{Cb^2c_\gamma^2},
		\qquad b\ge0.
	\end{equation*}
	Jensen's inequality and Cauchy--Schwarz therefore give
	\begin{equation*}
		\begin{aligned}
			\E U^{2r}
			&\le\sum_{m\ge0}
			\left(\frac{\theta_2}{t_2}\right)^{2rm}\E v_m\\
			&\le C\sum_{m\ge0}
			\left(\theta_2^{2r}t_2^{\sigma-2r}\right)^m
			\le\frac{C}{1-\rho},\\
			\E V^{2r}
			&\le\sum_{m\ge0}\E(v_m\Xi_m^{2r})\\
			&\le\sum_{m\ge0}(\E v_m^2)^{1/2}
			(\E e^{4r|z_{i-2-m}^\top\Delta|})^{1/2}\\
			&\le C\sum_{m\ge0}\bar t_2^{\sigma m/2}
			\le C.
		\end{aligned}
	\end{equation*}
	This proves the ratio moment bound. Finally,
	\begin{equation*}
		\theta_2^{2r}t_2^{\sigma-2r}
		=\left(\frac{\theta_2^{2r/(2r-\sigma)}}{t_2}\right)^{2r-\sigma},
	\end{equation*}
	which proves the stated sufficient condition involving $t_2^-$.
\end{proof}

\begin{lemmaA}\label{lem:transmission}
	Suppose Assumptions~\ref{ass:process}--\ref{ass:norm},
	\eqref{eq:compact}, and the ratio bound \eqref{eq:nbhd} hold.
	Define
	\begin{equation*}
		s_4(v)=\{\E|v^\top z_{i-1}|^4\}^{1/4},\qquad v\in\R^p.
	\end{equation*}
	Then, uniformly over $(t,d)\in\Ncal$, $u,v\in\R^p$ and
	$w\in\R^3$,
	\begin{equation}\label{eq:transmission-bilinear}
		\begin{gathered}
			\tnorm{a_i(t,d)}_8\le C,\qquad
			|u^\top G_\theta(t,d)w|\le Cs_4(u)\|w\|_2,\\
			|u^\top G_\gamma(t,d)v|\le Cs_4(u)s_4(v),\qquad
			|w^\top H(t,d)v|\le C\|w\|_2s_4(v).
		\end{gathered}
	\end{equation}
	Consequently, the entries of $G_\theta,G_\gamma,H$ and the Euclidean norms
	of the columns of $H$ are uniformly bounded. Under
	Assumption~\ref{ass:design}\textup{(iii)}, their operator norms
	are also uniformly bounded, independently of $n,p$.
\end{lemmaA}

\begin{proof}
	Fix $(t,d)\in\Ncal$ and put $\Delta=d-\gamma$. Throughout, $C,c>0$
	denote constants independent of $i,n,p,t,d$, which may change
	from line to line. By \eqref{eq:nbhd}, $\rR\ge16$ and Lyapunov's inequality,
	\begin{equation*}
		\E R_i(t,d)^{16}\le C_R^{16/\rR}.
	\end{equation*}
	Since
	\begin{equation*}
		a_i=\eta_i e^{-z_{i-1}^\top\Delta}R_i(t,d),
	\end{equation*}
	H\"older's inequality and the sub-exponential tail of $\eta_i$
	give
	\begin{equation*}
		\tnorm{a_i}_8
		\le\tnorm{\eta_i}_{32}
		\tnorm{e^{|z_{i-1}^\top\Delta|}}_{32}
		\tnorm{R_i(t,d)}_{16}
		\le C.
	\end{equation*}

	Put
	\begin{equation*}
		\psi_*=\left(\frac1{t_0},0,\frac1{1-t_2}\right)^\top,\qquad
		\psi_m=\left(0,\frac1{t_1},\frac{m}{t_2}\right)^\top.
	\end{equation*}
	Differentiating the positive-atom representation of $g_i$ gives
	\begin{equation*}
		\begin{aligned}
			h_i&=\pi_{i,0}\psi_*+\sum_{m\ge0}\omega_{i,m}\psi_m,\\
			q_i^\top v&=-\sum_{m\ge0}\omega_{i,m}
			z_{i-2-m}^\top v,\\
			w^\top\nabla_d\nabla_t\log g_i\,v
			&=-\sum_{m\ge0}\omega_{i,m}
			(w^\top\psi_m)(z_{i-2-m}^\top v)
			-(w^\top h_i)(q_i^\top v).
		\end{aligned}
	\end{equation*}
	Since $g_i(t,d)\ge c(t)$ and \eqref{eq:frac-pseudo} holds,
	\begin{equation*}
		0\le\omega_{i,m}\le1\wedge
		C\bar t_2^m\varepsilon_{i-1-m}(d),\qquad
		\E\omega_{i,m}^b\le C\bar t_2^{\sigma m},
		\quad b\ge\sigma.
	\end{equation*}
	Also $\|\psi_m\|_2\le C(1+m)$. Minkowski's and H\"older's
	inequalities give, for every fixed $q\ge1$,
	\begin{equation}\label{eq:transmission-weight-moments}
		\begin{aligned}
			\left(\E\|h_i\|_2^q\right)^{1/q}
			&\le C+C\sum_{m\ge0}(1+m)\tnorm{\omega_{i,m}}_q
			\le C_q,\\
			\tnorm{\sum_{m\ge0}(1+m)\omega_{i,m}
			|z_{i-2-m}^\top v|}_3
			&\le s_4(v)\sum_{m\ge0}(1+m)
			\tnorm{\omega_{i,m}}_{12}
			\le Cs_4(v).
		\end{aligned}
	\end{equation}
	Here $\tnorm{z_{i-2-m}^\top v}_4=s_4(v)$ by stationarity.

	For $w\in\R^3$ and $v\in\R^p$, put
	\begin{equation*}
		Q_1=z_{i-1}^\top v,\qquad
		Q_2=q_i^\top v,\qquad
		Q_3=\sum_{m\ge0}\omega_{i,m}
		(w^\top\psi_m)(z_{i-2-m}^\top v).
	\end{equation*}
	By \eqref{eq:transmission-weight-moments},
	\begin{equation*}
		\tnorm{Q_1}_3+\tnorm{Q_2}_3\le Cs_4(v),\qquad
		\tnorm{Q_3}_3\le C\|w\|_2s_4(v).
	\end{equation*}
	Consequently, by H\"older's inequality and the definitions of
	$G_\theta$ and $G_\gamma$,
	\begin{equation*}
		\begin{aligned}
			|u^\top G_\theta(t,d)w|
			&\le\tnorm{u^\top z_{i-1}}_4
			\tnorm{w^\top h_i}_{4/3}
			\le Cs_4(u)\|w\|_2,\\
			|u^\top G_\gamma(t,d)v|
			&\le\tnorm{u^\top z_{i-1}}_4
			\tnorm{Q_2}_{4/3}
			\le Cs_4(u)s_4(v).
		\end{aligned}
	\end{equation*}

	Finally, differentiating $\phi_i=(a_i-1)h_i$ and using
	$\nabla_d a_i=-a_i(z_{i-1}+q_i)$ yields
	\begin{equation*}
		\begin{aligned}
			w^\top\nabla_d\phi_i(t,d)v
			={}&-a_i(w^\top h_i)(Q_1+Q_2)\\
			&-(a_i-1)\{Q_3+(w^\top h_i)Q_2\}.
		\end{aligned}
	\end{equation*}
	By the $L^8$ bound on $a_i$, \eqref{eq:transmission-weight-moments},
	and H\"older's inequality,
	\begin{equation*}
		\begin{aligned}
			\tnorm{a_i(w^\top h_i)}_{3/2}
			+\tnorm{(a_i-1)(w^\top h_i)}_{3/2}
			&\le C\|w\|_2,\\
			\tnorm{a_i-1}_{3/2}&\le C.
		\end{aligned}
	\end{equation*}
	Therefore,
	\begin{equation*}
		\begin{aligned}
			|w^\top H(t,d)v|
			&\le C\|w\|_2
			\{\tnorm{Q_1}_3+\tnorm{Q_2}_3+\tnorm{Q_3}_3\}\\
			&\le C\|w\|_2s_4(v),
		\end{aligned}
	\end{equation*}
	proving \eqref{eq:transmission-bilinear}.

	Coordinatewise sub-Gaussianity gives
	\begin{equation*}
		\sup_{l\in[p]}s_4(e_l)\le C.
	\end{equation*}
	Taking $u,v$ among the canonical basis vectors and $w$ among
	those of $\R^3$ proves the entrywise bounds. Moreover,
	\begin{equation*}
		\|H(t,d)e_l\|_2
		=\sup_{\|w\|_2=1}|w^\top H(t,d)e_l|
		\le Cs_4(e_l)\le C.
	\end{equation*}
	Finally, Assumption~\ref{ass:design}\textup{(iii)} implies
	\begin{equation*}
		\sup_{\|v\|_2=1}s_4(v)\le C_{z,4}.
	\end{equation*}
	Taking suprema over unit vectors in \eqref{eq:transmission-bilinear}
	gives
	\begin{equation*}
		\sup_{\Ncal}\|G_\theta(t,d)\|_{\mathrm{op}}\le CC_{z,4},\qquad
		\sup_{\Ncal}\|H(t,d)\|_{\mathrm{op}}\le CC_{z,4},\qquad
		\sup_{\Ncal}\|G_\gamma(t,d)\|_{\mathrm{op}}\le CC_{z,4}^2,
	\end{equation*}
	so that the bounds $\bar g_\theta$, $\bar h$ and $\bar g_\gamma$ of Section~\ref{sec:procedures} can be chosen independently of $n$ and $p$.
	\end{proof}

\begin{lemmaA}[Exponential finite-memory approximation]\label{lem:memory}
	Under Assumptions~\ref{ass:process}--\ref{ass:norm} and
	\eqref{eq:compact}, with $c_\gamma=O(1)$, define the recent-history filter
	\begin{equation}\label{eq:trunc}
		g_i^{[L]}(t,d)=\frac{t_0}{1-t_2}
		+t_1\sum_{m=0}^{L-1}t_2^m\varepsilon_{i-1-m}(d),
		\qquad L\in\mathbb N_0,
	\end{equation}
	with the sum equal to zero when $L=0$. For every fixed $q\ge1$,
	there exist constants $C_q,c_q>0$, independent of $i,n,p,L$,
	such that
	\begin{equation*}
		\max_{0\le|\alpha|\le3}
		\tnorm{
			\left.
			\partial^\alpha\{\log g_i(t,d)-\log g_i^{[L]}(t,d)\}
			\right|_{(t,d)=(\theta,\gamma)}
		}_q
		\le C_qe^{-c_qL},
	\end{equation*}
	where $\alpha$ is a coordinate multi-index and $\partial^0$
	denotes the identity.
\end{lemmaA}

\begin{proof}
	Put $\sigma=\min(\sigma_0/2,1)$. Throughout the proof, quantities
	without displayed arguments are evaluated at $(\theta,\gamma)$.
	All constants are independent of $i,n,p,L$, unless stated otherwise.
	By subadditivity, stationarity, and $\theta_2<1$,
	\begin{equation*}
		\begin{aligned}
			g_i-g_i^{[L]}
			&=\theta_1\sum_{m\ge L}\theta_2^m
			\varepsilon_{i-1-m}\ge0,\\
			\E(g_i-g_i^{[L]})^\sigma
			&\le\theta_1^\sigma\sum_{m\ge L}
			\theta_2^{m\sigma}\E\varepsilon_{i-1-m}^\sigma
			\le C\bar t_2^{\sigma L}.
		\end{aligned}
	\end{equation*}
	Since $g_i^{[L]}\ge c(\theta)\ge c_0$ and
	$\{\log(1+x)\}^q\le C_{q,\sigma}x^\sigma$ for $x\ge0$,
	\begin{equation}\label{eq:log-memory}
		\begin{aligned}
			\tnorm{\log g_i-\log g_i^{[L]}}_q
			&=\tnorm{\log\left(
			1+\frac{g_i-g_i^{[L]}}{g_i^{[L]}}
			\right)}_q\\
			&\le C_q\{\E(g_i-g_i^{[L]})^\sigma\}^{1/q}\\
			&\le C_q\bar t_2^{\sigma L/q}.
		\end{aligned}
	\end{equation}

	Write $A_{i,*}=c(\theta)$ and
	$A_{i,m}=\theta_1\theta_2^m\varepsilon_{i-1-m}$.
	For $\alpha=(\alpha_0,\alpha_1,\alpha_2,\beta)$,
	where $\beta\in\mathbb N_0^p$, define
	\begin{equation*}
		\psi_{i,*,\alpha}
		=\frac{\partial^\alpha c(\theta)}{c(\theta)},
		\qquad
		\psi_{i,m,\alpha}
		=\frac{\partial^\alpha A_{i,m}}{A_{i,m}}.
	\end{equation*}
	For $|\alpha|\le3$,
	\begin{equation*}
		|\psi_{i,*,\alpha}|\le C,\qquad
		\psi_{i,m,\alpha}=
		\begin{cases}
			\theta_1^{-\alpha_1}\theta_2^{-\alpha_2}
			(m)_{\alpha_2}
			\displaystyle\prod_{l=1}^p
			(-z_{i-2-m,l})^{\beta_l},
			&\alpha_0=0,\ \alpha_1\le1,\\
			0,&\text{otherwise},
		\end{cases}
	\end{equation*}
	where $(m)_k=m(m-1)\cdots(m-k+1)$, $(m)_0=1$, and
	$(m)_k=0$ for $k>m$. In particular,
	\begin{equation*}
		|\psi_{i,m,\alpha}|
		\le C(1+m)^3
		\prod_{a=1}^{|\beta|}
		|z_{i-2-m,l_a}|,
	\end{equation*}
	where $l_1,\ldots,l_{|\beta|}$ list the coordinates appearing
	in $\beta$, with repetitions.

	At the truth, define
	\begin{equation*}
		\pi_{i,0}=\frac{A_{i,*}}{g_i},\qquad
		\omega_{i,m}=\frac{A_{i,m}}{g_i},
		\qquad
		\pi_{i,0}^{[L]}=\frac{A_{i,*}}{g_i^{[L]}},\qquad
		\omega_{i,m}^{[L]}=\frac{A_{i,m}}{g_i^{[L]}},
		\quad m<L.
	\end{equation*}
	Since $g_i,g_i^{[L]}\ge c_0$,
	\begin{equation*}
		0\le\omega_{i,m},\omega_{i,m}^{[L]}
		\le1\wedge C\bar t_2^m\varepsilon_{i-1-m},
	\end{equation*}
	and Lemma~\ref{lem:moments}, together with $0<\sigma\le1$,
	implies
	\begin{equation*}
		\E\omega_{i,m}^b+
		\E(\omega_{i,m}^{[L]})^b
		\le C\bar t_2^{\sigma m},\qquad b\ge\sigma.
	\end{equation*}
	Indeed, $0\le\omega\le1$ implies $\omega^b\le\omega^\sigma$
	for $b\ge\sigma$, while
	$\omega^\sigma\le C\bar t_2^{\sigma m}
	\varepsilon_{i-1-m}^\sigma$.

	Coordinatewise sub-Gaussianity gives
	$\sup_{j,l}\tnorm{z_{j,l}}_s\le C_s$ for every fixed $s>0$.
	Consequently, by H\"older's and Cauchy--Schwarz inequalities,
	for every fixed $q\ge1$ and $r\ge0$,
	\begin{equation*}
		\begin{aligned}
			&\tnorm{
			\omega_{i,m}
			\prod_{a=1}^r|z_{i-2-m,l_a}|
			}_q\\
			&\quad\le
			(\E\omega_{i,m}^{2q})^{1/(2q)}
			\tnorm{
			\prod_{a=1}^r|z_{i-2-m,l_a}|
			}_{2q}\\
			&\quad\le
			C_{q,r}\bar t_2^{\sigma m/(2q)}.
		\end{aligned}
	\end{equation*}
	For $r=0$, the product is one. For $r\ge1$, the second factor
	is bounded by
	$\prod_{a=1}^r\tnorm{z_{i-2-m,l_a}}_{2qr}$.
	Minkowski's inequality therefore yields
	\begin{equation}\label{eq:memory-weighted-tail}
		\begin{aligned}
			&\tnorm{
			\sum_{m\ge L}(1+m)^v\omega_{i,m}
			\prod_{a=1}^r|z_{i-2-m,l_a}|
			}_q\\
			&\quad\le C_{q,r,v}
			\sum_{m\ge L}(1+m)^v
			\bar t_2^{\sigma m/(2q)}
			\le C_{q,r,v}e^{-c_qL}.
		\end{aligned}
	\end{equation}
	The same argument applies to the weights $\omega_{i,m}^{[L]}$ and
	to sums over the retained lags $m<L$. In particular,
	\begin{equation*}
		\tnorm{
		\sum_{m<L}(1+m)^v\omega_{i,m}^{[L]}
		\prod_{a=1}^r|z_{i-2-m,l_a}|
		}_q\le C_{q,r,v}.
	\end{equation*}

	For $1\le|\alpha|\le3$, put
	\begin{equation*}
		H_{i,\alpha}=\frac{\partial^\alpha g_i}{g_i},
		\qquad
		H_{i,\alpha}^{[L]}
		=\frac{\partial^\alpha g_i^{[L]}}{g_i^{[L]}}.
	\end{equation*}
	Termwise differentiation of the Volterra series gives
	\begin{equation*}
		\begin{aligned}
			H_{i,\alpha}
			&=\pi_{i,0}\psi_{i,*,\alpha}
			+\sum_{m\ge0}\omega_{i,m}\psi_{i,m,\alpha},\\
			H_{i,\alpha}^{[L]}
			&=\pi_{i,0}^{[L]}\psi_{i,*,\alpha}
			+\sum_{m<L}\omega_{i,m}^{[L]}\psi_{i,m,\alpha}.
		\end{aligned}
	\end{equation*}
	The termwise differentiation is justified as follows. For fixed $p$, put $M_j=\max_{l\le p}|z_{j-1,l}|$. On a compact neighbourhood of $(\theta,\gamma)$, the absolute values of all derivatives of $A_{i,m}(t,d)$ through order three are bounded by
	\begin{equation*}
		D_{i,m}
		=C(1+m)^3\bar t_2^m\varepsilon_{i-1-m}
		e^{c_\gamma M_{i-1-m}}
		(1+M_{i-1-m})^3.
	\end{equation*}
	By subadditivity, stationarity, and Cauchy--Schwarz,
	\begin{equation*}
		\begin{aligned}
			\E\left(\sum_{m\ge0}D_{i,m}\right)^\sigma
			&\le\sum_{m\ge0}\E D_{i,m}^\sigma\\
			&\le C(\E\varepsilon_i^{2\sigma})^{1/2}
			\left\{\E e^{2\sigma c_\gamma M_i}
			(1+M_i)^{6\sigma}\right\}^{1/2}\sum_{m\ge0}(1+m)^{3\sigma}\bar t_2^{\sigma m}
			<\infty.
		\end{aligned}
	\end{equation*}
	The last expectation is finite by coordinatewise sub-Gaussianity and a union bound, for each fixed $p$. Hence $\sum_mD_{i,m}<\infty$ almost surely, which justifies uniform termwise differentiation through order three. The same argument holds on a slightly enlarged compact neighbourhood.

	By \eqref{eq:memory-weighted-tail} and the feature bound,
	\begin{equation*}
		\sup_{L\ge0}\max_{1\le|\alpha|\le3}
		\left\{
		\tnorm{H_{i,\alpha}}_q+
		\tnorm{H_{i,\alpha}^{[L]}}_q
		\right\}\le C_q,\qquad q\ge1.
	\end{equation*}
	Let
	\begin{equation*}
		\delta_{i,L}=\frac{g_i-g_i^{[L]}}{g_i}
		=\sum_{m\ge L}\omega_{i,m}.
	\end{equation*}
	Since the deterministic atom is retained,
	\begin{equation*}
		\pi_{i,0}=(1-\delta_{i,L})\pi_{i,0}^{[L]},
		\qquad
		\omega_{i,m}=(1-\delta_{i,L})\omega_{i,m}^{[L]},
		\quad m<L.
	\end{equation*}
	Consequently,
	\begin{equation*}
		H_{i,\alpha}-H_{i,\alpha}^{[L]}
		=\sum_{m\ge L}\omega_{i,m}\psi_{i,m,\alpha}
		-\delta_{i,L}H_{i,\alpha}^{[L]}.
	\end{equation*}
	By \eqref{eq:memory-weighted-tail} and Cauchy--Schwarz,
	\begin{equation*}
		\begin{aligned}
			\tnorm{H_{i,\alpha}-H_{i,\alpha}^{[L]}}_q
			&\le
			\tnorm{\sum_{m\ge L}
			\omega_{i,m}\psi_{i,m,\alpha}}_q\\
			&\quad+
			\tnorm{\delta_{i,L}}_{2q}
			\tnorm{H_{i,\alpha}^{[L]}}_{2q}\\
			&\le C_qe^{-c_qL},
			\qquad 1\le|\alpha|\le3.
		\end{aligned}
	\end{equation*}

	Writing $\mathcal L_i=\log g_i$, its first three coordinate
	derivatives satisfy
	\begin{equation*}
		\begin{aligned}
			\partial_a\mathcal L_i&=H_{i,a},\\
			\partial_{ab}\mathcal L_i
			&=H_{i,ab}-H_{i,a}H_{i,b},\\
			\partial_{abc}\mathcal L_i
			&=H_{i,abc}-H_{i,ab}H_{i,c}
			-H_{i,ac}H_{i,b}-H_{i,bc}H_{i,a}
			+2H_{i,a}H_{i,b}H_{i,c}.
		\end{aligned}
	\end{equation*}
	The same identities hold for $\mathcal L_i^{[L]}=\log g_i^{[L]}$
	with $H_{i,\alpha}^{[L]}$. For products of at most three
	normalised derivatives, telescoping and H\"older's inequality
	give
	\begin{equation*}
		\tnorm{
		\prod_{j=1}^kH_{i,\alpha_j}
		-\prod_{j=1}^kH_{i,\alpha_j}^{[L]}
		}_q
		\le C_qe^{-c_qL},
		\qquad 1\le k\le3.
	\end{equation*}
	Therefore,
	\begin{equation*}
		\max_{1\le|\alpha|\le3}
		\tnorm{\partial^\alpha(\log g_i-\log g_i^{[L]})}_q
		\le C_qe^{-c_qL}.
	\end{equation*}
	Together with \eqref{eq:log-memory}, this proves the result.
\end{proof}

\begin{lemmaA}[Weighted derivatives and geometric memory]\label{lem:weights}
Under Assumptions~\ref{ass:process}--\ref{ass:norm} and the uniform
parameter bounds in \eqref{eq:compact}, let $c(t)=t_0/(1-t_2)$ and write
\begin{equation*}
 \pi_{i,0}(t,d)=\frac{c(t)}{g_i(t,d)},\qquad
 \omega_{i,m}(t,d)=\frac{t_1t_2^m\varepsilon_{i-1-m}(d)}{g_i(t,d)}.
\end{equation*}
Then $\pi_{i,0}+\sum_{m\ge0}\omega_{i,m}=1$, and
\begin{align*}
 q_i(t,d)&=-\sum_{m\ge0}\omega_{i,m}(t,d)z_{i-2-m},\\
 \nabla_d^2\log g_i(t,d)
 &=\sum_m\omega_{i,m}z_{i-2-m}z_{i-2-m}^\top
       -q_iq_i^\top\succeq0.
\end{align*}
For each fixed finite $q\ge1$, integers $v,r\ge0$, and coordinate list
$l_1,\ldots,l_r$, there are $C,c>0$ such that
\begin{equation}\label{eq:weighted-tail}
 \tnorm{\sum_{m\ge L}(1+m)^v\omega_{i,m}(t,d)
              \prod_{a=1}^r|z_{i-2-m,l_a}|}_{q}
       \le C e^{-cL},\qquad L\ge0.
\end{equation}
The constants are uniform in the coordinate list, $n,p$, and deterministic
$(t,d)\in\Ncal$. All coordinate derivatives of $\log g_i$ of order at
most three have moments of every finite order. At the truth this is
also true of the coordinates of $\phi_i$, its first derivatives, and
all finite products used in Lemma~\ref{lem:inherit}.
\end{lemmaA}
\begin{proof}
	Fix $(t,d)\in\Ncal$ and put $\Delta=d-\gamma$ and
	$\sigma=\min(\sigma_0/2,1)$. Throughout, $C,c>0$ denote constants
	independent of $i,n,p,L,t,d$ and of the coordinate list, which may
	change from line to line, and quantities without displayed
	arguments are evaluated at $(t,d)$. Write
	\begin{equation*}
		g_i=c(t)+\sum_{m\ge0}A_{i,m},\qquad
		A_{i,m}=t_1t_2^m\varepsilon_{i-1-m}(d).
	\end{equation*}
	By subadditivity, stationarity and \eqref{eq:frac-pseudo},
	\begin{equation*}
		\E\Big(\sum_{m\ge0}A_{i,m}\Big)^\sigma
		\le\sum_{m\ge0}t_1^\sigma t_2^{\sigma m}
		\E\varepsilon_{i-1-m}(d)^\sigma
		\le C\sum_{m\ge0}\bar t_2^{\sigma m}<\infty,
	\end{equation*}
	so that the series converges almost surely. Dividing by $g_i$
	gives
	\begin{equation*}
		\pi_{i,0}+\sum_{m\ge0}\omega_{i,m}=1.
	\end{equation*}

	Since $\varepsilon_{i-1-m}(d)=x_{i-1-m}\exp(-z_{i-2-m}^\top d)$,
	\begin{equation*}
		\nabla_dA_{i,m}=-A_{i,m}z_{i-2-m},\qquad
		\nabla_d^2A_{i,m}=A_{i,m}z_{i-2-m}z_{i-2-m}^\top.
	\end{equation*}
	For fixed $p$ put $M_j=\max_{l\le p}|z_{j-1,l}|$. Since
	$|z_{i-2-m}^\top\Delta|\le c_\gamma M_{i-1-m}$ on $\Ncal$, as in
	the proof of Lemma~\ref{lem:memory},
	\begin{equation*}
		\begin{aligned}
			\sup_\Ncal\max_{|\alpha|\le3}|\partial^\alpha A_{i,m}|
			&\le D_{i,m}:=C(1+m)^3\bar t_2^m\varepsilon_{i-1-m}
			e^{c_\gamma M_{i-1-m}}(1+M_{i-1-m})^3,\\
			\E\Big(\sum_{m\ge0}D_{i,m}\Big)^\sigma
			&\le C(\E\varepsilon_i^{2\sigma})^{1/2}
			\big\{\E e^{2\sigma c_\gamma M_i}(1+M_i)^{6\sigma}\big\}^{1/2}
			\sum_{m\ge0}(1+m)^{3\sigma}\bar t_2^{\sigma m}<\infty.
		\end{aligned}
	\end{equation*}
	Hence the series can be differentiated term by term through
	order three, uniformly on $\Ncal$, and
	\begin{equation*}
		\begin{aligned}
			q_i&=\frac{\nabla_dg_i}{g_i}
			=-\sum_{m\ge0}\omega_{i,m}z_{i-2-m},\\
			\nabla_d^2\log g_i
			&=\frac{\nabla_d^2g_i}{g_i}-q_iq_i^\top
			=\sum_{m\ge0}\omega_{i,m}z_{i-2-m}z_{i-2-m}^\top
			-q_iq_i^\top.
		\end{aligned}
	\end{equation*}
	For $v\in\R^p$, the weights $\pi_{i,0}$ and $\omega_{i,m}$ are
	non-negative and sum to one, so that Cauchy--Schwarz gives
	\begin{equation*}
		(q_i^\top v)^2
		=\Big(\sum_{m\ge0}\omega_{i,m}z_{i-2-m}^\top v\Big)^2
		\le\sum_{m\ge0}\omega_{i,m}(z_{i-2-m}^\top v)^2.
	\end{equation*}
	Therefore,
	\begin{equation*}
		0\le v^\top\nabla_d^2\log g_i\,v
		\le\sum_{m\ge0}\omega_{i,m}(z_{i-2-m}^\top v)^2,
	\end{equation*}
	which proves $\nabla_d^2\log g_i\succeq0$.

	Since $g_i\ge c(t)\ge c_0$,
	\begin{equation*}
		0\le\omega_{i,m}\le1\wedge
		C\bar t_2^m\varepsilon_{i-1-m}(d).
	\end{equation*}
	For $b\ge\sigma$, $0\le\omega_{i,m}\le1$ implies
	$\omega_{i,m}^b\le\omega_{i,m}^\sigma$, so that, by
	\eqref{eq:frac-pseudo} and stationarity,
	\begin{equation*}
		\E\omega_{i,m}^b
		\le C\bar t_2^{\sigma m}\E\varepsilon_{i-1-m}(d)^\sigma
		\le C\bar t_2^{\sigma m},\qquad b\ge\sigma.
	\end{equation*}
	By coordinatewise sub-Gaussianity,
	\begin{equation*}
		\sup_{j,l}\tnorm{z_{j,l}}_s\le C_s,\qquad s>0.
	\end{equation*}
	Cauchy--Schwarz and H\"older's inequality give, for every fixed
	$q\ge1$ and $r\ge0$,
	\begin{equation*}
		\begin{aligned}
			\tnorm{\omega_{i,m}\prod_{a=1}^r|z_{i-2-m,l_a}|}_q
			&\le(\E\omega_{i,m}^{2q})^{1/(2q)}
			\tnorm{\prod_{a=1}^r|z_{i-2-m,l_a}|}_{2q}\\
			&\le C\bar t_2^{\sigma m/(2q)}
			\prod_{a=1}^r\tnorm{z_{i-2-m,l_a}}_{2qr}
			\le C\bar t_2^{\sigma m/(2q)},
		\end{aligned}
	\end{equation*}
	where the product is one when $r=0$. Minkowski's inequality
	therefore yields
	\begin{equation*}
		\tnorm{\sum_{m\ge L}(1+m)^v\omega_{i,m}
		\prod_{a=1}^r|z_{i-2-m,l_a}|}_q
		\le C\sum_{m\ge L}(1+m)^v\bar t_2^{\sigma m/(2q)}
		\le Ce^{-cL},
	\end{equation*}
	which proves \eqref{eq:weighted-tail}.

	Since $g_i\ge c_0$ and
	$|\log x|^q\le C_q(1+x^\sigma)$ for $x\ge c_0$, subadditivity
	gives
	\begin{equation*}
		\E|\log g_i|^q
		\le C_q\Big\{1+c(t)^\sigma
		+\sum_{m\ge0}\E A_{i,m}^\sigma\Big\}\le C_q.
	\end{equation*}
	For a coordinate multi-index
	$\alpha=(\alpha_0,\alpha_1,\alpha_2,\beta)$ with
	$\beta\in\mathbb N_0^p$ and $1\le|\alpha|\le3$, define, as in the
	proof of Lemma~\ref{lem:memory},
	\begin{equation*}
		\psi_{*,\alpha}=\frac{\partial^\alpha c(t)}{c(t)},\qquad
		\psi_{i,m,\alpha}=\frac{\partial^\alpha A_{i,m}}{A_{i,m}},
		\qquad
		H_{i,\alpha}=\frac{\partial^\alpha g_i}{g_i}
		=\pi_{i,0}\psi_{*,\alpha}
		+\sum_{m\ge0}\omega_{i,m}\psi_{i,m,\alpha}.
	\end{equation*}
	By \eqref{eq:compact},
	\begin{equation*}
		|\psi_{*,\alpha}|\le C,\qquad
		|\psi_{i,m,\alpha}|
		\le C(1+m)^3\prod_{a=1}^{|\beta|}|z_{i-2-m,l_a}|,
	\end{equation*}
	where $l_1,\ldots,l_{|\beta|}$ list the coordinates appearing in
	$\beta$, with repetitions. Since $0\le\pi_{i,0}\le1$,
	\eqref{eq:weighted-tail} with $L=0$ and $v=3$ gives
	\begin{equation*}
		\max_{1\le|\alpha|\le3}\tnorm{H_{i,\alpha}}_q\le C_q,
		\qquad q\ge1.
	\end{equation*}
	Writing $\mathcal L_i=\log g_i$, its coordinate derivatives of
	orders one to three satisfy
	\begin{equation*}
		\begin{aligned}
			\partial_a\mathcal L_i&=H_{i,a},\\
			\partial_{ab}\mathcal L_i&=H_{i,ab}-H_{i,a}H_{i,b},\\
			\partial_{abc}\mathcal L_i
			&=H_{i,abc}-H_{i,ab}H_{i,c}-H_{i,ac}H_{i,b}
			-H_{i,bc}H_{i,a}+2H_{i,a}H_{i,b}H_{i,c}.
		\end{aligned}
	\end{equation*}
	H\"older's inequality therefore gives
	\begin{equation*}
		\max_{0\le|\alpha|\le3}
		\tnorm{\partial^\alpha\log g_i(t,d)}_q\le C_q,
		\qquad q\ge1,
	\end{equation*}
	uniformly in the coordinates, in $n,p$ and in $(t,d)\in\Ncal$.

	Finally, let $(t,d)=(\theta,\gamma)$, so that $a_i=\eta_i$. The
	score identities of Section~\ref{sec:jacobian} read
	\begin{equation*}
		\begin{aligned}
			\phi_i&=(\eta_i-1)h_i,\\
			\nabla_t\phi_i
			&=-\eta_ih_ih_i^\top+(\eta_i-1)\nabla_t^2\log g_i,\\
			\nabla_d\phi_i
			&=-\eta_ih_i(z_{i-1}+q_i)^\top
			+(\eta_i-1)\nabla_d\nabla_t\log g_i.
		\end{aligned}
	\end{equation*}
	Assumption~\ref{ass:process}\textup{(ii)} gives
	$\tnorm{\eta_i}_s\le C_s$ for every fixed $s>0$. Let
	$v_{i,1},\ldots,v_{i,J}$ be coordinates of $z_{i-1}$, $\phi_i$,
	$\nabla_t\phi_i$ or $\nabla_d\phi_i$, or derivatives of
	$\log g_i$ of order at most three. H\"older's inequality and the
	preceding bounds give, for all fixed $q,J\ge1$,
	\begin{equation*}
		\tnorm{\prod_{j\le J}v_{i,j}}_q\le C_{q,J},
	\end{equation*}
	uniformly in the coordinates and in $n,p$.
\end{proof}

\subsection{Finite initialisation}
\begin{lemmaA}[An observed-prefix initialisation bound]\label{lem:initialize}
Suppose $\{(y_i,z_i)\}_{i\in\mathbb Z}$ is strictly stationary, Assumptions~\ref{ass:process}\textup{(iii)}
and~\ref{ass:design}\textup{(ii)} and the bounds \eqref{eq:compact} hold, and $c_\gamma$ is fixed.
For $N$ observed events initialise $\breve g_1(t,d)=g_*>0$, a fixed
constant, and run \eqref{eq:pseudodefs} forward using observed inputs.
Let $\breve\ell_i$ denote the resulting criterion. If
$\log(Np)=o(N)$, then for every fixed $A>0$ there is a finite $C_b$ such
that discarding
\begin{equation*}
 b_N=\lceil C_b\log(eNp)\rceil,\qquad n=N-b_N,
\end{equation*}
gives
\begin{equation}\label{eq:init-bound}
 \max_{b_N<i\le N}\sup_{(t,d)\in\Ncal}\max_{|\alpha|\le3}
 \left\{|\partial^\alpha(\log\breve g_i-\log g_i)|
       +|\partial^\alpha(\breve\ell_i-\ell_i)|\right\}
       =O_p((Np)^{-A}).
\end{equation}
The maximum is over coordinate partial derivatives, including order
zero. After increasing $C_b$, the same order holds for differences in
the sample moments and derivative blocks, also when multiplied by any
fixed-degree product of observed design coordinates, and for the
averages in \eqref{eq:weighted-smooth}. In particular, for $A\ge1$ these errors are $o_p(n^{-1/2})$ and negligible relative
to the tolerances of Section~\ref{sec:rates}.
\end{lemmaA}
\begin{proof}
	Throughout, $C>0$ denotes constants independent of $i,N,p$ and
	of $(t,d)\in\Ncal$, which may change from line to line and may
	depend on $g_*$, on $c_\gamma$ and on the constants in
	\eqref{eq:compact}. For $i\ge2$,
	\begin{equation*}
		\breve g_i=t_0+t_1\varepsilon_{i-1}(d)+t_2\breve g_{i-1},
		\qquad
		g_i=t_0+t_1\varepsilon_{i-1}(d)+t_2g_{i-1},
	\end{equation*}
	with the same observed inputs. Subtracting and iterating gives
	\begin{equation}\label{eq:init-exact}
		\breve g_i(t,d)-g_i(t,d)
		=t_2^{i-1}\{g_*-g_1(t,d)\},\qquad 1\le i\le N.
	\end{equation}
	For $0\le k\le3$, with $(i-1)_k=(i-1)(i-2)\cdots(i-k)$ and
	$(i-1)_0=1$,
	\begin{equation*}
		\left|\partial_{t_2}^kt_2^{i-1}\right|
		=(i-1)_kt_2^{i-1-k}
		\le c_2^{-3}(1+i)^3\bar t_2^{i-1}.
	\end{equation*}
	The Leibniz rule and \eqref{eq:init-exact} therefore give
	\begin{equation}\label{eq:init-leibniz}
		\max_{|\alpha|\le3}
		\left|\partial^\alpha(\breve g_i-g_i)(t,d)\right|
		\le C(1+i)^3\bar t_2^{i-1}
		\Big\{g_*+\max_{|\alpha|\le3}
		|\partial^\alpha g_1(t,d)|\Big\}.
	\end{equation}

	Put $M_j=\max_{l\le p}|z_{j-1,l}|$ and
	\begin{equation*}
		\bar D_i=C+C\sum_{m\ge0}(1+m)^3\bar t_2^m
		\varepsilon_{i-1-m}e^{c_\gamma M_{i-1-m}}
		(1+M_{i-1-m})^3,\qquad
		\bar\varepsilon_i=(1+\varepsilon_i)e^{c_\gamma M_i}(1+M_i)^3.
	\end{equation*}
	Since
	$\varepsilon_i(d)=\varepsilon_ie^{-z_{i-1}^\top(d-\gamma)}$ and
	$\|d-\gamma\|_1\le c_\gamma$ on $\Ncal$, the termwise bound in
	the proof of Lemma~\ref{lem:weights} gives
	\begin{equation}\label{eq:init-envelopes}
		\sup_{(t,d)\in\Ncal}\max_{|\alpha|\le3}
		|\partial^\alpha g_i(t,d)|\le\bar D_i,\qquad
		\sup_{d\in\Ncal_\gamma}\max_{|\alpha|\le3}
		|\partial^\alpha\varepsilon_i(d)|
		+\max_{l\le p}|z_{i-1,l}|\le\bar\varepsilon_i.
	\end{equation}
	Fix $0<r\le1$ with $2r\le\sigma_0$. For every fixed $q\ge0$,
	Cauchy--Schwarz, the monotonicity of
	$x\mapsto e^{2rc_\gamma x}(1+x)^{2q}$ on $[0,\infty)$ and
	coordinatewise sub-Gaussianity give
	\begin{equation}\label{eq:poly-envelope}
		\begin{aligned}
			\E\{(1+\varepsilon_j)^re^{rc_\gamma M_j}(1+M_j)^q\}
			&\le\{\E(1+\varepsilon_j)^{2r}\}^{1/2}
			\Big\{\sum_{l\le p}\E e^{2rc_\gamma|z_{j-1,l}|}
			(1+|z_{j-1,l}|)^{2q}\Big\}^{1/2}\\
			&\le C_qp^{C_q}.
		\end{aligned}
	\end{equation}
	Subadditivity, stationarity and \eqref{eq:poly-envelope} with
	$q=3$ give
	\begin{equation*}
		\E\bar D_i^r+\E\bar\varepsilon_i^r\le Cp^C.
	\end{equation*}
	By a union bound and Markov's inequality, for $B$ sufficiently
	large,
	\begin{equation*}
		\begin{gathered}
			\Prob\Big\{\max_{1\le i\le N}(\bar D_i+\bar\varepsilon_i)
			>2(Np)^B\Big\}\le CNp^C(Np)^{-Br}\to0,\\
			\bar E_N:=\max_{1\le i\le N}(\bar D_i+\bar\varepsilon_i)
			=O_p((Np)^C).
		\end{gathered}
	\end{equation*}
	By \eqref{eq:init-leibniz} and \eqref{eq:init-envelopes},
	uniformly on $\Ncal$ and for $1\le i\le N$,
	\begin{equation*}
		\max_{|\alpha|\le3}|\partial^\alpha(\breve g_i-g_i)|
		\le C(1+i)^3\bar t_2^{i-1}(1+\bar E_N),\qquad
		\max_{|\alpha|\le3}|\partial^\alpha\breve g_i|
		\le C(1+\bar E_N).
	\end{equation*}
	Moreover,
	\begin{equation*}
		g_i\ge c_0,\qquad\breve g_i\ge c_*:=\min(g_*,c_0)>0.
	\end{equation*}

	Recall that $\ell_i=-\log g_i-\varepsilon_i(d)/g_i$. The
	derivatives $\partial^\alpha\log g_i$, $1\le|\alpha|\le3$, and
	$\partial^\alpha\{\varepsilon_i(d)/g_i\}$, $|\alpha|\le3$, are
	sums of a bounded number of terms
	\begin{equation*}
		g_i^{-k}\prod_{j=1}^Ju_j,\qquad 1\le k\le4,\quad 1\le J\le4,
	\end{equation*}
	where each $u_j$ is a derivative of $g_i$ or of
	$\varepsilon_i(d)$ of order at most three, and likewise for
	$\breve g_i$ with the same $\varepsilon_i(d)$. For
	$|u_j|,|\breve u_j|\le U$ and $g,\breve g\ge c_*$, the mean
	value theorem gives
	\begin{equation*}
		\begin{aligned}
			\Big|\breve g^{-k}\prod_{j=1}^J\breve u_j
			-g^{-k}\prod_{j=1}^Ju_j\Big|
			&\le C(1+U)^J\Big\{|\breve g-g|
			+\max_{j\le J}|\breve u_j-u_j|\Big\},\\
			|\log\breve g-\log g|&\le c_*^{-1}|\breve g-g|.
		\end{aligned}
	\end{equation*}
	With $U=C(1+\bar E_N)$, it follows that, for $1\le i\le N$,
	\begin{equation*}
		\sup_{(t,d)\in\Ncal}\max_{|\alpha|\le3}
		\left\{|\partial^\alpha(\log\breve g_i-\log g_i)|
		+|\partial^\alpha(\breve\ell_i-\ell_i)|\right\}
		\le C(1+\bar E_N)^5(1+i)^3\bar t_2^{i-1}.
	\end{equation*}
	For $i>b_N$ and $C_b\ge2(A+5C)/|\log\bar t_2|$,
	\begin{equation*}
		(1+i)^3\bar t_2^{i-1}
		\le C\bar t_2^{b_N/2}
		\le C(eNp)^{-C_b|\log\bar t_2|/2},\qquad
		(1+\bar E_N)^5(eNp)^{-C_b|\log\bar t_2|/2}=O_p((Np)^{-A}),
	\end{equation*}
	which proves \eqref{eq:init-bound}, and $\log(Np)=o(N)$ gives
	\begin{equation*}
		b_N=o(N),\qquad n/N\to1.
	\end{equation*}
	Finally, let $v_{i,1},\ldots,v_{i,J}$ be coordinates of
	$z_{i-1}$ or derivatives of $\log g_i$ or of
	$\varepsilon_i(d)/g_i$ of order at most three, and $\breve
	v_{i,j}$ the same quantities computed from $\breve g_i$. By
	\eqref{eq:init-envelopes} and the preceding bounds, for every
	fixed $J$,
	\begin{equation*}
		\sup_\Ncal\Big|\prod_{j\le J}\breve v_{i,j}
		-\prod_{j\le J}v_{i,j}\Big|
		\le C(1+\bar E_N)^C\max_{j\le J}\sup_\Ncal
		|\breve v_{i,j}-v_{i,j}|.
	\end{equation*}
	The summands of the sample moments, of the derivative blocks and
	of the averages in \eqref{eq:weighted-smooth} are sums of a
	bounded number of such products, or suprema of such sums over
	subsets of $\Ncal$, and
	\begin{equation*}
		\Big|\sup_xa(x)-\sup_xb(x)\Big|\le\sup_x|a(x)-b(x)|.
	\end{equation*}
	After increasing $C_b$, the differences for $b_N<i\le N$, and
	hence their averages, are therefore $O_p((Np)^{-A})$, which is
	$o_p(n^{-1/2})$ for $A\ge1$.
\end{proof}

\begin{remark}
Lemma~\ref{lem:initialize} concerns the criterion and its derivatives, and not the distance between the maximisers of the two criteria. For estimators computed from the initialised recursion, the arguments below are applied to their own criterion, whose score and moment equations differ from those of the stationary solution by the errors in \eqref{eq:init-bound}. The tolerances of the event $\Ecal_n$ can be chosen with a fixed margin to accommodate these errors. The score of the regression step is unchanged in Procedure~1, and the perturbation of the response in Procedure~2 is of the same negligible order. Hence the rates of convergence and the expansions used for inference are not affected by the initialisation after the burn-in period, whereas the pathwise statements of Theorem~\ref{thm:proc2} refer to the criterion based on the stationary solution.
\end{remark}

\begin{lemmaA}[Uniform recent-history approximation]\label{lem:uniform-window}
Suppose $\{(y_i,z_i)\}_{i\in\mathbb Z}$ is strictly stationary, Assumptions~\ref{ass:process}\textup{(iii)}
and~\ref{ass:design}\textup{(ii)} and the bounds \eqref{eq:compact} hold, and $c_\gamma$ is fixed.
For every $B>0$, there is a constant $C_L<\infty$ such that, with
$L_n=\lceil C_L\log(enp)\rceil$ and the filter \eqref{eq:trunc},
\begin{equation*}
 \begin{split}
 \max_{i\le n}\sup_{(t,d)\in\Ncal}\max_{|\alpha|\le3}
 \bigl\{&|\partial^\alpha(g_i-g_i^{[L_n]})|
       +|\partial^\alpha(\log g_i-\log g_i^{[L_n]})|\\
       &+|\partial^\alpha(\ell_i-\ell_i^{[L_n]})|\bigr\}
       =O_p((np)^{-B}),
 \end{split}
\end{equation*}
where $\ell_i^{[L]}=-\log g_i^{[L]}-\varepsilon_i(d)/g_i^{[L]}$.
The same conclusion holds for the first coordinate derivatives of every
$\zeta_i\in\mathcal Z$ in \eqref{eq:k1-collection}, after increasing
$C_L$. The truncated recursion \eqref{eq:trunc} is used in the proofs only, and its inputs are observations from the stationary process.
\end{lemmaA}
\begin{proof}
	Throughout, $C,c>0$ denote constants independent of $i,n,p,L$ and
	of $(t,d)\in\Ncal$, which may change from line to line, and
	$M_j=\max_{l\le p}|z_{j-1,l}|$. By \eqref{eq:trunc},
	\begin{equation*}
		g_i(t,d)-g_i^{[L]}(t,d)
		=t_1\sum_{m\ge L}t_2^m\varepsilon_{i-1-m}(d).
	\end{equation*}
	As in the proof of Lemma~\ref{lem:weights},
	\begin{equation*}
		\sup_{(t,d)\in\Ncal}\max_{|\alpha|\le3}
		|\partial^\alpha(g_i-g_i^{[L]})|\le T_{i,L}
		:=C\sum_{m\ge L}(1+m)^3\bar t_2^m
		\varepsilon_{i-1-m}e^{c_\gamma M_{i-1-m}}(1+M_{i-1-m})^3.
	\end{equation*}
	Fix $0<r\le1$ with $2r\le\sigma_0$. By subadditivity, stationarity
	and \eqref{eq:poly-envelope},
	\begin{equation*}
		\E T_{i,L}^r
		\le Cp^C\sum_{m\ge L}(1+m)^{3r}\bar t_2^{rm}
		\le Cp^Ce^{-cL}.
	\end{equation*}
	A union bound and Markov's inequality give, for every fixed
	$b>0$ and $C_L$ sufficiently large,
	\begin{equation*}
		\Prob\Big(\max_{i\le n}T_{i,L_n}>(np)^{-b}\Big)
		\le n(np)^{br}\E T_{1,L_n}^r
		\le Cnp^C(np)^{br}(enp)^{-cC_L}\to0.
	\end{equation*}
	Let $\bar D_i$ and $\bar\varepsilon_i$ be as in the proof of
	Lemma~\ref{lem:initialize}. Since the series for $g_i^{[L]}$ is a
	partial sum of that for $g_i$, \eqref{eq:init-envelopes} and the
	argument given there yield
	\begin{equation*}
		\begin{gathered}
			\sup_{(t,d)\in\Ncal}\max_{|\alpha|\le3}
			\big\{|\partial^\alpha g_i|+|\partial^\alpha g_i^{[L]}|\big\}
			\le2\bar D_i,\qquad g_i\ge g_i^{[L]}\ge c_0,\\
			\bar E_n:=\max_{i\le n}(\bar D_i+\bar\varepsilon_i)
			=O_p((np)^C).
		\end{gathered}
	\end{equation*}
	The inputs $\varepsilon_i(d)$ of the two filters coincide, so
	that the telescoping inequality of that proof, with
	$U=C(1+\bar E_n)$, gives
	\begin{equation*}
		\begin{aligned}
			\max_{i\le n}\sup_{(t,d)\in\Ncal}\max_{|\alpha|\le3}
			\bigl\{&|\partial^\alpha(g_i-g_i^{[L_n]})|
			+|\partial^\alpha(\log g_i-\log g_i^{[L_n]})|
			+|\partial^\alpha(\ell_i-\ell_i^{[L_n]})|\bigr\}\\
			&\le C(1+\bar E_n)^4\max_{i\le n}T_{i,L_n}
			=O_p((np)^{4C-b}),
		\end{aligned}
	\end{equation*}
	and $b=B+4C$ proves the first assertion. Finally, by the
	score identities of Section~\ref{sec:jacobian}, each
	$\partial_a\zeta_i$, $\zeta\in\mathcal Z$, is a sum of a bounded
	number of products $\prod_{j\le J}v_{i,j}$, with $J$ bounded, of
	coordinates of $z_{i-1}$ and of derivatives of $\log g_i$ and of
	$\varepsilon_i(d)/g_i$ of order at most three. With
	$v_{i,j}^{[L_n]}$ computed from $g_i^{[L_n]}$,
	\begin{equation*}
		\max_{i\le n}\sup_\Ncal\Big|\prod_{j\le J}v_{i,j}^{[L_n]}
		-\prod_{j\le J}v_{i,j}\Big|
		\le C(1+\bar E_n)^C\max_{i\le n}\max_{j\le J}\sup_\Ncal
		|v_{i,j}^{[L_n]}-v_{i,j}|=O_p((np)^{-B})
	\end{equation*}
	after increasing $C_L$, uniformly in the coordinates.
\end{proof}

\clearpage

\subsection{Dependence and concentration}
For an integrable vector $V$ and a $\sigma$-field $\mathcal M$, use
\begin{equation}\label{eq:taudef}
	\begin{split}
		\tau(\mathcal M,V)
		&=\E\left[\sup_{f\in\operatorname{Lip}_1}
		|\E(f(V)\mid\mathcal M)-\E f(V)|\right],\\
		\tau_X(k)&=\sup_{t\in\mathbb Z}\sup_{q\ge1}\frac1q\sup_{t+k\le i_1<\cdots<i_q}
		\tau\{\sigma(X_j:j\le t),(X_{i_1},\ldots,X_{i_q})\}.
	\end{split}
\end{equation}
Here $X_j=(y_j,z_j)$, and $\tau_X(k)$ is the coefficient $\tau(k)$ of Assumptions~\ref{ass:process}\textup{(i)} and~\ref{e:base}\textup{(i)}. See \citet{dedecker2004,dedecker2005new} for its dependence and coupling definition and interpretation.

\begin{lemmaA}[Finite-memory dependence transfer]\label{lem:inherit}
Under Assumptions~\ref{ass:process}--\ref{ass:norm}, each scalar coordinate
of the following true-parameter quantities, after centring, has moments
of every finite order and $\tau$ coefficients bounded by $C_{a_0}k^{-a_0}$
for every fixed $0<a_0<a$:
\begin{equation}\label{eq:true-collection}
 \begin{gathered}
 z_{i-1},\quad z_{i-1}z_{i-1}^\top,\quad u_i,\quad\nu_i,\quad
 z_{i-1}u_i,\quad z_{i-1}\nu_i,\\
 h_i,\quad q_i,\quad z_{i-1}h_i^\top,\quad z_{i-1}q_i^\top,\quad
 \phi_i,\quad -\nabla_t\phi_i,\quad -\nabla_d\phi_i,\quad
 h_i(z_{i-1}+q_i)^\top,\\
 z_{i-1,l}^4,\qquad z_{i-1,l}^2\nu_i^2\quad(l\le p).
 \end{gathered}
\end{equation}
All constants are uniform in coordinate and dimension. In particular
one may use $a_0=\astar$ of Section~\ref{sec:transformation}.
\end{lemmaA}
\begin{proof}
	Throughout, $C,c>0$ denote constants independent of $i,k,L,M,p$
	and of the coordinate under consideration, which may change from
	line to line. Put
	\begin{equation*}
		X_j=(y_j,z_j),\qquad\mathcal F_t^X=\sigma(X_j:j\le t).
	\end{equation*}
	Let $\{Y_i\}$ be stationary and integrable with $Y_i$ $\mathcal
	F_i^X$-measurable, for example a coordinate of
	\eqref{eq:true-collection}, and suppose that
	\begin{equation*}
		Y_i^{L,M}=f_{L,M}(X_{i-L-1},\ldots,X_i),\qquad L,M\ge1,
	\end{equation*}
	satisfies, for a fixed integer $D$ and every $r>0$,
	\begin{align}
		\E|Y_i-Y_i^{L,M}|&\le C_r(1+L)^D
		\{M^{-r}+M^D e^{-c_rL}\},\label{eq:approx-error}\\
		\operatorname{Lip}(f_{L,M})&\le C(1+L)^D(1+M)^D,
		\qquad L,M\ge1,\label{eq:approx-lip}
	\end{align}
	with Lipschitz constants for the $\ell_1$ norm of the $L+2$
	observations. We first show that, for $k>L+1$,
	\begin{equation}\label{eq:transfer-budget}
		\tau_Y(k)\le
		2C_r(1+L)^D\{M^{-r}+M^D e^{-c_rL}\}
		+C(L+2)^2(1+L)^D(1+M)^D\tau_X(k-L-1).
	\end{equation}
	Fix $t\in\mathbb Z$, $q\ge1$ and $t+k\le i_1<\cdots<i_q$, and
	write
	\begin{equation*}
		V=(Y_{i_1},\ldots,Y_{i_q}),\qquad
		V^{L,M}=(Y_{i_1}^{L,M},\ldots,Y_{i_q}^{L,M}).
	\end{equation*}
	For $f\in\operatorname{Lip}_1$, the triangle inequality gives
	\begin{equation*}
		\begin{aligned}
			|\E(f(V)\mid\mathcal F_t^X)-\E f(V)|
			&\le|\E(f(V^{L,M})\mid\mathcal F_t^X)-\E f(V^{L,M})|\\
			&\quad+\E(\|V-V^{L,M}\|_1\mid\mathcal F_t^X)
			+\E\|V-V^{L,M}\|_1.
		\end{aligned}
	\end{equation*}
	Taking the supremum over $f$ and expectations, and using
	stationarity and \eqref{eq:approx-error},
	\begin{equation*}
		\tau(\mathcal F_t^X,V)
		\le\tau(\mathcal F_t^X,V^{L,M})
		+2qC_r(1+L)^D\{M^{-r}+M^D e^{-c_rL}\}.
	\end{equation*}
	Let
	\begin{equation*}
		\begin{gathered}
			J=\bigcup_{a\le q}\{i_a-L-1,\ldots,i_a\},\qquad
			W=(X_j)_{j\in J},\qquad V^{L,M}=F(W),\\
			|J|\le q(L+2),\qquad\min J\ge t+k-L-1,
		\end{gathered}
	\end{equation*}
	where each $j\in J$ belongs to at most $L+2$ of the $q$ windows.
	For
	$f\in\operatorname{Lip}_1$ and $w=(w_j)_{j\in J}$,
	$w'=(w_j')_{j\in J}$,
	\begin{equation*}
		\begin{aligned}
			|f(F(w))-f(F(w'))|
			&\le\sum_{a\le q}
			|f_{L,M}(w_{i_a-L-1},\ldots,w_{i_a})
			-f_{L,M}(w_{i_a-L-1}',\ldots,w_{i_a}')|\\
			&\le\operatorname{Lip}(f_{L,M})
			\sum_{a\le q}\sum_{j=i_a-L-1}^{i_a}\|w_j-w_j'\|_1\\
			&\le(L+2)\operatorname{Lip}(f_{L,M})
			\sum_{j\in J}\|w_j-w_j'\|_1.
		\end{aligned}
	\end{equation*}
	By \eqref{eq:taudef},
	\begin{equation*}
		\tau(\mathcal F_t^X,V^{L,M})
		\le(L+2)\operatorname{Lip}(f_{L,M})\tau(\mathcal F_t^X,W)
		\le q(L+2)^2\operatorname{Lip}(f_{L,M})\tau_X(k-L-1).
	\end{equation*}
	Since $Y_j$ is $\mathcal F_j^X$-measurable,
	$\sigma(Y_j:j\le t)\subset\mathcal F_t^X$, and the tower property
	gives
	\begin{equation*}
		\tau\{\sigma(Y_j:j\le t),V\}\le\tau(\mathcal F_t^X,V).
	\end{equation*}
	Dividing by $q$, taking the suprema in \eqref{eq:taudef} and
	using \eqref{eq:approx-lip} proves \eqref{eq:transfer-budget}.

	For the coordinates of \eqref{eq:true-collection}, evaluated at
	$(\theta,\gamma)$ and in the notation of the proof of
	Lemma~\ref{lem:memory}, define, for $M\ge1$,
	\begin{equation*}
		c_M(v)=(-M)\vee(v\wedge M),\qquad e_M(v)=e^v\wedge M,
		\qquad z_j^M=(c_M(z_{j,l}))_{l\le p},
	\end{equation*}
	let $\psi_{i,m,\alpha}^M$ denote $\psi_{i,m,\alpha}$ with
	$z_{i-2-m}$ replaced by $z_{i-2-m}^M$, and put
	\begin{equation*}
		H_{i,\alpha}^{M}
		=\pi_{i,0}\psi_{i,*,\alpha}
		+\sum_{m\ge0}\omega_{i,m}\psi_{i,m,\alpha}^M,\qquad
		H_{i,\alpha}^{L,M}
		=\pi_{i,0}^{[L]}\psi_{i,*,\alpha}
		+\sum_{m<L}\omega_{i,m}^{[L]}\psi_{i,m,\alpha}^M,
		\qquad1\le|\alpha|\le2.
	\end{equation*}
	The weights are not clipped. Recall that
	\begin{equation*}
		u_i=\log\varepsilon_i-m_1,\qquad
		\nu_i=\log\varepsilon_i-\log g_i-m_2,\qquad
		\eta_i=\exp(\log\varepsilon_i-\log g_i).
	\end{equation*}
	As in the proof of Lemma~\ref{lem:uniform-fixed}, with
	$a_i=\eta_i$,
	\begin{equation*}
		\begin{aligned}
			h_{i,r}&=H_{i,t_r},\qquad q_{i,l}=H_{i,d_l},\qquad
			\phi_{i,r}=(\eta_i-1)H_{i,t_r},\\
			(-\nabla_t\phi_i)_{rs}
			&=H_{i,t_rt_s}-H_{i,t_r}H_{i,t_s}
			+\eta_i(2H_{i,t_r}H_{i,t_s}-H_{i,t_rt_s}),\\
			(-\nabla_d\phi_i)_{rl}
			&=H_{i,t_rd_l}-H_{i,t_r}H_{i,d_l}
			+\eta_i(2H_{i,t_r}H_{i,d_l}+z_{i-1,l}H_{i,t_r}
			-H_{i,t_rd_l}).
		\end{aligned}
	\end{equation*}
	Hence every coordinate of \eqref{eq:true-collection} has the
	representation
	\begin{equation*}
		Y_i=P\big(z_{i-1},u_i,\nu_i,\eta_i,
		(H_{i,\alpha})_{1\le|\alpha|\le2}\big),
	\end{equation*}
	where $P$ is a polynomial of degree at most four with bounded
	coefficients that depends on a bounded number of its arguments.
	Define
	\begin{equation*}
		\begin{aligned}
			Y_i^{M}&=P\big(z_{i-1}^M,c_M(u_i),c_M(\nu_i),
			\eta_i\wedge M,(H_{i,\alpha}^{M})_\alpha\big),\\
			Y_i^{L,M}&=P\big(z_{i-1}^M,c_M(u_i),
			c_M(\log\varepsilon_i-\log g_i^{[L]}-m_2),
			e_M(\log\varepsilon_i-\log g_i^{[L]}),
			(H_{i,\alpha}^{L,M})_\alpha\big).
		\end{aligned}
	\end{equation*}
	Since $g_i^{[L]}$ depends on
	$\varepsilon_{i-1},\ldots,\varepsilon_{i-L}$ and the features on
	$z_{i-2},\ldots,z_{i-L-1}$,
	\begin{equation*}
		Y_i^{L,M}=f_{L,M}(X_{i-L-1},\ldots,X_i).
	\end{equation*}
	For \eqref{eq:approx-lip}, regard $Y_i^{L,M}$ as a function of
	the inputs $\xi_m=\log\varepsilon_{i-1-m}$, $-1\le m<L$, and of
	the clipped design coordinates. For $m<L$ and
	$1\le|\alpha|\le2$, the feature formula gives
	\begin{equation*}
		|\psi_{i,m,\alpha}^M|
		+\sum_{l\le p}\left|
		\frac{\partial\psi_{i,m,\alpha}^M}{\partial z_{i-2-m,l}^M}
		\right|\le C(1+L)^2(1+M)^2.
	\end{equation*}
	Differentiating the filter and the normalised weights gives, for
	$0\le m<L$,
	\begin{equation*}
		\frac{\partial\log g_i^{[L]}}{\partial\xi_m}
		=\omega_{i,m}^{[L]},\qquad
		\frac{\partial H_{i,\alpha}^{L,M}}{\partial\xi_m}
		=\omega_{i,m}^{[L]}\{\psi_{i,m,\alpha}^M-H_{i,\alpha}^{L,M}\}.
	\end{equation*}
	Since $\pi_{i,0}^{[L]}+\sum_{m<L}\omega_{i,m}^{[L]}=1$, these
	identities imply
	\begin{equation*}
		\begin{aligned}
			\sum_{m<L}\left|
			\frac{\partial\log g_i^{[L]}}{\partial\xi_m}\right|
			&\le1,&
			|H_{i,\alpha}^{L,M}|&\le C(1+L)^2(1+M)^2,\\
			\sum_{m<L}\left|
			\frac{\partial H_{i,\alpha}^{L,M}}{\partial\xi_m}\right|
			&\le C(1+L)^2(1+M)^2,&
			\sum_{m<L}\sum_{l\le p}\left|
			\frac{\partial H_{i,\alpha}^{L,M}}
			{\partial z_{i-2-m,l}^M}\right|
			&\le C(1+L)^2(1+M)^2.
		\end{aligned}
	\end{equation*}
	Moreover,
	\begin{equation*}
		\operatorname{Lip}(c_M)\le1,\qquad
		\operatorname{Lip}(e_M)\le M,\qquad
		|c_M|\le M,\qquad0\le e_M\le M,
	\end{equation*}
	and, by Assumption~\ref{ass:norm}\textup{(iv)}, for two values
	$(y_j,z_{j-1})$ and $(y_j',z_{j-1}')$ of the observations,
	\begin{equation*}
		|(y_j-z_{j-1}^\top\gamma)-(y_j'-z_{j-1}'^\top\gamma)|
		\le(1\vee C_\gamma)\{|y_j-y_j'|+\|z_{j-1}-z_{j-1}'\|_1\}.
	\end{equation*}
	Thus every argument of $P$ in $Y_i^{L,M}$ is bounded in absolute
	value by $B_{L,M}$, and Lipschitz in $(X_{i-L-1},\ldots,X_i)$
	with constant $B_{L,M}$, where
	\begin{equation*}
		B_{L,M}=C(1+L)^2(1+M)^2.
	\end{equation*}
	Since $P$ has degree at most four,
	\begin{equation*}
		\operatorname{Lip}(f_{L,M})\le CB_{L,M}^4
		\le C(1+L)^8(1+M)^8,
	\end{equation*}
	which is \eqref{eq:approx-lip} with $D=8$.

	For \eqref{eq:approx-error}, by Lemma~\ref{lem:moments},
	Assumptions~\ref{ass:process}\textup{(ii)}
	and~\ref{ass:design}\textup{(ii)}, for every fixed $s\ge1$,
	\begin{equation*}
		\max_{l\le p}\tnorm{z_{i-1,l}}_s+\tnorm{u_i}_s
		+\tnorm{\nu_i}_s+\tnorm{\eta_i}_s\le C_s.
	\end{equation*}
	Since
	\begin{equation*}
		|v-c_M(v)|\le M^{-r}|v|^{1+r},\qquad
		0\le v-v\wedge M\le M^{-r}v^{1+r}\quad(v\ge0),
	\end{equation*}
	it follows that, for $\chi_i\in\{z_{i-1,l},u_i,\nu_i\}$,
	\begin{equation*}
		\tnorm{\chi_i-c_M(\chi_i)}_s
		+\tnorm{\eta_i-\eta_i\wedge M}_s
		\le M^{-r}\big\{\tnorm{\chi_i}_{s(1+r)}^{1+r}
		+\tnorm{\eta_i}_{s(1+r)}^{1+r}\big\}
		\le C_{s,r}M^{-r}.
	\end{equation*}
	For $1\le|\alpha|\le2$, the features contain at most two
	coordinates $z_{i-2-m,l_a}$ and coincide unless one of them
	exceeds $M$ in absolute value. Hence
	\begin{equation*}
		|\psi_{i,m,\alpha}-\psi_{i,m,\alpha}^M|
		\le C(1+m)^2M^{-r}\prod_a|z_{i-2-m,l_a}|
		\sum_a|z_{i-2-m,l_a}|^r.
	\end{equation*}
	Minkowski's and Cauchy--Schwarz inequalities and the bound
	$\E\omega_{i,m}^{2s}\le C\bar t_2^{\sigma m}$ from the proof of
	Lemma~\ref{lem:memory} therefore give
	\begin{equation*}
		\begin{aligned}
			\tnorm{H_{i,\alpha}-H_{i,\alpha}^M}_s
			&\le\sum_{m\ge0}(\E\omega_{i,m}^{2s})^{1/(2s)}
			\tnorm{\psi_{i,m,\alpha}-\psi_{i,m,\alpha}^M}_{2s}\\
			&\le C_{s,r}M^{-r}\sum_{m\ge0}(1+m)^2
			\bar t_2^{\sigma m/(2s)}
			\le C_{s,r}M^{-r}.
		\end{aligned}
	\end{equation*}
	Since $|c_M(v)|\le|v|$, the bounds in the proof of
	Lemma~\ref{lem:memory} apply to the clipped features, uniformly
	in $M$, and yield
	\begin{equation}\label{eq:inherit-clipped}
		\sup_{L,M\ge1}\big\{\tnorm{H_{i,\alpha}^M}_s
		+\tnorm{H_{i,\alpha}^{L,M}}_s\big\}\le C_s,\qquad
		\tnorm{H_{i,\alpha}^M-H_{i,\alpha}^{L,M}}_s
		\le C_se^{-c_sL}.
	\end{equation}
	Hence the arguments of $P$ in $Y_i$ and $Y_i^M$ have moments of
	every order, uniformly in $M$, and telescoping the monomials of
	$P$ with H\"older's inequality gives
	\begin{equation*}
		\E|Y_i-Y_i^M|\le C_rM^{-r}.
	\end{equation*}
	Next, by the Lipschitz constants of $c_M$ and $e_M$,
	\begin{equation*}
		\begin{aligned}
			|c_M(\log\varepsilon_i-\log g_i^{[L]}-m_2)-c_M(\nu_i)|
			&\le|\log g_i-\log g_i^{[L]}|,\\
			|e_M(\log\varepsilon_i-\log g_i^{[L]})-\eta_i\wedge M|
			&\le M|\log g_i-\log g_i^{[L]}|,
		\end{aligned}
	\end{equation*}
	and $\tnorm{\log g_i-\log g_i^{[L]}}_s\le C_se^{-c_sL}$ by
	\eqref{eq:log-memory}. The first four groups of arguments of $P$
	in $Y_i^M$ and in $Y_i^{L,M}$ are bounded by $M$ in absolute
	value, and the remaining ones satisfy \eqref{eq:inherit-clipped}.
	Telescoping and H\"older's inequality therefore give
	\begin{equation*}
		\E|Y_i^M-Y_i^{L,M}|\le CM^4e^{-cL}.
	\end{equation*}
	The last two displays prove \eqref{eq:approx-error} with $D=8$.

	Finally, fix $0<a_0<a$, $\epsilon>0$ with $\epsilon D<a-a_0$ and
	$r$ with $\epsilon r>a_0$, and put, in
	\eqref{eq:transfer-budget},
	\begin{equation*}
		M=k^\epsilon,\qquad L=\lceil K\log(ek)\rceil,\qquad
		c_rK>\epsilon D+a_0.
	\end{equation*}
	For all sufficiently large $k$ we have $L+1<k/2$, and
	\eqref{eq:transfer-budget} and
	Assumption~\ref{ass:process}\textup{(i)} give
	\begin{equation*}
		\begin{aligned}
			\tau_Y(k)
			&\le C\{\log(ek)\}^D\big\{k^{-\epsilon r}
			+k^{\epsilon D-c_rK}\big\}
			+C\{\log(ek)\}^{D+2}k^{\epsilon D}(k/2)^{-a}\\
			&\le Ck^{-a_0}.
		\end{aligned}
	\end{equation*}
	For the remaining values of $k$, $\tau_Y(k)\le2\E|Y_i|\le C$, so
	that
	\begin{equation*}
		\tau_Y(k)\le C_{a_0}k^{-a_0},\qquad k\ge1.
	\end{equation*}
	Centring does not change $\tau_Y$, and one may take $a_0=\astar$
	because $\astar<a$. The moments of every finite order follow
	from the bounds on the arguments of $P$ and H\"older's
	inequality.
\end{proof}

\begin{lemmaA}[Fuk--Nagaev bound and the finite-coordinate events]\label{lem:fuknagaev}
Let $V_i\in\R^M$ be centred and stationary, with uniformly bounded
coordinate $L^{\varsigma}$ norms, $\varsigma=8$, and coordinate
$\tau$ coefficients at most $Ck^{-\astar}$, $\astar>7/6$. Then
\begin{equation}\label{eq:FN}
 \Prob\left\{\left\|\frac1n\sum_iV_i\right\|_\infty
                    >L_n(M,\delta)\right\}\le\delta
 \qquad(0<\delta<1)
\end{equation}
for a constant $C_{\rm FN}$ independent of $n,M,\delta$.
Under Assumptions~\ref{ass:process}--\ref{ass:norm}, with $b_n\to0$,
\begin{align}
 \|\bar z\|_\infty+|\bar\xi|
       +\left\|\frac1n\sum_i z_{i-1}\xi_i\right\|_\infty
       &=O_p(a_n),\label{eq:finite-score}\\
 \maxnorm{\hSig-\Sigma}&=O_p(b_n),\label{eq:finite-gram}\\
 \max_l\frac1n\sum_i z_{i-1,l}^4
       +\max_l\frac1n\sum_i z_{i-1,l}^2\nu_i^2&=O_p(1),\label{eq:finite-square}
\end{align}
where $\xi_i=u_i$ under \textup{(A1)} or $\xi_i=\nu_i$ under \textup{(A2)}, and
$\bar\xi=n^{-1}\sum_i\xi_i$. The first two bounds can be stated with
fixed constants on events of probability tending to one, by the
definition of $a_n$ and $b_n$ in Section~\ref{sec:rates}. Moreover, $\zeta_n=O_p(n^{-1/2})$, and
$\bar\nu=O_p(n^{-1/2})$ under \textup{(A2)}.
\end{lemmaA}
\begin{proof}
	Throughout, $C',C''>0$ denote constants independent of $n,M,\delta$
	and of the coordinate. By the covariance inequality for
	$\tau$-mixing sequences, the uniform bound on the $L^\varsigma$
	norms and $\astar(\varsigma-2)/(\varsigma-1)=6\astar/7>1$,
	\begin{equation*}
		\max_{l\le M}\sum_{k\ge0}|\Cov(V_{0,l},V_{k,l})|
		\le C'+C'\sum_{k\ge1}k^{-\astar(\varsigma-2)/(\varsigma-1)}
		<\infty,\qquad
		\max_{l\le M}\Var\Big(\sum_iV_{i,l}\Big)\le C'n.
	\end{equation*}
	Theorem~3.1 of \citet{babii2024high}, in its stationary
	form (equation~(7) of the May 2022 author version, where the
	covariance inequality is also given), therefore yields
	\begin{equation*}
		\Prob\left(\left\|\sum_iV_i\right\|_\infty>x\right)
		\le C'Mnx^{-\kfn}+4M\exp(-C''x^2/n),\qquad x>0.
	\end{equation*}
	Put $x=nL_n(M,\delta)$. By the definition of $L_n(M,\delta)$,
	\begin{equation*}
		\begin{aligned}
			C'Mnx^{-\kfn}
			&\le C'Mn^{1-\kfn}C_{\rm FN}^{-\kfn}
			\frac{\delta n^{\kfn-1}}M
			=C'C_{\rm FN}^{-\kfn}\delta,\\
			4M\exp(-C''x^2/n)
			&\le4M\exp\{-C''C_{\rm FN}^2\log(8M/\delta)\}
			=4M\left(\frac\delta{8M}\right)^{C''C_{\rm FN}^2}.
		\end{aligned}
	\end{equation*}
	Both terms are at most $\delta/2$ when
	$C_{\rm FN}^{\kfn}\ge2C'$ and $C''C_{\rm FN}^2\ge1$, which proves
	\eqref{eq:FN}.

	By Lemma~\ref{lem:inherit} with $a_0=\astar$, every centred
	coordinate $Y_i$ of \eqref{eq:true-collection} satisfies
	\begin{equation*}
		\tnorm{Y_i}_\varsigma\le C',\qquad
		\tau_Y(k)\le C'k^{-\astar},\quad k\ge1,
	\end{equation*}
	so that \eqref{eq:FN} applies. Moreover, by
	Assumption~\ref{ass:design}\textup{(i)}, the definitions of $m_1$
	and $m_2$, and \textup{(A1)} or \textup{(A2)}, respectively,
	\begin{equation*}
		\E z_{i-1}=0,\qquad\E\xi_i=0,\qquad\E[z_{i-1}\xi_i]=0.
	\end{equation*}
	The level $L_n(M,\delta)$ is non-decreasing in $M$, and
	$\log(8cM/\delta)\le c\log(8M/\delta)$ for $c\ge1$, so that
	\begin{equation*}
		L_n(M',\delta)\le L_n(cM,\delta)\le cL_n(M,\delta),
		\qquad M'\le cM,\quad c\ge1.
	\end{equation*}
	Applying \eqref{eq:FN} with $\delta=\delta_n$ to
	$V_i=(z_{i-1}^\top,\xi_i,z_{i-1}^\top\xi_i)^\top\in\R^{2p+1}$
	gives
	\begin{equation*}
		\Prob\left\{\|\bar z\|_\infty+|\bar\xi|
		+\left\|\frac1n\sum_iz_{i-1}\xi_i\right\|_\infty>9a_n\right\}
		\le\Prob\left\{\left\|\frac1n\sum_iV_i\right\|_\infty
		>L_n(3p,\delta_n)\right\}\le\delta_n,
	\end{equation*}
	and, for the $p^2$ entries of $z_{i-1}z_{i-1}^\top-\Sigma$,
	\begin{equation*}
		\Prob\{\maxnorm{\hSig-\Sigma}>b_n\}\le\delta_n.
	\end{equation*}
	Since $\delta_n\to0$, this proves \eqref{eq:finite-score} and
	\eqref{eq:finite-gram}, with fixed constants. By H\"older's
	inequality, coordinatewise
	sub-Gaussianity and Lemma~\ref{lem:moments},
	\begin{equation*}
		\max_{l\le p}\big\{\E z_{i-1,l}^4+\E z_{i-1,l}^2\nu_i^2\big\}
		\le C'.
	\end{equation*}
	Applying \eqref{eq:FN} to the $2p$ centred variables
	$z_{i-1,l}^4-\E z_{i-1,l}^4$ and
	$z_{i-1,l}^2\nu_i^2-\E z_{i-1,l}^2\nu_i^2$, $l\le p$, gives
	\begin{equation*}
		\Prob\left\{\max_{l\le p}\frac1n\sum_iz_{i-1,l}^4
		+\max_{l\le p}\frac1n\sum_iz_{i-1,l}^2\nu_i^2
		>2C'+4a_n\right\}\le\delta_n.
	\end{equation*}
	Since $a_n\le b_n\to0$, this proves \eqref{eq:finite-square}.

	Finally, by Assumption~\ref{ass:norm}\textup{(ii)},
	Lemma~\ref{lem:weights} and, for $\nu_i$, \textup{(A2)},
	\begin{equation*}
		\E(\phi_i\mid\Gcal_{i-1})=h_i\,\E(\eta_i-1\mid\Gcal_{i-1})=0,
		\qquad\E(\nu_i\mid\Gcal_{i-1})=0,\qquad
		\E\|\phi_i\|_2^2+\E\nu_i^2\le C'.
	\end{equation*}
	Orthogonality of the increments gives
	\begin{equation*}
		\E\zeta_n^2=\frac1{n^2}\sum_i\E\|\phi_i\|_2^2\le\frac{C'}n,
		\qquad
		\E\bar\nu^2=\frac1{n^2}\sum_i\E\nu_i^2\le\frac{C'}n,
	\end{equation*}
	and Markov's inequality gives $\zeta_n=O_p(n^{-1/2})$ and, under
	\textup{(A2)}, $\bar\nu=O_p(n^{-1/2})$.
\end{proof}

\subsection{Uniform estimation on the fixed parameter neighbourhood}
\label{sec:uniform-estimation-proof}

In this section $\Ncal$ is the fixed neighbourhood of Assumption~\ref{ass:uniform}.

\begin{lemmaA}[Uniform averages on a fixed neighbourhood]\label{lem:uniform-fixed}
	Suppose Assumptions~\ref{ass:process}--\ref{ass:norm}, the compact bounds \eqref{eq:compact}, and the ratio bound \eqref{eq:nbhd} hold, with $c_\gamma=O(1)$. Let $\mathcal V$ denote the collection of scalar entries of
	\begin{equation*}
		h_i(t,d),\quad q_i(t,d),\quad z_{i-1}h_i(t,d)^\top,\quad z_{i-1}q_i(t,d)^\top,\quad -\nabla_t\phi_i(t,d),\quad \nabla_d\phi_i(t,d),
	\end{equation*}
	and define
	\begin{equation*}
		\Delta_{E,n}=\max_{f\in\mathcal V}\sup_{(t,d)\in\Ncal}\left|\frac1n\sum_{i=1}^n\{f_i(t,d)-\E f_i(t,d)\}\right|.
	\end{equation*}
	There exist constants $C,D<\infty$, independent of $n$ and $p$, such that, for all $n,p\ge1$,
	\begin{equation*}
		\E\Delta_{E,n}\le C\exp\{C\sqrt{\log(ep)}\}\{\log(enp)\}^{D}n^{-\vartheta_a},\qquad \vartheta_a=\frac{7a}{8(2a+1)}.
	\end{equation*}
	If, in addition, $\log(ep)=O(\log n)$, then, for every fixed $\epsilon>0$,
	\begin{equation}\label{eq:uniform-hp}
		\Prob\{\Delta_{E,n}>n^{-\vartheta_a+\epsilon}\}\longrightarrow0.
	\end{equation}
\end{lemmaA}

\begin{proof}
	Throughout, $C,c\in(0,\infty)$ depend only on the constants in Assumptions~\ref{ass:process}--\ref{ass:norm}, \eqref{eq:compact}, \eqref{eq:nbhd}, and the uniform bounds on $c_\gamma$ and $\|\gamma\|_\infty$, and may change from line to line. Choose $C_\Lambda$ sufficiently large and put
	\begin{equation*}
		\Lambda_p=\exp\{C_\Lambda\sqrt{\log(ep)}\},\qquad M_i=\|z_{i-1}\|_\infty,\qquad X_i=(y_i,z_i).
	\end{equation*}
	For $L\in\mathbb N\cup\{\infty\}$ and $U,V\in[1,\infty]$, define
	\begin{equation*}
		c_V(v)=(-V)\vee(v\wedge V),\qquad e_U(v)=e^v\wedge U,\qquad z_j^V=(c_V(z_{j,l}))_{l\in[p]},
	\end{equation*}
	\begin{equation*}
		\varepsilon_j^V(d)=\varepsilon_j\exp\{-(z_{j-1}^V)^\top(d-\gamma)\},\qquad g_i^{L,V}(t,d)=c(t)+t_1\sum_{0\le m<L}t_2^m\varepsilon_{i-1-m}^V(d),
	\end{equation*}
	and
	\begin{equation*}
		\pi_{i,0}^{L,V}=\frac{c(t)}{g_i^{L,V}},\qquad \omega_{i,m}^{L,V}=\frac{t_1t_2^m\varepsilon_{i-1-m}^V(d)}{g_i^{L,V}},\qquad H_{i,\alpha}^{L,V}=\pi_{i,0}^{L,V}\psi_{i,\ast,\alpha}+\sum_{0\le m<L}\omega_{i,m}^{L,V}\psi_{i,m,\alpha}^V.
	\end{equation*}
	Here $\alpha=(\alpha_0,\alpha_1,\alpha_2,\beta)\in\mathbb N_0^3\times\mathbb N_0^p$ is a multi-index for $(t,d)$, $\psi_{i,\ast,\alpha}=\partial^\alpha c(t)/c(t)$, and
	\begin{equation*}
		\psi_{i,m,\alpha}^V=t_1^{-\alpha_1}t_2^{-\alpha_2}(m)_{\alpha_2}\prod_{l\in[p]}(-z_{i-2-m,l}^V)^{\beta_l}
	\end{equation*}
	if $\alpha_0=0$ and $\alpha_1\le1$, and $\psi_{i,m,\alpha}^V=0$ otherwise, where $(m)_k=m(m-1)\cdots(m-k+1)$ and $(m)_0=1$. For $m\ge L$, set $\omega_{i,m}^{L,V}=0$. Call $\alpha$ admissible if $1\le|\alpha|\le3$ and $|\beta|\le1$, and write $H_i^{L,V}=(H_{i,\alpha}^{L,V})_\alpha$ over admissible indices. Superscripts equal to $\infty$ are omitted. In particular, $\varepsilon_j^\infty(d)=\varepsilon_j(d)$, $g_i^{\infty,\infty}=g_i$, and $g_i^{L,\infty}=g_i^{[L]}$. By termwise differentiation as in Lemma~\ref{lem:weights}, $H_{i,\alpha}^{L,V}=\partial^\alpha g_i^{L,V}/g_i^{L,V}$, including $L=V=\infty$. The envelopes established below imply integrable domination for every $f\in\mathcal V$. Continuity of the filters and their derivatives, dominated convergence, and compactness of $\Ncal$ therefore imply that all suprema below are measurable and may be taken over a countable dense subset $\Ncal_0\subset\Ncal$.

	By coordinatewise sub-Gaussianity and a union bound,
	\begin{equation*}
		\Prob(M_i>v)\le2p e^{-v^2/C_z^2},\qquad v\ge0.
	\end{equation*}
	Writing $v_p=C_z\sqrt{\log(2p)}$, we have $\Prob(M_i>v_p+v)\le e^{-v^2/C_z^2}$ and hence, for every fixed $b\ge0$ and integer $r\ge0$,
	\begin{equation*}
		\begin{aligned}
			\E\{e^{bM_i}(1+M_i)^r\}
			&\le C\E e^{(b+r)M_i}\\
			&=C\left\{1+(b+r)\int_0^\infty e^{(b+r)v}\Prob(M_i>v)\,dv\right\}\\
			&\le C\exp\{C\sqrt{\log(ep)}\}\le C\Lambda_p.
		\end{aligned}
	\end{equation*}
	Put $\widetilde\omega_{i,m}=(C_1/c_0)\bar t_2^m\varepsilon_{i-1-m}e^{c_\gamma M_{i-1-m}}$ and $\overline\omega_{i,m}=1\wedge\widetilde\omega_{i,m}$. Since $g_i^{L,V}\ge c(t)$ and $|(z_{j-1}^V)^\top(d-\gamma)|\le c_\gamma M_j$, \eqref{eq:compact} implies
	\begin{equation}\label{eq:sup-weights}
		0\le\omega_{i,m}^{L,V}(t,d)\le\overline\omega_{i,m}\le\widetilde\omega_{i,m},\qquad (t,d)\in\Ncal.
	\end{equation}
	Choose $0<\sigma\le\min(1,\sigma_0/2)$. Since $(1\wedge x)^{2q}\le x^\sigma$ for $q\ge1$, Cauchy--Schwarz gives
	\begin{equation*}
		\begin{aligned}
			\E\overline\omega_{i,m}^{2q}
			&\le\E\widetilde\omega_{i,m}^{\sigma}\\
			&\le C\bar t_2^{\sigma m}(\E\varepsilon_i^{2\sigma})^{1/2}
			\{\E e^{2\sigma c_\gamma M_i}\}^{1/2}\\
			&\le C\Lambda_p\bar t_2^{\sigma m},\qquad q\ge1.
		\end{aligned}
	\end{equation*}
	Define
	\begin{equation*}
		S_{i,L}=\sum_{m\ge L}(1+m)^3\overline\omega_{i,m}e^{c_\gamma M_{i-1-m}}(1+M_{i-1-m}),\qquad S_i=1+S_{i,0},
	\end{equation*}
	and
	\begin{equation*}
		R_{i,L}=\sum_{m\ge L}\widetilde\omega_{i,m}.
	\end{equation*}
	Minkowski's and Cauchy--Schwarz inequalities and geometric summability yield, for every fixed $q\ge1$,
	\begin{equation}\label{eq:sup-weighted-memory}
		\begin{aligned}
			\tnorm{S_{i,L}}_q
			&\le\sum_{m\ge L}(1+m)^3\tnorm{\overline\omega_{i,m}}_{2q}
			\tnorm{e^{c_\gamma M_i}(1+M_i)}_{2q}
			\le C\Lambda_pe^{-cL},\\
			\tnorm{\log(1+R_{i,L})}_2
			&\le C\{\E R_{i,L}^{\sigma}\}^{1/2}
			\le C\left(\sum_{m\ge L}\E\widetilde\omega_{i,m}^{\sigma}\right)^{1/2}
			\le C\Lambda_pe^{-cL}.
		\end{aligned}
	\end{equation}

	Let $t^-\in\argmin_{t\in K_\theta}t_2$, $g_i^-=g_i(t^-,\gamma)$, $R_i^-=g_i(\theta,\gamma)/g_i^-$, and denote the weights at $(t^-,\gamma)$ by $\pi_{i,0}^-$ and $\omega_{i,m}^-$. The compact bounds imply, for some fixed $c_*>0$,
	\begin{equation*}
		c(t)\ge c_*c(t^-),\qquad t_1\ge c_*t_1^-,\qquad t_2\ge t_2^-.
	\end{equation*}
	For $\delta=d-\gamma$, it follows that
	\begin{equation*}
		\frac{g_i(t,d)}{g_i^-}\ge c_*\left\{\pi_{i,0}^-+\sum_{m\ge0}\omega_{i,m}^-e^{-z_{i-2-m}^\top\delta}\right\}.
	\end{equation*}
	Jensen's inequality for $x\mapsto1/x$ gives
	\begin{equation*}
		\begin{aligned}
			\frac{g_i^-}{g_i(t,d)}
			&\le c_*^{-1}
			\left\{\pi_{i,0}^-+\sum_{m\ge0}\omega_{i,m}^-e^{-z_{i-2-m}^\top\delta}\right\}^{-1}\\
			&\le c_*^{-1}\left\{\pi_{i,0}^-+\sum_{m\ge0}\omega_{i,m}^-e^{z_{i-2-m}^\top\delta}\right\}
			\le c_*^{-1}S_i.
		\end{aligned}
	\end{equation*}
	Since $\varepsilon_i=g_i(\theta,\gamma)\eta_i$ and $\varepsilon_i(d)=\varepsilon_ie^{-z_{i-1}^\top(d-\gamma)}$, the ratio envelope is
	\begin{equation}\label{eq:uniform-ratio-envelope}
		\sup_{\Ncal}a_i(t,d)\le A_i:=c_*^{-1}\eta_iR_i^-e^{c_\gamma M_i}S_i,\qquad \E(R_i^-)^{16}\le C_R^{16/\rR}.
	\end{equation}
	The last inequality follows from \eqref{eq:nbhd}, $\rR\ge16$ and Lyapunov's inequality, since $(t^-,\gamma)\in\Ncal$. Writing $H_{i,\alpha}=H_{i,\alpha}^{\infty,\infty}$, we have
	\begin{equation*}
		\begin{aligned}
			h_{i,r}&=H_{i,t_r},&
			(\nabla_t^2\log g_i)_{rs}&=H_{i,t_rt_s}-H_{i,t_r}H_{i,t_s},\\
			q_{i,l}&=H_{i,d_l},&
			(\nabla_d\nabla_t\log g_i)_{rl}&=H_{i,t_rd_l}-H_{i,t_r}H_{i,d_l}.
		\end{aligned}
	\end{equation*}
	Using $\phi_i=(a_i-1)h_i$, differentiation gives
	\begin{equation*}
		\begin{aligned}
			(-\nabla_t\phi_i)_{rs}
			&=H_{i,t_rt_s}-H_{i,t_r}H_{i,t_s}
			+a_i(2H_{i,t_r}H_{i,t_s}-H_{i,t_rt_s}),\\
			(\nabla_d\phi_i)_{rl}
			&=H_{i,t_r}H_{i,d_l}-H_{i,t_rd_l}
			+a_i(H_{i,t_rd_l}-2H_{i,t_r}H_{i,d_l}-z_{i-1,l}H_{i,t_r}).
		\end{aligned}
	\end{equation*}
	Thus every $f\in\mathcal V$ has the representation
	\begin{equation}\label{eq:affine-ratio-form}
		f_i(t,d)=f_{0i}(t,d)+a_i(t,d)f_{1i}(t,d),\qquad
		f_{\iota i}=P_{\iota,f}(z_{i-1},H_i),\quad \iota\in\{0,1\},
	\end{equation}
	where $P_{1,f}=0$ for the entries of $h_i,q_i,z_{i-1}h_i^\top,z_{i-1}q_i^\top$. Each $P_{\iota,f}$ is a uniformly bounded sum of monomials of degree at most two in $z_{i-1,l}$ and $H_{i,\alpha}$, $|\alpha|\le2$. The explicit feature formulas and \eqref{eq:sup-weighted-memory} give
	\begin{equation*}
		\sup_{L,V,\Ncal}|H_{i,\alpha}^{L,V}|\le CS_i.
	\end{equation*}
	Consequently,
	\begin{equation}\label{eq:uniform-P-envelope}
		\sup_{L,V,\Ncal}\max_{f\in\mathcal V}
		\{|P_{0,f}|+|P_{1,f}|\}(z_{i-1}^V,H_i^{L,V})
		\le C(1+M_i)S_i^2,
		\qquad
		\tnorm{(1+M_i)S_i^2}_q\le C\Lambda_p,\quad q\ge1.
	\end{equation}
	By \eqref{eq:uniform-ratio-envelope}, H\"older's inequality, and the sub-exponential tail of $\eta_i$,
	\begin{equation}\label{eq:ratio-eight-envelope}
		\begin{aligned}
			\E\{(1+A_i)^8(1+M_i)S_i^2\}
			&\le C\tnorm{(1+M_i)S_i^2}_1\\
			&\quad+C\tnorm{(R_i^-)^8}_2\tnorm{\eta_i^8}_8
			\tnorm{e^{8c_\gamma M_i}}_8\tnorm{S_i^8}_8
			\tnorm{(1+M_i)S_i^2}_8\\
			&\le C\Lambda_p.
		\end{aligned}
	\end{equation}
	Here $\E(R_i^-)^{16}\le C_R^{16/\rR}$ and $\E\eta_i^{64}<\infty$ by Assumption~\ref{ass:process}.

	For $U\ge1$, replace $a_i$ in \eqref{eq:affine-ratio-form} by $a_i\wedge U$, without differentiating the clipping map, and denote the result by $f_i^U$. Since $0\le x-x\wedge U\le U^{-7}x^8$,
	\begin{equation*}
		\E\sup_{\Ncal}\max_{f\in\mathcal V}|f_i-f_i^U|
		\le U^{-7}\E\{A_i^8(1+M_i)S_i^2\}
		\le C\Lambda_pU^{-7}.
	\end{equation*}
	Put $\delta_{i,L}=\sum_{m\ge L}\omega_{i,m}=1-g_i^{[L]}/g_i$. Then
	\begin{equation*}
		\pi_{i,0}^L=\frac{\pi_{i,0}}{1-\delta_{i,L}},\qquad
		\omega_{i,m}^L=\frac{\omega_{i,m}}{1-\delta_{i,L}},\quad m<L,
	\end{equation*}
	and
	\begin{equation*}
		H_{i,\alpha}-H_{i,\alpha}^L
		=\sum_{m\ge L}\omega_{i,m}\psi_{i,m,\alpha}
		-\delta_{i,L}H_{i,\alpha}^L.
	\end{equation*}
	By \eqref{eq:sup-weights}, the feature formula, and $\delta_{i,L}\le S_{i,L}$,
	\begin{equation*}
		|H_{i,\alpha}-H_{i,\alpha}^L|\le CS_iS_{i,L}.
	\end{equation*}
	Moreover,
	\begin{equation*}
		0\le\log\frac{g_i}{g_i^{[L]}}
		\le\log(1+R_{i,L}).
	\end{equation*}
	Since $P_{\iota,f}$ has degree at most two,
	\begin{equation*}
		|P_{\iota,f}(z_{i-1},H_i)-P_{\iota,f}(z_{i-1},H_i^L)|
		\le C(1+M_i)S_i^2S_{i,L}.
	\end{equation*}
	Using $0\le e_U\le U$ and $\operatorname{Lip}(e_U)\le U$ gives
	\begin{equation*}
		|f_i^U-f_i^{L,U}|
		\le C(1+U)(1+M_i)S_i^2\{S_{i,L}+\log(1+R_{i,L})\}.
	\end{equation*}
	Cauchy--Schwarz and \eqref{eq:sup-weighted-memory} therefore yield
	\begin{equation*}
		\E\sup_{\Ncal}\max_{f\in\mathcal V}|f_i^U-f_i^{L,U}|
		\le C\Lambda_p(1+U)e^{-cL}.
	\end{equation*}
	On $\{\max_{0\le j\le L}M_{i-j}\le V\}$, all design coordinates entering the finite filter and the explicit factors are unchanged by clipping, so that $f_i^{L,U,V}=f_i^{L,U}$ uniformly on $\Ncal$. By \eqref{eq:uniform-P-envelope},
	\begin{equation*}
		|f_i^{L,U,V}|\vee|f_i^{L,U}|\le C(1+U)(1+M_i)S_i^2.
	\end{equation*}
	The sub-Gaussian tail and a union bound consequently give
	\begin{equation*}
		\begin{aligned}
			\E\sup_{\Ncal}\max_{f\in\mathcal V}|f_i^{L,U}-f_i^{L,U,V}|
			&\le C(1+U)\tnorm{(1+M_i)S_i^2}_2
			\Prob\{\max_{0\le j\le L}M_{i-j}>V\}^{1/2}\\
			&\le C\Lambda_p(1+U)\{(L+1)p\}^{1/2}e^{-V^2/(2C_z^2)}.
		\end{aligned}
	\end{equation*}
	Choose
	\begin{equation}\label{eq:uniform-window-levels}
		L=\lceil C_L\log(enp)\rceil,\qquad V=C_L\sqrt{\log(enp)},
	\end{equation}
	with $C_L$ sufficiently large. Since $\Lambda_p$ is bounded by a fixed power of $np$, for $1\le U\le n$ the preceding bounds imply
	\begin{equation}\label{eq:uniform-total-approx}
		\E\sup_{\Ncal}\max_{f\in\mathcal V}|f_i-f_i^{L,U,V}|
		\le C\Lambda_p(U^{-7}+n^{-1}).
	\end{equation}

	Put
	\begin{equation*}
		W_i=(X_{i-L-1},\ldots,X_i),\qquad
		Z_m(W_i)=z_{i-2-m}^V,\quad -1\le m<L.
	\end{equation*}
	Thus $W_i$ is the observed raw window of $L+2$ consecutive observations needed to construct the finite filter and its derivatives. Write
	\begin{equation*}
		f_i^{L,U,V}(t,d)=f^{L,U,V}(W_i;t,d).
	\end{equation*}
	For the complexity calculation, regard the log-inputs
	\begin{equation*}
		\log\varepsilon_{i-1-m}^V(d)
		=\log\varepsilon_{i-1-m}-Z_m(W_i)^\top(d-\gamma),\qquad -1\le m<L,
	\end{equation*}
	and the explicit design coordinates as separate arguments. The input with $m=-1$ is that of the current ratio $a_i$. The inputs with $0\le m<L$ are those of the finite filter. For admissible $\alpha$, the feature formula gives
	\begin{equation*}
		|\psi_{i,m,\alpha}^V|
		+\sum_{l\in[p]}\left|\frac{\partial\psi_{i,m,\alpha}^V}{\partial z_{i-2-m,l}^V}\right|
		\le CL^3V,\qquad m<L.
	\end{equation*}
	Here derivatives with respect to explicit design coordinates hold the log-inputs fixed. Differentiating the normalised weights gives
	\begin{equation*}
		\frac{\partial H_{i,\alpha}^{L,V}}{\partial\log\varepsilon_{i-1-m}^V}
		=\omega_{i,m}^{L,V}\{\psi_{i,m,\alpha}^V-H_{i,\alpha}^{L,V}\},
	\end{equation*}
	and
	\begin{equation*}
		\partial_{t_r}H_{i,\alpha}^{L,V}
		=H_{i,\alpha^{(r)}}^{L,V}-H_{i,t_r}^{L,V}H_{i,\alpha}^{L,V}.
	\end{equation*}
	Since $\pi_{i,0}^{L,V}+\sum_{m<L}\omega_{i,m}^{L,V}=1$, these identities imply
	\begin{equation*}
		\begin{aligned}
			|H_{i,\alpha}^{L,V}|&\le CL^3V,\\
			\sum_{m<L}\left|\frac{\partial H_{i,\alpha}^{L,V}}{\partial\log\varepsilon_{i-1-m}^V}\right|&\le CL^3V,\\
			|\partial_{t_r}H_{i,\alpha}^{L,V}|&\le CL^6V^2,\\
			\sum_{m<L}\sum_{l\in[p]}
			\left|\frac{\partial H_{i,\alpha}^{L,V}}{\partial z_{i-2-m,l}^V}\right|&\le CL^3V.
		\end{aligned}
	\end{equation*}
	By the mean value theorem, the form of $P_{\iota,f}$, and $\operatorname{Lip}(e_U)\le U$, there is a constant $C_B$ such that, with
	\begin{equation*}
		B_{L,U,V}=C_B(1+U)L^9V^3,
	\end{equation*}
	uniformly over $f\in\mathcal V$ and $(t,d),(t',d')\in\Ncal$,
	\begin{equation}\label{eq:uniform-bounded-Lipschitz}
		\begin{aligned}
			|f^{L,U,V}(w;t,d)|&\le B_{L,U,V},\\
			|f^{L,U,V}(w;t,d)-f^{L,U,V}(w';t,d)|&\le B_{L,U,V}\|w-w'\|_1,\\
			|f^{L,U,V}(w;t,d)-f^{L,U,V}(w;t',d')|
			&\le B_{L,U,V}\left\{\|t-t'\|_1+\max_{-1\le m<L}|Z_m(w)^\top(d-d')|\right\}.
		\end{aligned}
	\end{equation}
	Indeed, $\log\varepsilon_j=y_j-z_{j-1}^\top\gamma$ is uniformly Lipschitz in the raw $\ell_1$ metric, and the dependence on $d$ in the finite filter and in the current ratio occurs only through the displayed linear shifts.

	Let $W^{(1)},\ldots,W^{(N)}$ be independent random windows, each having the same distribution as $W_0$. These are auxiliary independent copies on a product probability space, not additional observations. For a fixed $f\in\mathcal V$, put
	\begin{equation*}
		F_k(t,d)=f^{L,U,V}(W^{(k)};t,d),\qquad
		Z_f=\sup_{\Ncal}\left|\frac1N\sum_{k=1}^N\{F_k(t,d)-\E F_k(t,d)\}\right|.
	\end{equation*}
	Let $\rho_k,\rho_{kr}',\rho_{km}''$ be mutually independent Rademacher variables, independent of these copies. Symmetrisation and the vector-contraction inequality \citep[Theorem~3 and Corollary~4]{maurer2016}, applied to
	\begin{equation*}
		\Phi_k(t,d)
		=2B_{L,U,V}\left(t,\big(Z_m(W^{(k)})^\top(d-\gamma)\big)_{-1\le m<L}\right),
	\end{equation*}
	give
	\begin{equation*}
		\begin{aligned}
			\E Z_f
			&\le\frac{2}{N}\E_\rho\sup_{\Ncal}\left|\sum_{k=1}^N\rho_kF_k(t,d)\right|\\
			&\le\frac{CB_{L,U,V}}{N}\left\{\sqrt N+
			\E_\rho\sup_{t\in K_\theta}\sum_{k=1}^N\sum_{r=0}^2\rho_{kr}'t_r
			+\E_\rho\sup_{\|d-\gamma\|_1\le c_\gamma}
			\sum_{k=1}^N\sum_{m=-1}^{L-1}\rho_{km}''Z_m(W^{(k)})^\top(d-\gamma)\right\}\\
			&\le CB_{L,U,V}\left\{\frac1{\sqrt N}
			+c_\gamma V\sqrt{\frac{(L+1)\log(2p)}N}\right\}\\
			&\le CB_{L,U,V}V\sqrt{\frac{L\log(ep)}N}.
		\end{aligned}
	\end{equation*}
	For the slope term, the last inequalities follow from
	\begin{equation*}
		\begin{aligned}
			&\E_\rho\sup_{\|\delta\|_1\le c_\gamma}
			\sum_{k=1}^N\sum_{m=-1}^{L-1}
			\rho_{km}''Z_m(W^{(k)})^\top\delta\\
			&\qquad\le c_\gamma
			\left\{2N(L+1)V^2\log(2p)\right\}^{1/2}.
		\end{aligned}
	\end{equation*}
	The state contribution is $O(\sqrt N)$ because $K_\theta$ is compact. Replacing one independent window changes $Z_f$ by at most $2B_{L,U,V}/N$, so the bounded-differences inequality gives
	\begin{equation*}
		\Prob(Z_f-\E Z_f>v)
		\le\exp\left\{-\frac{Nv^2}{2B_{L,U,V}^2}\right\}.
	\end{equation*}
	Since $|\mathcal V|\le C(p+4)^2$, integration and a union bound yield
	\begin{equation}\label{eq:uniform-independent-all}
		\E\max_{f\in\mathcal V}\sup_{\Ncal}
		\left|\frac1N\sum_{k=1}^N
		\{f^{L,U,V}(W^{(k)};t,d)-\E f^{L,U,V}(W_0;t,d)\}\right|
		\le CB_{L,U,V}V\sqrt{\frac{L\log(ep)}N}.
	\end{equation}

	Let $Q\ge2(L+2)$ and let $I=\{i_1<\cdots<i_N\}$ be a non-empty residue class of $\{1,\ldots,n\}$ modulo $Q$. Write $\mathcal F_t^X=\sigma(X_j:j\le t)$. The windows $W_{i_k}$ are separated by $Q$ observations, and the first observation of $W_{i_k}$ is at least $Q-L-1$ periods after $i_{k-1}$. Thus, by \eqref{eq:taudef} and Assumption~\ref{ass:process},
	\begin{equation}\label{eq:uniform-window-tau}
		\begin{aligned}
			\tau\{\mathcal F_{i_{k-1}}^X,W_{i_k}\}
			&\le(L+2)\tau_X(Q-L-1)\\
			&\le C(L+2)Q^{-a}.
		\end{aligned}
	\end{equation}
	For independent-window comparison, let $W^{(1)},\ldots,W^{(N)}$ be auxiliary independent copies of $W_0$, independent of the observed process. Define
	\begin{equation*}
		\begin{aligned}
			\Gamma(w_1,\ldots,w_N)
			&=\max_{f\in\mathcal V}\sup_{\Ncal}
			\left|\frac1N\sum_{k=1}^N
			\{f^{L,U,V}(w_k;t,d)-\E f^{L,U,V}(W_0;t,d)\}\right|,\\
			\Gamma_k(w_1,\ldots,w_k)
			&=\E\Gamma(w_1,\ldots,w_k,W^{(k+1)},\ldots,W^{(N)}).
		\end{aligned}
	\end{equation*}
	By \eqref{eq:uniform-bounded-Lipschitz},
	\begin{equation*}
		0\le\Gamma\le2B_{L,U,V},\qquad
		\operatorname{Lip}_{w_k}(\Gamma_k)\le\frac{B_{L,U,V}}N.
	\end{equation*}
	The first window has the same marginal distribution as $W^{(1)}$. For $k\ge2$, the preceding windows are $\mathcal F_{i_{k-1}}^X$-measurable, while $W_{i_k}$ has the same marginal distribution as $W^{(k)}$. The definition \eqref{eq:taudef} therefore gives
	\begin{equation*}
		\begin{aligned}
			&\left|\E\Gamma_k(W_{i_1},\ldots,W_{i_k})
			-\E\Gamma_{k-1}(W_{i_1},\ldots,W_{i_{k-1}})\right|\\
			&\qquad\le\frac{B_{L,U,V}}N
			\tau\{\mathcal F_{i_{k-1}}^X,W_{i_k}\}.
		\end{aligned}
	\end{equation*}
	Summing over $k$ and using \eqref{eq:uniform-window-tau},
	\begin{equation*}
		\left|\E\Gamma(W_{i_1},\ldots,W_{i_N})
		-\E\Gamma(W^{(1)},\ldots,W^{(N)})\right|
		\le CB_{L,U,V}(L+2)Q^{-a}.
	\end{equation*}
	Since the full empirical average is a weighted average of the residue-class averages and $\sum_I|I|^{1/2}\le(Qn)^{1/2}$, \eqref{eq:uniform-independent-all} gives
	\begin{equation}\label{eq:uniform-block-bound}
		\begin{aligned}
			&\E\max_{f\in\mathcal V}\sup_{\Ncal}
			\left|\frac1n\sum_{i=1}^n\{f_i^{L,U,V}-\E f_i^{L,U,V}\}\right|\\
			&\qquad\le CB_{L,U,V}
			\left\{V\sqrt{\frac{LQ\log(ep)}n}+(L+2)Q^{-a}\right\}.
		\end{aligned}
	\end{equation}

	By stationarity and the triangle inequality,
	\begin{equation*}
		\begin{aligned}
			\E\Delta_{E,n}
			&\le2\E\sup_{\Ncal}\max_{f\in\mathcal V}|f_i-f_i^{L,U,V}|\\
			&\quad+\E\max_{f\in\mathcal V}\sup_{\Ncal}
			\left|\frac1n\sum_i\{f_i^{L,U,V}-\E f_i^{L,U,V}\}\right|.
		\end{aligned}
	\end{equation*}
	Take $L,V$ as in \eqref{eq:uniform-window-levels} and put
	\begin{equation*}
		Q=\lceil n^{1/(2a+1)}\rceil,\qquad U=n^{a/[8(2a+1)]}.
	\end{equation*}
	Then
	\begin{equation*}
		\sqrt{\frac Qn}\le\sqrt2\,n^{-a/(2a+1)},\qquad
		Q^{-a}\le n^{-a/(2a+1)},\qquad
		U^{-7}=Un^{-a/(2a+1)}=n^{-\vartheta_a}.
	\end{equation*}
	If $Q\ge2(L+2)$, then
	\begin{equation*}
		B_{L,U,V}\le CU\{\log(enp)\}^{21/2},\qquad
		V\sqrt{L\log(ep)}+L+2\le C\{\log(enp)\}^{3/2}.
	\end{equation*}
	Consequently, \eqref{eq:uniform-total-approx} and \eqref{eq:uniform-block-bound} give
	\begin{equation*}
		\E\Delta_{E,n}
		\le C\Lambda_p(U^{-7}+n^{-1})
		+CU\{\log(enp)\}^{12}n^{-a/(2a+1)}
		\le C\Lambda_p\{\log(enp)\}^{12}n^{-\vartheta_a}.
	\end{equation*}
	If $Q<2(L+2)$, then $n^{\vartheta_a}\le C\{\log(enp)\}^{7a/8}$ and, by \eqref{eq:uniform-ratio-envelope} and \eqref{eq:ratio-eight-envelope},
	\begin{equation*}
		\E\Delta_{E,n}
		\le2\E\sup_{\Ncal}\max_{f\in\mathcal V}|f_i|
		\le2\E\{(1+A_i)(1+M_i)S_i^2\}
		\le C\Lambda_p
		\le C\Lambda_p\{\log(enp)\}^{7a/8}n^{-\vartheta_a}.
	\end{equation*}
	Combining the two cases proves the bound for $\E\Delta_{E,n}$,
	with $D=12\vee(7a/8)$. Finally, Markov's inequality gives
	\begin{equation*}
		\begin{aligned}
			\Prob\{\Delta_{E,n}>n^{-\vartheta_a+\epsilon}\}
			&\le n^{\vartheta_a-\epsilon}\E\Delta_{E,n}\\
			&\le C\exp\{C\sqrt{\log(ep)}\}\{\log(enp)\}^{D}n^{-\epsilon}
			\longrightarrow0,
		\end{aligned}
	\end{equation*}
	whenever $\log(ep)=O(\log n)$. This proves \eqref{eq:uniform-hp}.
\end{proof}

\begin{lemmaA}[Population curvature on a fixed small neighbourhood]
\label{lem:population-neighbourhood}
Suppose Assumptions~\ref{ass:process}--\ref{ass:norm} hold. Let $\Ncal^0$ be a compact convex ambient neighbourhood satisfying the
compact bounds, a fixed slope radius, and \eqref{eq:nbhd}, all uniformly
in $n$, and suppose $\lambda_{\min}(J_\theta)\ge j_0>0$. There is a
constant $C_J<\infty$, independent of $n,p$, such that
\begin{equation*}
 \opnorm{J_\theta(t,d)-J_\theta}
 \le3C_J(\|t-\theta\|_2+\|d-\gamma\|_1),\qquad(t,d)\in\Ncal^0.
\end{equation*}
Consequently any fixed search neighbourhood $\Ncal\subset\Ncal^0$
satisfying
\begin{equation}\label{eq:population-radius}
 \sup_{t\in K_\theta}\|t-\theta\|_2+c_\gamma
                    \le\frac{j_0}{6C_J}
\end{equation}
has $J_\theta(t,d)\succeq(j_0/2)I_3$ throughout. It therefore satisfies
\eqref{eq:population-curvature} with $j_\theta=j_0/4$.
\end{lemmaA}
\begin{proof}
	Throughout, $C>0$ denotes constants independent of $i,n,p$ and of
	$(t,d)\in\Ncal^0$. Put
	\begin{equation*}
		J_i(t,d)=-\nabla_t\phi_i(t,d),\qquad
		J_\theta(t,d)=\E J_i(t,d),\qquad
		H_{i,\alpha}=\frac{\partial^\alpha g_i}{g_i},
	\end{equation*}
	and let $\partial_b$ denote the derivative with respect to a
	coordinate $b$ of $(t,d)$ and $\alpha+b$ the multi-index $\alpha$
	increased by one in that coordinate. As in the proof of
	Lemma~\ref{lem:uniform-fixed},
	\begin{equation*}
		\begin{gathered}
			J_{i,rs}=H_{i,t_rt_s}-H_{i,t_r}H_{i,t_s}
			+a_i(2H_{i,t_r}H_{i,t_s}-H_{i,t_rt_s}),\\
			\partial_bH_{i,\alpha}=H_{i,\alpha+b}-H_{i,b}H_{i,\alpha},
			\qquad
			\partial_{t_k}a_i=-a_iH_{i,t_k},\qquad
			\partial_{d_l}a_i=-a_i(z_{i-1,l}+H_{i,d_l}).
		\end{gathered}
	\end{equation*}
	Consequently,
	\begin{equation*}
		\partial_bJ_{i,rs}
		=P_{0,b}(z_{i-1},H_i)+a_iP_{1,b}(z_{i-1},H_i),
	\end{equation*}
	where $P_{0,b}$ and $P_{1,b}$ are polynomials of degree at most
	three, with bounded coefficients, in $z_{i-1,l}$ (when $b=d_l$)
	and in the $H_{i,\alpha}$ with $1\le|\alpha|\le3$ and at most one
	derivative with respect to $d$. By Lemma~\ref{lem:weights},
	coordinatewise sub-Gaussianity,
	\eqref{eq:transmission-bilinear} and H\"older's inequality, at
	every $(t,d)\in\Ncal^0$,
	\begin{equation*}
		\max_{1\le|\alpha|\le3}\tnorm{H_{i,\alpha}}_q
		+\max_{l\le p}\tnorm{z_{i-1,l}}_q\le C_q,\qquad
		\tnorm{a_i}_8\le C,\qquad
		\max_{r,s,b}\E|\partial_bJ_{i,rs}|\le C.
	\end{equation*}
	With $A_i$, $M_i$ and $S_i$ as in the proof of
	Lemma~\ref{lem:uniform-fixed}, the envelopes
	\eqref{eq:uniform-ratio-envelope} and
	\eqref{eq:uniform-P-envelope} give
	\begin{equation*}
		\sup_{(t,d)\in\Ncal^0}\max_{r,s,b}|\partial_bJ_{i,rs}(t,d)|
		\le C(1+A_i)(1+M_i)S_i^3,
	\end{equation*}
	which is integrable for every $n$ and $p$, as in
	\eqref{eq:ratio-eight-envelope}. Differentiating under the
	expectation gives, for a constant $C_J$ independent of $n$ and
	$p$,
	\begin{equation*}
		\sup_{(t,d)\in\Ncal^0}
		\left\{\|\nabla_tJ_{\theta,rs}(t,d)\|_2
		\vee\|\nabla_dJ_{\theta,rs}(t,d)\|_\infty\right\}\le C_J,
		\qquad r,s\le3.
	\end{equation*}
	For $(t,d)\in\Ncal^0$ put
	$(t_u,d_u)=(\theta+u(t-\theta),\gamma+u(d-\gamma))\in\Ncal^0$,
	$0\le u\le1$. Then
	\begin{equation*}
		\begin{aligned}
			|J_{\theta,rs}(t,d)-J_{\theta,rs}|
			&=\left|\int_0^1\big\{
			\nabla_tJ_{\theta,rs}(t_u,d_u)^\top(t-\theta)
			+\nabla_dJ_{\theta,rs}(t_u,d_u)^\top(d-\gamma)\big\}
			\,du\right|\\
			&\le C_J(\|t-\theta\|_2+\|d-\gamma\|_1),\\
			\opnorm{J_\theta(t,d)-J_\theta}
			&\le3C_J(\|t-\theta\|_2+\|d-\gamma\|_1),
		\end{aligned}
	\end{equation*}
	because $\opnorm{M}\le3\maxnorm{M}$ for $M\in\R^{3\times3}$. If
	$\Ncal\subset\Ncal^0$ satisfies \eqref{eq:population-radius},
	Weyl's inequality gives, for $(t,d)\in\Ncal$,
	\begin{equation*}
		\lambda_{\min}\{J_\theta(t,d)\}
		\ge\lambda_{\min}(J_\theta)-\opnorm{J_\theta(t,d)-J_\theta}
		\ge j_0-3C_J\frac{j_0}{6C_J}=\frac{j_0}2,
	\end{equation*}
	which is \eqref{eq:population-curvature} with $j_\theta=j_0/4$.
\end{proof}

\subsection*{Proof of Proposition~\ref{prop:uniform-estimation}}
\begin{proof}
	Throughout, $C>0$ denotes constants independent of $n$, $p$ and
	$(t,d)\in\Ncal$. Since $\delta_n<1$ and $b_n\to0$, the definition
	of $b_n=L_n(p^2,\delta_n)$ gives, for all sufficiently large $n$,
	\begin{equation*}
		p^2\le\delta_nn^{\kfn-1}
		\left(\frac{b_n}{C_{\rm FN}}\right)^{\kfn}\le n^{\kfn-1},
	\end{equation*}
	so that $\log(ep)=O(\log n)$. By \eqref{eq:uniform-hp} and
	Lemma~\ref{lem:fuknagaev}, the events
	\begin{equation*}
		\Omega_{1,n}=\{\Delta_{E,n}\le v_n\},\qquad
		\Omega_{2,n}=\left\{\maxnorm{\hSig-\Sigma}\le b_n,\quad
		\|\bar z\|_\infty+|\bar\xi|
		+\left\|\frac1n\sum_iz_{i-1}\xi_i\right\|_\infty\le9a_n\right\}
	\end{equation*}
	have probability tending to one, with $\xi_i=u_i$ under
	\textup{(A1)} and $\xi_i=\nu_i$ under \textup{(A2)}, and
	\eqref{eq:gram-event} holds on $\Omega_{2,n}$ with
	$d_{\Sigma,n}=b_n$. Since
	\begin{equation*}
		\nabla_d\nabla_t\ell_n=\frac1n\sum_i\nabla_d\phi_i,\qquad
		-\nabla_t^2\ell_n=-\frac1n\sum_i\nabla_t\phi_i,
	\end{equation*}
	and the rows of $G_\theta$ and the columns of $H$ have three
	entries, on $\Omega_{1,n}$,
	\begin{equation*}
		\begin{aligned}
			\sup_\Ncal\max_l\left\|\left[\frac1n\sum_iz_{i-1}
			h_i(t,d)^\top-G_\theta(t,d)\right]_{l\cdot}\right\|_2
			&\le\sqrt3\,v_n,\\
			\sup_\Ncal\maxnorm{\frac1n\sum_iz_{i-1}q_i(t,d)^\top
			-G_\gamma(t,d)}&\le v_n,\\
			\sup_\Ncal\max_l\left\|
			[\nabla_d\nabla_t\ell_n(t,d)+H(t,d)]_{\cdot l}
			\right\|_2&\le\sqrt3\,v_n,\\
			\sup_\Ncal\opnorm{-\nabla_t^2\ell_n(t,d)-J_\theta(t,d)}
			&\le3v_n.
		\end{aligned}
	\end{equation*}
	The first three bounds are
	\eqref{eq:uniftheta}--\eqref{eq:unifmixed} with
	$d_n=\sqrt3\,v_n$, and the fourth is the last assertion of the
	proposition. By \eqref{eq:population-curvature} and Weyl's
	inequality, on $\Omega_{1,n}$ and for $3v_n\le j_\theta$,
	\begin{equation*}
		-\nabla_t^2\ell_n(t,d)\succeq(2j_\theta-3v_n)I_3
		\succeq j_\theta I_3\qquad\text{for all }(t,d)\in\Ncal,
	\end{equation*}
	which is \eqref{eq:concave}. Next, integrating
	$\log R_i(t,d)=\log g_i(\theta,\gamma)-\log g_i(t,d)$ along the
	segments from $(\theta,\gamma)$ to $(t,\gamma)$ and from
	$(t,\gamma)$ to $(t,d)$, which lie in $\Ncal$,
	\begin{equation}\label{eq:two-leg}
		\log R_i(t,d)
		=-\int_0^1h_i(\theta+u(t-\theta),\gamma)^\top(t-\theta)\,du
		-\int_0^1q_i(t,\gamma+u(d-\gamma))^\top(d-\gamma)\,du.
	\end{equation}
	By Lemma~\ref{lem:weights}, $\|\E h_i(t,d)\|_\infty
	+\|\E q_i(t,d)\|_\infty\le C$ on $\Ncal$, so that, on
	$\Omega_{1,n}$,
	\begin{equation*}
		\begin{aligned}
			\sup_\Ncal\left|\frac1n\sum_i\log R_i(t,d)\right|
			&\le(\sqrt3D_\theta+c_\gamma)
			\sup_\Ncal\left\{\left\|\frac1n\sum_ih_i(t,d)\right\|_\infty
			+\left\|\frac1n\sum_iq_i(t,d)\right\|_\infty\right\}\\
			&\le(\sqrt3D_\theta+c_\gamma)(C+2v_n).
		\end{aligned}
	\end{equation*}
	Since $c_\gamma=O(1)$, $a_n\le b_n\to0$ and $v_n\le1$, on
	$\Omega_{1,n}\cap\Omega_{2,n}$ the left-hand side of
	\eqref{eq:score-event} is at most
	\begin{equation*}
		9a_n+9a_n\left\{\frac{9c_\gamma}2a_n+9a_n
		+(\sqrt3D_\theta+c_\gamma)(C+2v_n)\right\}\le Ca_n
		\le\frac{\lambda_n}4
	\end{equation*}
	when $\lambda_n\ge C_{\lambda}a_n$ with $C_{\lambda}=4C$. Hence,
	for all sufficiently large $n$, with $d_{\Sigma,n}=b_n$ and
	$d_n=\sqrt3\,v_n$,
	\begin{equation*}
		\Omega_{1,n}\cap\Omega_{2,n}\subset\Ecal_n,\qquad
		\Prob(\Ecal_n)\to1.
	\end{equation*}
	If the recursion is started from a fixed initial value,
	Lemma~\ref{lem:initialize} with $A\ge1$ shows that all averages
	above change by $o_p(n^{-1/2})$, which is of smaller order than
	$a_n$ and $v_n$, so that the conclusion holds after increasing
	the constants.
\end{proof}

\begin{remark}
The curvature condition \eqref{eq:population-curvature} cannot be dispensed with, because the quasi-log-likelihood is not concave in $t$ on $K_\theta$. For example,
\begin{equation*}
 -\partial_{t_0}^2\ell_i(t,d)
   =\frac{2a_i(t,d)-1}{(1-t_2)^2g_i(t,d)^2},
\end{equation*}
which can be negative. If $J_\theta(t,d)$ is not positive semi-definite at some point of $\Ncal$, then, by the uniform convergence in Lemma~\ref{lem:uniform-fixed}, neither is the sample Hessian $-\nabla_t^2\ell_n(t,d)$, with probability tending to one. Lemma~\ref{lem:population-neighbourhood} shows that \eqref{eq:population-curvature} holds when $\Ncal$ satisfies \eqref{eq:population-radius}. For Procedure~2, where $c_\gamma=2R$, this restricts the radius.
\end{remark}

\subsection{Identification and deterministic estimation bounds}
\subsection*{Proof of Proposition~\ref{prop:ident}}
\begin{proof}
	By \eqref{eq:logmodel1},
	\begin{equation*}
		y_i-b-z_{i-1}^\top d
		=(m_1-b)+u_i-z_{i-1}^\top(d-\gamma).
	\end{equation*}
	By Lemma~\ref{lem:moments} and
	Assumption~\ref{ass:design}\textup{(ii)}, the second moments of
	$u_i$ and of the coordinates of $z_{i-1}$ are finite, and
	\begin{equation*}
		\E u_i=0,\qquad\E z_{i-1}=0,\qquad
		\E[z_{i-1}u_i]=0\quad\text{under \textup{(A1)}.}
	\end{equation*}
	Hence the cross terms vanish and
	\begin{equation*}
		\E\big[(y_i-b-z_{i-1}^\top d)^2\big]
		=(m_1-b)^2+\E u_i^2+(d-\gamma)^\top\Sigma(d-\gamma).
	\end{equation*}
	Since $\Sigma$ is positive definite by
	Assumption~\ref{ass:design}\textup{(i)}, the right-hand side is
	uniquely minimised at $(b,d)=(m_1,\gamma)$, which proves (i).
	Under \textup{(A2)}, \eqref{eq:logmodel2} gives
	\begin{equation*}
		y_i-\log g_i-b-z_{i-1}^\top d
		=(m_2-b)+\nu_i-z_{i-1}^\top(d-\gamma),
	\end{equation*}
	and $\E\nu_i=0$ and $\E[z_{i-1}\nu_i]=0$. The same calculation
	yields
	\begin{equation*}
		\E\big[(y_i-\log g_i-b-z_{i-1}^\top d)^2\big]
		=(m_2-b)^2+\E\nu_i^2+(d-\gamma)^\top\Sigma(d-\gamma),
	\end{equation*}
	which proves (ii).

	We turn to (iii). Fix $t\in\Theta$ and put
	$\sigma=\min(\sigma_0,1)$. By the stationary representation of
	$g_i(t,\gamma)$ and subadditivity,
	\begin{equation*}
		g_i(t,\gamma)\ge\frac{t_0}{1-t_2}>0,\qquad
		\E g_i(t,\gamma)^\sigma
		\le\Big(\frac{t_0}{1-t_2}\Big)^\sigma
		+t_1^\sigma\sum_{m\ge0}t_2^{\sigma m}\E\varepsilon_i^\sigma
		<\infty,
	\end{equation*}
	so that $\log g_i(t,\gamma)$ is integrable. Since
	$\varepsilon_i/g_i(t,\gamma)\ge0$, the expectation
	\begin{equation*}
		\E\ell_i(t,\gamma)=-\E\log g_i(t,\gamma)
		-\E\Big\{\frac{\varepsilon_i}{g_i(t,\gamma)}\Big\}
	\end{equation*}
	is well defined with values in $[-\infty,\infty)$. At $t=\theta$
	it is finite, because $\varepsilon_i/g_i=\eta_i$ and
	$\E\eta_i=1$. Put
	\begin{equation*}
		\rho_i(t)=\frac{g_i(\theta,\gamma)}{g_i(t,\gamma)},
		\qquad\text{so that}\qquad
		\frac{\varepsilon_i}{g_i(t,\gamma)}=\eta_i\rho_i(t),
	\end{equation*}
	where $\rho_i(t)$ is $\Gcal_{i-1}$-measurable. Then
	\begin{equation*}
		\ell_i(t,\gamma)-\ell_i(\theta,\gamma)
		=\log\rho_i(t)-\eta_i\rho_i(t)+\eta_i.
	\end{equation*}
	Taking conditional expectations given $\Gcal_{i-1}$ and using
	$\E[\eta_i\mid\Gcal_{i-1}]=1$,
	\begin{equation*}
		\E\{\ell_i(t,\gamma)-\ell_i(\theta,\gamma)\}
		=-\E\{\rho_i(t)-1-\log\rho_i(t)\}\le0,
	\end{equation*}
	where the inequality follows from $x-1-\log x\ge0$ for $x>0$.
	The identity is valid also when the expectation is infinite,
	because $\eta_i\rho_i(t)\ge0$ and $\log\rho_i(t)$ is integrable.
	Since $x-1-\log x=0$ only at $x=1$, equality requires, for
	every $i$ by stationarity,
	\begin{equation*}
		g_i(t,\gamma)=g_i(\theta,\gamma)\qquad\text{almost surely.}
	\end{equation*}
	Subtracting the recursions \eqref{eq:pseudodefs} at $(t,\gamma)$
	and at $(\theta,\gamma)$ then gives
	\begin{equation*}
		(t_0-\theta_0)+(t_1-\theta_1)\varepsilon_{i-1}
		+(t_2-\theta_2)g_{i-1}=0\qquad\text{almost surely.}
	\end{equation*}
	If $t_1\ne\theta_1$, then $\varepsilon_{i-1}$ and
	$\eta_{i-1}=\varepsilon_{i-1}/g_{i-1}$ are
	$\Gcal_{i-2}$-measurable, so that
	\begin{equation*}
		\eta_{i-1}=\E[\eta_{i-1}\mid\Gcal_{i-2}]=1
		\qquad\text{almost surely,}
	\end{equation*}
	which contradicts
	Assumption~\ref{ass:norm}\textup{(iii)}. Hence $t_1=\theta_1$.
	If $t_2\ne\theta_2$, then, for every $i$,
	\begin{equation*}
		g_{i-1}=\frac{\theta_0-t_0}{t_2-\theta_2}=:\bar g,\qquad
		\bar g=\theta_0+(\theta_1\eta_{i-1}+\theta_2)\bar g
		\qquad\text{almost surely,}
	\end{equation*}
	so that $\eta_{i-1}$ is almost surely constant, again a
	contradiction. Hence $t_2=\theta_2$, and then $t_0=\theta_0$.
\end{proof}

\subsection*{Proof of Proposition~\ref{prop:joint}}
\begin{proof}
	Since $\|d\|_1\le R$ and $\|\gamma\|_1\le R$, we have $\|d-\gamma\|_1\le2R=c_\gamma$, so that $(t,d)\in\Ncal$. Put $t_u=\theta+u(t-\theta)$ and $d_u=\gamma+u(d-\gamma)$ for $0\le u\le1$. Since $K_\theta$ is convex, the points $(t_u,\gamma)$, $(t_u,d)$, $(t,d_u)$ and $(\theta,d_u)$ lie in $\Ncal$. By Lemma~\ref{lem:weights}, the bound $\tnorm{a_i(t',d')}_8\le C$ of Lemma~\ref{lem:transmission} and the moment bounds in its proof, the first absolute moments of $\phi_i(t',d')$, $\nabla_t\phi_i(t',d')$, $\nabla_d\phi_i(t',d')v$, $v^\top z_{i-1}h_i(t',d')$ and $v^\top z_{i-1}q_i(t',d')^\top v'$ and the second moments of $h_i(t',d')$ and $q_i(t',d')^\top v$ are bounded uniformly over $(t',d')\in\Ncal$, for fixed $v,v'\in\R^p$. By \eqref{eq:two-leg} and Lemma~\ref{lem:moments}, $\log R_i(t',d')$ therefore has a finite second moment and $\E[\ell_i(t',d')]$ is finite for $(t',d')\in\Ncal$. In particular, the two criteria of the proposition are finite, and expectations can be taken inside the integrals over $u$ below.

	By \eqref{eq:logmodel2},
	\begin{equation*}
		y_i-\log g_i(t,d)=m_2+z_{i-1}^\top\gamma+\nu_i+\log R_i(t,d).
	\end{equation*}
	Since $\E z_{i-1}=0$ and, under \textup{(A2)}, $\E[z_{i-1}\nu_i]=0$, the minimum over $b'$ of the least-squares criterion of the proposition equals a constant plus
	\begin{equation*}
		Q(d')=(d'-\gamma)^\top\Sigma(d'-\gamma)-2(d'-\gamma)^\top\E[z_{i-1}\log R_i(t,d)].
	\end{equation*}
	The function $Q$ is convex and $d$ minimises it over the convex set $\{d':\|d'\|_1\le R\}$, which contains $\gamma$. Hence $\nabla Q(d)^\top(\gamma-d)\ge0$, that is,
	\begin{equation*}
		(d-\gamma)^\top\Sigma(d-\gamma)\le(d-\gamma)^\top\E[z_{i-1}\log R_i(t,d)].
	\end{equation*}
	By \eqref{eq:two-leg} and the definitions of $\bar g_\theta$ and $\bar g_\gamma$,
	\begin{equation*}
		\begin{aligned}
			(d-\gamma)^\top\E[z_{i-1}\log R_i(t,d)]
			&=-\int_0^1(d-\gamma)^\top G_\theta(t_u,\gamma)(t-\theta)\,du\\
			&\quad-\int_0^1(d-\gamma)^\top G_\gamma(t,d_u)(d-\gamma)\,du\\
			&\le\{\bar g_\theta\|t-\theta\|_2+\bar g_\gamma\|d-\gamma\|_2\}\|d-\gamma\|_2.
		\end{aligned}
	\end{equation*}
	Next, a Taylor expansion of $\ell_i(\cdot,d)$ at $\theta$ and \eqref{eq:population-curvature} give
	\begin{equation*}
		\begin{aligned}
			\E[\ell_i(t,d)]-\E[\ell_i(\theta,d)]
			&=\E[\phi_i(\theta,d)]^\top(t-\theta)
			-\int_0^1(1-u)(t-\theta)^\top J_\theta(t_u,d)(t-\theta)\,du\\
			&\le\|\E\phi_i(\theta,d)\|_2\|t-\theta\|_2-j_\theta\|t-\theta\|_2^2.
		\end{aligned}
	\end{equation*}
	The left-hand side is non-negative, because $t$ maximises $\E[\ell_i(\cdot,d)]$ over $K_\theta$ and $\theta\in K_\theta$. Since $\E\phi_i(\theta,\gamma)=0$ by Assumption~\ref{ass:norm}\textup{(ii)}, the definition of $\bar h$ gives
	\begin{equation*}
		j_\theta\|t-\theta\|_2\le\|\E\phi_i(\theta,d)\|_2
		=\left\|\int_0^1H(\theta,d_u)(d-\gamma)\,du\right\|_2
		\le\bar h\|d-\gamma\|_2.
	\end{equation*}
	Combining the last three displays with $\lambda_{\min}(\Sigma)>\kappa_1$ and the definitions of $\beta$, $\chi$ and $\kappa_2$,
	\begin{equation*}
		\kappa_1\|d-\gamma\|_2^2\le(d-\gamma)^\top\Sigma(d-\gamma)
		\le\beta\|d-\gamma\|_2^2=\tfrac12\chi\kappa_1\|d-\gamma\|_2^2.
	\end{equation*}
	Since $\chi<1$, it follows that $d=\gamma$. Then $t$ maximises $\E[\ell_i(\cdot,\gamma)]$ over $K_\theta$, and $\theta\in K_\theta\subset\Theta$, so that $t=\theta$ by Proposition~\ref{prop:ident}\textup{(iii)}.
\end{proof}

\begin{lemmaA}[State-step stability and the regression perturbation]\label{lem:stability}
On $\Ecal_n$, for every $d\in\Ncal_\gamma$
and $\widehat\theta(d)\in\argmax_{t\in K_\theta}\ell_n(t,d)$,
\begin{equation}\label{eq:theta-stability}
 \|\widehat\theta(d)-\theta\|_2
 \le j_\theta^{-1}\{\zeta_n+(h_\infty+d_n)\|d-\gamma\|_1\}.
\end{equation}
For Procedure~2 the alternative bound is
\begin{equation}\label{eq:theta-stability-2}
 \|\widehat\theta(d)-\theta\|_2
 \le j_\theta^{-1}\{\zeta_n+\bar h\|d-\gamma\|_2+2R d_n\}
 \qquad(\|d-\gamma\|_1\le2R).
\end{equation}
For every
$v\in\R^p$ and $(t,d)\in\Ncal$,
\begin{equation}\label{eq:perturbation}
 \begin{split}
 \left|v^\top\frac1n\sum_iz_{i-1}\log R_i(t,d)\right|
 &\le\{\bar g_\theta\|t-\theta\|_2+\bar g_\gamma\|d-\gamma\|_2\}\|v\|_2\\
 &\quad+d_n\{\|t-\theta\|_2+\|d-\gamma\|_1\}\|v\|_1.
 \end{split}
\end{equation}
\end{lemmaA}
\begin{proof}
	Fix $d\in\Ncal_\gamma$. The map $t\mapsto\ell_n(t,d)$ is continuous
	on the compact set $K_\theta$, so that a maximiser exists and can
	be chosen measurably. Write $\hth=\widehat\theta(d)$. Since
	$\theta\in K_\theta$ and $K_\theta$ is convex, the first-order
	condition for $\hth$ reads
	\begin{equation*}
		\nabla_t\ell_n(\hth,d)^\top(\theta-\hth)\le0.
	\end{equation*}
	By \eqref{eq:concave}, on $\Ecal_n$ the map $t\mapsto\ell_n(t,d)$
	is strongly concave on $K_\theta$ with modulus $j_\theta$, so that
	\begin{equation*}
		\begin{aligned}
			j_\theta\|\hth-\theta\|_2^2
			&\le\{\nabla_t\ell_n(\theta,d)
			-\nabla_t\ell_n(\hth,d)\}^\top(\hth-\theta)\\
			&\le\nabla_t\ell_n(\theta,d)^\top(\hth-\theta)
			\le\|\nabla_t\ell_n(\theta,d)\|_2\|\hth-\theta\|_2.
		\end{aligned}
	\end{equation*}
	Consequently,
	\begin{equation*}
		j_\theta\|\hth-\theta\|_2\le\|\nabla_t\ell_n(\theta,d)\|_2.
	\end{equation*}
	Put $d_u=\gamma+u(d-\gamma)$, $0\le u\le1$, which lies in
	$\Ncal_\gamma$. Since
	$\nabla_t\ell_n(\theta,\gamma)=n^{-1}\sum_i\phi_i$,
	\begin{equation*}
		\begin{aligned}
			\nabla_t\ell_n(\theta,d)
			&=\frac1n\sum_i\phi_i
			+\int_0^1\nabla_d\nabla_t\ell_n(\theta,d_u)(d-\gamma)\,du\\
			&=\frac1n\sum_i\phi_i
			-\int_0^1H(\theta,d_u)(d-\gamma)\,du
			+\int_0^1\{\nabla_d\nabla_t\ell_n(\theta,d_u)
			+H(\theta,d_u)\}(d-\gamma)\,du.
		\end{aligned}
	\end{equation*}
	By the definitions of $h_\infty$ and $\bar h$,
	\begin{equation*}
		\|H(\theta,d_u)(d-\gamma)\|_2
		\le\sum_{l\le p}|d_l-\gamma_l|\,\|H(\theta,d_u)_{\cdot l}\|_2
		\le h_\infty\|d-\gamma\|_1,\qquad
		\|H(\theta,d_u)(d-\gamma)\|_2\le\bar h\|d-\gamma\|_2,
	\end{equation*}
	and, by \eqref{eq:unifmixed}, on $\Ecal_n$,
	\begin{equation*}
		\|\{\nabla_d\nabla_t\ell_n(\theta,d_u)
		+H(\theta,d_u)\}(d-\gamma)\|_2
		\le\sum_{l\le p}|d_l-\gamma_l|\,
		\big\|[\nabla_d\nabla_t\ell_n(\theta,d_u)
		+H(\theta,d_u)]_{\cdot l}\big\|_2
		\le d_n\|d-\gamma\|_1.
	\end{equation*}
	Therefore,
	\begin{equation*}
		\begin{aligned}
			\|\nabla_t\ell_n(\theta,d)\|_2
			&\le\zeta_n+(h_\infty+d_n)\|d-\gamma\|_1,\\
			\|\nabla_t\ell_n(\theta,d)\|_2
			&\le\zeta_n+\bar h\|d-\gamma\|_2+d_n\|d-\gamma\|_1.
		\end{aligned}
	\end{equation*}
	The first bound is \eqref{eq:theta-stability}, and the second
	gives \eqref{eq:theta-stability-2} when $\|d-\gamma\|_1\le2R$.

	For \eqref{eq:perturbation}, fix $(t,d)\in\Ncal$ and $v\in\R^p$,
	and put $t_u=\theta+u(t-\theta)$. By \eqref{eq:two-leg},
	\begin{equation*}
		\begin{aligned}
			v^\top\frac1n\sum_iz_{i-1}\log R_i(t,d)
			&=-\int_0^1v^\top\Big\{\frac1n\sum_iz_{i-1}
			h_i(t_u,\gamma)^\top\Big\}(t-\theta)\,du\\
			&\quad-\int_0^1v^\top\Big\{\frac1n\sum_iz_{i-1}
			q_i(t,d_u)^\top\Big\}(d-\gamma)\,du,
		\end{aligned}
	\end{equation*}
	and $(t_u,\gamma)$ and $(t,d_u)$ lie in $\Ncal$. Write
	\begin{equation*}
		\frac1n\sum_iz_{i-1}h_i(t_u,\gamma)^\top
		=G_\theta(t_u,\gamma)+E_{\theta,u},\qquad
		\frac1n\sum_iz_{i-1}q_i(t,d_u)^\top
		=G_\gamma(t,d_u)+E_{\gamma,u}.
	\end{equation*}
	By the definitions of $\bar g_\theta$ and $\bar g_\gamma$,
	\begin{equation*}
		|v^\top G_\theta(t_u,\gamma)(t-\theta)|
		\le\bar g_\theta\|v\|_2\|t-\theta\|_2,\qquad
		|v^\top G_\gamma(t,d_u)(d-\gamma)|
		\le\bar g_\gamma\|v\|_2\|d-\gamma\|_2,
	\end{equation*}
	and, by \eqref{eq:uniftheta} and \eqref{eq:unifgamma}, on
	$\Ecal_n$,
	\begin{equation*}
		\begin{aligned}
			|v^\top E_{\theta,u}(t-\theta)|
			&\le\sum_{l\le p}|v_l|\,\|[E_{\theta,u}]_{l\cdot}\|_2
			\|t-\theta\|_2
			\le d_n\|v\|_1\|t-\theta\|_2,\\
			|v^\top E_{\gamma,u}(d-\gamma)|
			&\le\maxnorm{E_{\gamma,u}}\|v\|_1\|d-\gamma\|_1
			\le d_n\|v\|_1\|d-\gamma\|_1.
		\end{aligned}
	\end{equation*}
	Combining the last three displays proves \eqref{eq:perturbation}.
\end{proof}

\begin{lemmaA}[LASSO with an intercept]\label{lem:oracle}
Suppose $y_i^*=b_0+z_{i-1}^\top\gamma+\xi_i^*$ for $i=1,\dots,n$, and let
$(\widehat b,\hgam)$ minimise
\begin{equation*}
 \frac1{2n}\sum_i(y_i^*-b-z_{i-1}^\top d)^2+\lambda\|d\|_1
\end{equation*}
over $b\in\R$ and over $d$ in a convex set that contains $\gamma$. Let
$\Delta=\hgam-\gamma$ and $\bar\xi^*=n^{-1}\sum_i\xi_i^*$. Then
\begin{equation}\label{eq:intercept}
 0\le\tfrac12\big\{\Delta^\top\hSig\Delta-(\bar z^\top\Delta)^2\big\}
 \le\Delta^\top\Big\{\frac1n\sum_iz_{i-1}\xi_i^*-\bar\xi^*\bar z\Big\}
       +\lambda(\|\gamma\|_1-\|\gamma+\Delta\|_1).
\end{equation}
Consequently, with
$\omega=\|n^{-1}\sum_iz_{i-1}\xi_i^*-\bar\xi^*\bar z\|_\infty$,
\begin{equation}\label{eq:basic}
 \tfrac12\big\{\Delta^\top\hSig\Delta-(\bar z^\top\Delta)^2\big\}
       +(\lambda-\omega)\|\Delta_{S^c}\|_1
       \le(\lambda+\omega)\|\Delta_S\|_1.
\end{equation}
If $\omega\le\lambda/\alpha$, $\alpha=1+\sqrt2$, then
$\|\Delta_{S^c}\|_1\le\alpha\|\Delta_S\|_1$. If, in addition,
$\Delta^\top\hSig\Delta-(\bar z^\top\Delta)^2\ge\kappa_2\|\Delta\|_2^2$,
then $\|\Delta\|_2\le2\sqrt2\sqrt s\lambda/\kappa_2$ and $\|\Delta\|_1\le(4+4\sqrt2)s\lambda/\kappa_2$.
\end{lemmaA}
\begin{proof}
	Write $\bar y^*=n^{-1}\sum_iy_i^*$. For fixed $d$, the criterion
	is minimised over $b$ at $b(d)=\bar y^*-\bar z^\top d$, and
	\begin{equation*}
		y_i^*-b(d)-z_{i-1}^\top d
		=(\xi_i^*-\bar\xi^*)-(z_{i-1}-\bar z)^\top(d-\gamma).
	\end{equation*}
	Hence $\widehat b=b(\hgam)$. Comparing the criterion at
	$(\widehat b,\hgam)$ and at $(b(\gamma),\gamma)$, which is
	feasible, gives
	\begin{equation*}
		\frac1{2n}\sum_i\big\{(\xi_i^*-\bar\xi^*)
		-(z_{i-1}-\bar z)^\top\Delta\big\}^2+\lambda\|\gamma+\Delta\|_1
		\le\frac1{2n}\sum_i(\xi_i^*-\bar\xi^*)^2+\lambda\|\gamma\|_1.
	\end{equation*}
	Expanding the square,
	\begin{equation*}
		\frac1{2n}\sum_i\{(z_{i-1}-\bar z)^\top\Delta\}^2
		\le\frac1n\sum_i(\xi_i^*-\bar\xi^*)(z_{i-1}-\bar z)^\top\Delta
		+\lambda(\|\gamma\|_1-\|\gamma+\Delta\|_1).
	\end{equation*}
	Since
	\begin{equation*}
		\frac1n\sum_i\{(z_{i-1}-\bar z)^\top\Delta\}^2
		=\Delta^\top\hSig\Delta-(\bar z^\top\Delta)^2,\qquad
		\frac1n\sum_i(\xi_i^*-\bar\xi^*)(z_{i-1}-\bar z)
		=\frac1n\sum_iz_{i-1}\xi_i^*-\bar\xi^*\bar z,
	\end{equation*}
	this proves \eqref{eq:intercept}. By H\"older's inequality and the
	definition of $\omega$,
	\begin{equation*}
		\Delta^\top\Big\{\frac1n\sum_iz_{i-1}\xi_i^*
		-\bar\xi^*\bar z\Big\}
		\le\omega(\|\Delta_S\|_1+\|\Delta_{S^c}\|_1),
	\end{equation*}
	and, since $\gamma_{S^c}=0$, the triangle inequality gives
	\begin{equation*}
		\|\gamma\|_1-\|\gamma+\Delta\|_1
		=\|\gamma_S\|_1-\|\gamma_S+\Delta_S\|_1-\|\Delta_{S^c}\|_1
		\le\|\Delta_S\|_1-\|\Delta_{S^c}\|_1.
	\end{equation*}
	Substituting the last two displays into \eqref{eq:intercept}
	proves \eqref{eq:basic}.

	Suppose that $\omega\le\lambda/\alpha$. Since the first term of
	\eqref{eq:basic} is non-negative and
	$(\alpha+1)/(\alpha-1)=\alpha$,
	\begin{equation*}
		\|\Delta_{S^c}\|_1
		\le\frac{\lambda+\omega}{\lambda-\omega}\|\Delta_S\|_1
		\le\frac{1+\alpha^{-1}}{1-\alpha^{-1}}\|\Delta_S\|_1
		=\alpha\|\Delta_S\|_1,
	\end{equation*}
	and consequently
	\begin{equation*}
		\|\Delta\|_1\le(1+\alpha)\|\Delta_S\|_1
		\le(1+\alpha)\sqrt s\|\Delta\|_2.
	\end{equation*}
	If, in addition,
	$\Delta^\top\hSig\Delta-(\bar z^\top\Delta)^2
	\ge\kappa_2\|\Delta\|_2^2$, then \eqref{eq:basic} and
	$1+\alpha^{-1}=\sqrt2$ give
	\begin{equation*}
		\frac{\kappa_2}2\|\Delta\|_2^2
		\le(\lambda+\omega)\|\Delta_S\|_1
		\le\sqrt2\lambda\sqrt s\|\Delta\|_2.
	\end{equation*}
	Therefore,
	\begin{equation*}
		\|\Delta\|_2\le\frac{2\sqrt2\sqrt s\lambda}{\kappa_2},
		\qquad
		\|\Delta\|_1\le(1+\alpha)\sqrt s\|\Delta\|_2
		\le\frac{(4+4\sqrt2)s\lambda}{\kappa_2}.
	\end{equation*}
\end{proof}

\subsection*{Proof of Theorem~\ref{thm:proc1}}
\begin{proof}
	Apply Lemma~\ref{lem:oracle} with $y_i^*=y_i$, $b_0=m_1$,
	$\xi_i^*=u_i$ and $\lambda=\lambda_n$, and write
	$\Delta=\hgam-\gamma$ and $\bar u=n^{-1}\sum_iu_i$. Since
	$\log R_i(\theta,\gamma)=0$, \eqref{eq:score-event} gives, on
	$\Ecal_n$,
	\begin{equation*}
		\omega\le\left\|\frac1n\sum_iz_{i-1}u_i\right\|_\infty
		+\|\bar z\|_\infty|\bar u|
		\le\frac{\lambda_n}4\le\frac{\lambda_n}\alpha,
		\qquad
		\|\bar z\|_\infty^2\le\frac{\lambda_n}{2c_\gamma},
	\end{equation*}
	so that, by Lemma~\ref{lem:oracle},
	\begin{equation*}
		\|\Delta_{S^c}\|_1\le\alpha\|\Delta_S\|_1,\qquad
		\|\Delta\|_1\le(1+\alpha)\sqrt s\|\Delta\|_2.
	\end{equation*}
	By \eqref{eq:gram-event} and
	Assumptions~\ref{ass:design}\textup{(i)}
	and~\ref{ass:rate}\textup{(i)}, for all sufficiently large $n$,
	\begin{equation*}
		\begin{aligned}
			\Delta^\top\hSig\Delta-(\bar z^\top\Delta)^2
			&\ge\Delta^\top\Sigma\Delta
			-\big\{\maxnorm{\hSig-\Sigma}+\|\bar z\|_\infty^2\big\}
			\|\Delta\|_1^2\\
			&\ge\Big\{\kappa_1-(1+\alpha)^2s
			\Big(d_{\Sigma,n}+\frac{\lambda_n}{2c_\gamma}\Big)\Big\}
			\|\Delta\|_2^2
			\ge\kappa_2\|\Delta\|_2^2,
		\end{aligned}
	\end{equation*}
	and Lemma~\ref{lem:oracle} gives
	\begin{equation*}
		\|\hgam-\gamma\|_2\le\frac{2\sqrt2\sqrt s\lambda_n}{\kappa_2},
		\qquad
		\|\hgam-\gamma\|_1\le\frac{(4+4\sqrt2)s\lambda_n}{\kappa_2}.
	\end{equation*}
	Since $s\lambda_n\to0$, we have $\hgam\in\Ncal_\gamma$ for all
	sufficiently large $n$, and \eqref{eq:theta-stability} gives
	\begin{equation*}
		\|\hth-\theta\|_2
		\le j_\theta^{-1}\{\zeta_n+(h_\infty+d_n)\|\hgam-\gamma\|_1\}
		=O_p(n^{-1/2}+s\lambda_n),
	\end{equation*}
	because $\zeta_n=O_p(n^{-1/2})$ by Lemma~\ref{lem:fuknagaev} and
	$d_n\to0$. Since $\Prob(\Ecal_n)\to1$ by
	Proposition~\ref{prop:uniform-estimation}, the stochastic orders
	for the slope follow.
\end{proof}

\subsection*{Proof of Theorem~\ref{thm:proc2}}
\begin{proof}
	We work on the event $\Ecal_n$. Fix $k\ge1$ and write
	\begin{equation*}
		(t,d)=(\hth^{[k-1]},\hgam^{[k-1]}),\qquad
		\Delta=\hgam^{[k]}-\gamma,\qquad
		\xi_i^*=\nu_i+\log R_i(t,d),\qquad
		\bar\xi^*=\frac1n\sum_i\xi_i^*.
	\end{equation*}
	Since $\|\gamma\|_1\le R$ and the slope iterates satisfy the
	constraint,
	\begin{equation*}
		\|d-\gamma\|_1\le2R=c_\gamma,\qquad\|\Delta\|_1\le2R,
	\end{equation*}
	so that $(t,d)\in\Ncal$. By \eqref{eq:logmodel2},
	\begin{equation*}
		\widetilde y_i^{[k]}=y_i-\log g_i(t,d)
		=m_2+z_{i-1}^\top\gamma+\xi_i^*,
	\end{equation*}
	and $\gamma$ is feasible. Lemma~\ref{lem:oracle} with
	$y_i^*=\widetilde y_i^{[k]}$, $b_0=m_2$ and $\lambda=\lambda_n$
	gives, by \eqref{eq:intercept},
	\begin{equation*}
		\tfrac12\Delta^\top\hSig\Delta
		\le\Delta^\top\frac1n\sum_iz_{i-1}\{\nu_i+\log R_i(t,d)\}
		+\tfrac12(\bar z^\top\Delta)^2-\bar\xi^*\bar z^\top\Delta
		+\lambda_n(\|\gamma\|_1-\|\gamma+\Delta\|_1).
	\end{equation*}
	By
	Assumption~\ref{ass:design}\textup{(i)}, \eqref{eq:gram-event}
	and $\|\Delta\|_1\le2R$,
	\begin{equation*}
		\tfrac12\Delta^\top\hSig\Delta
		\ge\tfrac12\Delta^\top\Sigma\Delta
		-\tfrac12\maxnorm{\hSig-\Sigma}\|\Delta\|_1^2
		\ge\kappa_2\|\Delta\|_2^2-Rd_{\Sigma,n}\|\Delta\|_1,
	\end{equation*}
	and
	\begin{equation*}
		\big|\tfrac12(\bar z^\top\Delta)^2
		-\bar\xi^*\bar z^\top\Delta\big|
		\le\|\bar z\|_\infty\big\{R\|\bar z\|_\infty
		+|\bar\xi^*|\big\}\|\Delta\|_1.
	\end{equation*}
	Since $(t,d)\in\Ncal$ and $c_\gamma=2R$, \eqref{eq:score-event}
	with $\xi_i=\nu_i$ gives
	\begin{equation*}
		\left\|\frac1n\sum_iz_{i-1}\nu_i\right\|_\infty
		+\|\bar z\|_\infty\big\{R\|\bar z\|_\infty+|\bar\xi^*|\big\}
		\le\frac{\lambda_n}4.
	\end{equation*}
	By \eqref{eq:perturbation} with $v=\Delta$,
	$\|t-\theta\|_2\le D_\theta$ and $\|d-\gamma\|_1\le2R$,
	\begin{equation*}
		\left|\Delta^\top\frac1n\sum_iz_{i-1}\log R_i(t,d)\right|
		\le\{\bar g_\theta\|t-\theta\|_2
		+\bar g_\gamma\|d-\gamma\|_2\}\|\Delta\|_2
		+(D_\theta+2R)d_n\|\Delta\|_1.
	\end{equation*}
	Since $t=\widehat\theta(d)$ and $\|d-\gamma\|_2=e_{k-1}$, also
	for $k=1$, \eqref{eq:theta-stability-2} and the definitions of
	$\beta$ and $F_n$ give
	\begin{equation*}
		\bar g_\theta\|t-\theta\|_2+\bar g_\gamma\|d-\gamma\|_2
		\le\frac{\bar g_\theta}{j_\theta}
		(\zeta_n+\bar he_{k-1}+2Rd_n)+\bar g_\gamma e_{k-1}
		=\beta e_{k-1}+F_n.
	\end{equation*}
	Finally, as in the proof of Lemma~\ref{lem:oracle},
	\begin{equation*}
		\|\gamma\|_1-\|\gamma+\Delta\|_1
		\le\|\Delta_S\|_1-\|\Delta_{S^c}\|_1.
	\end{equation*}
	Combining these bounds and recalling the definition of
	$\omega_n$ in \eqref{eq:small}, we obtain
	\begin{equation}\label{eq:iteration-basic}
		\kappa_2 e_k^2
		+(\lambda_n-\omega_n)\|\Delta_{S^c}\|_1
		\le(\lambda_n+\omega_n)\|\Delta_S\|_1
		+(\beta e_{k-1}+F_n)e_k.
	\end{equation}

	Since $\omega_n\le\lambda_n/\alpha$ by \eqref{eq:small}, the
	second term on the left-hand side of \eqref{eq:iteration-basic}
	is non-negative. With $\|\Delta_S\|_1\le\sqrt se_k$ and
	$1+\alpha^{-1}=\sqrt2$, dividing by $e_k$ when $e_k>0$ gives
	\begin{equation*}
		\kappa_2 e_k
		\le\sqrt2\sqrt s\lambda_n+\beta e_{k-1}+F_n,
	\end{equation*}
	that is, $e_k\le\chi e_{k-1}+B_n$. Iterating this inequality and
	using $\chi<1$ gives
	\begin{equation*}
		e_k\le\chi^ke_0+B_n\sum_{j=0}^{k-1}\chi^j
		=\chi^ke_0+\frac{1-\chi^k}{1-\chi}B_n,
	\end{equation*}
	which proves \eqref{eq:pathrate}. Next, since
	$\omega_n\le\lambda_n/\alpha$,
	\begin{equation*}
		\frac{\lambda_n+\omega_n}{\lambda_n-\omega_n}\le\alpha,\qquad
		\lambda_n-\omega_n\ge(1-\alpha^{-1})\lambda_n,
	\end{equation*}
	and dropping the first term on the left-hand side of
	\eqref{eq:iteration-basic} gives
	\begin{equation*}
		\|\Delta_{S^c}\|_1
		\le\alpha\|\Delta_S\|_1
		+\frac{(\beta e_{k-1}+F_n)e_k}{(1-\alpha^{-1})\lambda_n}.
	\end{equation*}
	Adding $\|\Delta_S\|_1$ and using $\|\Delta_S\|_1\le\sqrt se_k$,
	\begin{equation*}
		\|\hgam^{[k]}-\gamma\|_1
		\le\left\{(1+\alpha)\sqrt s
		+\frac{\beta e_{k-1}+F_n}{(1-\alpha^{-1})\lambda_n}\right\}e_k,
	\end{equation*}
	which is \eqref{eq:l1path}. Finally, since
	$\hth^{[k]}=\widehat\theta(\hgam^{[k]})$ and
	$\|\hgam^{[k]}-\gamma\|_1\le2R$, \eqref{eq:theta-stability-2}
	gives
	\begin{equation*}
		\|\hth^{[k]}-\theta\|_2
		\le j_\theta^{-1}(\zeta_n+\bar he_k+2Rd_n),
	\end{equation*}
	which is \eqref{eq:thetapath}. All bounds hold on $\Ecal_n$ for
	every $k\ge1$.
\end{proof}

\subsection*{Proof of Corollary~\ref{cor:rate}}
\begin{proof}
	By Proposition~\ref{prop:uniform-estimation},
	$\Prob(\Ecal_n)\to1$. By
	Assumption~\ref{ass:rate}\textup{(i)}, the definition of $a_n$
	and \eqref{eq:small},
	\begin{equation*}
		\lambda_n\ge C_{\lambda}C_{\rm FN}
		\sqrt{\frac{\log(8p/\delta_n)}n}\ge cn^{-1/2},\qquad
		2Rd_n\le\omega_n\le\lambda_n.
	\end{equation*}
	Since $\zeta_n=O_p(n^{-1/2})$ and $s\ge1$, it follows that
	\begin{equation*}
		F_n=\frac{\bar g_\theta}{j_\theta}(\zeta_n+2Rd_n)
		=O_p(\lambda_n),\qquad
		B_n=\frac{\sqrt2\sqrt s\lambda_n+F_n}{\kappa_2}
		=O_p(\sqrt s\lambda_n).
	\end{equation*}
	Let $k=k_n$, so that $\chi^ke_0\le\lambda_n$. By
	\eqref{eq:pathrate} at iterations $k$ and $k-1$,
	$\chi\le\chi_0<1$ and $\beta=\kappa_2\chi$,
	\begin{equation*}
		e_k\le\lambda_n+\frac{B_n}{1-\chi_0}=O_p(\sqrt s\lambda_n),
		\qquad
		\beta e_{k-1}\le\kappa_2\chi^ke_0+\frac{\beta B_n}{1-\chi}
		=O_p(\sqrt s\lambda_n).
	\end{equation*}
	Hence, by \eqref{eq:l1path} and \eqref{eq:thetapath},
	\begin{equation*}
		\begin{aligned}
			\|\hgam^{[k]}-\gamma\|_1
			&\le\left\{(1+\alpha)\sqrt s
			+\frac{\beta e_{k-1}+F_n}{(1-\alpha^{-1})\lambda_n}\right\}e_k
			=O_p(s\lambda_n),\\
			\|\hth^{[k]}-\theta\|_2
			&\le j_\theta^{-1}(\zeta_n+\bar he_k+2Rd_n)
			=O_p(n^{-1/2}+\sqrt s\lambda_n),
		\end{aligned}
	\end{equation*}
	which proves \eqref{eq:reported}. For $0<\chi<1$,
	\begin{equation*}
		\chi^k\|\gamma\|_2
		\le\exp\{-\log^+(\|\gamma\|_2/\lambda_n)\}\|\gamma\|_2
		\le\lambda_n\qquad\text{for }
		k\ge\frac{\log^+(\|\gamma\|_2/\lambda_n)}{\log(1/\chi)},
	\end{equation*}
	the condition holds for every $k\ge1$ when $\chi=0$, and
	$\chi^k\|\gamma\|_2\le\chi_0^kR$. For the last assertion of the
	corollary, let $k=k_n\ge1$ be an iteration with
	$\|\hgam^{[k]}-\hgam^{[k-1]}\|_2\le\lambda_n$, so that
	$e_{k-1}\le e_k+\lambda_n$. The first inequality in
	\eqref{eq:pathrate} holds on $\Ecal_n$ for every $k\ge1$, and
	therefore for an iteration selected from the data, and gives
	$e_k\le\chi(e_k+\lambda_n)+B_n$. Hence
	\begin{equation*}
		e_k\le\frac{\chi_0\lambda_n+B_n}{1-\chi_0}=O_p(\sqrt s\lambda_n),
		\qquad
		\beta e_{k-1}\le\beta(e_k+\lambda_n)=O_p(\sqrt s\lambda_n),
	\end{equation*}
	and \eqref{eq:reported} follows from \eqref{eq:l1path} and
	\eqref{eq:thetapath} as before. Finally, since $\theta$ is an
	interior point of $K_\theta$ and
	$\|\hth^{[k_n]}-\theta\|_2=o_p(1)$,
	\begin{equation*}
		\Prob\{\nabla_t\ell_n(\hth^{[k_n]},\hgam^{[k_n]})=0\}\to1.
	\end{equation*}
\end{proof}

\subsection{Proofs for Section~\ref{sec:radius}}\label{app:radius}

Throughout this section \textup{(A2)} and Assumptions~\ref{ass:process}--\ref{ass:norm} hold. In particular, $\E z_{i-1}=0$. We write $\sd(X)=\Var(X)^{1/2}$, and $P$ for the $L_2$ projection on the linear span of the coordinates of $z_{i-1}$, so that $\|\go\|_\Sigma=\sd(Py_i)$ for the projection slope $\go$ of Section~\ref{sec:radius}. For a non-empty set $I\subseteq[p]$, let $z_{i-1,I}$ denote the corresponding sub-vector of $z_{i-1}$, $\Sigma_I$ its covariance matrix and $P_I$ the $L_2$ projection on the linear span of its coordinates, and let
\begin{equation*}
 \begin{gathered}
 \go_I\eqdef\Sigma_I^{-1}\Cov(z_{i-1,I},y_i),\qquad
 c(I)\eqdef\sup\{\|b\|_1:\ b\in\R^I,\ \|b\|_{\Sigma_I}\le1\},\\
 \cp(I)^2\eqdef\min\Big\{\sum_{j,l\in I}|(\Sigma_I^{-1})_{jl}|,\ \frac{|I|}{\lambda_{\min}(\Sigma_I)}\Big\}.
 \end{gathered}
\end{equation*}
Thus $\go_I$ is the slope of the population linear projection of $y_i$ on $z_{i-1,I}$, so that $\|\go_I\|_{\Sigma_I}=\sd(P_Iy_i)$, and $c(I)$ is the smallest constant such that $\|b\|_1\le c(I)\|b\|_{\Sigma_I}$ for all $b\in\R^I$. With $\bar y$, $\widehat v$ and $\widehat\Sigma_I$ as in Section~\ref{sec:radius}, let
\begin{equation*}
 v\eqdef\Cov(z_{i-1},y_i),\qquad
 \widehat s_y^{\,2}\eqdef\frac1n\sum_i(y_i-\bar y)^2,
\end{equation*}
so that Assumption~\ref{ass:radius}\textup{(ii)} states that $\maxnorm{\hSig-\Sigma}$, $\|\widehat v-v\|_\infty$ and $\widehat s_y-\sd(y_i)$ tend to zero in probability. The quantities $\widehat\sigma_y(I)$ and $\hc(I)$ of Section~\ref{sec:radius} are the sample counterparts of $\sd(P_Iy_i)$ and $\cp(I)$.

\subsubsection{Linear projections of the log durations}\label{r:sec:proj}
The following lemmas relate the index $z_{i-1}^\top\gamma$ to linear projections of $y_i$ on subsets of the covariates. They involve second moments only.

\begin{lemmaA}[Projection slope and omitted-state bias]\label{r:lem:proj}
The following hold.
\begin{enumerate}
\item[(i)] $\go=\gamma+\Sigma^{-1}\Cov(z_{i-1},\log g_i)$.
\item[(ii)] $\|\go-\gamma\|_\Sigma=\|\Sigma^{-1/2}\Cov(z_{i-1},\log g_i)\|_2=\sd(P\log g_i)\le\sd(\log g_i)$.
\item[(iii)] $\|\gamma\|_\Sigma\le\|\go\|_\Sigma+\|\go-\gamma\|_\Sigma$, and, if $\gamma\ne0$,
      $\|\gamma\|_\Sigma\le\|\go\|_\Sigma-\Cov(z_{i-1}^\top\gamma,\log g_i)/\|\gamma\|_\Sigma$.
\item[(iv)] $\|\go\|_\Sigma\le\sd(y_i)$.
\end{enumerate}
\end{lemmaA}
\begin{proof}
	Put $w=\Cov(z_{i-1},\log g_i)$. Since $z_{i-1}$ is
	$\Gcal_{i-1}$-measurable, \textup{(A2)} gives
	\begin{equation*}
		\Cov(z_{i-1},\nu_i)
		=\E[z_{i-1}\E(\nu_i\mid\Gcal_{i-1})]=0.
	\end{equation*}
	By \eqref{eq:logmodel2}, it follows that
	\begin{equation*}
		\Cov(z_{i-1},y_i)=\Sigma\gamma+w,\qquad
		\go=\Sigma^{-1}\Cov(z_{i-1},y_i)=\gamma+\Sigma^{-1}w,
	\end{equation*}
	which is (i). Since $\E z_{i-1}=0$, the projection of $\log g_i$
	is $P\log g_i=z_{i-1}^\top\Sigma^{-1}w$, and its residual is
	uncorrelated with $z_{i-1}$. Hence
	\begin{equation*}
		\|\go-\gamma\|_\Sigma^2=w^\top\Sigma^{-1}w
		=\|\Sigma^{-1/2}w\|_2^2=\Var(P\log g_i)
		\le\Var(\log g_i),
	\end{equation*}
	which is (ii). The first part of (iii) is the triangle
	inequality for $\|\cdot\|_\Sigma$. For the second part, let
	$\gamma\ne0$. By Cauchy--Schwarz,
	\begin{equation*}
		(\gamma^\top w)^2
		=\{(\Sigma^{1/2}\gamma)^\top\Sigma^{-1/2}w\}^2
		\le\|\gamma\|_\Sigma^2\,w^\top\Sigma^{-1}w.
	\end{equation*}
	Therefore, by (i),
	\begin{equation*}
		\begin{aligned}
			\|\go\|_\Sigma^2
			&=\|\gamma\|_\Sigma^2+2\gamma^\top w+w^\top\Sigma^{-1}w\\
			&\ge\|\gamma\|_\Sigma^2+2\gamma^\top w
			+\frac{(\gamma^\top w)^2}{\|\gamma\|_\Sigma^2}
			=\Big(\|\gamma\|_\Sigma
			+\frac{\gamma^\top w}{\|\gamma\|_\Sigma}\Big)^2.
		\end{aligned}
	\end{equation*}
	Taking square roots and using
	$\gamma^\top w=\Cov(z_{i-1}^\top\gamma,\log g_i)$,
	\begin{equation*}
		\|\gamma\|_\Sigma\le\|\go\|_\Sigma
		-\frac{\Cov(z_{i-1}^\top\gamma,\log g_i)}{\|\gamma\|_\Sigma}.
	\end{equation*}
	Finally, a projection does not increase the variance, so that
	\begin{equation*}
		\|\go\|_\Sigma=\sd(Py_i)\le\sd(y_i),
	\end{equation*}
	which is (iv).
\end{proof}

\begin{remark}\label{r:rem:sharp}
The first bound in Lemma~\ref{r:lem:proj}\textup{(iii)} cannot be improved without information on the omitted-state bias. If $\Cov(z_{i-1},\log g_i)=-\tau\Sigma\gamma$ with $0\le\tau\le1$, then $\go=(1-\tau)\gamma$, $\|\go\|_\Sigma=(1-\tau)\|\gamma\|_\Sigma$ and $\|\go-\gamma\|_\Sigma=\tau\|\gamma\|_\Sigma$, so that $\|\gamma\|_\Sigma=\|\go\|_\Sigma+\|\go-\gamma\|_\Sigma$. Thus the regression of $y_i$ on $z_{i-1}$ identifies $\|\gamma\|_\Sigma$ only up to $\|\go-\gamma\|_\Sigma$, and when $\Cov(z_{i-1}^\top\gamma,\log g_i)<0$ the standard deviation $\|\go\|_\Sigma$ of the projection is smaller than $\|\gamma\|_\Sigma$. For this reason Procedure~3 requires the constant $\bar\sigma_g$.
\end{remark}

\begin{lemmaA}[Regression on a subset of the covariates]\label{r:lem:subset}
For every non-empty $I\subseteq[p]$:
\begin{enumerate}
\item[(i)] $P_Iy_i=P_I(z_{i-1}^\top\gamma)+P_I\log g_i$, and $\sd(P_I\log g_i)\le\|\go-\gamma\|_\Sigma$.
\item[(ii)] $\sd\{P_I(z_{i-1}^\top\gamma)\}\le\sd(P_Iy_i)+\sd(P_I\log g_i)$.
\item[(iii)] If $\supp(\gamma)\subseteq I$, then
      $\|\gamma\|_1\le\|\go_I\|_1+c(I)\,\sd(P_I\log g_i)\le c(I)\,\{\sd(P_Iy_i)+\sd(P_I\log g_i)\}$.
\item[(iv)] For every $b\in\R^p$ with $\supp(b)\subseteq I$,
      \begin{equation*}
       \sd\{z_{i-1}^\top\gamma-P_I(z_{i-1}^\top\gamma)\}\le\|\gamma-b\|_\Sigma,\qquad
       \|\go\|_\Sigma-\sd(P_Iy_i)\le\|\go-b\|_\Sigma,
      \end{equation*}
      hence $\|\gamma\|_\Sigma\le\sd(P_Iy_i)+\|\go-\gamma\|_\Sigma+\|\go-b\|_\Sigma$.
\end{enumerate}
\end{lemmaA}
\begin{proof}
	By \eqref{eq:logmodel2},
	$y_i=m_2+z_{i-1}^\top\gamma+\log g_i+\nu_i$. Since
	$\E z_{i-1}=0$ and $\Cov(z_{i-1,I},\nu_i)=0$,
	\begin{equation*}
		P_Im_2=0,\qquad P_I\nu_i=0,\qquad
		P_Iy_i=P_I(z_{i-1}^\top\gamma)+P_I\log g_i.
	\end{equation*}
	The linear span of $z_{i-1,I}$ is contained in that of $z_{i-1}$,
	so that $P_I=P_IP$. By Lemma~\ref{r:lem:proj}\textup{(ii)},
	\begin{equation*}
		\sd(P_I\log g_i)=\sd(P_IP\log g_i)\le\sd(P\log g_i)
		=\|\go-\gamma\|_\Sigma,
	\end{equation*}
	which proves (i). The triangle inequality and (i) give
	\begin{equation*}
		\sd\{P_I(z_{i-1}^\top\gamma)\}
		=\sd(P_Iy_i-P_I\log g_i)
		\le\sd(P_Iy_i)+\sd(P_I\log g_i),
	\end{equation*}
	which is (ii).

	Suppose that $\supp(\gamma)\subseteq I$, so that
	$z_{i-1}^\top\gamma=z_{i-1,I}^\top\gamma_I$. Then
	\begin{equation*}
		\Cov(z_{i-1,I},y_i)
		=\Sigma_I\gamma_I+\Cov(z_{i-1,I},\log g_i),\qquad
		\go_I=\gamma_I+u_I,\qquad
		u_I=\Sigma_I^{-1}\Cov(z_{i-1,I},\log g_i).
	\end{equation*}
	Moreover,
	\begin{equation*}
		\|u_I\|_{\Sigma_I}=\sd(P_I\log g_i),\qquad
		\|\go_I\|_{\Sigma_I}=\sd(P_Iy_i).
	\end{equation*}
	By the definition of $c(I)$, applied first to $u_I$ and then to
	$\go_I$,
	\begin{equation*}
		\|\gamma\|_1\le\|\go_I\|_1+\|u_I\|_1
		\le\|\go_I\|_1+c(I)\,\sd(P_I\log g_i)
		\le c(I)\{\sd(P_Iy_i)+\sd(P_I\log g_i)\},
	\end{equation*}
	which is (iii).

	Let $b\in\R^p$ with $\supp(b)\subseteq I$. Then $z_{i-1}^\top b$
	lies in the linear span of $z_{i-1,I}$, and
	$P_I(z_{i-1}^\top\gamma)$ is the element of that span closest to
	$z_{i-1}^\top\gamma$ in $L_2$. Hence
	\begin{equation*}
		\sd\{z_{i-1}^\top\gamma-P_I(z_{i-1}^\top\gamma)\}
		\le\sd(z_{i-1}^\top\gamma-z_{i-1}^\top b)
		=\|\gamma-b\|_\Sigma.
	\end{equation*}
	The residual $y_i-\E y_i-z_{i-1}^\top\go$ is uncorrelated with
	$z_{i-1}$, so that $P_Iy_i=P_I(z_{i-1}^\top\go)$, and the same
	argument gives
	\begin{equation*}
		\sd\{z_{i-1}^\top\go-P_I(z_{i-1}^\top\go)\}
		\le\|\go-b\|_\Sigma.
	\end{equation*}
	By the triangle inequality,
	\begin{equation*}
		\|\go\|_\Sigma=\sd(z_{i-1}^\top\go)
		\le\sd\{P_I(z_{i-1}^\top\go)\}+\|\go-b\|_\Sigma
		=\sd(P_Iy_i)+\|\go-b\|_\Sigma.
	\end{equation*}
	Together with Lemma~\ref{r:lem:proj}\textup{(iii)}, this yields
	\begin{equation*}
		\|\gamma\|_\Sigma\le\|\go\|_\Sigma+\|\go-\gamma\|_\Sigma
		\le\sd(P_Iy_i)+\|\go-\gamma\|_\Sigma+\|\go-b\|_\Sigma,
	\end{equation*}
	which proves (iv).
\end{proof}

\begin{remark}\label{r:rem:twoways}
Parts (ii) and (iv) of Lemma~\ref{r:lem:subset} bound $\|\gamma\|_\Sigma$ from a regression on a subset of the covariates in two different ways. If the correlation between $z_{i-1}^\top\gamma$ and its linear projection on $z_{i-1,I}$ is $\rho$, then $\sd\{P_I(z_{i-1}^\top\gamma)\}=\rho\|\gamma\|_\Sigma$ and, by (ii), $\|\gamma\|_\Sigma\le\{\sd(P_Iy_i)+\sd(P_I\log g_i)\}/\rho$, so that the bound is inflated by the factor $1/\rho$. By (iv), $\|\gamma\|_\Sigma\le\sd(P_Iy_i)+\|\go-\gamma\|_\Sigma+\{\|\go\|_\Sigma-\sd(P_Iy_i)\}$, where the last term is at most $\|\go\|_\Sigma$ and vanishes when $I$ contains the support of $\go$. For (ii) it suffices that $I$ contains the support of a vector $b$ for which $z_{i-1}^\top b$ is correlated with $z_{i-1}^\top\gamma$, because $\sd\{z_{i-1}^\top\gamma-P_I(z_{i-1}^\top\gamma)\}\le\min_{c\in\R}\|\gamma-cb\|_\Sigma$ by (iv). The scale of $b$ is irrelevant.
\end{remark}

\begin{lemmaA}[Bounds for $c(I)$]\label{r:lem:c}
For every non-empty $I$,
\begin{equation*}
 c(I)^2=\max_{e\in\{-1,1\}^I}e^\top\Sigma_I^{-1}e,\qquad
 \frac{|I|}{\max_{j\in I}\Sigma_{jj}}\ \le\ \operatorname{tr}(\Sigma_I^{-1})\ \le\ c(I)^2\ \le\ \cp(I)^2\ \le\ \frac{|I|}{\lambda_{\min}(\Sigma_I)} .
\end{equation*}
The same holds with $\hSig$ in place of $\Sigma$ when $\widehat\Sigma_I$ is positive definite. In
particular, $\hc(I)^2\ge|I|/\max_{j\in I}(\hSig)_{jj}$.
\end{lemmaA}
\begin{proof}
	For $b\in\R^I$ we have
	$\|b\|_1=\max_{e\in\{-1,1\}^I}e^\top b$. For a fixed sign vector
	$e$, the Cauchy--Schwarz inequality gives
	\begin{equation*}
		e^\top b=(\Sigma_I^{-1/2}e)^\top\Sigma_I^{1/2}b
		\le(e^\top\Sigma_I^{-1}e)^{1/2}\|b\|_{\Sigma_I},
	\end{equation*}
	with equality when $b$ is proportional to $\Sigma_I^{-1}e$.
	Taking the supremum over $\|b\|_{\Sigma_I}\le1$ and the maximum
	over $e$,
	\begin{equation*}
		c(I)^2=\max_{e\in\{-1,1\}^I}e^\top\Sigma_I^{-1}e.
	\end{equation*}
	A maximum over sign vectors is at least the average over
	independent uniform signs, so that
	\begin{equation*}
		c(I)^2\ge2^{-|I|}\sum_{e\in\{-1,1\}^I}e^\top\Sigma_I^{-1}e
		=\operatorname{tr}(\Sigma_I^{-1}).
	\end{equation*}
	For a unit coordinate vector $e_j$, $j\in I$, the Cauchy--Schwarz
	inequality gives
	\begin{equation*}
		1=(e_j^\top\Sigma_I^{1/2}\Sigma_I^{-1/2}e_j)^2
		\le\Sigma_{jj}(\Sigma_I^{-1})_{jj},
	\end{equation*}
	and hence
	\begin{equation*}
		\operatorname{tr}(\Sigma_I^{-1})
		\ge\sum_{j\in I}\frac1{\Sigma_{jj}}
		\ge\frac{|I|}{\max_{j\in I}\Sigma_{jj}}.
	\end{equation*}
	Finally, for every sign vector $e$,
	\begin{equation*}
		e^\top\Sigma_I^{-1}e\le\sum_{j,l\in I}|(\Sigma_I^{-1})_{jl}|,
		\qquad
		e^\top\Sigma_I^{-1}e\le\frac{\|e\|_2^2}{\lambda_{\min}(\Sigma_I)}
		=\frac{|I|}{\lambda_{\min}(\Sigma_I)},
	\end{equation*}
	so that $c(I)^2\le\cp(I)^2\le|I|/\lambda_{\min}(\Sigma_I)$. The
	argument uses only that $\Sigma_I$ is positive definite, and
	therefore applies to $\widehat\Sigma_I$.
\end{proof}

\begin{lemmaA}[Least squares on small sets]\label{r:lem:ols}
Let $K\ge1$ be an integer and suppose $K\maxnorm{\hSig-\Sigma}\le\kappa_1/2$. Then for every $I$
with $|I|\le K$,
\begin{align*}
 \big|\widehat\sigma_y(I)^2-\Var(P_Iy_i)\big|&\le\frac{2\Var(y_i)}{\kappa_1}K\maxnorm{\hSig-\Sigma}
   +\frac{4\,\sd(y_i)}{\sqrt{\kappa_1}}\sqrt K\,\|\widehat v-v\|_\infty+\frac2{\kappa_1}K\,\|\widehat v-v\|_\infty^2,\\
 \big|\hc(I)^2-\cp(I)^2\big|&\le\frac{2}{\kappa_1^2}K^{5/2}\maxnorm{\hSig-\Sigma}.
\end{align*}
Consequently, if $\maxnorm{\hSig-\Sigma}\to0$ and $\|\widehat v-v\|_\infty\to0$ in probability and $\sup_n\Var(y_i)<\infty$, then
$\sup_{|I|\le K}\{|\widehat\sigma_y(I)-\sd(P_Iy_i)|+|\hc(I)-\cp(I)|\}\to0$ in probability for every fixed $K$.
\end{lemmaA}
\begin{proof}
	Fix $I$ with $|I|\le K$ and put
	\begin{equation*}
		E=\widehat\Sigma_I-\Sigma_I,\qquad
		\delta=\widehat v_I-v_I,\qquad
		u=\Sigma_I^{-1}v_I=\go_I.
	\end{equation*}
	Since $E$ has at most $K$ rows and columns and $\delta$ at most
	$K$ entries,
	\begin{equation*}
		\opnorm{E}\le K\maxnorm{\hSig-\Sigma}\le\frac{\kappa_1}2,
		\qquad
		\|\delta\|_2\le\sqrt K\,\|\widehat v-v\|_\infty.
	\end{equation*}
	By Assumption~\ref{ass:design}\textup{(i)} and Weyl's inequality,
	\begin{equation*}
		\lambda_{\min}(\Sigma_I)\ge\kappa_1,\qquad
		\lambda_{\min}(\widehat\Sigma_I)\ge\frac{\kappa_1}2,\qquad
		\opnorm{\widehat\Sigma_I^{-1}}\le\frac2{\kappa_1}.
	\end{equation*}
	Moreover,
	\begin{equation*}
		\|u\|_2\le\frac{\|u\|_{\Sigma_I}}{\sqrt{\kappa_1}}
		=\frac{\sd(P_Iy_i)}{\sqrt{\kappa_1}}
		\le\frac{\sd(y_i)}{\sqrt{\kappa_1}},
	\end{equation*}
	and, since
	\begin{equation*}
		\widehat\Sigma_I^{-1}v_I=\widehat\Sigma_I^{-1}\Sigma_Iu
		=u-\widehat\Sigma_I^{-1}Eu,
	\end{equation*}
	we have
	\begin{equation*}
		\|\widehat\Sigma_I^{-1}v_I\|_2
		\le\|u\|_2+\opnorm{\widehat\Sigma_I^{-1}}\opnorm{E}\|u\|_2
		\le2\|u\|_2.
	\end{equation*}
	Since
	\begin{equation*}
		\widehat\Sigma_I^{-1}-\Sigma_I^{-1}
		=-\widehat\Sigma_I^{-1}E\Sigma_I^{-1},
	\end{equation*}
	we obtain the decomposition
	\begin{equation*}
		\begin{aligned}
			\widehat\sigma_y(I)^2-\Var(P_Iy_i)
			&=\widehat v_I^\top\widehat\Sigma_I^{-1}\widehat v_I
			-v_I^\top\Sigma_I^{-1}v_I\\
			&=-(\widehat\Sigma_I^{-1}v_I)^\top Eu
			+2\delta^\top\widehat\Sigma_I^{-1}v_I
			+\delta^\top\widehat\Sigma_I^{-1}\delta.
		\end{aligned}
	\end{equation*}
	The three terms satisfy
	\begin{equation*}
		\begin{aligned}
			|(\widehat\Sigma_I^{-1}v_I)^\top Eu|
			&\le2\|u\|_2^2K\maxnorm{\hSig-\Sigma}
			\le\frac{2\Var(y_i)}{\kappa_1}K\maxnorm{\hSig-\Sigma},\\
			|2\delta^\top\widehat\Sigma_I^{-1}v_I|
			&\le4\|u\|_2\sqrt K\,\|\widehat v-v\|_\infty
			\le\frac{4\,\sd(y_i)}{\sqrt{\kappa_1}}
			\sqrt K\,\|\widehat v-v\|_\infty,\\
			\delta^\top\widehat\Sigma_I^{-1}\delta
			&\le\frac2{\kappa_1}K\|\widehat v-v\|_\infty^2,
		\end{aligned}
	\end{equation*}
	which proves the first inequality. For the second, the same
	identity gives
	\begin{equation*}
		\opnorm{\widehat\Sigma_I^{-1}-\Sigma_I^{-1}}
		\le\opnorm{\widehat\Sigma_I^{-1}}\opnorm{E}
		\opnorm{\Sigma_I^{-1}}
		\le\frac{2K}{\kappa_1^2}\maxnorm{\hSig-\Sigma}.
	\end{equation*}
	The sum of the absolute entries of a $K\times K$ matrix is at
	most $K^{3/2}$ times its operator norm, so that
	\begin{equation*}
		\Big|\sum_{j,l\in I}|(\widehat\Sigma_I^{-1})_{jl}|
		-\sum_{j,l\in I}|(\Sigma_I^{-1})_{jl}|\Big|
		\le\frac{2K^{5/2}}{\kappa_1^2}\maxnorm{\hSig-\Sigma},
	\end{equation*}
	and, by Weyl's inequality,
	\begin{equation*}
		\left|\frac{|I|}{\lambda_{\min}(\widehat\Sigma_I)}
		-\frac{|I|}{\lambda_{\min}(\Sigma_I)}\right|
		\le\frac{K\opnorm{E}}
		{\lambda_{\min}(\widehat\Sigma_I)\lambda_{\min}(\Sigma_I)}
		\le\frac{2K^2}{\kappa_1^2}\maxnorm{\hSig-\Sigma}.
	\end{equation*}
	Since
	\begin{equation*}
		|\min(x,y)-\min(x',y')|\le|x-x'|\vee|y-y'|,
	\end{equation*}
	the last two displays prove the second inequality.

	For the last assertion, both bounds hold uniformly over $|I|\le
	K$ on $\{K\maxnorm{\hSig-\Sigma}\le\kappa_1/2\}$, an event of
	probability tending to one. Since
	\begin{equation*}
		|x-y|\le|x^2-y^2|^{1/2}\quad(x,y\ge0),\qquad
		\cp(I)^2\ge\frac1{\bar\sigma_z^2},
	\end{equation*}
	the latter by Lemma~\ref{r:lem:c},
	\begin{equation*}
		|\widehat\sigma_y(I)-\sd(P_Iy_i)|
		\le\big|\widehat\sigma_y(I)^2-\Var(P_Iy_i)\big|^{1/2},
		\qquad
		|\hc(I)-\cp(I)|\le\bar\sigma_z\big|\hc(I)^2-\cp(I)^2\big|,
	\end{equation*}
	and the right-hand sides tend to zero in probability, uniformly over
	$|I|\le K$, because $\sup_n\Var(y_i)<\infty$.
\end{proof}

\subsubsection*{Proof of Theorem~\ref{r:thm:R}}
\begin{proof}
	Put
	\begin{equation*}
		\begin{gathered}
			\Delta_n=\sup_{|I|\le2p_1}\big\{|\widehat\sigma_y(I)
			-\sd(P_Iy_i)|+|\hc(I)-\cp(I)|\big\},\\
			\Omega_n=\big\{|\supp(\widetilde\gamma)|
			\vee|\supp(\widetilde\gamma^{\circ})|\le p_1\big\}.
		\end{gathered}
	\end{equation*}
	By Lemma~\ref{r:lem:ols} with $K=2p_1$ and
	Assumption~\ref{ass:radius}\textup{(ii)}--\textup{(iii)},
	\begin{equation*}
		\Delta_n\pto0,\qquad\Prob(\Omega_n)\to1,\qquad
		p_0\le|\hS|\le2p_1\quad\text{on }\Omega_n.
	\end{equation*}
	On $\Omega_n$, Lemma~\ref{r:lem:c} and
	Assumption~\ref{ass:design}\textup{(i)} give
	\begin{equation}\label{r:eq:cbounds}
		(p_0/\bar\sigma_z^2)^{1/2}\le c(\hS)\le\cp(\hS)
		\le(2p_1/\kappa_1)^{1/2},\qquad
		\sd(P_{\hS}y_i)\le\sd(y_i).
	\end{equation}

	We first prove that $\Prob(\|\gamma\|_1\le\hR)\to1$, which is
	trivial if $\gamma=0$. Let $\gamma\ne0$. On
	$\Omega_n\cap\{\Delta_n\le\min\{(p_0/\bar\sigma_z^2)^{1/2},
	\bar\sigma_g\}\}$, the
	definition of $\Delta_n$ and \eqref{r:eq:cbounds} give
	\begin{equation}\label{r:eq:Rlower}
		\begin{aligned}
			\hR=\hc(\hS)\{\widehat\sigma_y(\hS)+\bar\sigma_g\}
			&\ge\{\cp(\hS)-\Delta_n\}
			\{\sd(P_{\hS}y_i)+\bar\sigma_g-\Delta_n\}\\
			&\ge\cp(\hS)\{\sd(P_{\hS}y_i)+\bar\sigma_g\}
			-\{(2p_1/\kappa_1)^{1/2}+\sd(y_i)+\bar\sigma_g\}\Delta_n.
		\end{aligned}
	\end{equation}
	It therefore suffices to show that, with probability tending to
	one,
	\begin{equation}\label{r:eq:target}
		\|\gamma\|_1\le\cp(\hS)\{\sd(P_{\hS}y_i)+\bar\sigma_g\}
		-(p_0/\bar\sigma_z^2)^{1/2}\delta_g+o_p(1).
	\end{equation}

	Under \textup{(iv)(a)}, the support of $\widetilde\gamma^{\circ}$
	is contained in $\widetilde S^{\circ}\subseteq\hS$.
	Lemma~\ref{r:lem:subset}\textup{(iv)} with $b=\widetilde\gamma^{\circ}$ and
	Assumption~\ref{ass:radius}\textup{(i)} give
	\begin{equation*}
		\|\gamma\|_\Sigma
		\le\sd(P_{\hS}y_i)+\|\go-\gamma\|_\Sigma
		+\|\go-\widetilde\gamma^{\circ}\|_\Sigma
		\le\sd(P_{\hS}y_i)+\bar\sigma_g-\delta_g+o_p(1).
	\end{equation*}
	By \textup{(iv)(a)} and \eqref{r:eq:cbounds},
	\begin{equation*}
		(s/\kappa_1)^{1/2}\le(p_0/\bar\sigma_z^2)^{1/2}\le\cp(\hS),
	\end{equation*}
	so that \eqref{eq:radius-l1} yields
	\begin{equation*}
		\begin{aligned}
			\|\gamma\|_1
			&\le(s/\kappa_1)^{1/2}
			\{\sd(P_{\hS}y_i)+\bar\sigma_g-\delta_g\}+o_p(1)\\
			&\le\cp(\hS)\{\sd(P_{\hS}y_i)+\bar\sigma_g\}
			-(p_0/\bar\sigma_z^2)^{1/2}\delta_g+o_p(1).
		\end{aligned}
	\end{equation*}

	Under \textup{(iv)(b)}, the support of $\widetilde\gamma$ is
	contained in $\widetilde S\subseteq\hS$.
	Lemma~\ref{r:lem:subset}\textup{(iv)} with $b=\widetilde\gamma$ gives, with
	probability tending to one,
	\begin{equation*}
		\sd\{z_{i-1}^\top\gamma-P_{\hS}(z_{i-1}^\top\gamma)\}
		\le\|\gamma-\widetilde\gamma\|_\Sigma
		\le\varrho\|\gamma\|_\Sigma,
	\end{equation*}
	and hence, by the Pythagorean theorem,
	\begin{equation*}
		\sd\{P_{\hS}(z_{i-1}^\top\gamma)\}
		\ge(1-\varrho^2)^{1/2}\|\gamma\|_\Sigma.
	\end{equation*}
	Lemma~\ref{r:lem:subset}\textup{(i)--(ii)} and
	Assumption~\ref{ass:radius}\textup{(i)} then give
	\begin{equation*}
		(1-\varrho^2)^{1/2}\|\gamma\|_\Sigma
		\le\sd(P_{\hS}y_i)+\sd(P_{\hS}\log g_i)
		\le\sd(P_{\hS}y_i)+\bar\sigma_g-\delta_g.
	\end{equation*}
	By \textup{(iv)(b)} and \eqref{r:eq:cbounds},
	\begin{equation*}
		\{s/(\kappa_1(1-\varrho^2))\}^{1/2}
		\le(p_0/\bar\sigma_z^2)^{1/2}\le\cp(\hS),
	\end{equation*}
	so that
	\begin{equation*}
		\begin{aligned}
			\|\gamma\|_1
			&\le\{s/(\kappa_1(1-\varrho^2))\}^{1/2}
			\{\sd(P_{\hS}y_i)+\bar\sigma_g-\delta_g\}\\
			&\le\cp(\hS)\{\sd(P_{\hS}y_i)+\bar\sigma_g\}
			-(p_0/\bar\sigma_z^2)^{1/2}\delta_g.
		\end{aligned}
	\end{equation*}

	Under \textup{(iv)(c)}, Lemma~\ref{r:lem:subset}\textup{(iii)} and (i),
	Assumption~\ref{ass:radius}\textup{(i)} and \eqref{r:eq:cbounds}
	give, with probability tending to one,
	\begin{equation*}
		\begin{aligned}
			\|\gamma\|_1
			&\le c(\hS)\{\sd(P_{\hS}y_i)+\sd(P_{\hS}\log g_i)\}
			\le\cp(\hS)\{\sd(P_{\hS}y_i)+\bar\sigma_g-\delta_g\}\\
			&\le\cp(\hS)\{\sd(P_{\hS}y_i)+\bar\sigma_g\}
			-(p_0/\bar\sigma_z^2)^{1/2}\delta_g.
		\end{aligned}
	\end{equation*}
	This proves \eqref{r:eq:target} in all three cases. Since
	$\Delta_n\pto0$ and $\delta_g>0$, \eqref{r:eq:Rlower} and
	\eqref{r:eq:target} give
	\begin{equation*}
		\Prob(\|\gamma\|_1\le\hR)\to1.
	\end{equation*}
	It remains to prove that $\Prob(\hR\le\bar R)\to1$. On
	$\Omega_n$, least-squares fitted values have mean square at most
	that of the response, and Weyl's inequality gives
	\begin{equation*}
		\widehat\sigma_y(\hS)\le\widehat s_y,\qquad
		\hc(\hS)^2\le\frac{|\hS|}{\lambda_{\min}(\widehat\Sigma_{\hS})}
		\le\frac{2p_1}{\kappa_1-2p_1\maxnorm{\hSig-\Sigma}},
	\end{equation*}
	and Assumption~\ref{ass:radius}\textup{(ii)} gives
	\begin{equation*}
		\hR\le(2p_1/\kappa_1)^{1/2}\{\sd(y_i)+\bar\sigma_g\}+o_p(1).
	\end{equation*}
	Since
	$\bar R>(2p_1/\kappa_1)^{1/2}\{\sup_n\sd(y_i)+\bar\sigma_g\}$, it
	follows that $\Prob(\hR\le\bar R)\to1$.
\end{proof}

\subsubsection*{Proof of Corollary~\ref{r:cor:proc2}}
\begin{proof}
	Let $\Ncal$ and $\Ecal_n$ be defined with $c_\gamma=2\bar R$. By
	Theorem~\ref{r:thm:R} and
	Proposition~\ref{prop:uniform-estimation},
	\begin{equation*}
		\Prob(\Omega_n)\to1,\qquad
		\Omega_n=\{\|\gamma\|_1\le\hR\le\bar R\}\cap\Ecal_n.
	\end{equation*}
	On $\Omega_n$, the iterates of Procedure~2 with $R=\hR$ satisfy,
	for every $k\ge0$,
	\begin{equation*}
		\|\gamma\|_1\le\hR,\qquad
		\|\hgam^{[k]}-\gamma\|_1\le2\hR\le2\bar R=c_\gamma,\qquad
		(\hth^{[k]},\hgam^{[k]})\in\Ncal.
	\end{equation*}
	The proof of Theorem~\ref{thm:proc2} uses the radius only
	through these three properties. It therefore gives
	\eqref{eq:pathrate}--\eqref{eq:thetapath} on $\Omega_n$, with
	$\bar R$ in place of $R$ in $\omega_n$ and $F_n$, and
	\eqref{eq:reported} follows as in the proof of
	Corollary~\ref{cor:rate}.
\end{proof}

\subsubsection{Sufficient conditions for Assumption~\ref{ass:radius}\textup{(iv)}}
\begin{lemmaA}[Slow rate for the projection slope]\label{r:lem:slow}
Let $e^\circ_i=y_i-\E y_i-z_{i-1}^\top\go$ denote the error of the population linear projection of $y_i$ on $z_{i-1}$, and $\bar e^\circ=n^{-1}\sum_ie^\circ_i$. Suppose $\|\go\|_1\le R^\circ$ and
\begin{equation*}
 \Big\|\frac1n\sum_iz_{i-1}(e^\circ_i-\bar e^\circ)\Big\|_\infty\le\frac{\lambda_n^{\circ}}2 .
\end{equation*}
Then $\|\widetilde\gamma^{\circ}\|_1\le3R^\circ$ and
$\|\widetilde\gamma^{\circ}-\go\|_\Sigma^2\le3\lambda_n^{\circ}R^\circ+16\{\maxnorm{\hSig-\Sigma}+\|\bar z\|_\infty^2\}(R^\circ)^2$. Consequently, $\|\widetilde\gamma^{\circ}-\go\|_\Sigma\to0$ in probability if $R^\circ$ is bounded, $\lambda_n^{\circ}\to0$, $\maxnorm{\hSig-\Sigma}$ and $\|\bar z\|_\infty$ tend to zero in probability and the event in the display has probability tending to one.
\end{lemmaA}
\begin{proof}
	Put
	\begin{equation*}
		\Delta=\widetilde\gamma^{\circ}-\go,\qquad
		Q=\Delta^\top\hSig\Delta-(\bar z^\top\Delta)^2.
	\end{equation*}
	Since $y_i=\E y_i+z_{i-1}^\top\go+e^\circ_i$,
	Lemma~\ref{lem:oracle} applies with $y_i^*=y_i$, $b_0=\E y_i$,
	$\go$ in place of $\gamma$, $\xi_i^*=e^\circ_i$ and
	$\lambda=\lambda_n^{\circ}$. By \eqref{eq:intercept} and the
	assumption on $\lambda_n^{\circ}$,
	\begin{equation*}
		\begin{aligned}
			0\le\tfrac12Q
			&\le\Delta^\top\frac1n\sum_iz_{i-1}(e^\circ_i-\bar e^\circ)
			+\lambda_n^{\circ}(\|\go\|_1-\|\widetilde\gamma^{\circ}\|_1)\\
			&\le\tfrac12\lambda_n^{\circ}\|\Delta\|_1
			+\lambda_n^{\circ}(\|\go\|_1-\|\widetilde\gamma^{\circ}\|_1).
		\end{aligned}
	\end{equation*}
	Since
	$\|\Delta\|_1\le\|\widetilde\gamma^{\circ}\|_1+\|\go\|_1$, it
	follows that
	\begin{equation*}
		0\le\tfrac12Q\le\tfrac32\lambda_n^{\circ}\|\go\|_1
		-\tfrac12\lambda_n^{\circ}\|\widetilde\gamma^{\circ}\|_1.
	\end{equation*}
	Consequently,
	\begin{equation*}
		\|\widetilde\gamma^{\circ}\|_1\le3\|\go\|_1\le3R^\circ,\qquad
		Q\le3\lambda_n^{\circ}R^\circ,\qquad
		\|\Delta\|_1\le4R^\circ.
	\end{equation*}
	Finally, by H\"older's inequality,
	\begin{equation*}
		\begin{aligned}
			\|\widetilde\gamma^{\circ}-\go\|_\Sigma^2
			=\Delta^\top\Sigma\Delta
			&=Q+(\bar z^\top\Delta)^2-\Delta^\top(\hSig-\Sigma)\Delta\\
			&\le Q+\{\maxnorm{\hSig-\Sigma}+\|\bar z\|_\infty^2\}
			\|\Delta\|_1^2\\
			&\le3\lambda_n^{\circ}R^\circ
			+16\{\maxnorm{\hSig-\Sigma}+\|\bar z\|_\infty^2\}(R^\circ)^2.
		\end{aligned}
	\end{equation*}
	The last assertion follows, because the right-hand side tends to
	zero in probability under the stated conditions.
\end{proof}

\begin{remark}\label{r:rem:S1}
Lemma~\ref{r:lem:slow} is the slow-rate bound for the LASSO. It requires neither sparsity of $\go$ nor a restricted eigenvalue condition, and it does not involve the constant $\chi$ of Assumption~\ref{ass:feedback}. It requires $\|\go\|_1$ to be bounded. The error $e^\circ_i$ is not a martingale difference sequence, because it contains the part of $\log g_i$ that is not linearly explained by $z_{i-1}$. The condition on $\lambda_n^{\circ}$ can be verified with the inequality of Lemma~\ref{lem:fuknagaev}.
\end{remark}

\begin{propositionA}[First iterate of Procedure~2]\label{r:prop:firststep}
Suppose the assumptions of Theorem~\ref{thm:proc2} hold with a fixed radius $R_0\ge\|\gamma\|_1$, and let
$\hgam^{[1]}$ be the first $\gamma$-step of Procedure~2 computed with that radius. On $\Ecal_n$,
\begin{equation*}
 \|\hgam^{[1]}-\gamma\|_\Sigma\le\chi\,\|\gamma\|_\Sigma+\sqrt{\kappa_1}\,B_n+2R_0\,d_{\Sigma,n}^{1/2},
\end{equation*}
with $\chi$ of Assumption~\ref{ass:feedback}, $B_n$ of Theorem~\ref{thm:proc2} and the tolerance $d_{\Sigma,n}$
of \eqref{eq:gram-event}. Consequently, if $\chi\le\chi_0<1$, $B_n\to0$ in probability,
$d_{\Sigma,n}\to0$ and $\|\gamma\|_\Sigma$ is bounded away from zero, then Assumption~\ref{ass:radius}\textup{(iv)(b)} holds with $\hgam^{[1]}$ in place of $\widetilde\gamma$, for every $\varrho\in(\chi_0,1)$ and every $p_0\ge s\bar\sigma_z^2/\{\kappa_1(1-\varrho^2)\}$.
\end{propositionA}
\begin{proof}
	Put $\Delta=\hgam^{[1]}-\gamma$, $e_1=\|\Delta\|_2$ and
	$e_0=\|\gamma\|_2$. The bounds in the proof of
	Theorem~\ref{thm:proc2} for $k=1$, without the lower bound for
	$\tfrac12\Delta^\top\hSig\Delta$, give on $\Ecal_n$
	\begin{equation*}
		\tfrac12\Delta^\top\hSig\Delta
		+(\lambda_n-\omega_n)\|\Delta_{S^c}\|_1
		\le(\lambda_n+\omega_n)\|\Delta_S\|_1+(\beta e_0+F_n)e_1.
	\end{equation*}
	Since $\omega_n\le\lambda_n/\alpha$, $1+\alpha^{-1}=\sqrt2$ and
	$\|\Delta_S\|_1\le\sqrt se_1$, and since
	$\beta=\chi\kappa_2$ and
	$\kappa_2 B_n=\sqrt2\sqrt s\lambda_n+F_n$,
	\begin{equation*}
		\tfrac12\Delta^\top\hSig\Delta
		\le\{\sqrt2\sqrt s\lambda_n+\beta e_0+F_n\}e_1
		=\kappa_2(\chi e_0+B_n)e_1
		\le\kappa_2(\chi e_0+B_n)^2,
	\end{equation*}
	where the last inequality follows from \eqref{eq:pathrate} with
	$k=1$. By Assumption~\ref{ass:design}\textup{(i)},
	$\sqrt{\kappa_1}e_0\le\|\gamma\|_\Sigma$, and
	$2\kappa_2=\kappa_1$, so that
	\begin{equation*}
		(\Delta^\top\hSig\Delta)^{1/2}
		\le\sqrt{\kappa_1}(\chi e_0+B_n)
		\le\chi\|\gamma\|_\Sigma+\sqrt{\kappa_1}B_n.
	\end{equation*}
	By \eqref{eq:gram-event} and $\|\Delta\|_1\le2R_0$,
	\begin{equation*}
		\|\hgam^{[1]}-\gamma\|_\Sigma
		=(\Delta^\top\Sigma\Delta)^{1/2}
		\le(\Delta^\top\hSig\Delta)^{1/2}
		+d_{\Sigma,n}^{1/2}\|\Delta\|_1
		\le\chi\|\gamma\|_\Sigma+\sqrt{\kappa_1}B_n
		+2R_0d_{\Sigma,n}^{1/2},
	\end{equation*}
	which is the first assertion. For the second, let
	$\varrho\in(\chi_0,1)$. Under the stated conditions,
	\begin{equation*}
		\sqrt{\kappa_1}B_n+2R_0d_{\Sigma,n}^{1/2}=o_p(1),\qquad
		(\varrho-\chi_0)\|\gamma\|_\Sigma\ge c>0,
	\end{equation*}
	and $\Prob(\Ecal_n)\to1$ by
	Proposition~\ref{prop:uniform-estimation}. Hence
	\begin{equation*}
		\Prob\{\|\hgam^{[1]}-\gamma\|_\Sigma
		\le\varrho\|\gamma\|_\Sigma\}\to1,
	\end{equation*}
	which is the first part of
	Assumption~\ref{ass:radius}\textup{(iv)(b)}.
\end{proof}

\begin{remark}\label{r:rem:S2}
The slope $\widetilde\gamma$ of Procedure~3 is computed without the constraint and coincides with $\hgam^{[1]}$ of Proposition~\ref{r:prop:firststep} on the event $\{\|\widetilde\gamma\|_1\le R_0\}$. Alternatively, $\widetilde\gamma$ can be computed under the constraint with the radius of Proposition~\ref{r:prop:crude}, which does not require a preliminary regression. Proposition~\ref{r:prop:firststep} then applies directly. Assumption~\ref{ass:radius}\textup{(iv)(b)} is used in the proof of Theorem~\ref{r:thm:R} only through Lemma~\ref{r:lem:subset}\textup{(iv)}, which can be applied with any multiple of $\widetilde\gamma$. It can therefore be replaced by the requirement that the correlation between $z_{i-1}^\top\widetilde\gamma$ and $z_{i-1}^\top\gamma$ is at least $(1-\varrho^2)^{1/2}$ with probability tending to one.
\end{remark}

\begin{lemmaA}[Screening by the largest coefficients]\label{r:lem:topk}
Let $b\in\R^p$ with $\|b-\gamma\|_2\le e$, let
$\gamma_{\min}=\min_{j\in\supp(\gamma)}|\gamma_j|>e$ and let $p_0$ satisfy
$(p_0-s)(\gamma_{\min}-e)^2\ge e^2$. Then every set of $p_0$ indices with the largest
$|b_j|$ contains $\supp(\gamma)$.
\end{lemmaA}
\begin{proof}
	Let $I$ be a set of $p_0$ indices with the largest $|b_j|$,
	suppose that $j_0\in\supp(\gamma)\setminus I$, and put
	$I_0=I\setminus\supp(\gamma)$. Then
	\begin{equation*}
		\min_{l\in I}|b_l|\ge|b_{j_0}|
		\ge|\gamma_{j_0}|-|b_{j_0}-\gamma_{j_0}|
		\ge\gamma_{\min}-e>0,\qquad
		|I_0|\ge p_0-s+1,\qquad
		\gamma_l=0\quad(l\in I_0),
	\end{equation*}
	and therefore
	\begin{equation*}
		e^2\ge\|b-\gamma\|_2^2\ge\sum_{l\in I_0}b_l^2
		\ge(p_0-s+1)(\gamma_{\min}-e)^2
		>(p_0-s)(\gamma_{\min}-e)^2\ge e^2,
	\end{equation*}
	which is a contradiction.
\end{proof}
By \eqref{eq:pathrate}, the first iterate of Procedure~2 with a fixed radius satisfies $\|\hgam^{[1]}-\gamma\|_2\le\chi_0\|\gamma\|_2+B_n$ on $\Ecal_n$. Lemma~\ref{r:lem:topk} with $e=\chi_0\|\gamma\|_2+B_n$ therefore yields Assumption~\ref{ass:radius}\textup{(iv)(c)} if $\gamma_{\min}\ge\{1+(p_0-s)^{-1/2}\}(\chi_0\|\gamma\|_2+B_n)$. This requires the error of the first iterate to be smaller than the smallest non-zero coefficient, which is restrictive. Conditions \textup{(iv)(a)} and \textup{(iv)(b)} do not require it.

\subsubsection{Remarks on Procedure~3}
\begin{propositionA}[A radius without screening]\label{r:prop:crude}
Suppose Assumption~\ref{ass:radius}\textup{(i)} holds and $\widehat s_y\to\sd(y_i)$ in probability. Then
$\|\gamma\|_1\le(s/\kappa_1)^{1/2}\{\sd(y_i)+\|\go-\gamma\|_\Sigma\}$, and for every $\bar s\ge s$,
\begin{equation*}
 \Prob\big\{\|\gamma\|_1\le(\bar s/\kappa_1)^{1/2}(\widehat s_y+\bar\sigma_g)\big\}\to1 .
\end{equation*}
If $p_0\ge s\bar\sigma_z^2/\kappa_1$ and $\maxnorm{\hSig-\Sigma}\to0$ in probability, the same holds for
$\{p_0/\max_j(\hSig)_{jj}\}^{1/2}(\widehat s_y+\bar\sigma_g)$.
\end{propositionA}
\begin{proof}
	By Lemma~\ref{r:lem:proj}\textup{(iii)--(iv)} and
	Assumption~\ref{ass:radius}\textup{(i)},
	\begin{equation*}
		\|\gamma\|_\Sigma\le\|\go\|_\Sigma+\|\go-\gamma\|_\Sigma
		\le\sd(y_i)+\|\go-\gamma\|_\Sigma
		\le\sd(y_i)+\bar\sigma_g-\delta_g.
	\end{equation*}
	By \eqref{eq:radius-l1}, for every $\bar s\ge s$,
	\begin{equation*}
		\|\gamma\|_1\le(s/\kappa_1)^{1/2}
		\{\sd(y_i)+\|\go-\gamma\|_\Sigma\}
		\le(\bar s/\kappa_1)^{1/2}\{\sd(y_i)+\bar\sigma_g-\delta_g\}.
	\end{equation*}
	Since $\widehat s_y-\sd(y_i)\pto0$ and $\delta_g>0$,
	\begin{equation*}
		\Prob\{\sd(y_i)-\delta_g\le\widehat s_y\}\to1,
	\end{equation*}
	which proves the second assertion. For the last assertion, if
	$p_0\ge s\bar\sigma_z^2/\kappa_1$, the same argument gives
	\begin{equation*}
		\|\gamma\|_1\le(p_0/\bar\sigma_z^2)^{1/2}
		\{\sd(y_i)+\bar\sigma_g-\delta_g\},
	\end{equation*}
	and
	\begin{equation*}
		\max_j(\hSig)_{jj}\le\bar\sigma_z^2+\maxnorm{\hSig-\Sigma}
		=\bar\sigma_z^2+o_p(1),
	\end{equation*}
	so that
	\begin{equation*}
		\{p_0/\max_j(\hSig)_{jj}\}^{1/2}(\widehat s_y+\bar\sigma_g)
		\ge(p_0/\bar\sigma_z^2)^{1/2}\{\sd(y_i)+\bar\sigma_g\}-o_p(1).
	\end{equation*}
	Since $(p_0/\bar\sigma_z^2)^{1/2}\delta_g$ is bounded away from
	zero, the right-hand side exceeds the bound for $\|\gamma\|_1$
	with probability tending to one.
\end{proof}

\begin{remark}\label{r:rem:k}
Under Assumption~\ref{ass:radius}\textup{(iv)(a)} and \textup{(iv)(b)}, the integer $p_0$ has to exceed the number $s$ of active covariates multiplied by the ratio $\bar\sigma_z^2/\kappa_1$ of the largest variance to the smallest eigenvalue of $\Sigma$, and by $1/(1-\varrho^2)$ under \textup{(iv)(b)}. In \eqref{eq:radius-l1} the constant $\kappa_1$ can be replaced by the smallest eigenvalue of the covariance matrix of the active covariates. The integer $p_0$ plays the role of the bound $\bar s$ on the sparsity and of the constant $\kappa_1$ in Proposition~\ref{r:prop:crude}. By Lemma~\ref{r:lem:c}, the sample quantity $\hc(\hS)$ can be used in their place. Under \textup{(iv)(c)} no condition on $p_0$ is needed, because $\hc(\hS)$ then adapts to the covariance matrix of the selected covariates.
\end{remark}

\begin{remark}\label{r:rem:mult}
Under Assumption~\ref{ass:radius}\textup{(iv)(a)} and \textup{(iv)(b)}, the proof of Theorem~\ref{r:thm:R} uses $\hc(\hS)$ only through the bound $\hc(\hS)\ge\{p_0/\max_j(\hSig)_{jj}\}^{1/2}$. The conclusion of the theorem therefore holds for two smaller radii. The first is
$\max\{\hc(\widetilde S)(\widehat\sigma_y(\widetilde S)+\bar\sigma_g),\ \hc(\widetilde S^{\circ})(\widehat\sigma_y(\widetilde S^{\circ})+\bar\sigma_g)\}$, which is valid under \textup{(iv)(a)} through $\widetilde S^{\circ}$, under \textup{(iv)(b)} through $\widetilde S$, and under \textup{(iv)(c)} if one of the two sets contains $S$ with probability tending to one. The second is
$\{p_0/\max_j(\hSig)_{jj}\}^{1/2}(\widehat\sigma_y(\hS)+\bar\sigma_g)$, which is valid under \textup{(iv)(a)} and \textup{(iv)(b)}, and under \textup{(iv)(c)} if $p_0\ge s\bar\sigma_z^2/\kappa_1$.
\end{remark}

\begin{remark}\label{r:rem:logx}
The least-squares regression in Procedure~3 uses $y_i$ and not the adjusted response $\ty_i^{[1]}$. Since least squares is linear in the response, the slope for $y_i$ on a given set is the sum of the slopes for $\ty_i^{[1]}$ and for $\log g_i(\hth^{[0]},0)$. The bias of the regression of $\ty_i^{[1]}$ is the projection of $\log g_i-\log g_i(\hth^{[0]},0)$, for which the only bound available a priori is $\bar\sigma_g$ plus the standard deviation of the projection of $\log g_i(\hth^{[0]},0)$. The resulting radius is never smaller than \eqref{eq:Rhat}.
\end{remark}

\begin{remark}\label{r:rem:true}
Assumption~\ref{ass:radius}\textup{(i)} concerns the true parameter $\theta$ only. Since $\theta$ is unknown, the bounds in Sections~\ref{r:sec:Bgeneral} and~\ref{r:sec:Blaw} are stated as suprema over $K_\theta$, and each of them bounds $\|\go-\gamma\|_\Sigma$ for every value of $\theta$ in $K_\theta$.
\end{remark}

\subsubsection{Bounds for the omitted-state bias without assumptions on the innovation law}\label{r:sec:Bgeneral}
By Lemma~\ref{r:lem:proj}\textup{(ii)}, $\|\go-\gamma\|_\Sigma=\sd(P\log g_i)$ is the standard deviation of the linear projection of $\log g_i$ on $z_{i-1}$. We give two types of bounds. The first uses $\|\go-\gamma\|_\Sigma\le\sd(\log g_i)$ and does not restrict the dependence between the covariates and past innovations, which we refer to as feedback. The second applies when the covariates depend on the innovations only through the last $L$ of them. Recall that
$g_i=\theta_0+\Pi_ig_{i-1}$ with $\Pi_i=\theta_1\eta_{i-1}+\theta_2$, and write
\begin{equation*}
 \mg\eqdef\exp(\E\log\Pi_i).
\end{equation*}
By Assumption~\ref{ass:norm}\textup{(ii)}, $\E[\Pi_i\mid\Gcal_{i-2}]=\theta_1+\theta_2$, and by Jensen's
inequality $\theta_2\le\mg\le\theta_1+\theta_2$. For $t\in K_\theta$, $\mg(t)$ denotes the same
quantity with $t$ in place of $\theta$. Table~\ref{r:tab:B} summarises the bounds derived in this section and in Section~\ref{r:sec:Blaw}.

\begin{table}[ht]
\centering\small
\renewcommand{\arraystretch}{1.3}
\begin{tabular}{@{}llll@{}}
\toprule
Feedback & Innovation law & Bound for $\|\go-\gamma\|_\Sigma$ & Reference\\
\midrule
Arbitrary & unknown, $\bar m<1$ & $\arccosh\big[\{1+C_1/(1-\bar m)\}^{1/2}\big]$ & Prop.~\ref{r:prop:Bany}\\
Arbitrary & in $\Ccal$, $\bar m<1$ & right-hand side of \eqref{r:eq:BCany} & Prop.~\ref{r:prop:BC}\\
Arbitrary & known, i.i.d. & right-hand side of \eqref{r:eq:Bknown} & Props.~\ref{r:prop:Bknown}, \ref{r:prop:Bexp}\\
\addlinespace
Order $L$ & unknown & $\sqrt L\,\arccosh\big\{(1+1/\cl)^{1/2}\big\}$ & Prop.~\ref{r:prop:Bfm}\\
Order $L$ & in $\Ccal$ & $\sqrt L\,\arccosh\big[\{(1+\cl)e^{\cl}\Eone(\cl)\}^{1/2}\big]$ & Prop.~\ref{r:prop:BC}\\
Order $L$ & $\mathrm{Exp}(1)$ & $\sqrt L\,\sd\{\log(\eta_i+\cl)\}$, see \eqref{r:eq:varexp} & Prop.~\ref{r:prop:Bexp}\\
Order $L$ & known & $\sqrt L\,\sd\{\log(\eta_i+\cl)\}$ & Prop.~\ref{r:prop:Bknown}\\
\bottomrule
\end{tabular}
\caption{Upper bounds for the omitted-state bias $\|\go-\gamma\|_\Sigma$. Any $\bar\sigma_g$ larger than the bound satisfies Assumption~\ref{ass:radius}\textup{(i)}. Here $\bar m=\max_{t\in K_\theta}(t_1+t_2)$, $\cl=c_2/C_1$ with $C_1$ and $c_2$ as in \eqref{eq:compact}, $\Eone(x)=\int_x^\infty u^{-1}e^{-u}\,du$, and $\Ccal$ is the class of laws in Definition~\ref{r:def:C}. Feedback of order $L$ is defined in Definition~\ref{r:def:FL} and requires i.i.d.\ innovations. For exponential innovations and arbitrary feedback, the third row applies with the moments of Lemma~\ref{r:lem:expformulas}. When the law is unknown and $\bar m\ge1$, no bound is available for arbitrary feedback (Remark~\ref{r:rem:nolawfree}). When several rows apply, the smallest bound can be used.}\label{r:tab:B}
\end{table}

\paragraph{Arbitrary feedback.}

\begin{lemmaA}[Moments of the state]\label{r:lem:state}
The following hold.
\begin{enumerate}
\item[(i)] $\E\log(1-\theta_0/g_i)=\log\mg$.
\item[(ii)] $\theta_0\,\E(1/g_i)\le1-\mg$.
\item[(iii)] For every random variable $X>0$ with $\E X<\infty$ and $\E X^{-1}<\infty$,
      \begin{equation*}
      \Var(\log X)\le\arccosh^2\big\{(\E X\cdot\E X^{-1})^{1/2}\big\}.
      \end{equation*}
\item[(iv)] If $\theta_1+\theta_2<1$, then $\E g_i=\theta_0/(1-\theta_1-\theta_2)$ and
      \begin{equation*}
       \sd(\log g_i)\le\arccosh\Big\{\Big(\frac{1-\mg}{1-\theta_1-\theta_2}\Big)^{1/2}\Big\}
       \le\arccosh\Big\{\Big(\frac{1-\theta_2}{1-\theta_1-\theta_2}\Big)^{1/2}\Big\}.
      \end{equation*}
\end{enumerate}
\end{lemmaA}
\begin{proof}
	By the recursion \eqref{eq:acd},
	\begin{equation*}
		g_{i+1}-\theta_0=\theta_1\varepsilon_i+\theta_2g_i=\Pi_{i+1}g_i,
	\end{equation*}
	and taking logarithms,
	\begin{equation*}
		\log g_{i+1}+\log(1-\theta_0/g_{i+1})
		=\log\Pi_{i+1}+\log g_i.
	\end{equation*}
	Since $g_i\ge\theta_0/(1-\theta_2)$ and $\Pi_i\ge\theta_2$,
	\begin{equation*}
		\log\theta_2\le\log(1-\theta_0/g_i)\le0,\qquad
		\log\theta_2\le\log\Pi_i\le\Pi_i,
	\end{equation*}
	so that both variables are integrable, as is $\log g_i$ by
	Lemma~\ref{lem:moments}. Taking expectations, with $\E\log
	g_{i+1}=\E\log g_i$ by stationarity,
	\begin{equation*}
		\E\log(1-\theta_0/g_i)=\E\log\Pi_i=\log\mg,
	\end{equation*}
	which is (i). Jensen's inequality for the logarithm then gives
	\begin{equation*}
		\log\mg=\E\log(1-\theta_0/g_i)
		\le\log\{1-\theta_0\E(1/g_i)\},
	\end{equation*}
	which is (ii).

	For (iii), put
	\begin{equation*}
		M=(\E X\cdot\E X^{-1})^{1/2},\qquad
		c=\tfrac12\log(\E X/\E X^{-1}),\qquad U=\log X-c.
	\end{equation*}
	Then
	\begin{equation*}
		\E e^{U}=e^{-c}\E X=M,\qquad
		\E e^{-U}=e^{c}\E X^{-1}=M,\qquad\E\cosh U=M.
	\end{equation*}
	The function
	$u\mapsto\cosh(\sqrt u)=\sum_{j\ge0}u^j/(2j)!$ is convex and
	increasing on $[0,\infty)$. Jensen's inequality and
	$\E U^2\ge\Var(\log X)$ therefore give
	\begin{equation*}
		M=\E\cosh\big(\sqrt{U^2}\big)
		\ge\cosh\big\{(\E U^2)^{1/2}\big\}
		\ge\cosh\{\sd(\log X)\},
	\end{equation*}
	which is (iii).

	For (iv), iterating $g_i=\theta_0+\Pi_ig_{i-1}$ gives, for every
	$J\ge1$,
	\begin{equation*}
		g_i=\theta_0\sum_{j=0}^{J-1}\prod_{m=0}^{j-1}\Pi_{i-m}
		+\Big(\prod_{m=0}^{J-1}\Pi_{i-m}\Big)g_{i-J}.
	\end{equation*}
	By Assumption~\ref{ass:norm}\textup{(iii)} and the ergodic
	theorem, and since $g_{i-J}$ has the law of $g_i$,
	\begin{equation*}
		\frac1J\sum_{m=0}^{J-1}\log\Pi_{i-m}\to\log\mg<0
		\quad\text{almost surely,}\qquad
		\Big(\prod_{m=0}^{J-1}\Pi_{i-m}\Big)g_{i-J}\pto0.
	\end{equation*}
	The partial sums are increasing in $J$, and hence
	\begin{equation*}
		g_i=\theta_0\sum_{j\ge0}\prod_{m=0}^{j-1}\Pi_{i-m}
		\qquad\text{almost surely.}
	\end{equation*}
	By Assumption~\ref{ass:norm}\textup{(ii)},
	$\E[\Pi_{i-m}\mid\Gcal_{i-m-2}]=\theta_1+\theta_2$, and
	$\Pi_{i-m-1},\Pi_{i-m-2},\ldots$ are
	$\Gcal_{i-m-2}$-measurable. Conditioning successively on
	$\Gcal_{i-2},\Gcal_{i-3},\ldots$ and using monotone convergence,
	\begin{equation*}
		\E\prod_{m=0}^{j-1}\Pi_{i-m}=(\theta_1+\theta_2)^j,\qquad
		\E g_i=\frac{\theta_0}{1-\theta_1-\theta_2}.
	\end{equation*}
	Together with (ii),
	\begin{equation*}
		\E g_i\cdot\E g_i^{-1}
		\le\frac{1-\mg}{1-\theta_1-\theta_2},
	\end{equation*}
	and (iii) with $X=g_i$ gives the first bound in (iv). The second
	bound follows from $\mg\ge\theta_2$.
\end{proof}

\begin{propositionA}[Arbitrary feedback]\label{r:prop:Bany}
Suppose $t_1+t_2<1$ on $K_\theta$. Then
\begin{equation*}
 \|\go-\gamma\|_\Sigma\le\sd(\log g_i)\le\arccosh\Big[\sup_{t\in K_\theta}\Big\{\frac{1-t_2}{1-t_1-t_2}\Big\}^{1/2}\Big]
 \le\arccosh\Big[\Big\{1+\frac{C_1}{1-\bar m}\Big\}^{1/2}\Big],
\end{equation*}
with $C_1$ of \eqref{eq:compact} and $\bar m=\max_{t\in K_\theta}(t_1+t_2)$. Any $\bar\sigma_g$ larger
than the right-hand side satisfies Assumption~\ref{ass:radius}\textup{(i)}.
\end{propositionA}
\begin{proof}
	Since $\theta\in K_\theta$, Lemma~\ref{r:lem:proj}\textup{(ii)} and
	Lemma~\ref{r:lem:state}\textup{(iv)} give
	\begin{equation*}
		\|\go-\gamma\|_\Sigma\le\sd(\log g_i)
		\le\arccosh\Big\{\Big(\frac{1-\theta_2}
		{1-\theta_1-\theta_2}\Big)^{1/2}\Big\}
		\le\arccosh\Big[\sup_{t\in K_\theta}
		\Big\{\frac{1-t_2}{1-t_1-t_2}\Big\}^{1/2}\Big].
	\end{equation*}
	For $t\in K_\theta$ we have $t_1\le C_1$ and
	$t_1+t_2\le\bar m<1$, so that
	\begin{equation*}
		\frac{1-t_2}{1-t_1-t_2}=1+\frac{t_1}{1-t_1-t_2}
		\le1+\frac{C_1}{1-\bar m},
	\end{equation*}
	which proves the last inequality, because $\arccosh$ is
	increasing.
\end{proof}

\begin{remark}\label{r:rem:nolawfree}
The restriction to $t_1+t_2<1$ in Proposition~\ref{r:prop:Bany} comes from the mean of $g_i$, on which the bound of Lemma~\ref{r:lem:state}\textup{(iv)} rests. If $\theta_1+\theta_2\ge1$, the proof of that lemma gives $\E g_i=\theta_0\sum_{j\ge0}(\theta_1+\theta_2)^j=\infty$ under Assumption~\ref{ass:norm}\textup{(ii)}, so that Lemma~\ref{r:lem:state}\textup{(iii)} cannot be applied to $g_i$. For this case we have no bound on $\sd(\log g_i)$ that holds for every innovation law. When the law of the innovations is known, Lemma~\ref{r:lem:frac} covers the whole of $\Theta$. For $\theta_1+\theta_2\ge1$ its exponent $r$ has to be smaller than the tail index $\kappa_0$ of Section~\ref{sec:transformation}.
\end{remark}

\paragraph{Feedback of finite order.}

\begin{definitionA}\label{r:def:FL}
The feedback is of order $L\ge0$ if the innovations $\{\eta_i\}$ are i.i.d.\ and $z_{i-1}$ is measurable with respect to
$\sigma(\eta_{i-1},\dots,\eta_{i-L})\vee\mathcal A$, where $\mathcal A$ is a $\sigma$-field that is independent of
the innovation sequence.
\end{definitionA}
Thus the covariates may depend in an arbitrary way on the last $L$ innovations and on any source of randomness that is independent of the innovations. For $L=0$ the covariates are independent of the innovation sequence, so that \textup{(A1)} holds.

\begin{lemmaA}[Finite-memory bound]\label{r:lem:fm}
If the feedback is of order $L$,
\begin{equation*}
 \|\go-\gamma\|_\Sigma^2\le\Var\,\E(\log g_i\mid\eta_{i-1},\dots,\eta_{i-L})\le L\,\Var(\log\Pi_i)
 =L\,\Var\{\log(\eta_i+\theta_2/\theta_1)\}.
\end{equation*}
Moreover $c\mapsto\Var\{\log(\eta_i+c)\}$ is non-increasing on $(0,\infty)$.
\end{lemmaA}
\begin{proof}
	Let $\mathcal H=\sigma(\eta_{i-1},\dots,\eta_{i-L})\vee\mathcal A$.
	By Definition~\ref{r:def:FL}, $z_{i-1}$ is $\mathcal H$-measurable,
	so that
	\begin{equation*}
		\Cov(z_{i-1},\log g_i)
		=\Cov\{z_{i-1},\E(\log g_i\mid\mathcal H)\},\qquad
		P\log g_i=P\,\E(\log g_i\mid\mathcal H),
	\end{equation*}
	and Lemma~\ref{r:lem:proj}\textup{(ii)} gives
	\begin{equation*}
		\|\go-\gamma\|_\Sigma^2=\Var(P\log g_i)
		\le\Var\,\E(\log g_i\mid\mathcal H).
	\end{equation*}
	By the series representation in the proof of
	Lemma~\ref{r:lem:state}\textup{(iv)}, $\log g_i$ is a function of
	$\{\eta_j\}_{j<i}$, which is independent of $\mathcal A$. Hence
	\begin{equation*}
		\E(\log g_i\mid\mathcal H)
		=\E(\log g_i\mid\eta_{i-1},\dots,\eta_{i-L})
		\eqdef F(\eta_{i-1},\dots,\eta_{i-L}).
	\end{equation*}
	For $1\le j\le L$, let $F^{(j)}$ and $g_i^{(j)}$ denote $F$ and
	$g_i$ with $\eta_{i-j}$ replaced by an independent copy $\eta'$,
	so that
	\begin{equation*}
		F-F^{(j)}=\E(\log g_i-\log g_i^{(j)}\mid
		\eta_{i-1},\dots,\eta_{i-L},\eta').
	\end{equation*}
	The Efron--Stein inequality \citep{efronstein1981} and Jensen's
	inequality give
	\begin{equation*}
		\Var F\le\frac12\sum_{j=1}^L\E(F-F^{(j)})^2
		\le\frac12\sum_{j=1}^L\E(\log g_i-\log g_i^{(j)})^2.
	\end{equation*}
	Iterating the recursion $g_i=\theta_0+\Pi_ig_{i-1}$,
	\begin{equation*}
		g_i=A+D\,\Pi_{i-j+1},\qquad
		A=\theta_0\sum_{l=0}^{j-1}\prod_{m=0}^{l-1}\Pi_{i-m},\qquad
		D=\Big(\prod_{m=0}^{j-2}\Pi_{i-m}\Big)g_{i-j},
	\end{equation*}
	where $\Pi_{i-j+1}=\theta_1\eta_{i-j}+\theta_2$, and $A\ge\theta_0$
	and $D\ge0$ do not depend on $\eta_{i-j}$. The map
	$u\mapsto\log(A+De^{u})$ has derivative
	$De^u/(A+De^u)\in[0,1)$, so that, with
	$\Pi'=\theta_1\eta'+\theta_2$,
	\begin{equation*}
		|\log g_i-\log g_i^{(j)}|\le|\log\Pi_{i-j+1}-\log\Pi'|,
		\qquad
		\E(\log g_i-\log g_i^{(j)})^2\le2\Var(\log\Pi_i).
	\end{equation*}
	Summing over $j$ and using
	$\log\Pi_i=\log\theta_1+\log(\eta_{i-1}+\theta_2/\theta_1)$,
	\begin{equation*}
		\Var\,\E(\log g_i\mid\eta_{i-1},\dots,\eta_{i-L})
		\le L\,\Var(\log\Pi_i)
		=L\,\Var\{\log(\eta_i+\theta_2/\theta_1)\}.
	\end{equation*}
	Finally, for $c'>c>0$,
	\begin{equation*}
		\log(\eta_i+c')=\varphi\{\log(\eta_i+c)\},\qquad
		\varphi(u)=\log(e^u+c'-c),
	\end{equation*}
	and $\varphi$ is $1$-Lipschitz. A $1$-Lipschitz map does not
	increase the variance, which proves the last assertion.
\end{proof}

\begin{propositionA}[Feedback of finite order]\label{r:prop:Bfm}
If the feedback is of order $L$, with $\cl=c_2/C_1$ for the constants of \eqref{eq:compact},
\begin{equation*}
 \|\go-\gamma\|_\Sigma\le\sqrt L\,\sd\{\log(\eta_i+\cl)\}\le\sqrt L\,\arccosh\big\{(1+1/\cl)^{1/2}\big\}.
\end{equation*}
\end{propositionA}
\begin{proof}
	By \eqref{eq:compact}, $\theta_2/\theta_1\ge c_2/C_1=\cl$.
	Lemma~\ref{r:lem:fm}, including the monotonicity in its last
	assertion, gives
	\begin{equation*}
		\|\go-\gamma\|_\Sigma^2
		\le L\,\Var\{\log(\eta_i+\theta_2/\theta_1)\}
		\le L\,\Var\{\log(\eta_i+\cl)\}.
	\end{equation*}
	For $X=\eta_i+\cl$ we have $\E X=1+\cl$ and $\E X^{-1}\le1/\cl$,
	so that Lemma~\ref{r:lem:state}\textup{(iii)} gives
	\begin{equation*}
		\Var\{\log(\eta_i+\cl)\}
		\le\arccosh^2\big\{(1+1/\cl)^{1/2}\big\},
	\end{equation*}
	which proves the second bound.
\end{proof}

\subsubsection{Bounds for the omitted-state bias under assumptions on the innovation law}\label{r:sec:Blaw}
The bounds of Section~\ref{r:sec:Bgeneral} depend on the law of the innovations through $\E\log(t_1\eta_i+t_2)$ and $\E(t_1\eta_i+t_2)^r$, for arbitrary feedback, and through $\Var\{\log(\eta_i+c)\}$, for feedback of finite order. When these quantities are known, smaller bounds are obtained, and parameter sets $K_\theta$ containing points with $t_1+t_2\ge1$ are covered.

\paragraph{I.i.d.\ innovations with a known law.}

\begin{lemmaA}[Fractional moments]\label{r:lem:frac}
Suppose the innovations are i.i.d.\ and $0<r\le1$ satisfies $\varrho_r\eqdef\E\Pi_i^{\,r}<1$. Then
\begin{equation*}
 \sd(\log g_i)\le\frac1r\arccosh\Big\{\Big(\frac{C_r(1-\mg)}{1-\varrho_r}\Big)^{1/2}\Big\},\qquad
 C_r\eqdef\frac{1-\theta_2^{\,r}}{1-\theta_2}.
\end{equation*}
For $r=1$ and $\theta_1+\theta_2<1$ this is the first bound of Lemma~\ref{r:lem:state}\textup{(iv)}. If $\E\log\Pi_i<0$ and
$\E\Pi_i^{\,r_0}<\infty$ for some $r_0>0$, then $\varrho_r<1$ for all sufficiently small $r>0$.
\end{lemmaA}
\begin{proof}
	By the series representation in the proof of
	Lemma~\ref{r:lem:state}\textup{(iv)}, the inequality
	$(x+y)^r\le x^r+y^r$ for $x,y\ge0$ and the independence of the
	innovations,
	\begin{equation*}
		\E g_i^{\,r}
		\le\theta_0^{\,r}\sum_{j\ge0}\E\prod_{m=0}^{j-1}\Pi_{i-m}^{\,r}
		=\theta_0^{\,r}\sum_{j\ge0}\varrho_r^{\,j}<\infty.
	\end{equation*}
	Since $g_{i+1}-\theta_0=\Pi_{i+1}g_i$ and $\Pi_{i+1}$ is
	independent of $g_i$,
	\begin{equation*}
		\E(g_{i+1}-\theta_0)^r=\varrho_r\E g_i^{\,r}.
	\end{equation*}
	The function $x\mapsto(1-x)^r$ is concave and therefore lies
	above its chord on $[0,1-\theta_2]$, which contains
	$\theta_0/g_i$, that is,
	\begin{equation*}
		(1-x)^r\ge1-C_rx,\qquad0\le x\le1-\theta_2.
	\end{equation*}
	By stationarity,
	\begin{equation*}
		\varrho_r\E g_i^{\,r}
		=\E\{g_i^{\,r}(1-\theta_0/g_i)^r\}
		\ge\E g_i^{\,r}-C_r\theta_0\E g_i^{\,r-1},
	\end{equation*}
	and consequently
	\begin{equation*}
		(1-\varrho_r)\E g_i^{\,r}\le C_r\theta_0\E g_i^{\,r-1}.
	\end{equation*}
	Jensen's inequality gives
	\begin{equation*}
		\E g_i^{-(1-r)}\le(\E g_i^{-1})^{1-r},\qquad
		\E g_i^{-r}\le(\E g_i^{-1})^{r},\qquad
		\E g_i^{\,r-1}\cdot\E g_i^{-r}\le\E g_i^{-1}.
	\end{equation*}
	Together with Lemma~\ref{r:lem:state}\textup{(ii)},
	\begin{equation*}
		\E g_i^{\,r}\cdot\E g_i^{-r}
		\le\frac{C_r\theta_0\E g_i^{-1}}{1-\varrho_r}
		\le\frac{C_r(1-\mg)}{1-\varrho_r}.
	\end{equation*}
	Lemma~\ref{r:lem:state}\textup{(iii)} with $X=g_i^{\,r}$ then yields
	\begin{equation*}
		r\,\sd(\log g_i)
		\le\arccosh\big\{(\E g_i^{\,r}\cdot\E g_i^{-r})^{1/2}\big\}
		\le\arccosh\Big\{\Big(\frac{C_r(1-\mg)}{1-\varrho_r}
		\Big)^{1/2}\Big\},
	\end{equation*}
	which is the stated bound. Finally,
	\begin{equation*}
		\E\Pi_i^{\,0}=1,\qquad
		\frac{d}{dr}\E\Pi_i^{\,r}\Big|_{r=0+}=\E\log\Pi_i<0,
	\end{equation*}
	so that $\varrho_r<1$ for all sufficiently small $r>0$.
\end{proof}

\begin{propositionA}[Known law]\label{r:prop:Bknown}
Suppose the innovations are i.i.d.\ with a known law. For $t\in K_\theta$ let
$\mg(t)=\exp\E\log(t_1\eta_i+t_2)$, $\varrho_r(t)=\E(t_1\eta_i+t_2)^r$ and
$C_r(t)=(1-t_2^{\,r})/(1-t_2)$. Then, for any feedback allowed by \textup{(A2)},
\begin{equation}\label{r:eq:Bknown}
 \|\go-\gamma\|_\Sigma\le\sup_{t\in K_\theta}\ \min_{0<r\le1:\ \varrho_r(t)<1}\
 \frac1r\arccosh\Big\{\Big(\frac{C_r(t)\{1-\mg(t)\}}{1-\varrho_r(t)}\Big)^{1/2}\Big\},
\end{equation}
and if the feedback is of order $L$,
\begin{equation*}
 \|\go-\gamma\|_\Sigma\le\sqrt L\,\sd\{\log(\eta_i+\cl)\}.
\end{equation*}
\end{propositionA}
\begin{proof}
	Since $\theta\in K_\theta$, Lemma~\ref{r:lem:proj}\textup{(ii)} and
	Lemma~\ref{r:lem:frac}, applied with every $0<r\le1$ such that
	$\varrho_r(\theta)<1$, give
	\begin{equation*}
		\|\go-\gamma\|_\Sigma\le\sd(\log g_i)
		\le\min_{0<r\le1:\ \varrho_r(\theta)<1}\
		\frac1r\arccosh\Big\{\Big(
		\frac{C_r(\theta)\{1-\mg(\theta)\}}{1-\varrho_r(\theta)}
		\Big)^{1/2}\Big\},
	\end{equation*}
	which is at most the right-hand side of \eqref{r:eq:Bknown}. If
	the feedback is of order $L$, Lemma~\ref{r:lem:fm} and
	$\theta_2/\theta_1\ge\cl$ give
	\begin{equation*}
		\|\go-\gamma\|_\Sigma^2
		\le L\,\Var\{\log(\eta_i+\theta_2/\theta_1)\}
		\le L\,\Var\{\log(\eta_i+\cl)\}.
	\end{equation*}
\end{proof}

\paragraph{Exponential innovations.}

Let $\Eone(x)=\int_x^\infty u^{-1}e^{-u}\,du$ denote the exponential integral and, for $r>0$, $\Gamma(1+r,x)=\int_x^\infty u^{r}e^{-u}\,du$ the upper incomplete gamma function.

\begin{lemmaA}[Exponential moments]\label{r:lem:expformulas}
Let $\eta\sim\mathrm{Exp}(1)$, $t_1,t_2,c>0$, $r>0$ and $x=t_2/t_1$. Then
\begin{align}
 \E\log(t_1\eta+t_2)&=\log t_2+e^{x}\Eone(x), &
 \E(t_1\eta+t_2)^r&=t_1^{\,r}e^{x}\Gamma(1+r,x),\label{r:eq:expmom}\\
 \E\frac1{\eta+c}&=e^{c}\Eone(c), &
 \Var\{\log(\eta+c)\}&=2e^{c}\int_c^\infty\frac{\Eone(u)}u\,du-\{e^{c}\Eone(c)\}^2.\label{r:eq:varexp}
\end{align}
\end{lemmaA}
\begin{proof}
	For a measurable function $f$ for which the integrals exist, the
	substitution $u\mapsto u+x$ gives
	\begin{equation*}
		\E f(\eta+x)=\int_0^\infty f(u+x)e^{-u}\,du
		=e^x\int_x^\infty f(u)e^{-u}\,du.
	\end{equation*}
	With $f(u)=u^r$ and $f(u)=1/u$, respectively,
	\begin{equation*}
		\E(t_1\eta+t_2)^r=t_1^{\,r}\E(\eta+x)^r
		=t_1^{\,r}e^{x}\Gamma(1+r,x),\qquad
		\E\frac1{\eta+c}=e^{c}\Eone(c).
	\end{equation*}
	Integrating by parts,
	\begin{equation*}
		\int_x^\infty\log(u)e^{-u}\,du=e^{-x}\log x+\Eone(x),\qquad
		\int_c^\infty\log^2(u)e^{-u}\,du
		=e^{-c}\log^2c+2\int_c^\infty\frac{\log u}u\,e^{-u}\,du.
	\end{equation*}
	The first identity gives
	\begin{equation*}
		\E\log(\eta+x)=\log x+e^x\Eone(x),\qquad
		\E\log(t_1\eta+t_2)=\log t_1+\E\log(\eta+x)
		=\log t_2+e^{x}\Eone(x),
	\end{equation*}
	which completes the proof of \eqref{r:eq:expmom}. The two
	identities together give
	\begin{equation*}
		\begin{aligned}
			\Var\{\log(\eta+c)\}
			&=\log^2c+2e^c\int_c^\infty\frac{\log u}u\,e^{-u}\,du
			-\{\log c+e^c\Eone(c)\}^2\\
			&=2e^c\int_c^\infty\frac{\log(u/c)}u\,e^{-u}\,du
			-\{e^c\Eone(c)\}^2.
		\end{aligned}
	\end{equation*}
	Finally, by Fubini's theorem,
	\begin{equation*}
		\int_c^\infty\frac{\Eone(u)}u\,du
		=\int_c^\infty\frac{e^{-v}}v\int_c^v\frac{du}u\,dv
		=\int_c^\infty\frac{\log(v/c)}v\,e^{-v}\,dv,
	\end{equation*}
	which proves the second formula in \eqref{r:eq:varexp}.
\end{proof}

\begin{propositionA}[Exponential innovations]\label{r:prop:Bexp}
Suppose the innovations are i.i.d.\ $\mathrm{Exp}(1)$. Then \eqref{r:eq:Bknown} holds with
\begin{equation*}
 \mg(t)=\mg^{\exp}(t)\eqdef t_2\exp\{e^{t_2/t_1}\Eone(t_2/t_1)\},\qquad
 \varrho_r(t)=t_1^{\,r}e^{t_2/t_1}\Gamma(1+r,t_2/t_1),
\end{equation*}
and if the feedback is of order $L$, $\|\go-\gamma\|_\Sigma\le\sqrt L\,\sd\{\log(\eta_i+\cl)\}$ with the variance given by \eqref{r:eq:varexp}.
\end{propositionA}
\begin{proof}
	By \eqref{r:eq:expmom} with $x=t_2/t_1$,
	\begin{equation*}
		\begin{aligned}
			\mg(t)&=\exp\E\log(t_1\eta_i+t_2)
			=t_2\exp\{e^{t_2/t_1}\Eone(t_2/t_1)\},\\
			\varrho_r(t)&=\E(t_1\eta_i+t_2)^r
			=t_1^{\,r}e^{t_2/t_1}\Gamma(1+r,t_2/t_1).
		\end{aligned}
	\end{equation*}
	Both assertions therefore follow from
	Proposition~\ref{r:prop:Bknown}, with the variance of
	$\log(\eta_i+\cl)$ given by \eqref{r:eq:varexp}.
\end{proof}

Table~\ref{r:tab:c} reports the bounds for feedback of order $L=1$. As $\cl\to0$ the bound for exponential innovations tends to
$\pi/\sqrt6=1.283$, the standard deviation of $\log\eta_i$, and for large $\cl$ it is of order
$1/\cl$.

\begin{table}[ht]
\centering\small
\begin{tabular}{@{}lccccccccc@{}}
\toprule
$\cl$ & 0.1 & 0.25 & 0.5 & 2/3 & 1 & 2 & 3.5 & 5 & 9\\
\midrule
$\mathrm{Exp}(1)$, exact & 0.911 & 0.729 & 0.574 & 0.509 & 0.420 & 0.283 & 0.194 & 0.149 & 0.093\\
Class $\Ccal$ & 0.952 & 0.750 & 0.586 & 0.518 & 0.426 & 0.286 & 0.195 & 0.150 & 0.093\\
Unknown law & 1.869 & 1.444 & 1.146 & 1.032 & 0.881 & 0.658 & 0.512 & 0.434 & 0.327\\
\bottomrule
\end{tabular}
\caption{Bounds for $\|\go-\gamma\|_\Sigma$ under feedback of order $L=1$: $\sd\{\log(\eta_i+\cl)\}$ for the exponential law,
$\arccosh[\{(1+\cl)e^{\cl}\Eone(\cl)\}^{1/2}]$ for the class $\Ccal$, and
$\arccosh\{(1+1/\cl)^{1/2}\}$ for an unknown law. For feedback of order $L$ the entries are multiplied by $\sqrt L$.}\label{r:tab:c}
\end{table}

\paragraph{Laws dominated by the exponential law in the convex order.}

The bounds for exponential innovations extend, with slightly larger constants, to every innovation law in the following class.

\begin{definitionA}\label{r:def:C}
$\Ccal$ is the class of laws of a random variable $\eta\ge0$ with $\E\eta=1$ and
\begin{equation*}
 \E(\eta-u)_+\le e^{-u}\qquad\text{for all }u\ge0 .
\end{equation*}
\end{definitionA}

Since $\E(\eta-u)_+=e^{-u}$ for $\eta\sim\mathrm{Exp}(1)$, $\Ccal$ is the class of laws with mean one
that are smaller than $\mathrm{Exp}(1)$ in the convex order \citep[Section~3.A]{shaked2007}.

\begin{lemmaA}[Convex order]\label{r:lem:cx}
Let the law of $\eta$ be in $\Ccal$, and let $f$ be convex and twice
continuously differentiable on $[0,\infty)$ with $\int_0^\infty|f(u)|e^{-u}\,du<\infty$. Then
\begin{equation*}
 \E f(\eta)\le\int_0^\infty f(u)e^{-u}\,du ,
\end{equation*}
the expectation of $f$ under the $\mathrm{Exp}(1)$ law.
\end{lemmaA}
\begin{proof}
	By Taylor's formula with integral remainder, for $x\ge0$,
	\begin{equation*}
		f(x)=f(0)+f'(0)x+\int_0^\infty(x-u)_+f''(u)\,du.
	\end{equation*}
	Since $f''\ge0$, Tonelli's theorem, $\E\eta=1$ and the definition
	of $\Ccal$ give
	\begin{equation*}
		\E f(\eta)
		=f(0)+f'(0)+\int_0^\infty\E(\eta-u)_+f''(u)\,du
		\le f(0)+f'(0)+\int_0^\infty e^{-u}f''(u)\,du.
	\end{equation*}
	For the $\mathrm{Exp}(1)$ law, $\E\eta=1$ and
	$\E(\eta-u)_+=e^{-u}$, so that the same identity gives
	\begin{equation*}
		f(0)+f'(0)+\int_0^\infty e^{-u}f''(u)\,du
		=\int_0^\infty f(u)e^{-u}\,du.
	\end{equation*}
\end{proof}

\begin{lemmaA}[Membership in $\Ccal$]\label{r:lem:member}
Let $\eta\ge0$ have $\E\eta=1$ and mean residual life $\E(\eta-u\mid\eta>u)\le1$ for every $u\ge0$
with $\Prob(\eta>u)>0$. Then the law of $\eta$ is in $\Ccal$. In particular $\Ccal$ contains every
law with mean one and non-decreasing failure rate, such as the Weibull and gamma laws with shape
parameter at least one and the uniform law on $(0,2)$.
\end{lemmaA}
\begin{proof}
	Put
	\begin{equation*}
		\bar F(u)=\Prob(\eta>u),\qquad
		G(u)=\E(\eta-u)_+=\int_u^\infty\bar F(v)\,dv.
	\end{equation*}
	Then $G$ is absolutely continuous with $G'=-\bar F$ almost
	everywhere, and the assumption on the mean residual life reads
	$G(u)\le\bar F(u)$ for all $u\ge0$. Hence
	\begin{equation*}
		\{e^uG(u)\}'=e^u\{G(u)-\bar F(u)\}\le0,\qquad
		G(u)\le e^{-u}G(0)=e^{-u},
	\end{equation*}
	so that the law of $\eta$ is in $\Ccal$. If $\eta$ has a
	non-decreasing failure rate $h$, then, for every $w\ge0$,
	\begin{equation*}
		\Prob(\eta>u+w\mid\eta>u)
		=\exp\Big\{-\int_u^{u+w}h(x)\,dx\Big\}
	\end{equation*}
	is non-increasing in $u$. The mean residual life
	\begin{equation*}
		\E(\eta-u\mid\eta>u)
		=\int_0^\infty\Prob(\eta>u+w\mid\eta>u)\,dw
	\end{equation*}
	is therefore non-increasing in $u$ \citep{barlow1975} and at
	most its value at $u=0$, which is $\E\eta=1$.
\end{proof}

\begin{propositionA}[Innovation law in $\Ccal$]\label{r:prop:BC}
Suppose the innovations have a common law in $\Ccal$.
\begin{enumerate}
\item[(i)] If the feedback is of order $L$,
      $\ \|\go-\gamma\|_\Sigma\le\sqrt L\,\arccosh\big[\{(1+\cl)e^{\cl}\Eone(\cl)\}^{1/2}\big]$.
\item[(ii)] If $t_1+t_2<1$ on $K_\theta$, then for any feedback allowed by \textup{(A2)},
      \begin{equation}\label{r:eq:BCany}
       \|\go-\gamma\|_\Sigma\le\sd(\log g_i)\le\arccosh\Big[\sup_{t\in K_\theta}\Big\{\frac{1-\mg^{\exp}(t)}{1-t_1-t_2}\Big\}^{1/2}\Big],
      \end{equation}
      with $\mg^{\exp}$ as in Proposition~\ref{r:prop:Bexp}.
\end{enumerate}
\end{propositionA}
\begin{proof}
	By Lemma~\ref{r:lem:fm} and $\theta_2/\theta_1\ge\cl$,
	\begin{equation*}
		\|\go-\gamma\|_\Sigma^2\le L\,\Var\{\log(\eta_i+\cl)\}.
	\end{equation*}
	Lemma~\ref{r:lem:state}\textup{(iii)} with $X=\eta_i+\cl$ and $\E X=1+\cl$
	gives
	\begin{equation*}
		\Var\{\log(\eta_i+\cl)\}
		\le\arccosh^2\big[\{(1+\cl)\E(\eta_i+\cl)^{-1}\}^{1/2}\big].
	\end{equation*}
	The function $u\mapsto1/(u+\cl)$ is convex, so that
	Lemmas~\ref{r:lem:cx} and~\ref{r:lem:expformulas} give
	\begin{equation*}
		\E(\eta_i+\cl)^{-1}\le e^{\cl}\Eone(\cl),
	\end{equation*}
	which proves (i). For (ii), the function
	$u\mapsto-\log(t_1u+t_2)$ is convex, and the same two lemmas
	give, for $t\in K_\theta$,
	\begin{equation*}
		\E\log(t_1\eta_i+t_2)
		\ge\log t_2+e^{t_2/t_1}\Eone(t_2/t_1),
		\qquad\text{that is,}\qquad\mg(t)\ge\mg^{\exp}(t).
	\end{equation*}
	The first bound of Lemma~\ref{r:lem:state}\textup{(iv)} depends on the law
	of the innovations only through $\mg$ and is decreasing in
	$\mg$. With Lemma~\ref{r:lem:proj}\textup{(ii)} and $\theta\in K_\theta$,
	\begin{equation*}
		\|\go-\gamma\|_\Sigma\le\sd(\log g_i)
		\le\arccosh\Big\{\Big(
		\frac{1-\mg^{\exp}(\theta)}{1-\theta_1-\theta_2}
		\Big)^{1/2}\Big\},
	\end{equation*}
	which is at most the right-hand side of \eqref{r:eq:BCany}.
\end{proof}

\begin{remark}\label{r:rem:notcovered}
Proposition~\ref{r:prop:BC}\textup{(ii)} is restricted to $t_1+t_2<1$ on $K_\theta$. For $r<1$ the function $u\mapsto(t_1u+t_2)^r$ is concave, so that $\E(t_1\eta_i+t_2)^r$ is larger for a law in $\Ccal$ than for the exponential law, and the bound \eqref{r:eq:Bknown} computed for the exponential law does not extend to $\Ccal$. Moreover, for $t_1+t_2\ge1$ the model need not be stationary for every law in $\Ccal$. When $K_\theta$ contains points with $t_1+t_2\ge1$, the bound \eqref{r:eq:Bknown} is therefore valid only for the law for which it is computed.
\end{remark}

\paragraph{Laws outside $\Ccal$.}

For innovation laws outside $\Ccal$ the bounds for exponential innovations need not hold. Table~\ref{r:tab:laws} reports $\sd\{\log(\eta+c)\}$ relative to its value for the exponential law, for several laws with mean one. Gamma and Weibull laws with shape parameter larger than one belong to $\Ccal$ and give smaller values, whereas those with shape parameter smaller than one, which have a decreasing failure rate, give values that are between 9 and 28 per cent larger. For such laws, Proposition~\ref{r:prop:Bknown} or the bounds of Section~\ref{r:sec:Bgeneral} should be used.

\begin{table}[ht]
\centering\small
\begin{tabular}{@{}lcccccccc@{}}
\toprule
 & \multicolumn{4}{c}{in $\Ccal$} & \multicolumn{4}{c}{not in $\Ccal$}\\
\cmidrule(lr){2-5}\cmidrule(l){6-9}
Law (mean one) & G(4) & W(2) & G(2) & W(1.5) & W(0.85) & G(0.7) & W(0.7) & G(0.5)\\
\midrule
$c=2/3$ & 0.57 & 0.62 & 0.77 & 0.77 & 1.09 & 1.12 & 1.20 & 1.23\\
$c=3.5$ & 0.55 & 0.59 & 0.75 & 0.74 & 1.12 & 1.14 & 1.27 & 1.28\\
\bottomrule
\end{tabular}
\caption{$\sd\{\log(\eta+c)\}$ divided by its value for $\eta\sim\mathrm{Exp}(1)$. G$(\cdot)$ and
W$(\cdot)$ are the gamma and Weibull laws with the indicated shape parameter, scaled to mean one.}\label{r:tab:laws}
\end{table}

\subsection{Proofs for Section~\ref{sec:calendar-estimation}}\label{app:calendar-estimation}

We use the notation of Section~\ref{sec:calendar-estimation}.
\subsubsection{The number of events}
\begin{lemmaA}[Divergence and a lower bound for $n(T)$]\label{e:clocklemma}
Suppose the law of $\{x_i\}$ does not depend on $T$ and $\{x_i\}$ is strictly stationary and ergodic with $0<x_i<\infty$ almost surely. Then $T_m\to\infty$ as $m\to\infty$ and $n(T)\to\infty$ as $T\to\infty$, almost surely, and $n(T)/T\to0$ almost surely if $\E x_i=\infty$. If, for each $T$, $\{x_i\}$ is strictly stationary and $\sup_T\E x_i^{\sigma_x}\le C_x$ for some $0<\sigma_x\le1$, then, for every positive integer $m$,
\begin{equation*}
\Prob(n(T)<m)=\Prob(T_m>T)\le C_x mT^{-\sigma_x}.
\end{equation*}
Under Assumption~\ref{e:base} and $\|\gamma\|_1\le R<\infty$, the last condition holds with $\sigma_x=\min(\sigma_0/2,1)$.
\end{lemmaA}
\begin{proof}
	Since $x_i>0$ almost surely, there is $b>0$ with
	$\Prob(x_i\ge b)>0$. The ergodic theorem gives
	\begin{equation*}
		\liminf_{m\to\infty}\frac{T_m}m
		\ge\lim_{m\to\infty}\frac bm\sum_{i\le m}\mathbf 1\{x_i\ge b\}
		=b\,\Prob(x_i\ge b)>0\qquad\text{almost surely,}
	\end{equation*}
	so that $T_m\to\infty$. Since $T_m<\infty$ almost surely,
	\begin{equation*}
		n(T)\ge m\quad\text{for all }T\ge T_m,\qquad
		n(T)\to\infty\quad\text{as }T\to\infty.
	\end{equation*}
	If $\E x_i=\infty$, the ergodic theorem gives, for every integer
	$K$,
	\begin{equation*}
		\liminf_{m\to\infty}\frac{T_m}m
		\ge\lim_{m\to\infty}\frac1m\sum_{i\le m}(x_i\wedge K)
		=\E(x_i\wedge K)\qquad\text{almost surely.}
	\end{equation*}
	Letting $K\to\infty$ gives $T_m/m\to\infty$ almost surely, by
	monotone convergence. Since $T_{n(T)}\le T$ and $n(T)\to\infty$,
	\begin{equation*}
		\frac{n(T)}T\le\frac{n(T)}{T_{n(T)}}\to0
		\qquad\text{almost surely.}
	\end{equation*}

	For the second part, $n(T)<m$ if and only if $T_m>T$. Markov's
	inequality, subadditivity of $x\mapsto x^{\sigma_x}$ and
	stationarity give
	\begin{equation*}
		\Prob(T_m>T)
		\le T^{-\sigma_x}\E\Big(\sum_{i\le m}x_i\Big)^{\sigma_x}
		\le T^{-\sigma_x}\sum_{i\le m}\E x_i^{\sigma_x}
		\le C_xmT^{-\sigma_x},
	\end{equation*}
	which is the stated bound for $\Prob(n(T)<m)$. Finally, let
	$\sigma_x=\min(\sigma_0/2,1)$. Since
	$x_i=\exp(z_{i-1}^\top\gamma)\varepsilon_i$, the Cauchy--Schwarz
	inequality gives
	\begin{equation*}
		\E x_i^{\sigma_x}
		\le(\E\varepsilon_i^{2\sigma_x})^{1/2}
		\{\E e^{2\sigma_xz_{i-1}^\top\gamma}\}^{1/2}\le C_x,
	\end{equation*}
	where the last inequality follows from
	$\E\varepsilon_i^{\sigma_0}\le C$, coordinatewise sub-Gaussianity
	and $\|\gamma\|_1\le R$.
\end{proof}
In particular, $\Prob(n(T)<m_T)\to0$ for $m_T=\lfloor T^{\sigma_x}/\log(eT)\rfloor$. This threshold is not sharp. For Procedure~1 the norm $\|\gamma\|_1$ may grow with $T$, in which case $C_x$ is replaced by a bound $C_{x,T}$ and $m_T$ is required to satisfy $C_{x,T}m_T/T^{\sigma_x}\to0$.

\subsubsection{Maximal inequalities for a finite number of coordinates}
Let $V_i\in\R^M$ be a centred stationary process whose coordinates have uniformly bounded eighth moments and $\tau$-mixing coefficients bounded by $Ck^{-\astar}$, with $\astar$ and $\kfn$ as in Section~\ref{sec:transformation}. Applying \citet[Theorem~3.1 in the version of May 2022]{babii2024high} to each coordinate and taking a union bound gives, uniformly over $h\ge0$ and $b\ge1$,
\begin{equation}\label{e:fninput}
\Prob\left(\left\|\sum_{i=h+1}^{h+b}V_i\right\|_\infty>x\right)\le C'Mb x^{-\kfn}+4M e^{-C''x^2/b}.
\end{equation}
Here we use that $|\Cov(V_{0,l},V_{k,l})|\le Ck^{-6\astar/7}$, so that the variance of each coordinate of a sum of $b$ terms is $O(b)$. No condition on the dependence between coordinates is needed. By Lemma~\ref{lem:inherit}, these conditions are satisfied by the centred coordinates of the quantities in \eqref{eq:true-collection}.

\begin{lemmaA}[Maximal inequality]\label{e:maxfn}
Let $J_m=1+\lceil\log_2m\rceil$. For a sufficiently large fixed $C$, define
\begin{equation*}
\mathcal L_m^{\max}(M,\delta)=CJ_m\left\{\sqrt{\frac{\log(16Mm/\delta)}m}+\frac1m\left(\frac{MmJ_m}{\delta}\right)^{1/\kfn}\right\}.
\end{equation*}
Under \eqref{e:fninput},
\begin{equation*}
\Prob\left(\max_{k\le m}\left\|\sum_{i\le k}V_i\right\|_\infty>m\mathcal L_m^{\max}(M,\delta)\right)\le\delta.
\end{equation*}
\end{lemmaA}
\begin{proof}
	Put
	\begin{equation*}
		J=\lceil\log_2m\rceil,\qquad n=2^J,\qquad
		I_{j,r}=\{r2^j+1,\ldots,(r+1)2^j\},\quad
		0\le j\le J,\ 0\le r<n2^{-j},
	\end{equation*}
	so that $m\le n<2m$ and $J_m=J+1$. Every set $\{1,\ldots,k\}$
	with $k\le n$ is a disjoint union of at most $J+1$ of these
	dyadic intervals, so that
	\begin{equation*}
		\max_{k\le m}\left\|\sum_{i\le k}V_i\right\|_\infty
		\le(J+1)\max_{0\le j\le J}\max_{0\le r<n2^{-j}}
		\left\|\sum_{i\in I_{j,r}}V_i\right\|_\infty.
	\end{equation*}
	A union bound and \eqref{e:fninput} with $b=2^j\le n$ therefore
	give, for $x>0$,
	\begin{equation*}
		\begin{aligned}
			\Prob\left(\max_{k\le m}\left\|\sum_{i\le k}V_i
			\right\|_\infty>(J+1)x\right)
			&\le\sum_{j=0}^Jn2^{-j}
			\big\{C'M2^jx^{-\kfn}+4Me^{-C''x^2/2^j}\big\}\\
			&\le C'Mn(J+1)x^{-\kfn}+8Mne^{-C''x^2/n}.
		\end{aligned}
	\end{equation*}
	Take
	\begin{equation*}
		x=\bar C\left\{\sqrt{n\log(16Mn/\delta)}
		+\left(\frac{Mn(J+1)}\delta\right)^{1/\kfn}\right\}
	\end{equation*}
	with $\bar C^{\kfn}\ge2C'$ and $C''\bar C^2\ge1$. Then
	\begin{equation*}
		C'Mn(J+1)x^{-\kfn}\le C'\bar C^{-\kfn}\delta\le\frac\delta2,
		\qquad
		8Mne^{-C''x^2/n}
		\le8Mn\left(\frac\delta{16Mn}\right)^{C''\bar C^2}
		\le\frac\delta2.
	\end{equation*}
	Since $n<2m$, we have
	$\log(16Mn/\delta)\le2\log(16Mm/\delta)$, and hence
	\begin{equation*}
		(J+1)x\le2\bar CJ_m\left\{\sqrt{m\log(16Mm/\delta)}
		+\left(\frac{MmJ_m}\delta\right)^{1/\kfn}\right\}
		=m\mathcal L_m^{\max}(M,\delta)
	\end{equation*}
	for $C=2\bar C$, which proves the assertion.
\end{proof}
The bound in Lemma~\ref{e:maxfn} is larger than \eqref{e:fninput} by logarithmic factors, which is sufficient for our purposes. See \citet{dedecker2006} for inequalities for partial sums of dependent sequences.

For $m\ge1$, let $j(m)=\lfloor\log_2m\rfloor$ and $n_j=2^{j+1}$, so that the weights $\varpi_m$ of Section~\ref{sec:calendar-estimation} satisfy
\begin{equation*}
\varpi_m=\varpi_{2^{j(m)}}=\frac1{(j(m)+1)(j(m)+2)},\qquad \sum_{j\ge0}\varpi_{2^j}=1,
\end{equation*}
and define
\begin{equation*}
\mathcal A_m(M,\delta)=2\mathcal L_{n_{j(m)}}^{\max}(M,\delta\varpi_m).
\end{equation*}
\begin{corollaryA}[Uniformity in the sample size]\label{e:anyfn}
Under \eqref{e:fninput}, for every $\delta\in(0,1)$,
\begin{equation*}
\Prob\left\{\text{for all }m\ge1:\ \left\|m^{-1}\sum_{i\le m}V_i\right\|_\infty\le\mathcal A_m(M,\delta)\right\}\ge1-\delta.
\end{equation*}
Consequently, on this event the bound holds with $m$ replaced by any positive integer-valued random variable, whatever its dependence on the process.
\end{corollaryA}
\begin{proof}
	For $j\ge0$, Lemma~\ref{e:maxfn} with $m=n_j$ and with
	$\delta\varpi_{2^j}$ in place of $\delta$ gives
	$\Prob(\Omega_j^c)\le\delta\varpi_{2^j}$ for the event
	\begin{equation*}
		\Omega_j=\left\{\max_{k\le n_j}\left\|\sum_{i\le k}V_i
		\right\|_\infty\le n_j\mathcal L_{n_j}^{\max}
		(M,\delta\varpi_{2^j})\right\}.
	\end{equation*}
	Since $\sum_{j\ge0}\varpi_{2^j}=1$,
	\begin{equation*}
		\Prob\Big(\bigcap_{j\ge0}\Omega_j\Big)
		\ge1-\delta\sum_{j\ge0}\varpi_{2^j}=1-\delta.
	\end{equation*}
	Let $m\ge1$ and $j=j(m)$, so that $2^j\le m<n_j$,
	$\varpi_m=\varpi_{2^j}$ and $n_j/m\le2$. On $\Omega_j$,
	\begin{equation*}
		\left\|\frac1m\sum_{i\le m}V_i\right\|_\infty
		\le\frac{n_j}m\mathcal L_{n_j}^{\max}(M,\delta\varpi_m)
		\le\mathcal A_m(M,\delta).
	\end{equation*}
	The bound thus holds on $\bigcap_{j\ge0}\Omega_j$ for all
	$m\ge1$ simultaneously, and therefore also for a random $m$.
\end{proof}

\subsubsection{Maximal inequalities uniform over the neighbourhood}
Let $\mathcal Z$ be the collection of functions in \eqref{eq:k1-collection}, which has at most $C(p+3)^2$ elements. With $\vartheta_a$ as in Proposition~\ref{prop:uniform-estimation}, define
\begin{equation*}
\mathcal D_m=\max_{k\le m}\max_{f\in\mathcal Z}\sup_{(t,d)\in\Ncal}\left|\sum_{i\le k}\{f_i(t,d)-\E f_i(t,d)\}\right|.
\end{equation*}
\begin{theoremA}[Maximal inequality on $\Ncal$]\label{e:uniformmax}
Suppose Assumption~\ref{e:base} holds, $K_\theta$ does not depend on $T$, $c_\gamma=O(1)$, and \eqref{eq:nbhd} holds for every $T$ with $\rR$ and $C_R$ independent of $T$. Then there are constants $C$ and $D$ such that, for all $m,p\ge1$,
\begin{equation}\label{e:unifmax}
\E\mathcal D_m\le K(m,p)m^{1-\vartheta_a},\qquad K(m,p)=C e^{C\sqrt{\log(ep)}}\{\log(emp)\}^D.
\end{equation}
\end{theoremA}
\begin{proof}
	We use the notation of the proof of
	Lemma~\ref{lem:uniform-fixed}, with $m$ in place of $n$. By
	Assumption~\ref{e:base},
	Assumptions~\ref{ass:process}--\ref{ass:norm},
	\eqref{eq:compact} and \eqref{eq:nbhd} hold with constants that
	do not depend on $T$.
	Throughout, $C,c>0$ denote constants independent of $i,m,p$ and
	$T$, which may change from line to line. Since
	\begin{equation*}
		h_{i,r}(z_{i-1,l}+q_{i,l})=H_{i,t_r}z_{i-1,l}+H_{i,t_r}H_{i,d_l}
	\end{equation*}
	is of the form \eqref{eq:affine-ratio-form} with $P_{1,f}=0$,
	and $-\nabla_d\phi_i$ differs from $\nabla_d\phi_i$ only in
	sign, every $f\in\mathcal Z$ has the representation
	\eqref{eq:affine-ratio-form}, and the bounds of that proof hold
	with $\mathcal Z$ in place of $\mathcal V$. Let
	\begin{equation*}
		f_i^{L,U,V}=f^{L,U,V}(W_i;t,d),\qquad
		W_i=(X_{i-L-1},\ldots,X_i),
	\end{equation*}
	be the truncated functions, with $L$ and $V$ as in
	\eqref{eq:uniform-window-levels}. By
	\eqref{eq:uniform-total-approx}, for $1\le U\le m$,
	\begin{equation}\label{e:approx}
		\begin{aligned}
			&\E\max_{k\le m}\max_{f\in\mathcal Z}\sup_\Ncal\left|
			\sum_{i\le k}\big\{(f_i-f_i^{L,U,V})
			-\E(f_i-f_i^{L,U,V})\big\}\right|\\
			&\qquad\le2\sum_{i\le m}\E\sup_\Ncal\max_{f\in\mathcal Z}
			|f_i-f_i^{L,U,V}|
			\le C\Lambda_p(mU^{-7}+1).
		\end{aligned}
	\end{equation}

	Let $W^{(1)},\ldots,W^{(N)}$ be independent copies of $W_0$, and
	let
	\begin{equation*}
		Z_k=\big(f^{L,U,V}(W^{(k)};\cdot)
		-\E f^{L,U,V}(W_0;\cdot)\big)_{f\in\mathcal Z},\qquad
		\|Z\|=\max_{f\in\mathcal Z}\sup_\Ncal|Z_f(t,d)|.
	\end{equation*}
	These are independent centred random elements of a separable
	Banach space. By \eqref{eq:uniform-independent-all},
	\begin{equation*}
		\E\Big\|\sum_{k\le N}Z_k\Big\|
		\le CB_{L,U,V}V\sqrt{NL\log(ep)}.
	\end{equation*}
	Let $Z_1',\ldots,Z_N'$ be an independent copy of
	$Z_1,\ldots,Z_N$. Jensen's inequality, L\'evy's maximal
	inequality for the symmetric variables $Z_k-Z_k'$ and the
	triangle inequality give
	\begin{equation*}
		\E\max_{r\le N}\Big\|\sum_{k\le r}Z_k\Big\|
		\le\E\max_{r\le N}\Big\|\sum_{k\le r}(Z_k-Z_k')\Big\|
		\le2\E\Big\|\sum_{k\le N}(Z_k-Z_k')\Big\|
		\le4\E\Big\|\sum_{k\le N}Z_k\Big\|.
	\end{equation*}
	Consequently,
	\begin{equation}\label{e:prefix-independent}
		\E\max_{r\le N}\Big\|\sum_{k\le r}Z_k\Big\|
		\le CB_{L,U,V}V\sqrt{NL\log(ep)}.
	\end{equation}

	Let $Q\ge2(L+2)$ and let $I=\{i_1<\cdots<i_N\}$ be a non-empty
	residue class of $\{1,\ldots,m\}$ modulo $Q$. Define
	\begin{equation*}
		\begin{aligned}
			\Gamma(w_1,\ldots,w_N)
			&=\max_{r\le N}\max_{f\in\mathcal Z}\sup_\Ncal
			\left|\sum_{k\le r}\{f^{L,U,V}(w_k;t,d)
			-\E f^{L,U,V}(W_0;t,d)\}\right|,\\
			\Gamma_k(w_1,\ldots,w_k)
			&=\E\Gamma(w_1,\ldots,w_k,W^{(k+1)},\ldots,W^{(N)}).
		\end{aligned}
	\end{equation*}
	By \eqref{eq:uniform-bounded-Lipschitz}, a change of one window
	changes every partial sum by at most $B_{L,U,V}$ times the
	$\ell_1$ distance, so that
	\begin{equation*}
		\operatorname{Lip}_{w_k}(\Gamma_k)\le B_{L,U,V}.
	\end{equation*}
	As in the proof of Lemma~\ref{lem:uniform-fixed}, the windows
	$W_{i_1},\ldots,W_{i_{k-1}}$ are $\mathcal F_{i_{k-1}}^X$-measurable
	and $W_{i_k}$ has the law of $W^{(k)}$, so that
	\eqref{eq:taudef} and \eqref{eq:uniform-window-tau} give
	\begin{equation*}
		\left|\E\Gamma_k(W_{i_1},\ldots,W_{i_k})
		-\E\Gamma_{k-1}(W_{i_1},\ldots,W_{i_{k-1}})\right|
		\le B_{L,U,V}\tau\{\mathcal F_{i_{k-1}}^X,W_{i_k}\}
		\le CB_{L,U,V}(L+2)Q^{-a}.
	\end{equation*}
	Summing over $k\le N$ and using \eqref{e:prefix-independent},
	\begin{equation*}
		\E\Gamma(W_{i_1},\ldots,W_{i_N})
		\le CB_{L,U,V}\big\{V\sqrt{NL\log(ep)}+N(L+2)Q^{-a}\big\}.
	\end{equation*}
	Every set $\{1,\ldots,k\}$ with $k\le m$ intersects each residue
	class in an initial segment of that class. Summing the last
	bound over the $Q$ residue classes and using
	$\sum_I|I|^{1/2}\le(Qm)^{1/2}$ and $\sum_I|I|=m$,
	\begin{equation}\label{e:maxblock}
		\E\max_{k\le m}\max_{f\in\mathcal Z}\sup_\Ncal
		\left|\sum_{i\le k}(f_i^{L,U,V}-\E f_i^{L,U,V})\right|
		\le CB_{L,U,V}\big\{V\sqrt{mQL\log(ep)}+m(L+2)Q^{-a}\big\}.
	\end{equation}

	Put
	\begin{equation*}
		Q=\lceil m^{1/(2a+1)}\rceil,\qquad U=m^{a/[8(2a+1)]},
	\end{equation*}
	so that $1\le U\le m$ and
	\begin{equation*}
		\sqrt{\frac Qm}\le\sqrt2\,m^{-a/(2a+1)},\qquad
		Q^{-a}\le m^{-a/(2a+1)},\qquad
		U^{-7}=Um^{-a/(2a+1)}=m^{-\vartheta_a}.
	\end{equation*}
	If $Q\ge2(L+2)$, then
	\begin{equation*}
		B_{L,U,V}\le CU\{\log(emp)\}^{21/2},\qquad
		V\sqrt{L\log(ep)}+L+2\le C\{\log(emp)\}^{3/2},
	\end{equation*}
	and the triangle inequality, \eqref{e:approx} and
	\eqref{e:maxblock} give
	\begin{equation*}
		\E\mathcal D_m
		\le C\Lambda_p(mU^{-7}+1)
		+CU\{\log(emp)\}^{12}m^{1-a/(2a+1)}
		\le C\Lambda_p\{\log(emp)\}^{12}m^{1-\vartheta_a}.
	\end{equation*}
	If $Q<2(L+2)$, then
	$m^{\vartheta_a}\le C\{\log(emp)\}^{7a/8}$ and, by
	\eqref{eq:uniform-ratio-envelope} and
	\eqref{eq:ratio-eight-envelope},
	\begin{equation*}
		\E\mathcal D_m
		\le2m\E\sup_\Ncal\max_{f\in\mathcal Z}|f_i|
		\le2m\E\{(1+A_i)(1+M_i)S_i^2\}
		\le C\Lambda_pm
		\le C\Lambda_p\{\log(emp)\}^{7a/8}m^{1-\vartheta_a}.
	\end{equation*}
	Combining the two cases proves \eqref{e:unifmax}, with
	$D=12\vee(7a/8)$.
\end{proof}

\begin{corollaryA}[Uniformity in the sample size on $\Ncal$]\label{e:anyunif}
With $j=j(m)$, let
\begin{equation*}
\mathcal A_m^{\Ncal}(p,\delta)=\frac{2K(n_j,p)n_j^{-\vartheta_a}}{\delta\varpi_m}.
\end{equation*}
Under the assumptions of Theorem~\ref{e:uniformmax}, for every $\delta\in(0,1)$, with probability at least $1-\delta$, simultaneously for all $m\ge1$,
\begin{equation*}
\max_{f\in\mathcal Z}\sup_{(t,d)\in\Ncal}\left|m^{-1}\sum_{i\le m}\{f_i(t,d)-\E f_i(t,d)\}\right|\le\mathcal A_m^{\Ncal}(p,\delta).
\end{equation*}
\end{corollaryA}
\begin{proof}
	For $j\ge0$, Markov's inequality and \eqref{e:unifmax} give
	\begin{equation*}
		\Prob\left\{\mathcal D_{n_j}
		>\frac{K(n_j,p)n_j^{1-\vartheta_a}}{\delta\varpi_{2^j}}\right\}
		\le\delta\varpi_{2^j}.
	\end{equation*}
	Since $\sum_{j\ge0}\varpi_{2^j}=1$, a union bound gives
	\begin{equation*}
		\Prob\left\{\mathcal D_{n_j}
		\le\frac{K(n_j,p)n_j^{1-\vartheta_a}}{\delta\varpi_{2^j}}
		\text{ for every }j\ge0\right\}\ge1-\delta.
	\end{equation*}
	On this event, for $m\ge1$ and $j=j(m)$, so that $n_j/2\le
	m<n_j$ and $\varpi_m=\varpi_{2^j}$,
	\begin{equation*}
		\max_{f\in\mathcal Z}\sup_{(t,d)\in\Ncal}
		\left|\frac1m\sum_{i\le m}\{f_i(t,d)-\E f_i(t,d)\}\right|
		\le\frac{\mathcal D_{n_j}}m
		\le\frac{2K(n_j,p)n_j^{-\vartheta_a}}{\delta\varpi_m}
		=\mathcal A_m^{\Ncal}(p,\delta).
	\end{equation*}
\end{proof}
The level $\mathcal A_m^{\Ncal}(p,\delta)$ is of order $\delta^{-1}e^{C\sqrt{\log(ep)}}\{\log(emp)\}^{D+2}m^{-\vartheta_a}$. Its dependence on $\delta$, which results from Markov's inequality, is not optimal. Below we take $\delta=\delta_T\downarrow0$.

\subsubsection{The event \texorpdfstring{$\Ecal_T$}{E\_T}}
Let $C_*>0$ be a constant such that the vector- and matrix-valued averages considered below have at most $C_*(p+3)$ and $C_*(p+3)^2$ coordinates, respectively, and define
\begin{equation}\label{e:levels}
\begin{aligned}
a_m&=\mathcal A_m(C_*(p+3),\delta_T/8),&b_m&=\mathcal A_m(C_*(p+3)^2,\delta_T/8),\\
v_m&=\mathcal A_m^{\Ncal}(p,\delta_T/8),&c_m&=C\{m\delta_T\varpi_m\}^{-1/2},
\end{aligned}
\end{equation}
where the constant $C$ in $c_m$ depends on the second moments of the coordinates of $\phi_i$ and, under \textup{(A2)}, of $\nu_i$.
\begin{lemmaA}[The event $\Ecal_T$]\label{e:event}
Suppose Assumptions~\ref{e:base} and~\ref{e:reg} hold. For $m\ge1$, let $\widehat\Sigma_m=m^{-1}\sum_{i\le m}z_{i-1}z_{i-1}^\top$, $\bar z_m=m^{-1}\sum_{i\le m}z_{i-1}$ and $\bar\xi_m=m^{-1}\sum_{i\le m}\xi_i$, where $\xi_i=u_i$ under \textup{(A1)} and $\xi_i=\nu_i$ under \textup{(A2)}. There is an event $\Ecal_T$ with $\Prob(\Ecal_T)\ge1-\delta_T$ on which the following holds for every $m\ge1$:
\begin{gather*}
\maxnorm{\widehat\Sigma_m-\Sigma}\le d_{\Sigma,m}=Cb_m,\qquad \zeta_m=\left\|m^{-1}\sum_{i\le m}\phi_i\right\|_2\le c_m,\\
\|\bar z_m\|_\infty+|\bar\xi_m|+\left\|m^{-1}\sum_{i\le m}z_{i-1}\xi_i\right\|_\infty\le Ca_m,
\end{gather*}
\begin{equation*}
\begin{aligned}
\sup_{(t,d)\in\Ncal}\max_l\left\|[m^{-1}\sum_{i\le m}z_{i-1}h_i(t,d)^\top-G_\theta(t,d)]_{l\cdot}\right\|_2&\le d_m,\\
\sup_{(t,d)\in\Ncal}\maxnorm{m^{-1}\sum_{i\le m}z_{i-1}q_i(t,d)^\top-G_\gamma(t,d)}&\le d_m,\\
\sup_{(t,d)\in\Ncal}\max_l\left\|[m^{-1}\sum_{i\le m}\nabla_d\phi_i(t,d)+H(t,d)]_{\cdot l}\right\|_2&\le d_m,
\end{aligned}
\end{equation*}
where $d_m=Cv_m$, and $-\nabla_t^2\ell_m(t,d)\succeq j_\theta I_3$ for all $(t,d)\in\Ncal$ if $Cv_m\le j_\theta$. Moreover, $\max_lm^{-1}\sum_{i\le m}z_{i-1,l}^4$ and $\max_lm^{-1}\sum_{i\le m}z_{i-1,l}^2\nu_i^2$ are at most $C(1+a_m)$, and $|\bar\nu_m|\le c_m$ under \textup{(A2)}, where $\bar\nu_m=m^{-1}\sum_{i\le m}\nu_i$. Finally, for every $m$ with $a_m\le1$ and $v_m\le1$,
\begin{equation*}
\sup_{(t,d)\in\Ncal}\left|m^{-1}\sum_{i\le m}\log R_i(t,d)\right|\le C,
\end{equation*}
so that the left-hand side of \eqref{eq:score-event}, computed from the first $m$ events, is at most $Ca_m$.
\end{lemmaA}
\begin{proof}
	Throughout, $C>0$ denotes constants independent of $m$, $p$ and
	$T$. Let
	\begin{equation*}
		V_i^{(1)}=\big(z_{i-1},\ \xi_i,\ z_{i-1}\xi_i,\
		(z_{i-1,l}^4-\E z_{i-1,l}^4)_{l\le p},\
		(z_{i-1,l}^2\nu_i^2-\E z_{i-1,l}^2\nu_i^2)_{l\le p}\big),
		\qquad
		V_i^{(2)}=z_{i-1}z_{i-1}^\top-\Sigma,
	\end{equation*}
	with at most $C_*(p+3)$ and $C_*(p+3)^2$ coordinates. These
	vectors are centred, as in the proof of
	Lemma~\ref{lem:fuknagaev}, and satisfy \eqref{e:fninput} by
	Lemma~\ref{lem:inherit}, and Theorem~\ref{e:uniformmax} applies
	by Assumption~\ref{e:reg}. Corollaries~\ref{e:anyfn}
	and~\ref{e:anyunif} with $\delta=\delta_T/8$ give events
	$\Omega_1$, $\Omega_2$ and $\Omega_3$ with
	\begin{equation*}
		\Prob(\Omega_k)\ge1-\frac{\delta_T}8,\qquad k=1,2,3,
	\end{equation*}
	on which, respectively, for every $m\ge1$,
	\begin{equation*}
		\begin{gathered}
			\left\|\frac1m\sum_{i\le m}V_i^{(1)}\right\|_\infty\le a_m,
			\qquad
			\maxnorm{\widehat\Sigma_m-\Sigma}\le b_m,\\
			\max_{f\in\mathcal Z}\sup_{(t,d)\in\Ncal}
			\left|\frac1m\sum_{i\le m}\{f_i(t,d)-\E f_i(t,d)\}\right|
			\le v_m.
		\end{gathered}
	\end{equation*}
	Since
	$\max_l\{\E z_{i-1,l}^4+\E z_{i-1,l}^2\nu_i^2\}\le C$, on
	$\Omega_1$,
	\begin{equation*}
		\|\bar z_m\|_\infty+|\bar\xi_m|
		+\left\|\frac1m\sum_{i\le m}z_{i-1}\xi_i\right\|_\infty
		\le3a_m,\qquad
		\max_l\frac1m\sum_{i\le m}z_{i-1,l}^4
		+\max_l\frac1m\sum_{i\le m}z_{i-1,l}^2\nu_i^2
		\le C(1+a_m).
	\end{equation*}
	As in the proof of Proposition~\ref{prop:uniform-estimation}, on
	$\Omega_3$,
	\begin{equation*}
		\begin{aligned}
			\sup_\Ncal\max_l\left\|\left[\frac1m\sum_{i\le m}
			z_{i-1}h_i(t,d)^\top-G_\theta(t,d)\right]_{l\cdot}
			\right\|_2&\le\sqrt3\,v_m,\\
			\sup_\Ncal\maxnorm{\frac1m\sum_{i\le m}
			z_{i-1}q_i(t,d)^\top-G_\gamma(t,d)}&\le v_m,\\
			\sup_\Ncal\max_l\left\|\left[\frac1m\sum_{i\le m}
			\nabla_d\phi_i(t,d)+H(t,d)\right]_{\cdot l}
			\right\|_2&\le\sqrt3\,v_m,\\
			\sup_\Ncal\opnorm{-\nabla_t^2\ell_m(t,d)-J_\theta(t,d)}
			&\le3v_m,\\
			\sup_\Ncal\left|\frac1m\sum_{i\le m}\log R_i(t,d)\right|
			&\le(\sqrt3D_\theta+c_\gamma)(C+2v_m).
		\end{aligned}
	\end{equation*}
	By \eqref{eq:population-curvature} and Weyl's inequality, for
	$3v_m\le j_\theta$,
	\begin{equation*}
		-\nabla_t^2\ell_m(t,d)\succeq(2j_\theta-3v_m)I_3
		\succeq j_\theta I_3,\qquad(t,d)\in\Ncal.
	\end{equation*}
	For $a_m\le1$ and $v_m\le1$, on $\Omega_1\cap\Omega_3$ the
	left-hand side of \eqref{eq:score-event}, computed from the
	first $m$ events, is therefore at most
	\begin{equation*}
		3a_m+3a_m\Big\{\frac{3c_\gamma}2a_m+3a_m+C\Big\}\le Ca_m.
	\end{equation*}
	By Assumption~\ref{ass:norm}\textup{(ii)} and
	Lemma~\ref{lem:weights},
	\begin{equation*}
		\E(\phi_i\mid\Gcal_{i-1})=0,\qquad\E\|\phi_i\|_2^2\le C,
	\end{equation*}
	and Doob's inequality gives, for $j\ge0$,
	\begin{equation*}
		\Prob\Big(\max_{k\le n_j}\Big\|\sum_{i\le k}\phi_i\Big\|_2
		>x_j\Big)\le\frac{Cn_j}{x_j^2}
		=\frac{\delta_T\varpi_{2^j}}8,\qquad
		x_j^2=\frac{8Cn_j}{\delta_T\varpi_{2^j}}.
	\end{equation*}
	Since $\sum_{j\ge0}\varpi_{2^j}=1$, and $n_j\le2m$ and
	$\varpi_m=\varpi_{2^j}$ for $j=j(m)$, there is an event
	$\Omega_4$ with $\Prob(\Omega_4)\ge1-\delta_T/8$ on which
	\begin{equation*}
		\zeta_m\le\frac{x_{j(m)}}m
		\le\Big\{\frac{16C}{m\delta_T\varpi_m}\Big\}^{1/2}=c_m,
		\qquad m\ge1.
	\end{equation*}
	Under \textup{(A2)}, the same argument for the martingale
	difference sequence $\{\nu_i\}$ gives an event $\Omega_5$ with
	\begin{equation*}
		\Prob(\Omega_5)\ge1-\frac{\delta_T}8,\qquad
		|\bar\nu_m|\le c_m\quad\text{on }\Omega_5,\quad m\ge1.
	\end{equation*}
	Hence
	\begin{equation*}
		\Ecal_T=\Omega_1\cap\cdots\cap\Omega_5,\qquad
		\Prob(\Ecal_T)\ge1-\frac{5\delta_T}8,
	\end{equation*}
	has the stated properties, with $d_{\Sigma,m}=b_m$ and
	$d_m=\sqrt3\,v_m$.
\end{proof}

\subsubsection*{Proof of Theorem~\ref{e:estimation}}
\begin{proof}
	Throughout, $C>0$ denotes constants independent of $m$, $p$ and
	$T$, and $T$ is so large that
	\begin{equation*}
		a_m\le1,\qquad v_m\le1,\qquad Cv_m\le j_\theta,
		\qquad m\ge m_T.
	\end{equation*}
	By Lemma~\ref{e:event}, on $\Ecal_T$ and for every $m\ge m_T$,
	the inequalities \eqref{eq:gram-event}--\eqref{eq:unifmixed} hold
	for the first $m$ events with $(d_{\Sigma,m},d_m)$ in place of
	$(d_{\Sigma,n},d_n)$, and, for $C_{\lambda}\ge4C$,
	\begin{equation*}
		\begin{gathered}
			\zeta_m\le c_m,\qquad\|\bar z_m\|_\infty\le Ca_m,\\
			\left\|\frac1m\sum_{i\le m}z_{i-1}\xi_i\right\|_\infty
			+\|\bar z_m\|_\infty\Big\{\frac{c_\gamma}2\|\bar z_m\|_\infty
			+\sup_{(t,d)\in\Ncal}\Big|\frac1m\sum_{i\le m}
			\{\xi_i+\log R_i(t,d)\}\Big|\Big\}
			\le Ca_m\le\frac{\lambda_m}4.
		\end{gathered}
	\end{equation*}
	The proofs of Lemmas~\ref{lem:stability} and~\ref{lem:oracle}
	and of Theorems~\ref{thm:proc1} and~\ref{thm:proc2} use the event
	$\Ecal_n$ only through these inequalities. On $\Ecal_T$, they
	therefore apply to the first $m$ events, for every $m\ge m_T$,
	with
	\begin{equation*}
		(\lambda_m,d_{\Sigma,m},d_m,\zeta_m)\quad\text{in place of}\quad
		(\lambda_n,d_{\Sigma,n},d_n,\zeta_n).
	\end{equation*}

	For Procedure~1, let $\Delta=\hgam_m-\gamma$. As in the proof
	of Theorem~\ref{thm:proc1}, for all sufficiently large $T$,
	\begin{equation*}
		\begin{aligned}
			\|\Delta\|_1&\le(1+\alpha)\sqrt s\|\Delta\|_2,\\
			\Delta^\top\widehat\Sigma_m\Delta-(\bar z_m^\top\Delta)^2
			&\ge\{\kappa_1-(1+\alpha)^2s(d_{\Sigma,m}+Ca_m^2)\}
			\|\Delta\|_2^2
			\ge\kappa_2\|\Delta\|_2^2,
		\end{aligned}
	\end{equation*}
	because
	\begin{equation*}
		\sup_{m\ge m_T}s\,d_{\Sigma,m}\to0,\qquad
		\sup_{m\ge m_T}s\,a_m^2\le\sup_{m\ge m_T}s\lambda_m^2\to0.
	\end{equation*}
	Hence $\hgam_m\in\Ncal_\gamma$ for all sufficiently large $T$, and
	Lemma~\ref{lem:oracle} and \eqref{eq:theta-stability} give
	\begin{equation*}
		\begin{gathered}
			\|\hgam_m-\gamma\|_2
			\le\frac{2\sqrt2\sqrt s\lambda_m}{\kappa_2},\qquad
			\|\hgam_m-\gamma\|_1
			\le\frac{(4+4\sqrt2)s\lambda_m}{\kappa_2},\\
			\|\hth_m-\theta\|_2
			\le j_\theta^{-1}\{\zeta_m+(h_\infty+d_m)
			\|\hgam_m-\gamma\|_1\}\le C(c_m+s\lambda_m).
		\end{gathered}
	\end{equation*}

	For Procedure~2, by \eqref{e:penalty},
	\begin{equation*}
		\omega_m=\frac{\lambda_m}4+Rd_{\Sigma,m}+(D_\theta+2R)d_m
		\le\frac{\lambda_m}\alpha,\qquad
		\zeta_m\le c_m\le\lambda_m,\qquad2Rd_m\le\lambda_m.
	\end{equation*}
	With $\Delta=\hgam_m^{[k]}-\gamma$, the proof of
	Theorem~\ref{thm:proc2} gives, for all $m\ge m_T$ and $k\ge1$,
	\begin{equation*}
		\kappa_2 e_{m,k}^2
		+(\lambda_m-\omega_m)\|\Delta_{S^c}\|_1
		\le(\lambda_m+\omega_m)\|\Delta_S\|_1
		+(\beta e_{m,k-1}+F_m)e_{m,k},
	\end{equation*}
	and hence the three bounds in (ii). As in the proof of
	Corollary~\ref{cor:rate}, for every $k$ with
	$\chi^k\|\gamma\|_2\le\lambda_m$,
	\begin{equation*}
		\begin{gathered}
			F_m\le C\lambda_m,\qquad B_m\le C\sqrt s\lambda_m,\qquad
			e_{m,k}\le C\sqrt s\lambda_m,\\
			\|\hgam_m^{[k]}-\gamma\|_1\le Cs\lambda_m,\qquad
			\|\hth_m^{[k]}-\theta\|_2\le C(c_m+\sqrt s\lambda_m).
		\end{gathered}
	\end{equation*}
	All these bounds hold on $\Ecal_T$ simultaneously for
	$m\ge m_T$, and hence for $m=n(T)$ on
	$\Ecal_T\cap\{n(T)\ge m_T\}$, where
	\begin{equation*}
		\Prob\big(\Ecal_T\cap\{n(T)\ge m_T\}\big)
		\ge1-\delta_T-\Prob(n(T)<m_T)\to1.
	\end{equation*}
\end{proof}

\subsubsection{Remarks}
\begin{remark}
Suppose $p$, $s$ and $R$ are fixed and $m_T$ grows polynomially in $T$, as in Lemma~\ref{e:clocklemma}. With $\delta_T$ decreasing logarithmically in $T$, the penalty in \eqref{e:penalty} can be chosen such that
\begin{equation*}
\lambda_m\le Cm^{-\vartheta_a}\{\log(emT)\}^{D'}+C\mathcal A_m(C(p+3)^2,\delta_T/8),\qquad m\ge m_T,
\end{equation*}
for constants $C$ and $D'$, so that the rates of the theorem tend to zero without a finite mean duration. When $p$ grows with $T$, the conditions of the theorem have to be verified for the penalties $\lambda_m$, which exceed the penalty $\lambda_n$ of Section~\ref{sec:rates} by logarithmic factors. The rates are stated in terms of $n(T)$. If $\E x_i<\infty$ and the law of the process does not depend on $T$, then $n(T)/T\to1/\E x_i$ almost surely by the ergodic theorem, and the rates can be expressed in terms of $T$. If $\E x_i=\infty$, only the conclusions of Lemma~\ref{e:clocklemma} are available without further assumptions. In particular, regular variation of the marginal law of $x_i$ does not by itself imply a limit distribution for $n(T)$ when the durations are dependent.
\end{remark}

\begin{remark}\label{e:burn}
The results of this section are stated for the stationary solution of the recursion. If the recursion is started from a fixed value $g_*>0$, then $\breve g_i(t,d)-g_i(t,d)=t_2^{i-1}\{g_*-g_1(t,d)\}$, and the derivatives of this difference up to order three are bounded by a polynomial in $i$ times $\bar t_2^{i-1}$ times a random variable with a finite fractional moment. The argument of Lemma~\ref{lem:initialize} can be made uniform in the sample size as follows. For $2^j\le m<2^{j+1}$, discard the first
\begin{equation*}
b_j=\left\lceil C_b\log\frac{e\,n_jp}{\delta_T\varpi_{2^j}}\right\rceil
\end{equation*}
events. By a union bound over $i\le n_j$ and Markov's inequality, for $C_b$ sufficiently large the errors in \eqref{eq:init-bound} are at most $n_j^{-A}$ with probability at least $1-\delta_T\varpi_{2^j}/8$, and these probabilities can be combined over $j\ge0$ because $\sum_{j\ge0}\varpi_{2^j}=1$. If $b_{j(m)}/m\to0$ uniformly over $m\ge m_T$, then the number $m-b_{j(m)}$ of retained events is asymptotically equivalent to $m$. Each sum over the retained events is a difference of two sums of the form considered above, so that the maximal inequalities apply with larger constants when $b_{j(m)}\le m/2$, and the proof of Theorem~\ref{e:estimation} applies to the criterion based on the initialised recursion. For inference, the errors due to the initialisation and to the discarded events have to be of smaller order than $m^{-1/2}$ (see Appendix~\ref{app:calendar-inference}).
\end{remark}

\section{Proofs for Section~\ref{sec:inference}}
\label{app:inference}
Throughout this appendix we write $\dg=\hgam-\gamma$ and $\dt=\hth-\theta$, and $D_n=r_{\gamma,n}+r_{\theta,n}$ is the rate of Assumption~\ref{ass:rate2}\textup{(i)}. We also write $Q_j=w_j^\top G_\theta J_\theta^{-1}$, so that $W_i=w_j^\top z_{i-1}\nu_i-Q_j\phi_i$ in \eqref{eq:influence}. The sample counterparts of the matrices in \eqref{eq:transmaps} are
\begin{align}
 G_{\theta,n}(t,d)&=\frac1n\sum_iz_{i-1}h_i(t,d)^\top,\qquad
 G_{\gamma,n}(t,d)=\frac1n\sum_iz_{i-1}q_i(t,d)^\top,\label{eq:sample-G}\\
 J_{\theta,n}(t,d)&=-\frac1n\sum_i\nabla_t\phi_i(t,d),\qquad
 H_n(t,d)=-\frac1n\sum_i\nabla_d\phi_i(t,d),\label{eq:sample-JH}
\end{align}
and we let
\begin{equation}\label{eq:info-H}
 H_n^{\rm I}(t,d)=\frac1n\sum_ih_i(t,d)\{z_{i-1}+q_i(t,d)\}^\top .
\end{equation}
The arguments are omitted when these matrices are evaluated at $(\theta,\gamma)$. The estimators of Section~\ref{sec:debias} are $\hGt=G_{\theta,n}(\hth,\hgam)$, $\hGg=G_{\gamma,n}(\hth,\hgam)$, $\hJ=J_{\theta,n}(\hth,\hgam)$ and $\hH=H_n^{\rm I}(\hth,\hgam)$.

\subsection*{Proof of Proposition~\ref{prop:scope}}
\begin{proof}
	Differentiating $a_i=\varepsilon_i(d)/g_i(t,d)$ gives
	\begin{equation*}
		\nabla_ta_i=-a_ih_i,\qquad\nabla_da_i=-a_i(z_{i-1}+q_i).
	\end{equation*}
	Since $\phi_i=(a_i-1)h_i$, the product rule gives
	\begin{equation*}
		\begin{aligned}
			\nabla_t\phi_i&=-a_ih_ih_i^\top+(a_i-1)\nabla_t^2\log g_i,\\
			\nabla_d\phi_i&=-a_ih_i(z_{i-1}+q_i)^\top
			+(a_i-1)\nabla_d\nabla_t\log g_i,
		\end{aligned}
	\end{equation*}
	as stated in Section~\ref{sec:jacobian}. At $(\theta,\gamma)$,
	$a_i=\eta_i$, the other factors are $\Gcal_{i-1}$-measurable and
	$\E[\eta_i\mid\Gcal_{i-1}]=1$ by
	Assumption~\ref{ass:norm}\textup{(ii)}, so that
	\begin{equation*}
		J_\theta=-\E\nabla_t\phi_i=\E h_ih_i^\top,\qquad
		H=-\E\nabla_d\phi_i=\E[h_i(z_{i-1}+q_i)^\top]
		=G_\theta^\top+\E[h_iq_i^\top],
	\end{equation*}
	which is \eqref{eq:H}.

	Put
	$M(t,d)=\E[z_{i-1}\{y_i-m_2-z_{i-1}^\top d-\log g_i(t,d)\}]$. At
	$(\theta,\gamma)$,
	\begin{equation*}
		\nabla_tM=-G_\theta,\qquad\nabla_dM=-(\Sigma+G_\gamma),
		\qquad
		\nabla_t\E\phi_i=-J_\theta,\qquad\nabla_d\E\phi_i=-H.
	\end{equation*}
	Since $\E\phi_i(\theta,\gamma)=0$ and $J_\theta$ is invertible,
	the implicit function theorem gives a continuously differentiable
	solution $t(d)$ of $\E\phi_i(t(d),d)=0$ in a neighbourhood of
	$\gamma$, with
	\begin{equation*}
		t(\gamma)=\theta,\qquad
		\nabla_dt(\gamma)=-J_\theta^{-1}H.
	\end{equation*}
	By the chain rule,
	\begin{equation*}
		\nabla_dM(t(d),d)\big|_{d=\gamma}
		=-(\Sigma+G_\gamma)+G_\theta J_\theta^{-1}H=-A.
	\end{equation*}
	The argument uses only that $g_i(t,d)$ is differentiable and
	$\Gcal_{i-1}$-measurable, and therefore applies to any such state
	recursion.

	Next, since $\E[z_{i-1}h_i^\top]=G_\theta$ and
	$\E h_ih_i^\top=J_\theta$, the definition
	$\widetilde z_{i-1}=z_{i-1}-G_\theta J_\theta^{-1}h_i$ gives
	\begin{equation*}
		\E\widetilde z_{i-1}\widetilde z_{i-1}^\top
		=\Sigma-G_\theta J_\theta^{-1}G_\theta^\top,
		\qquad
		\E\widetilde z_{i-1}q_i^\top
		=G_\gamma-G_\theta J_\theta^{-1}\E[h_iq_i^\top].
	\end{equation*}
	Adding the two identities and using \eqref{eq:H},
	\begin{equation*}
		\E\{\widetilde z_{i-1}(\widetilde z_{i-1}+q_i)^\top\}
		=\Sigma+G_\gamma
		-G_\theta J_\theta^{-1}\{G_\theta^\top+\E[h_iq_i^\top]\}
		=A,
	\end{equation*}
	which is \eqref{eq:Aalt}. Finally, for a unit vector $v\in\R^p$,
	Assumption~\ref{ass:design}\textup{(i)} and the
	submultiplicativity of the operator norm give
	\begin{equation*}
		\|Av\|_2\ge\|\Sigma v\|_2-\|(A-\Sigma)v\|_2
		\ge\kappa_1-\{\opnorm{G_\gamma}
		+\opnorm{G_\theta}\opnorm{J_\theta^{-1}}\opnorm H\},
	\end{equation*}
	which proves the bound for $\sigma_{\min}(A)$.
\end{proof}

\subsection*{Proof of Proposition~\ref{prop:design}}
\begin{proof}
	Throughout, $C$ denotes constants that do not depend on $p$ and $\delta$ and may change from line to line, $\Pi_i=\theta_1\eta_{i-1}+\theta_2$ as in Section~\ref{sec:transformation}, and $\mathcal I_i=\sigma\{(\eta_j,v_j):j\le i\}$.

	We first prove (i). The sequence $\{(\eta_i,v_i)\}$ is i.i.d., and $g_i$, $\varepsilon_i$, $z_i$ and $y_i$ are functions of $(\eta_j,v_j)$, $j\le i$. Hence $\{(y_i,z_i)\}$ is strictly stationary and $\Gcal_{i-1}\subseteq\mathcal I_{i-1}$. Since $\eta_i$ is independent of $\mathcal I_{i-1}$ and $\E\eta_i=1$,
	\begin{equation*}
		\E[\nu_i\mid\Gcal_{i-1}]=\E\nu_i=0,\qquad
		\E[\eta_i\mid\Gcal_{i-1}]=1,
	\end{equation*}
	which are \textup{(A2)} and Assumption~\ref{ass:norm}\textup{(ii)}. Since $v_i$ is centred and independent of $\eta_i$ and $\E f(\eta_i)=0$,
	\begin{equation*}
		\E z_i=0,\qquad\Sigma=\Sigma_v+\delta^2\sigma_f^2bb^\top,\qquad
		\lambda_{\min}(\Sigma)\ge\lambda_{\min}(\Sigma_v)>\kappa_1.
	\end{equation*}
	Since $|\delta|\le1$, $\|b\|_2\le1$ and $f$ is bounded, $|u^\top z_i-u^\top v_i|\le\|f\|_\infty$ for every $u\in\R^p$ with $\|u\|_2\le1$. Hence parts \textup{(ii)} and \textup{(iii)} of Assumption~\ref{ass:design} hold for $z_i$, with constants that do not depend on $p$ and $\delta$. Assumption~\ref{ass:norm}\textup{(i)} holds because every coordinate of $z_i$ is centred with variance at least $\kappa_1$, and Assumption~\ref{ass:norm}\textup{(iv)} holds because $\|\gamma\|_\infty\le\|\gamma\|_1\le R$. By Assumptions~\ref{ass:process}\textup{(ii)} and~\ref{ass:norm}\textup{(iii)}, $\E\log\Pi_i<0$ and $\Pi_i$ has moments of every order. As in the proof of Lemma~\ref{lem:moments}, there is therefore $\sigma\in(0,1]$ such that $\rho=\E\Pi_i^\sigma<1$. Since $g_i=\theta_0+\Pi_ig_{i-1}$, the stationary state is $g_i=\theta_0\sum_{m\ge0}\prod_{j=0}^{m-1}\Pi_{i-j}$, and the subadditivity of $x\mapsto x^\sigma$ and the independence of the $\Pi_j$ give
	\begin{equation*}
		\E g_i^\sigma\le\theta_0^\sigma\sum_{m\ge0}\rho^m=\frac{\theta_0^\sigma}{1-\rho},\qquad
		\E\varepsilon_i^\sigma=\E g_i^\sigma\,\E\eta_i^\sigma<\infty,
	\end{equation*}
	which is Assumption~\ref{ass:process}\textup{(iii)}. Since $g_i\ge\theta_0$, it also gives $\E|\log g_i|\le C$.

	It remains to bound the coefficients $\tau(k)$. Fix $t\in\mathbb Z$, and let $\{(\eta_j^*,v_j^*)\}_{j\le t}$ be a copy of $\{(\eta_j,v_j)\}_{j\le t}$ that is independent of $\{(\eta_j,v_j)\}_{j\in\mathbb Z}$. Let $g_i^*$, $z_i^*$ and $y_i^*$ be defined as $g_i$, $z_i$ and $y_i$, with $(\eta_j^*,v_j^*)$ in place of $(\eta_j,v_j)$ for all $j\le t$. For indices $t+k\le i_1<\dots<i_q$, put $V=\{(y_{i_l},z_{i_l})\}_{l\le q}$ and $V^*=\{(y_{i_l}^*,z_{i_l}^*)\}_{l\le q}$. The vector $V^*$ has the law of $V$ and is independent of $\mathcal M=\sigma\{(y_j,z_j):j\le t\}\subseteq\mathcal I_t$. Hence, for every function $\varphi$ that is Lipschitz with constant one for the $\ell_1$ norm, $\E\{\varphi(V^*)\mid\mathcal M\}=\E\varphi(V)$ and
	\begin{equation*}
		|\E\{\varphi(V)\mid\mathcal M\}-\E\varphi(V)|
		=|\E\{\varphi(V)-\varphi(V^*)\mid\mathcal M\}|
		\le\E\{\|V-V^*\|_1\mid\mathcal M\},
	\end{equation*}
	so that $\tau(\mathcal M,V)\le\E\|V-V^*\|_1$ in \eqref{eq:taudef}. For $i>t$ we have $z_i^*=z_i$. For $i\ge t+2$, $y_i-y_i^*=\log g_i-\log g_i^*$ and
	\begin{equation*}
		g_i-g_i^*=\Big(\prod_{j=t+2}^i\Pi_j\Big)(g_{t+1}-g_{t+1}^*),
	\end{equation*}
	where $\Pi_{t+2},\ldots,\Pi_i$ are independent of $(g_{t+1},g_{t+1}^*)$. Since $g_i\wedge g_i^*\ge\theta_0$ and $\log(1+x)\le x^\sigma/\sigma$ for $x\ge0$,
	\begin{equation*}
		\E|y_i-y_i^*|
		\le\frac{\E|g_i-g_i^*|^\sigma}{\sigma\theta_0^\sigma}
		\le\frac{2\rho^{i-t-1}\E g_i^\sigma}{\sigma\theta_0^\sigma}
		\le C\rho^{i-t-1},\qquad i\ge t+2.
	\end{equation*}
	Moreover, $\E|y_{t+1}-y_{t+1}^*|\le2\E|z_t^\top\gamma|+2\E|\log g_{t+1}|\le C$, because $\|\gamma\|_1\le R$ and the coordinates of $z_t$ are sub-Gaussian. Consequently $q^{-1}\E\|V-V^*\|_1\le C\rho^{k-1}$ for all $k\ge1$, so that $\tau(k)\le C\rho^{k-1}$, and Assumption~\ref{ass:process}\textup{(i)} holds for every exponent $a$.

	For (ii), recall that $u_i=\log g_i-\E\log g_i+\nu_i$. By \textup{(A2)}, $\E[z_{i-1}\nu_i]=0$. Since $g_i$ is a function of $(\eta_j)_{j\le i-1}$, it is independent of $v_{i-1}$, and $\E f(\eta_{i-1})=0$. Hence
	\begin{equation*}
		\E[z_{i-1}u_i]=\delta\,b\,\E[f(\eta_{i-1})\log g_i]=\delta c_fb.
	\end{equation*}
	Write $g_i=\theta_0+(\theta_1\eta_{i-1}+\theta_2)g_{i-1}$, where $g_{i-1}$ is independent of $\eta_{i-1}$. Let $\eta'$ be a copy of $\eta_{i-1}$ that is independent of $(\eta_{i-1},g_{i-1})$, and put $g_i'=\theta_0+(\theta_1\eta'+\theta_2)g_{i-1}$. Since $f(\eta_{i-1})$ is centred and independent of $g_i'$, $f(\eta')$ is centred and independent of $g_i$, and $(\eta',g_i')$ has the law of $(\eta_{i-1},g_i)$,
	\begin{equation*}
		c_f=\tfrac12\E\big[\{f(\eta_{i-1})-f(\eta')\}(\log g_i-\log g_i')\big].
	\end{equation*}
	Since $f$ is non-decreasing and $g_i-g_i'=\theta_1(\eta_{i-1}-\eta')g_{i-1}$ with $\theta_1g_{i-1}>0$, the product is non-negative, and it is positive on the event $\{f(\eta_{i-1})\ne f(\eta')\}$, which has positive probability because $\sigma_f^2>0$. Hence $c_f>0$. By \eqref{eq:logmodel1}, the slope of the population projection of $y_i$ on $(1,z_{i-1})$ is $\gamma+\Sigma^{-1}\E[z_{i-1}u_i]=\gamma+\delta c_f\Sigma^{-1}b$.

	We turn to (iii). Fix $(t,d)\in\Ncal$. By the stationary representation of $g_i(t,d)$ and Lemma~\ref{lem:weights}, $h_i(t,d)$ and $q_i(t,d)$ are functions of $\varepsilon_j(d)=\varepsilon_j\exp\{-z_{j-1}^\top(d-\gamma)\}$, $j\le i-1$, and of $z_j$, $j\le i-2$, and hence of $(\eta_j)_{j\le i-1}$ and $(v_j)_{j\le i-2}$. Since $v_{i-1}$ is centred and independent of these variables,
	\begin{equation*}
		G_\theta(t,d)=\E[z_{i-1}h_i(t,d)^\top]=\delta\,b\,a_\theta(t,d)^\top,\qquad
		G_\gamma(t,d)=\E[z_{i-1}q_i(t,d)^\top]=\delta\,b\,a_\gamma(t,d)^\top.
	\end{equation*}
	By \eqref{eq:transmission-weight-moments} and part (i), $\E\|h_i(t,d)\|_2\le C$ and $\E|q_i(t,d)^\top u|\le C$ for every $u\in\R^p$ with $\|u\|_2=1$, uniformly over $\Ncal$. Since $f$ is bounded, $\|a_\theta(t,d)\|_2+\|a_\gamma(t,d)\|_2\le C$. The operator norm of $b\,a^\top$ is $\|b\|_2\|a\|_2\le\|a\|_2$, so that $\bar g_\theta=\bar g_\gamma=C|\delta|$ bound the operator norms of $G_\theta$ and $G_\gamma$ over $\Ncal$. By Lemma~\ref{lem:transmission}, $\bar h=C$ bounds that of $H$. Hence
	\begin{equation*}
		\chi=\frac{2\beta}{\kappa_1}
		=\frac{2}{\kappa_1}\Big(\frac{\bar g_\theta\bar h}{j_\theta}+\bar g_\gamma\Big)
		\le C|\delta|,
	\end{equation*}
	and Assumption~\ref{ass:feedback}\textup{(i)} holds with $\chi_0=1/2$ if $|\delta|\le\delta_0=\min\{1,1/(2C)\}$.

	We now prove (iv). At the true parameters, $h_i$ and the weights $\omega_{i,m}=\omega_{i,m}(\theta,\gamma)$ of Lemma~\ref{lem:weights} are functions of $(\eta_j)_{j\le i-1}$, and $q_i=-\sum_{m\ge0}\omega_{i,m}z_{i-2-m}$ with $\omega_{i,m}\ge0$ and $\sum_{m\ge0}\omega_{i,m}\le1$. Since $v_{i-2-m}$ is centred and independent of the innovations,
	\begin{equation*}
		a_\gamma=-\delta\kappa_qb,\qquad
		\E[h_iq_i^\top]=-\delta\,a_qb^\top,
	\end{equation*}
	where
	\begin{equation*}
		\kappa_q=\sum_{m\ge0}\E[f(\eta_{i-1})\omega_{i,m}f(\eta_{i-2-m})],\qquad
		a_q=\sum_{m\ge0}\E[h_i\omega_{i,m}f(\eta_{i-2-m})].
	\end{equation*}
	By (iii) and \eqref{eq:H}, with $a_\theta=a_\theta(\theta,\gamma)$,
	\begin{equation*}
		G_\theta=\delta\,b\,a_\theta^\top,\qquad
		G_\gamma=-\delta^2\kappa_qbb^\top,\qquad
		H=G_\theta^\top+\E[h_iq_i^\top]=\delta(a_\theta-a_q)b^\top.
	\end{equation*}
	Therefore
	\begin{equation*}
		A=\Sigma+G_\gamma-G_\theta J_\theta^{-1}H
		=\Sigma_v+\delta^2\big\{\sigma_f^2-\kappa_q
		-a_\theta^\top J_\theta^{-1}(a_\theta-a_q)\big\}bb^\top
		=\Sigma_v+\delta^2c_Abb^\top.
	\end{equation*}
	Since $f$ is bounded and $\sum_{m\ge0}\omega_{i,m}\le1$, we have $|\kappa_q|\le\|f\|_\infty^2$ and $\|a_\theta\|_2\vee\|a_q\|_2\le\|f\|_\infty\E\|h_i\|_2$, and $\lambda_{\min}(J_\theta)\ge2j_\theta$ by \eqref{eq:population-curvature}. Hence $|c_A|\le C$.

	Suppose now that $\delta^2|c_A|\le\kappa_1/2$. Then $\delta^2|c_A|\,b^\top\Sigma_v^{-1}b\le\delta^2|c_A|/\lambda_{\min}(\Sigma_v)<1/2$, and the Sherman--Morrison formula gives
	\begin{equation*}
		A^{-1}=\Sigma_v^{-1}
		-\frac{\delta^2c_A\,\Sigma_v^{-1}bb^\top\Sigma_v^{-1}}
		{1+\delta^2c_A\,b^\top\Sigma_v^{-1}b}.
	\end{equation*}
	Since $A$ is symmetric, $w_j=A^{-1}e_j$, which is the stated formula. In it, the coefficient of $\Sigma_v^{-1}b$ is at most $2\delta^2|c_A|\,\|\Sigma_v^{-1}b\|_\infty\le1$ in absolute value, because $\|\Sigma_v^{-1}b\|_\infty\le\|\Sigma_v^{-1}b\|_2\le1/\kappa_1$. Consequently
	\begin{equation*}
		\|A^{-1}\|_{L_1}=\max_{j\le p}\|w_j\|_1
		\le\|\Sigma_v^{-1}\|_{L_1}+\|\Sigma_v^{-1}b\|_1,\qquad
		\|w_j\|_0\le\|\Sigma_v^{-1}e_j\|_0+\|\Sigma_v^{-1}b\|_0.
	\end{equation*}
	If $\|\Sigma_v^{-1}\|_{L_1}$ and $\|\Sigma_v^{-1}b\|_1$ are bounded, parts \textup{(ii)} and \textup{(iii)} of Assumption~\ref{ass:ident2} follow. Part \textup{(i)} holds because the entries of $J_\theta$, $G_\theta$, $G_\gamma$ and $H$ are bounded by Lemma~\ref{lem:transmission} and \eqref{eq:transmission-weight-moments}, and $\lambda_{\min}(J_\theta)\ge2j_\theta$.

	It remains to prove (v). By Assumption~\ref{ass:norm}\textup{(iii)}, the law of $\eta_i$ has a density on an interval, and for all real $a$ and $c$ the function $x\mapsto\log x-a-cx$ has at most two zeros in $(0,\infty)$. Hence $\eta_i$ is not degenerate and $\nu_i$ is not almost surely a multiple of $\eta_i-1$, so that $\Var(\eta_i)>0$ and, by the Cauchy--Schwarz inequality,
	\begin{equation*}
		c_\nu=\Var(\nu_i)-\frac{\Cov(\nu_i,\eta_i)^2}{\Var(\eta_i)}>0.
	\end{equation*}
	For all real $x$ and $y$,
	\begin{equation*}
		\E\{x\nu_i-y(\eta_i-1)\}^2
		=x^2\Var(\nu_i)-2xy\Cov(\nu_i,\eta_i)+y^2\Var(\eta_i)\ge c_\nu x^2.
	\end{equation*}
	At the true parameters $\phi_i=(\eta_i-1)h_i$, the variables $w_j^\top z_{i-1}$ and $w_j^\top G_\theta J_\theta^{-1}h_i$ are $\mathcal I_{i-1}$-measurable, and $\eta_i$ is independent of $\mathcal I_{i-1}$. By \eqref{eq:influence},
	\begin{equation*}
		\E[W_i^2\mid\mathcal I_{i-1}]\ge c_\nu(w_j^\top z_{i-1})^2,\qquad
		\Omega_j\ge c_\nu\,w_j^\top\Sigma w_j\ge c_\nu\kappa_1\|w_j\|_2^2.
	\end{equation*}
	Finally, $Aw_j=e_j$ and $\opnorm{A}\le\opnorm{\Sigma_v}+\delta^2|c_A|\le C$ by Assumption~\ref{ass:design}\textup{(iii)} for $v_i$, so that $\|w_j\|_2\ge1/C$. This proves (v) with $c_\Omega=c_\nu\kappa_1/C^2$.
\end{proof}

\subsection*{Local bounds for the derivatives of the criterion}
The proof of Theorem~\ref{thm:debias} is based on expansions of the two estimating equations around $(\theta,\gamma)$. Their remainders are controlled by averages of derivatives over a neighbourhood of $(\theta,\gamma)$ that shrinks as $n$ increases. Let $\mathcal U_n\subset\Ncal$ be a deterministic convex set that contains $(\theta,\gamma)$ and is contained in
\begin{equation}\label{eq:k1-local-set}
 \left\{(t,d):\|t-\theta\|_2\le\bar r_{\theta,n},\quad
                  \|d-\gamma\|_1\le\bar r_{\gamma,n}\right\},
 \qquad
 \bar r_{\theta,n}\log(enp)+\bar r_{\gamma,n}\sqrt{\log(enp)}=O(1),
\end{equation}
for deterministic sequences $\bar r_{\theta,n}$ and $\bar r_{\gamma,n}$. Let $\mathcal Z$ denote the collection of the scalar entries of
\begin{equation}\label{eq:k1-collection}
 h_i,\quad q_i,\quad z_{i-1}h_i^\top,\quad z_{i-1}q_i^\top,\quad
 -\nabla_t\phi_i,\quad -\nabla_d\phi_i,\quad
 h_i(z_{i-1}+q_i)^\top,
\end{equation}
regarded as functions of $(t,d)$, and, with $\|(v,w)\|_*=\|v\|_2\vee\|w\|_\infty$ for $v\in\R^3$ and $w\in\R^p$, define
\begin{align}
 K_{1,n}&=\max_{\zeta\in\mathcal Z}\sup_{(t,d)\in\mathcal U_n}
 \left\|\frac1n\sum_i\nabla_{(t,d)}\zeta_i(t,d)\right\|_*,\label{eq:empirical-smooth}\\
 K_{2,n}&=\max_{f,a,l}\frac1n\sum_i(1+z_{i-1,l}^2)
       \sup_{(t,d)\in\mathcal U_n}|\partial_a f_i(t,d)|^2,\label{eq:weighted-smooth}
\end{align}
where the maximum in \eqref{eq:weighted-smooth} is over $f_i\in\{\log g_i,\phi_{i,1},\phi_{i,2},\phi_{i,3}\}$, over the partial derivatives $\partial_a$ with respect to the $p+3$ coordinates of $(t,d)$, and over $l\in[p]$. The derivatives are continuous by Lemma~\ref{lem:weights}. Lemmas~\ref{lem:local-K1} and~\ref{lem:local-K2} show that $K_{1,n}$ and $K_{2,n}$ are bounded in probability, and that under Assumption~\ref{ass:rate2} the set $\mathcal U_n$ can be chosen such that $(\hth,\hgam)\in\mathcal U_n$ with probability tending to one. All expansions below are carried out on this event.

\begin{lemmaA}[Local bound for first derivatives]\label{lem:local-K1}
Suppose Assumptions~\ref{ass:process}--\ref{ass:norm} hold, $c_\gamma=O(1)$ and $b_n\to0$. Then
\begin{equation*}
 \max_{\zeta\in\mathcal Z}\max_a\frac1n\sum_i
        \sup_{(t,d)\in\mathcal U_n}|\partial_a\zeta_i(t,d)|
        =O_p(1),\qquad K_{1,n}=O_p(1),
\end{equation*}
where the maximum over $a$ is over the $p+3$ coordinates of $(t,d)$. Moreover, if $\|\hth-\theta\|_2=O_p(r_{\theta,n})$, $\|\hgam-\gamma\|_1=O_p(r_{\gamma,n})$ and $\sqrt n(r_{\gamma,n}+r_{\theta,n})^2\to0$, then there are deterministic sequences $\bar r_{\theta,n}$ and $\bar r_{\gamma,n}$ satisfying the condition in \eqref{eq:k1-local-set} such that $\|\hth-\theta\|_2\le\bar r_{\theta,n}$ and $\|\hgam-\gamma\|_1\le\bar r_{\gamma,n}$ with probability tending to one.
\end{lemmaA}
\begin{proof}
	Throughout, $C,c>0$ denote constants independent of $i,n,p$, of
	$(t,d)\in\mathcal U_n$ and of the coordinates, which may change
	from line to line. They may depend on the bound in
	\eqref{eq:k1-local-set}. Let
	$L_n=\lceil C_L\log(enp)\rceil$ be the truncation level of
	Lemma~\ref{lem:uniform-window} with $B=2$, and let
	$\zeta_i^{[L_n]}$ denote $\zeta_i$ computed from $g_i^{[L_n]}$ in
	place of $g_i$. By that lemma,
	\begin{equation}\label{eq:K1-window-error}
		\max_{\zeta\in\mathcal Z}\max_a\max_{i\le n}
		\sup_{(t,d)\in\Ncal}
		|\partial_a\zeta_i(t,d)-\partial_a\zeta_i^{[L_n]}(t,d)|
		=O_p((np)^{-2}).
	\end{equation}
	For $i\le n$, $\zeta_i^{[L_n]}$ depends on the covariates only
	through $z_v$, $-L_n\le v\le n-1$. Let $\Omega_{1,n}$ be the
	event on which
	\begin{equation}\label{eq:recent-design-maximum}
		\max_{-L_n\le v\le n-1}\max_{l\le p}|z_{v,l}|
		\le C_z'\sqrt{\log(enp)}.
	\end{equation}
	By coordinatewise sub-Gaussianity and a union bound, for $C_z'$
	sufficiently large,
	\begin{equation*}
		\Prob(\Omega_{1,n}^c)
		\le2(n+L_n+1)p\,(enp)^{-C_z'^2/C_z^2}\to0.
	\end{equation*}

	Write
	$A_{i,m}(t,d)=t_1t_2^m\varepsilon_{i-1-m}(d)$, so that
	\begin{equation*}
		\log\frac{A_{i,m}(t,d)}{A_{i,m}(\theta,\gamma)}
		=\log\frac{t_1}{\theta_1}+m\log\frac{t_2}{\theta_2}
		-z_{i-2-m}^\top(d-\gamma).
	\end{equation*}
	By \eqref{eq:compact}, \eqref{eq:recent-design-maximum} and
	\eqref{eq:k1-local-set}, on $\Omega_{1,n}$, for $i\le n$ and
	$0\le m<L_n$,
	\begin{equation*}
		\left|\log\frac{A_{i,m}(t,d)}{A_{i,m}(\theta,\gamma)}\right|
		\le C(1+m)\bar r_{\theta,n}
		+C_z'\sqrt{\log(enp)}\,\bar r_{\gamma,n}
		\le C\{\bar r_{\theta,n}\log(enp)
		+\bar r_{\gamma,n}\sqrt{\log(enp)}\}\le C,
	\end{equation*}
	and $|\log\{c(t)/c(\theta)\}|\le C\bar r_{\theta,n}\le C$.
	Summing the terms of the filter,
	\begin{equation*}
		C^{-1}\le\frac{A_{i,m}(t,d)}{A_{i,m}(\theta,\gamma)}\le C,
		\qquad
		C^{-1}\le\frac{c(t)}{c(\theta)}\le C,\qquad
		C^{-1}\le\frac{g_i^{[L_n]}(t,d)}{g_i^{[L_n]}(\theta,\gamma)}
		\le C.
	\end{equation*}
	Moreover, by Lemma~\ref{lem:uniform-window} and
	$g_i^{[L_n]}\ge c_0$, the event $\Omega_{2,n}$ on which
	\begin{equation*}
		\max_{i\le n}
		\frac{g_i(\theta,\gamma)}{g_i^{[L_n]}(\theta,\gamma)}\le2
	\end{equation*}
	has probability tending to one. Let
	\begin{equation*}
		\pi_{i,0}^{[L_n]}(t,d)=\frac{c(t)}{g_i^{[L_n]}(t,d)},\qquad
		\omega_{i,m}^{[L_n]}(t,d)
		=\frac{A_{i,m}(t,d)}{g_i^{[L_n]}(t,d)}
	\end{equation*}
	denote the weights of the truncated filter, and $\pi_{i,0}$ and
	$\omega_{i,m}$ the weights of $g_i$ at $(\theta,\gamma)$. On
	$\Omega_{1,n}\cap\Omega_{2,n}$, uniformly over $i\le n$ and
	$(t,d)\in\mathcal U_n$,
	\begin{equation}\label{eq:local-atom-comparison}
		\begin{gathered}
			\pi_{i,0}^{[L_n]}(t,d)\le C\pi_{i,0},\qquad
			\omega_{i,m}^{[L_n]}(t,d)\le C\omega_{i,m}
			\quad(0\le m<L_n),\\
			a_i^{[L_n]}(t,d):=
			\frac{\varepsilon_i(d)}{g_i^{[L_n]}(t,d)}\le C\eta_i,
		\end{gathered}
	\end{equation}
	where the last inequality also uses
	$\varepsilon_i(d)=\varepsilon_ie^{-z_{i-1}^\top(d-\gamma)}
	\le C\varepsilon_i$.

	For integers $\kappa\ge1$ and $\iota\in\{1,2\}$ define the
	envelopes
	\begin{equation}\label{eq:cubic-envelope}
		F_{i,l}^{\kappa,\iota}=(1+\eta_i)^\iota
		\Big[1+|z_{i-1,l}|^\kappa
		+\sum_{m\ge0}\omega_{i,m}
		\{(1+m)^\kappa+|z_{i-2-m,l}|^\kappa\}\Big],
		\qquad l\le p,
	\end{equation}
	and put $F_{i,l}=F_{i,l}^{3,1}$. We show that, for each
	$\zeta\in\mathcal Z$ and each coordinate $a$, there is a set
	$I\subset[p]$ with $|I|\le3$ such that, on
	$\Omega_{1,n}\cap\Omega_{2,n}$,
	\begin{equation}\label{eq:cubic-domination}
		\sup_{(t,d)\in\mathcal U_n}|\partial_a\zeta_i^{[L_n]}(t,d)|
		\le C\sum_{l\in I\cup\{1\}}F_{i,l},\qquad i\le n.
	\end{equation}
	Fix $(t,d)\in\mathcal U_n$ and let
	$H_{i,\alpha}^{[L_n]}=\partial^\alpha g_i^{[L_n]}/g_i^{[L_n]}$,
	evaluated at $(t,d)$. As in the proof of
	Theorem~\ref{e:uniformmax}, every $\zeta_i^{[L_n]}$ has the form
	\eqref{eq:affine-ratio-form}, with $H_{i,\alpha}^{[L_n]}$ and
	$a_i^{[L_n]}$ in place of $H_{i,\alpha}$ and $a_i$, and, as in
	the proof of Lemma~\ref{lem:population-neighbourhood},
	\begin{equation*}
		\partial_bH_{i,\alpha}^{[L_n]}
		=H_{i,\alpha+b}^{[L_n]}-H_{i,b}^{[L_n]}H_{i,\alpha}^{[L_n]},
		\qquad
		\partial_{t_k}a_i^{[L_n]}=-a_i^{[L_n]}H_{i,t_k}^{[L_n]},\qquad
		\partial_{d_l}a_i^{[L_n]}
		=-a_i^{[L_n]}(z_{i-1,l}+H_{i,d_l}^{[L_n]}).
	\end{equation*}
	Hence $\partial_a\zeta_i^{[L_n]}$ is a sum of a bounded number of
	terms of the form
	\begin{equation*}
		c\,(a_i^{[L_n]})^{\iota'}\prod_{j\le J}x_j,
		\qquad\iota'\in\{0,1\},\quad|c|\le2,
	\end{equation*}
	where each $x_j$ is either a coordinate $z_{i-1,l}$, of order
	one, or a normalised derivative $H_{i,\alpha}^{[L_n]}$ with
	$1\le|\alpha|\le3$, of order $|\alpha|$, and the orders of
	$x_1,\ldots,x_J$ add up to at most three. Let $I$ be the set of
	the indices $l$ of the coordinates $z_{i-1,l}$ and of the
	derivatives with respect to $d_l$ that occur in these terms, so
	that $|I|\le3$, and put
	\begin{equation*}
		f_*=1+\sum_{l\in I}|z_{i-1,l}|,\qquad
		f_m=1+m+\sum_{l\in I}(|z_{i-1,l}|+|z_{i-2-m,l}|),
		\qquad
		\langle f^r\rangle=\pi_{i,0}^{[L_n]}f_*^r
		+\sum_{m<L_n}\omega_{i,m}^{[L_n]}f_m^r.
	\end{equation*}
	By the feature bound in the proof of Lemma~\ref{lem:memory} and
	\eqref{eq:compact},
	\begin{equation*}
		|\psi_{i,*,\alpha}|\le C\le Cf_*^{|\alpha|},\qquad
		|\psi_{i,m,\alpha}|\le Cf_m^{|\alpha|},\qquad
		|z_{i-1,l}|\le f_*\wedge f_m\quad(l\in I),
	\end{equation*}
	and the weights are non-negative and sum to one. Hence
	\begin{equation*}
		|H_{i,\alpha}^{[L_n]}|\le C\langle f^{|\alpha|}\rangle,\qquad
		|z_{i-1,l}|\le\langle f\rangle,\qquad
		\langle f^r\rangle\le\langle f^3\rangle^{r/3}
		\quad(1\le r\le3),
	\end{equation*}
	where the last inequality is Jensen's inequality. Since
	$f_*,f_m\ge1$, a product of factors whose orders add up to at
	most three is bounded by $C\langle f^3\rangle$, and therefore
	\begin{equation*}
		|\partial_a\zeta_i^{[L_n]}(t,d)|
		\le C(1+a_i^{[L_n]}(t,d))\langle f^3\rangle.
	\end{equation*}
	By \eqref{eq:local-atom-comparison} and
	$(x_1+\cdots+x_v)^3\le v^2(x_1^3+\cdots+x_v^3)$ for
	$x_b\ge0$, with $v\le8$,
	\begin{equation*}
		\begin{aligned}
			(1+a_i^{[L_n]}(t,d))\langle f^3\rangle
			&\le C(1+\eta_i)\Big\{\pi_{i,0}f_*^3
			+\sum_{m\ge0}\omega_{i,m}f_m^3\Big\}\\
			&\le C(1+\eta_i)\Big\{1+\sum_{m\ge0}\omega_{i,m}(1+m)^3\\
			&\qquad\qquad\qquad+\sum_{l\in I}\Big(|z_{i-1,l}|^3
			+\sum_{m\ge0}\omega_{i,m}|z_{i-2-m,l}|^3\Big)\Big\}\\
			&\le C\sum_{l\in I\cup\{1\}}F_{i,l},
		\end{aligned}
	\end{equation*}
	which proves \eqref{eq:cubic-domination}.

	We now show that, for all fixed $\kappa\ge1$ and
	$\iota\in\{1,2\}$,
	\begin{equation}\label{eq:envelope-lln}
		\max_{l\le p}\frac1n\sum_iF_{i,l}^{\kappa,\iota}=O_p(1).
	\end{equation}
	Write
	\begin{equation*}
		\varphi_m(v)=(1+m)^\kappa+|v|^\kappa,\qquad
		T_{i,l}=\sum_{m\ge0}\omega_{i,m}\varphi_m(z_{i-2-m,l}).
	\end{equation*}
	By \eqref{eq:weighted-tail} with $L=0$,
	Assumption~\ref{ass:process}\textup{(ii)} and H\"older's
	inequality, for every fixed $q\ge1$,
	\begin{equation}\label{eq:cubic-envelope-moments}
		\sup_{l\le p}\tnorm{T_{i,l}}_q\le C_q,\qquad
		\sup_{l\le p}\tnorm{F_{i,l}^{\kappa,\iota}}_q\le C_q.
	\end{equation}
	For $L,M\ge1$, with $c_M$, $e_M$ and
	$\delta_{i,L}=\sum_{m\ge L}\omega_{i,m}$ as in the proofs of
	Lemmas~\ref{lem:inherit} and~\ref{lem:memory}, define
	\begin{equation*}
		T_{i,l}^{M}=\sum_{m\ge0}\omega_{i,m}
		\varphi_m(c_M(z_{i-2-m,l})),\qquad
		T_{i,l}^{L,M}=\sum_{m<L}\omega_{i,m}^{[L]}
		\varphi_m(c_M(z_{i-2-m,l})),
	\end{equation*}
	and
	\begin{equation*}
		\begin{aligned}
			F_{i,l}^{M}&=(1+\eta_i\wedge M)^\iota
			\big[1+|c_M(z_{i-1,l})|^\kappa+T_{i,l}^M\big],\\
			F_{i,l}^{L,M}&=\{1+e_M(\log\varepsilon_i-\log g_i^{[L]})\}^\iota
			\big[1+|c_M(z_{i-1,l})|^\kappa+T_{i,l}^{L,M}\big],
		\end{aligned}
	\end{equation*}
	where all weights are evaluated at $(\theta,\gamma)$, so that
	$F_{i,l}^{L,M}$ is a function of $(X_{i-L-1},\ldots,X_i)$. Since
	\begin{equation*}
		\big||v|^\kappa-|c_M(v)|^\kappa\big|\le M^{-r}|v|^{\kappa+r},
		\qquad
		0\le\eta_i-\eta_i\wedge M\le M^{-r}\eta_i^{1+r},
	\end{equation*}
	Minkowski's and Cauchy--Schwarz inequalities give, for every
	fixed $s\ge1$ and $r>0$,
	\begin{equation*}
		\tnorm{|z_{i-1,l}|^\kappa-|c_M(z_{i-1,l})|^\kappa}_s
		+\tnorm{T_{i,l}-T_{i,l}^M}_s
		+\tnorm{(1+\eta_i)^\iota-(1+\eta_i\wedge M)^\iota}_s
		\le C_{s,r}M^{-r},
	\end{equation*}
	and hence, by H\"older's inequality,
	\begin{equation*}
		\E|F_{i,l}^{\kappa,\iota}-F_{i,l}^M|\le C_rM^{-r}.
	\end{equation*}
	Next, as in the proof of Lemma~\ref{lem:memory},
	$\omega_{i,m}=(1-\delta_{i,L})\omega_{i,m}^{[L]}$ for $m<L$, so
	that
	\begin{equation*}
		T_{i,l}^M-T_{i,l}^{L,M}
		=\sum_{m\ge L}\omega_{i,m}\varphi_m(c_M(z_{i-2-m,l}))
		-\delta_{i,L}T_{i,l}^{L,M},\qquad
		\tnorm{T_{i,l}^M-T_{i,l}^{L,M}}_s\le C_se^{-c_sL},
	\end{equation*}
	by \eqref{eq:weighted-tail} and the corresponding bound for the
	weights $\omega_{i,m}^{[L]}$. Moreover, since $\iota\le2$,
	\begin{equation*}
		\big|\{1+e_M(\log\varepsilon_i-\log g_i^{[L]})\}^\iota
		-(1+\eta_i\wedge M)^\iota\big|
		\le2(1+M)M|\log g_i-\log g_i^{[L]}|.
	\end{equation*}
	By \eqref{eq:log-memory} and H\"older's inequality,
	\begin{equation*}
		\E|F_{i,l}^M-F_{i,l}^{L,M}|\le CM^2e^{-cL},
	\end{equation*}
	so that, for every $r>0$,
	\begin{equation}\label{eq:envelope-approx}
		\E|F_{i,l}^{\kappa,\iota}-F_{i,l}^{L,M}|
		\le C_r\{M^{-r}+M^2e^{-c_rL}\}.
	\end{equation}
	Regard $F_{i,l}^{L,M}$ as a function of the inputs
	$\xi_m=\log\varepsilon_{i-1-m}$, $-1\le m<L$, and of the clipped
	coordinates, as in the proof of Lemma~\ref{lem:inherit}. For
	$m<L$,
	\begin{equation*}
		0\le\varphi_m(c_M(v))\le(1+L)^\kappa+M^\kappa,\qquad
		\frac{\partial T_{i,l}^{L,M}}{\partial\xi_m}
		=\omega_{i,m}^{[L]}\{\varphi_m(c_M(z_{i-2-m,l}))-T_{i,l}^{L,M}\},
	\end{equation*}
	and
	\begin{equation*}
		\operatorname{Lip}(|c_M|^\kappa)\le\kappa M^{\kappa-1},\qquad
		1\le\{1+e_M\}^\iota\le(1+M)^2,\qquad
		\operatorname{Lip}(\{1+e_M\}^\iota)\le2(1+M)M.
	\end{equation*}
	Together with the Lipschitz bounds for $\log g_i^{[L]}$ and for
	$\log\varepsilon_j$ in that proof,
	\begin{equation}\label{eq:envelope-lip}
		\operatorname{Lip}(F_{i,l}^{L,M})
		\le C(1+L)^\kappa(1+M)^{\kappa+2}.
	\end{equation}
	Since \eqref{eq:envelope-approx} and \eqref{eq:envelope-lip} are
	of the form \eqref{eq:approx-error} and \eqref{eq:approx-lip},
	uniformly in $l\le p$, \eqref{eq:transfer-budget} with $L$ and
	$M$ as in the proof of Lemma~\ref{lem:inherit} gives
	\begin{equation*}
		\tau_{F_l^{\kappa,\iota}}(k)\le Ck^{-\astar},\qquad k\ge1,
	\end{equation*}
	uniformly in $l\le p$. By \eqref{eq:cubic-envelope-moments}, the
	inequality \eqref{eq:FN} applies to the $p$ centred variables
	$F_{i,l}^{\kappa,\iota}-\E F_{i,l}^{\kappa,\iota}$ and gives
	\begin{equation*}
		\Prob\Big\{\max_{l\le p}\frac1n\sum_iF_{i,l}^{\kappa,\iota}
		>C+a_n\Big\}\le\delta_n.
	\end{equation*}
	Since $a_n\le b_n\to0$, this proves \eqref{eq:envelope-lln}.

	By
	\eqref{eq:cubic-domination} and \eqref{eq:envelope-lln} with
	$(\kappa,\iota)=(3,1)$, on $\Omega_{1,n}\cap\Omega_{2,n}$,
	\begin{equation*}
		\max_{\zeta\in\mathcal Z}\max_a\frac1n\sum_i
		\sup_{(t,d)\in\mathcal U_n}|\partial_a\zeta_i^{[L_n]}(t,d)|
		\le4C\max_{l\le p}\frac1n\sum_iF_{i,l}=O_p(1).
	\end{equation*}
	Together with \eqref{eq:K1-window-error}, this proves the first
	bound of the lemma. Since
	$\|v\|_2\le\sqrt3\|v\|_\infty$ for $v\in\R^3$,
	\begin{equation*}
		K_{1,n}\le\sqrt3\max_{\zeta\in\mathcal Z}\max_a\frac1n\sum_i
		\sup_{(t,d)\in\mathcal U_n}|\partial_a\zeta_i(t,d)|=O_p(1).
	\end{equation*}

	For the last assertion, as in the proof of
	Proposition~\ref{prop:uniform-estimation}, $b_n\to0$ and
	$\sqrt n(r_{\gamma,n}+r_{\theta,n})^2\to0$ give
	\begin{equation*}
		\log(enp)=O(\log n),\qquad
		r_{\gamma,n}+r_{\theta,n}=o(n^{-1/4}),\qquad
		r_{\theta,n}\log(enp)+r_{\gamma,n}\sqrt{\log(enp)}\to0.
	\end{equation*}
	Choose a deterministic sequence $c_n\to\infty$ such that
	$c_n\{r_{\theta,n}\log(enp)+r_{\gamma,n}\sqrt{\log(enp)}\}\to0$,
	and put
	\begin{equation*}
		\bar r_{\theta,n}=c_nr_{\theta,n},\qquad
		\bar r_{\gamma,n}=c_nr_{\gamma,n}.
	\end{equation*}
	These sequences satisfy the condition in
	\eqref{eq:k1-local-set}, and, since $c_n\to\infty$,
	\begin{equation*}
		\Prob\{\|\hth-\theta\|_2\le\bar r_{\theta,n},\
		\|\hgam-\gamma\|_1\le\bar r_{\gamma,n}\}\to1.
	\end{equation*}
\end{proof}

\begin{lemmaA}[Local bound for squared derivatives]\label{lem:local-K2}
Under the assumptions of Lemma~\ref{lem:local-K1},
\begin{equation*}
 K_{2,n}=O_p(1).
\end{equation*}
\end{lemmaA}
\begin{proof}
	We use the notation, the constants and the events
	$\Omega_{1,n}$ and $\Omega_{2,n}$ of the proof of
	Lemma~\ref{lem:local-K1}. Let $f_i^{[L_n]}$ denote
	$\log g_i^{[L_n]}$ or a coordinate of
	$\phi_i^{[L_n]}=(a_i^{[L_n]}-1)\nabla_t\log g_i^{[L_n]}$. By
	Lemma~\ref{lem:uniform-window},
	\begin{equation}\label{eq:K2-window-error}
		\epsilon_n:=\max_{i\le n}\max_{f,a}
		\sup_{(t,d)\in\mathcal U_n}
		|\partial_af_i(t,d)-\partial_af_i^{[L_n]}(t,d)|
		=O_p((np)^{-2}).
	\end{equation}
	Write $K_{2,n}^{[L_n]}$ for \eqref{eq:weighted-smooth} with
	$f_i^{[L_n]}$ in place of $f_i$. Since
	$|v+w|^2\le2|v|^2+2|w|^2$, and by
	\eqref{eq:recent-design-maximum} and \eqref{eq:K2-window-error},
	\begin{equation}\label{eq:K2-transfer}
		K_{2,n}\le2K_{2,n}^{[L_n]}
		+2\Big(1+\max_{i\le n,\,l\le p}z_{i-1,l}^2\Big)\epsilon_n^2
		=2K_{2,n}^{[L_n]}+o_p(1).
	\end{equation}

	Let $E_{i,k}=F_{i,k}^{6,2}$ be the envelope
	\eqref{eq:cubic-envelope} with $(\kappa,\iota)=(6,2)$, that is,
	\begin{equation*}
		E_{i,k}=(1+\eta_i)^2\Big[1+|z_{i-1,k}|^6
		+\sum_{m\ge0}\omega_{i,m}
		\{(1+m)^6+|z_{i-2-m,k}|^6\}\Big],\qquad k\le p.
	\end{equation*}
	Fix $f$, a coordinate $a$ and $l\le p$, and let $I=\{l\}$ if $a$
	is a coordinate of $t$ and $I=\{l,k\}$ if $a=d_k$. We show that,
	on $\Omega_{1,n}\cap\Omega_{2,n}$,
	\begin{equation}\label{eq:sextic-domination}
		(1+z_{i-1,l}^2)\sup_{(t,d)\in\mathcal U_n}
		|\partial_af_i^{[L_n]}(t,d)|^2
		\le C\sum_{k\in I}E_{i,k},\qquad i\le n.
	\end{equation}
	Fix $(t,d)\in\mathcal U_n$ and let $f_*$, $f_m$ and
	$\langle\cdot\rangle$ be defined as in the proof of
	Lemma~\ref{lem:local-K1} for this set $I$. For $r\le3$,
	\begin{equation*}
		\partial_a\log g_i^{[L_n]}=H_{i,a}^{[L_n]},\qquad
		\partial_a\phi_{i,r}^{[L_n]}
		=(a_i^{[L_n]}-1)\big(H_{i,t_r+a}^{[L_n]}
		-H_{i,a}^{[L_n]}H_{i,t_r}^{[L_n]}\big)
		+(\partial_aa_i^{[L_n]})H_{i,t_r}^{[L_n]},
	\end{equation*}
	where
	\begin{equation*}
		\partial_aa_i^{[L_n]}=
		\begin{cases}
			-a_i^{[L_n]}H_{i,a}^{[L_n]},&a\text{ a coordinate of }t,\\
			-a_i^{[L_n]}(z_{i-1,k}+H_{i,a}^{[L_n]}),&a=d_k.
		\end{cases}
	\end{equation*}
	By the bounds in the proof of Lemma~\ref{lem:local-K1} and
	Jensen's inequality,
	\begin{equation*}
		|H_{i,a}^{[L_n]}|+|H_{i,t_r}^{[L_n]}|+|z_{i-1,k}|
		\le C\langle f\rangle,\qquad
		|H_{i,t_r+a}^{[L_n]}|\le C\langle f^2\rangle,\qquad
		\langle f\rangle^2\le\langle f^2\rangle,
	\end{equation*}
	so that
	\begin{equation*}
		|\partial_af_i^{[L_n]}(t,d)|
		\le C(1+a_i^{[L_n]}(t,d))\langle f^2\rangle.
	\end{equation*}
	Since $l\in I$ and by Jensen's inequality,
	\begin{equation*}
		1+z_{i-1,l}^2\le f_*^2\wedge f_m^2,\qquad
		1+z_{i-1,l}^2\le\langle f^2\rangle,\qquad
		\langle f^2\rangle^3\le\langle f^6\rangle,
	\end{equation*}
	and therefore
	\begin{equation*}
		(1+z_{i-1,l}^2)|\partial_af_i^{[L_n]}(t,d)|^2
		\le C(1+a_i^{[L_n]}(t,d))^2\langle f^2\rangle^3
		\le C(1+a_i^{[L_n]}(t,d))^2\langle f^6\rangle.
	\end{equation*}
	By \eqref{eq:local-atom-comparison} and
	$(x_1+\cdots+x_v)^6\le v^5(x_1^6+\cdots+x_v^6)$ for $x_b\ge0$,
	with $v\le6$,
	\begin{equation*}
		\begin{aligned}
			(1+a_i^{[L_n]}(t,d))^2\langle f^6\rangle
			&\le C(1+\eta_i)^2\Big\{\pi_{i,0}f_*^6
			+\sum_{m\ge0}\omega_{i,m}f_m^6\Big\}\\
			&\le C(1+\eta_i)^2\Big\{1+\sum_{m\ge0}\omega_{i,m}(1+m)^6\\
			&\qquad\qquad\qquad+\sum_{k\in I}\Big(|z_{i-1,k}|^6
			+\sum_{m\ge0}\omega_{i,m}|z_{i-2-m,k}|^6\Big)\Big\}\\
			&\le C\sum_{k\in I}E_{i,k},
		\end{aligned}
	\end{equation*}
	which proves \eqref{eq:sextic-domination}.

	By \eqref{eq:sextic-domination}, where $|I|\le2$, and
	\eqref{eq:envelope-lln} with $(\kappa,\iota)=(6,2)$, on
	$\Omega_{1,n}\cap\Omega_{2,n}$,
	\begin{equation*}
		K_{2,n}^{[L_n]}\le2C\max_{k\le p}\frac1n\sum_iE_{i,k}=O_p(1),
	\end{equation*}
	and \eqref{eq:K2-transfer} gives $K_{2,n}=O_p(1)$. If the
	recursion is started from a fixed initial value, the same bound
	follows from Lemma~\ref{lem:initialize}.
\end{proof}

\begin{lemmaA}[Sample counterparts of the population matrices]\label{lem:block}
Suppose the assumptions of Theorem~\ref{thm:debias} hold. Then the matrices \eqref{eq:sample-G}--\eqref{eq:info-H}, evaluated at $(\theta,\gamma)$, differ from their population counterparts $G_\theta$, $G_\gamma$, $J_\theta$ and $H$ by $O_p(b_n)$ in maximum norm, and their values at $(\hth,\hgam)$ and at $(\theta,\gamma)$ differ by $O_p(D_n)$ in maximum norm. For the $3\times3$ matrices, the same holds in operator norm. Moreover, with
\begin{equation*}
 A_n=\hSig+G_{\gamma,n}
       -G_{\theta,n}J_{\theta,n}^{-1}H_n,
\end{equation*}
where the matrices on the right-hand side are evaluated at $(\theta,\gamma)$,
\begin{equation*}
 \maxnorm{A_n-A}=O_p(b_n),\qquad
 \maxnorm{\hA-A}=O_p(\rho_n),\qquad
 \maxnorm{\hA-A_n}=O_p(\rho_n),
\end{equation*}
and $\maxnorm{H_n-H_n^{\rm I}}=O_p(a_n)$.
\end{lemmaA}
\begin{proof}
	Throughout, $C>0$ denotes constants independent of $n$ and $p$.
	By Lemma~\ref{lem:inherit}, \eqref{eq:transmaps} and
	\eqref{eq:H}, the at most $Cp^2$ centred entries of the summands
	of $\hSig$ and of \eqref{eq:sample-G}--\eqref{eq:info-H} at
	$(\theta,\gamma)$ satisfy the conditions of
	Lemma~\ref{lem:fuknagaev}. Since $L_n(Cp^2,\delta_n)\le Cb_n$,
	\eqref{eq:FN} gives
	\begin{equation*}
		\begin{aligned}
			&\maxnorm{\hSig-\Sigma}+\maxnorm{G_{\theta,n}-G_\theta}
			+\maxnorm{G_{\gamma,n}-G_\gamma}\\
			&\qquad+\maxnorm{J_{\theta,n}-J_\theta}+\maxnorm{H_n-H}
			+\maxnorm{H_n^{\rm I}-H}=O_p(b_n).
		\end{aligned}
	\end{equation*}
	By Assumption~\ref{ass:rate2} and Lemma~\ref{lem:local-K1},
	there is a set $\mathcal U_n$ as in \eqref{eq:k1-local-set} with
	\begin{equation*}
		\Prob\{(\hth,\hgam)\in\mathcal U_n\}\to1,\qquad K_{1,n}=O_p(1).
	\end{equation*}
	On this event, with
	$(t_u,d_u)=(\theta+u\dt,\gamma+u\dg)\in\mathcal U_n$, the
	definition \eqref{eq:empirical-smooth} gives, uniformly over
	$\zeta\in\mathcal Z$,
	\begin{equation*}
		\begin{aligned}
			\left|\frac1n\sum_i\{\zeta_i(\hth,\hgam)
			-\zeta_i(\theta,\gamma)\}\right|
			&=\left|\int_0^1\Big\{\frac1n\sum_i
			\nabla_{(t,d)}\zeta_i(t_u,d_u)\Big\}^\top
			\begin{pmatrix}\dt\\\dg\end{pmatrix}du\right|\\
			&\le K_{1,n}(\|\dt\|_2+\|\dg\|_1)=O_p(D_n).
		\end{aligned}
	\end{equation*}
	Hence the matrices \eqref{eq:sample-G}--\eqref{eq:info-H} at
	$(\hth,\hgam)$ and at $(\theta,\gamma)$ differ by $O_p(D_n)$ in
	maximum norm. Since
	\begin{equation*}
		\opnorm{M}\le3\maxnorm{M}\quad(M\in\R^{3\times3}),\qquad
		\lambda_{\min}(J_\theta)\ge j_0,\qquad
		U^{-1}-V^{-1}=U^{-1}(V-U)V^{-1},
	\end{equation*}
	and $b_n\to0$, $D_n\to0$, with probability tending to one,
	\begin{equation*}
		\opnorm{J_{\theta,n}^{-1}}+\opnorm{\hJ^{-1}}\le\frac4{j_0},
		\qquad
		\opnorm{J_{\theta,n}^{-1}-J_\theta^{-1}}=O_p(b_n),\qquad
		\opnorm{\hJ^{-1}-J_{\theta,n}^{-1}}=O_p(D_n).
	\end{equation*}
	For $G_1,G_2\in\R^{p\times3}$, $U_1,U_2\in\R^{3\times3}$ and
	$H_1,H_2\in\R^{3\times p}$,
	\begin{equation*}
		\begin{aligned}
			\maxnorm{G_1U_1H_1-G_2U_2H_2}
			&\le9\big\{\maxnorm{G_1-G_2}\maxnorm{U_1}\maxnorm{H_1}\\
			&\qquad+\maxnorm{G_2}\maxnorm{U_1-U_2}\maxnorm{H_1}\\
			&\qquad+\maxnorm{G_2}\maxnorm{U_2}\maxnorm{H_1-H_2}\big\},
		\end{aligned}
	\end{equation*}
	without a factor depending on $p$. The entries of $G_\theta$ and
	$H$ are bounded by Assumption~\ref{ass:ident2}\textup{(i)}, and
	\begin{equation*}
		\maxnorm{\hH-H_n}
		\le\maxnorm{H_n^{\rm I}(\hth,\hgam)-H_n^{\rm I}}
		+\maxnorm{H_n^{\rm I}-H_n}=O_p(D_n+b_n).
	\end{equation*}
	Applying the product inequality to
	$(G_{\theta,n},J_{\theta,n}^{-1},H_n)$ and
	$(G_\theta,J_\theta^{-1},H)$, and to $(\hGt,\hJ^{-1},\hH)$ and
	$(G_{\theta,n},J_{\theta,n}^{-1},H_n)$,
	\begin{equation*}
		\maxnorm{A_n-A}=O_p(b_n),\qquad
		\maxnorm{\hA-A_n}=O_p(\rho_n),\qquad
		\maxnorm{\hA-A}=O_p(\rho_n),
	\end{equation*}
	which are the rates for $A_n$ and $\hA$ in the lemma. Finally,
	at $(\theta,\gamma)$
	the formula for $\nabla_d\phi_i$ in Section~\ref{sec:jacobian}
	gives
	\begin{equation*}
		H_n-H_n^{\rm I}
		=\frac1n\sum_i(\eta_i-1)
		\{h_i(z_{i-1}+q_i)^\top-\nabla_d\nabla_t\log g_i\}.
	\end{equation*}
	The $3p$ entries of the summands are differences of entries of
	\eqref{eq:true-collection} and have mean zero, because
	$\E[\eta_i\mid\Gcal_{i-1}]=1$. Hence \eqref{eq:FN} with $M=3p$
	gives
	\begin{equation*}
		\Prob\{\maxnorm{H_n-H_n^{\rm I}}>3a_n\}\le\delta_n.
	\end{equation*}
\end{proof}

\begin{lemmaA}[Feasibility and rate for the direction]\label{lem:direction}
The following hold.
\begin{enumerate}
\item[(i)] Let $M\in\R^{p\times p}$ and $\mu\in(0,1)$. A vector $w$
minimises $\|w\|_1$ subject to $\|M^\top w-e_j\|_\infty\le\mu$ if and
only if $w/(1-\mu)$ minimises $\|w\|_1$ subject to $(M^\top w)_j=1$ and
$\max_{k\ne j}|(M^\top w)_k|\le\mu/(1-\mu)$. Every such $w$ satisfies
$(M^\top w)_j=1-\mu$.
\item[(ii)] Under the assumptions of Theorem~\ref{thm:debias}, with
probability tending to one the programme in \eqref{eq:Ahat} is feasible
and $\|\hw_j\|_1\le(1+\mu_n)C_w$. Moreover,
\begin{equation*}
 \|\hw_j-w_j\|_\infty=O_p(\mu_n),\qquad
 \|\hw_j-w_j\|_1=O_p(s_j\mu_n).
\end{equation*}
\end{enumerate}
\end{lemmaA}
\begin{proof}
	For part (i), let $w$ satisfy $\|M^\top w-e_j\|_\infty\le\mu$
	and put $c=(M^\top w)_j$ and $t=(1-\mu)/c$, so that
	$c\ge1-\mu>0$ and $t\le1$. Then
	\begin{equation*}
		(M^\top tw)_j=1-\mu,\qquad
		\max_{k\ne j}|(M^\top tw)_k|\le t\mu\le\mu,\qquad
		\|tw\|_1=t\|w\|_1,
	\end{equation*}
	so that $tw$ satisfies the constraint, and
	$\|tw\|_1<\|w\|_1$ if $c>1-\mu$, because $w\ne0$ for $\mu<1$.
	Hence every minimiser satisfies $(M^\top w)_j=1-\mu$, and the
	minimisers are the vectors of smallest $\ell_1$ norm in the set
	\begin{equation*}
		\Big\{w\in\R^p:(M^\top w)_j=1-\mu,\
		\max_{k\ne j}|(M^\top w)_k|\le\mu\Big\}.
	\end{equation*}
	The map $w\mapsto w/(1-\mu)$ is a bijection from this set onto
	the set of $w$ with $(M^\top w)_j=1$ and
	$\max_{k\ne j}|(M^\top w)_k|\le\mu/(1-\mu)$, and it multiplies
	the $\ell_1$ norm by $1/(1-\mu)$. This proves part (i).

	For part (ii), put $\widetilde\mu_n=\mu_n/(1+\mu_n)$, so that
	$\widetilde\mu_n/(1-\widetilde\mu_n)=\mu_n$ and
	$1/(1-\widetilde\mu_n)=1+\mu_n$. Each of the two programmes of
	part (i) has a minimiser whenever its constraints are satisfied
	by some $w$. Hence, by part (i) with $M=\hA$ and
	$\mu=\widetilde\mu_n$, the programme in \eqref{eq:Ahat} is
	feasible if and only if the constraint
	$\|\hA^\top w-e_j\|_\infty\le\widetilde\mu_n$ is satisfied by
	some $w$, and then
	\begin{equation*}
		\widetilde w_j=\frac{\hw_j}{1+\mu_n}
		\in\argmin_{w\in\R^p}\|w\|_1
		\quad\text{subject to}\quad
		\|\hA^\top w-e_j\|_\infty\le\widetilde\mu_n.
	\end{equation*}
	Since $A^\top w_j=e_j$ and $\|w_j\|_1\le C_w$,
	Lemma~\ref{lem:block} gives
	\begin{equation*}
		\|\hA^\top w_j-e_j\|_\infty
		=\|(\hA-A)^\top w_j\|_\infty
		\le C_w\maxnorm{\hA-A}=O_p(\rho_n).
	\end{equation*}
	Since $s_j\mu_n\to0$ and $s_j\ge1$, we have $\mu_n\to0$ and
	$\widetilde\mu_n\ge\mu_n/2$ for all sufficiently large $n$, and
	$\mu_n=C_{\mu,n}\rho_n$ with $C_{\mu,n}\to\infty$. Hence
	\begin{equation*}
		\Prob\{\|\hA^\top w_j-e_j\|_\infty\le\widetilde\mu_n\}\to1.
	\end{equation*}
	On this event the programme in \eqref{eq:Ahat} is feasible, and,
	with $\Delta=\widetilde w_j-w_j$, the minimality of
	$\widetilde w_j$ and the constraint, which both $\widetilde w_j$
	and $w_j$ satisfy, give
	\begin{equation*}
		\|\widetilde w_j\|_1\le\|w_j\|_1\le C_w,\qquad
		\|\hA^\top\Delta\|_\infty\le2\widetilde\mu_n\le2\mu_n,\qquad
		\|\Delta\|_1\le2C_w,
	\end{equation*}
	and consequently
	\begin{equation*}
		\|A^\top\Delta\|_\infty
		\le\|\hA^\top\Delta\|_\infty
		+\maxnorm{\hA-A}\|\Delta\|_1
		\le2\mu_n+2C_w\maxnorm{\hA-A}=O_p(\mu_n).
	\end{equation*}
	The maximum absolute row sum of $A^{-\top}$ equals
	$\|A^{-1}\|_{L_1}\le C_A$, by
	Assumption~\ref{ass:ident2}\textup{(ii)}. Hence
	\begin{equation*}
		\|\Delta\|_\infty
		=\|A^{-\top}A^\top\Delta\|_\infty
		\le\|A^{-1}\|_{L_1}\|A^\top\Delta\|_\infty=O_p(\mu_n).
	\end{equation*}
	Let $S_j=\supp(w_j)$. The minimality of $\widetilde w_j$ and the
	triangle inequality give
	\begin{equation*}
		\|w_j\|_1\ge\|\widetilde w_j\|_1
		=\|w_{j,S_j}+\Delta_{S_j}\|_1+\|\Delta_{S_j^c}\|_1
		\ge\|w_j\|_1-\|\Delta_{S_j}\|_1+\|\Delta_{S_j^c}\|_1,
	\end{equation*}
	so that $\|\Delta_{S_j^c}\|_1\le\|\Delta_{S_j}\|_1$. Therefore,
	\begin{equation*}
		\|\Delta\|_1\le2\|\Delta_{S_j}\|_1
		\le2s_j\|\Delta\|_\infty=O_p(s_j\mu_n).
	\end{equation*}
	Finally, $\|\hw_j\|_1=(1+\mu_n)\|\widetilde w_j\|_1\le(1+\mu_n)C_w$
	and $\hw_j-w_j=(1+\mu_n)\Delta+\mu_nw_j$. Since
	$\|w_j\|_\infty\le\|w_j\|_1\le C_w$ and $\mu_n\le1$ for all
	sufficiently large $n$,
	\begin{equation*}
		\|\hw_j-w_j\|_\infty\le2\|\Delta\|_\infty+C_w\mu_n=O_p(\mu_n),
		\qquad
		\|\hw_j-w_j\|_1\le2\|\Delta\|_1+C_w\mu_n=O_p(s_j\mu_n).
	\end{equation*}
\end{proof}

\begin{lemmaA}[Linear expansion of the two estimating equations]\label{lem:linear}
Under the assumptions of Theorem~\ref{thm:debias}, put
$\widehat s_\theta=n^{-1}\sum_i\phi_i(\hth,\hgam)$ and
$\widehat s_\gamma=n^{-1}\sum_iz_{i-1}\{y_i-m_2-z_{i-1}^\top\hgam-\log g_i(\hth,\hgam)\}$. Then
\begin{align}
 \widehat s_\theta
 &=\frac1n\sum_i\phi_i-J_{\theta,n}\dt-H_n\dg+R_{\theta,n},
 &\|R_{\theta,n}\|_2&=O_p(D_n^2),\label{eq:state-expansion}\\
 \widehat s_\gamma
 &=\frac1n\sum_iz_{i-1}\nu_i-G_{\theta,n}\dt
                   -(\hSig+G_{\gamma,n})\dg+R_{\gamma,n},
 &\|R_{\gamma,n}\|_\infty&=O_p(D_n^2).\label{eq:moment-expansion}
\end{align}
Consequently
\begin{equation}\label{eq:master}
 \begin{split}
 \check\gamma_j-\gamma_j
 &=\hw_j^\top\frac1n\sum_iz_{i-1}\nu_i
 -\hw_j^\top G_{\theta,n}J_{\theta,n}^{-1}\frac1n\sum_i\phi_i\\
 &\quad-\{A_n^\top\hw_j-e_j\}^\top\dg
       -(\widehat m_2-m_2)\,\hw_j^\top\bar z+R_n,\\
 |R_n|&=O_p(D_n^2)+O_p(1)\|\widehat s_\theta\|_2.
 \end{split}
\end{equation}
\end{lemmaA}
\begin{proof}
	Put
	\begin{equation*}
		s_\theta(t,d)=\frac1n\sum_i\phi_i(t,d),\qquad
		s_\gamma(t,d)=\frac1n\sum_iz_{i-1}
		\{y_i-m_2-z_{i-1}^\top d-\log g_i(t,d)\},
	\end{equation*}
	so that, by \eqref{eq:logmodel2},
	\begin{equation*}
		\begin{gathered}
			\widehat s_\theta=s_\theta(\hth,\hgam),\qquad
			\widehat s_\gamma=s_\gamma(\hth,\hgam),\\
			s_\theta(\theta,\gamma)=\frac1n\sum_i\phi_i,\qquad
			s_\gamma(\theta,\gamma)=\frac1n\sum_iz_{i-1}\nu_i.
		\end{gathered}
	\end{equation*}
	By the definitions \eqref{eq:sample-G} and \eqref{eq:sample-JH},
	\begin{equation*}
		\begin{aligned}
			\nabla_ts_\theta&=-J_{\theta,n}(t,d),&
			\nabla_ds_\theta&=-H_n(t,d),\\
			\nabla_ts_\gamma&=-G_{\theta,n}(t,d),&
			\nabla_ds_\gamma&=-\{\hSig+G_{\gamma,n}(t,d)\}.
		\end{aligned}
	\end{equation*}
	With $\mathcal U_n$ and $(t_u,d_u)=(\theta+u\dt,\gamma+u\dg)$ as
	in the proof of Lemma~\ref{lem:block}, on the event
	$\{(\hth,\hgam)\in\mathcal U_n\}$ the mean value theorem in
	integral form gives
	\eqref{eq:state-expansion} and \eqref{eq:moment-expansion} with
	\begin{equation*}
		\begin{aligned}
			R_{\theta,n}&=-\int_0^1\big\{[J_{\theta,n}(t_u,d_u)
			-J_{\theta,n}]\dt+[H_n(t_u,d_u)-H_n]\dg\big\}\,du,\\
			R_{\gamma,n}&=-\int_0^1\big\{[G_{\theta,n}(t_u,d_u)
			-G_{\theta,n}]\dt+[G_{\gamma,n}(t_u,d_u)-G_{\gamma,n}]\dg
			\big\}\,du.
		\end{aligned}
	\end{equation*}
	The entries of these matrices are averages of functions in
	$\mathcal Z$, so that, as in the proof of Lemma~\ref{lem:block},
	for $M_n\in\{J_{\theta,n},H_n,G_{\theta,n},G_{\gamma,n}\}$,
	\begin{equation*}
		\sup_{0\le u\le1}\maxnorm{M_n(t_u,d_u)-M_n}
		\le K_{1,n}(\|\dt\|_2+\|\dg\|_1).
	\end{equation*}
	Since $\|\dt\|_1\le\sqrt3\|\dt\|_2$ and $K_{1,n}=O_p(1)$,
	\begin{equation*}
		\|R_{\theta,n}\|_2\le3K_{1,n}(\|\dt\|_2+\|\dg\|_1)^2
		=O_p(D_n^2),\qquad
		\|R_{\gamma,n}\|_\infty
		\le\sqrt3K_{1,n}(\|\dt\|_2+\|\dg\|_1)^2=O_p(D_n^2).
	\end{equation*}

	By Lemma~\ref{lem:block},
	$J_{\theta,n}$ is invertible with probability tending to one,
	and \eqref{eq:state-expansion} gives
	\begin{equation*}
		\dt=J_{\theta,n}^{-1}\Big\{\frac1n\sum_i\phi_i-H_n\dg
		+R_{\theta,n}-\widehat s_\theta\Big\}.
	\end{equation*}
	Substituting into \eqref{eq:moment-expansion} and recalling the
	definition of $A_n$,
	\begin{equation*}
		\widehat s_\gamma
		=\frac1n\sum_iz_{i-1}\nu_i
		-G_{\theta,n}J_{\theta,n}^{-1}\frac1n\sum_i\phi_i-A_n\dg
		+R_{\gamma,n}
		-G_{\theta,n}J_{\theta,n}^{-1}(R_{\theta,n}-\widehat s_\theta).
	\end{equation*}
	By the definitions of $\widehat m_2$ and $\widehat\nu_i$ in
	\eqref{eq:est},
	\begin{equation*}
		\frac1n\sum_iz_{i-1}\widehat\nu_i
		=\widehat s_\gamma-(\widehat m_2-m_2)\bar z,\qquad
		\check\gamma_j-\gamma_j
		=e_j^\top\dg+\hw_j^\top
		\{\widehat s_\gamma-(\widehat m_2-m_2)\bar z\}.
	\end{equation*}
	Combining the last two displays gives the first part of
	\eqref{eq:master}, with
	\begin{equation*}
		R_n=\hw_j^\top R_{\gamma,n}
		-\hw_j^\top G_{\theta,n}J_{\theta,n}^{-1}
		(R_{\theta,n}-\widehat s_\theta).
	\end{equation*}
	By Lemmas~\ref{lem:block} and~\ref{lem:direction} and
	Assumption~\ref{ass:ident2}\textup{(i)},
	\begin{equation*}
		\Prob\{\|\hw_j\|_1\le2C_w\}\to1,\qquad
		\maxnorm{G_{\theta,n}}=O_p(1),\qquad
		\opnorm{J_{\theta,n}^{-1}}=O_p(1).
	\end{equation*}
	Hence
	\begin{equation*}
		|R_n|\le\|\hw_j\|_1\|R_{\gamma,n}\|_\infty
		+\sqrt3\|\hw_j\|_1\maxnorm{G_{\theta,n}}
		\opnorm{J_{\theta,n}^{-1}}
		(\|R_{\theta,n}\|_2+\|\widehat s_\theta\|_2)
		=O_p(D_n^2)+O_p(1)\|\widehat s_\theta\|_2.
	\end{equation*}
\end{proof}

\begin{lemmaA}[Second moments of the influence function]\label{lem:oracle-variance-law}
Suppose Assumptions~\ref{ass:process}--\ref{ass:norm} hold. Let $j=j_n\in[p]$ be deterministic, and suppose $\|w_j\|_1\le C_w$, the entries of $G_\theta$ are bounded and $\lambda_{\min}(J_\theta)\ge j_0>0$, with constants that do not depend on $n$ or $p$. Then, for $W_i$ and
$\Omega_j$ defined in \eqref{eq:influence}, there is a constant
$C$ independent of $n$ and $p$ such that
\begin{align}
 \tnorm{\frac1n\sum_i W_i^2-\Omega_j}_{2}
       &\le Cn^{-1/2},\label{eq:oracle-square-rate}\\
 \tnorm{\frac1n\sum_i\E(W_i^2\mid\Gcal_{i-1})
                    -\Omega_j}_{2}
       &\le Cn^{-1/2},\label{eq:conditional-var}\\
 \sup_n\max_{i\le n}\tnorm{W_i}_{4}&\le C.
 \label{eq:oracle-fourth-uniform}
\end{align}
\end{lemmaA}
\begin{proof}
	Throughout, $C>0$ denotes constants independent of $i,n,p$ and of
	the coordinates, which may change from line to line. Put
	\begin{equation*}
		U_i=\begin{pmatrix}z_{i-1}\nu_i\\ \phi_i\end{pmatrix}
		\in\R^{p+3}.
	\end{equation*}
	The coordinates of $U_i$ belong to \eqref{eq:true-collection}. By
	the proof of Lemma~\ref{lem:inherit}, each coordinate $V_i$ of
	$U_i$ has moments of every finite order and approximations
	$f_V^{L,M}(X_{i-L-1},\ldots,X_i)$ that satisfy
	\eqref{eq:approx-error} and \eqref{eq:approx-lip}, uniformly in
	the coordinate. For $k,l\le p+3$ define
	\begin{equation*}
		F_{kl}^{L,M}=c_M(f_{U_k}^{L,M})c_M(f_{U_l}^{L,M}).
	\end{equation*}
	Since
	$\tnorm{V_i-c_M(V_i)}_2\le M^{-r}\tnorm{V_i}_{2r+2}^{r+1}$, the
	Cauchy--Schwarz inequality gives
	\begin{equation*}
		\E|U_{i,k}U_{i,l}-c_M(U_{i,k})c_M(U_{i,l})|\le C_rM^{-r}.
	\end{equation*}
	Since $|c_M|\le M$ and $\operatorname{Lip}(c_M)\le1$,
	\begin{equation*}
		\begin{aligned}
			\E|c_M(U_{i,k})c_M(U_{i,l})-F_{kl}^{L,M}|
			&\le M\{\E|U_{i,k}-f_{U_k}^{L,M}|
			+\E|U_{i,l}-f_{U_l}^{L,M}|\},\\
			\operatorname{Lip}(F_{kl}^{L,M})
			&\le M\{\operatorname{Lip}(f_{U_k}^{L,M})
			+\operatorname{Lip}(f_{U_l}^{L,M})\}.
		\end{aligned}
	\end{equation*}
	Hence the products $U_{i,k}U_{i,l}$ satisfy
	\eqref{eq:approx-error} and \eqref{eq:approx-lip} with $D+1$ in
	place of $D$, uniformly in $k,l$, and
	\eqref{eq:transfer-budget}, with $L$ and $M$ chosen as in the
	proof of Lemma~\ref{lem:inherit}, gives
	\begin{equation*}
		\tau_{U_kU_l}(h)\le Ch^{-\astar},\qquad h\ge1.
	\end{equation*}

	Fix $k,l$ and put
	\begin{equation*}
		Y_i=U_{i,k}U_{i,l}-\E(U_{i,k}U_{i,l}),\qquad
		\mathcal H_0=\sigma(Y_i:i\le0),\qquad
		m_h=\E(Y_h\mid\mathcal H_0).
	\end{equation*}
	Since the identity is $1$-Lipschitz, the definition
	\eqref{eq:taudef} and Jensen's inequality give
	\begin{equation*}
		\tnorm{m_h}_1\le\tau_Y(h)\le Ch^{-\astar},\qquad
		\tnorm{m_h}_8\le\tnorm{Y_0}_8\le C.
	\end{equation*}
	By H\"older's inequality and interpolation between $L^1$ and
	$L^8$,
	\begin{equation*}
		|\Cov(Y_0,Y_h)|=|\E Y_0m_h|
		\le\tnorm{Y_0}_8\tnorm{m_h}_{8/7}
		\le\tnorm{Y_0}_8\tnorm{m_h}_1^{6/7}\tnorm{m_h}_8^{1/7}
		\le Ch^{-6\astar/7}.
	\end{equation*}
	Since $6\astar/7>1$, the covariances are summable, and
	stationarity gives
	\begin{equation*}
		\tnorm{\frac1n\sum_iY_i}_2^2
		=\frac1{n^2}\Big\{n\E Y_0^2
		+2\sum_{h=1}^{n-1}(n-h)\Cov(Y_0,Y_h)\Big\}\le\frac Cn.
	\end{equation*}
	Consequently,
	\begin{equation}\label{eq:product-mean-square}
		\sup_{k,l\le p+3}\tnorm{\frac1n\sum_i
		\{U_{i,k}U_{i,l}-\E(U_{i,k}U_{i,l})\}}_2\le Cn^{-1/2}.
	\end{equation}

	Let $c_j=(w_j^\top,-Q_j)^\top$, so that $W_i=c_j^\top U_i$. Since
	the entries of $G_\theta$ are bounded, $\|w_j\|_1\le C_w$ and
	$\lambda_{\min}(J_\theta)\ge j_0$,
	\begin{equation*}
		\|Q_j\|_2\le\sqrt3\,\maxnorm{G_\theta}\|w_j\|_1j_0^{-1}\le C,
		\qquad
		\|c_j\|_1\le C_w+\sqrt3\|Q_j\|_2\le C.
	\end{equation*}
	Minkowski's inequality and \eqref{eq:product-mean-square}
	therefore give
	\begin{equation*}
		\begin{aligned}
			\tnorm{\frac1n\sum_iW_i^2-\Omega_j}_2
			&\le\sum_{k,l\le p+3}|c_{j,k}c_{j,l}|
			\tnorm{\frac1n\sum_i
			\{U_{i,k}U_{i,l}-\E(U_{i,k}U_{i,l})\}}_2\\
			&\le Cn^{-1/2}\|c_j\|_1^2\le Cn^{-1/2},
		\end{aligned}
	\end{equation*}
	which is \eqref{eq:oracle-square-rate}, and
	\begin{equation*}
		\tnorm{W_i}_4\le\sum_{k\le p+3}|c_{j,k}|\tnorm{U_{i,k}}_4\le C,
	\end{equation*}
	which is \eqref{eq:oracle-fourth-uniform}. Finally, put
	$D_i=W_i^2-\E(W_i^2\mid\Gcal_{i-1})$. These variables form a
	square-integrable martingale difference sequence, and
	orthogonality gives
	\begin{equation*}
		\E\Big(\frac1n\sum_iD_i\Big)^2
		=\frac1{n^2}\sum_i\E D_i^2
		\le\frac1{n^2}\sum_i\E W_i^4\le\frac Cn.
	\end{equation*}
	Since
	\begin{equation*}
		\frac1n\sum_i\E(W_i^2\mid\Gcal_{i-1})-\Omega_j
		=\Big\{\frac1n\sum_iW_i^2-\Omega_j\Big\}-\frac1n\sum_iD_i,
	\end{equation*}
	the triangle inequality and \eqref{eq:oracle-square-rate} prove
	\eqref{eq:conditional-var}.
\end{proof}

\begin{lemmaA}[Central limit theorem for the influence function]\label{lem:martingale}
Under \textup{(A2)} and Assumptions~\ref{ass:process}--\ref{ass:norm}, \ref{ass:ident2} and~\ref{ass:clt},
\begin{equation*}
 \frac1{\sqrt{n\Omega_j}}\sum_iW_i\dto N(0,1),
 \qquad
 \frac1n\sum_iW_i^2-\Omega_j\pto0.
\end{equation*}
\end{lemmaA}
\begin{proof}
	Since $z_{i-1}$ and $h_i$ are $\Gcal_{i-1}$-measurable,
	\textup{(A2)} and Assumption~\ref{ass:norm}\textup{(ii)} give
	\begin{equation*}
		\E(W_i\mid\Gcal_{i-1})
		=w_j^\top z_{i-1}\E(\nu_i\mid\Gcal_{i-1})
		-Q_jh_i\,\E(\eta_i-1\mid\Gcal_{i-1})=0.
	\end{equation*}
	By \eqref{eq:oracle-fourth-uniform} and
	Assumption~\ref{ass:clt},
	\begin{equation*}
		\sup_n\max_{i\le n}\E W_i^4\le C,\qquad
		0<\liminf_{n\to\infty}\Omega_j\le\limsup_{n\to\infty}\Omega_j
		<\infty.
	\end{equation*}
	Hence, for every $\epsilon>0$,
	\begin{equation*}
		\frac1{n\Omega_j}\sum_i\E\big[W_i^2
		\mathbf 1\{|W_i|>\epsilon\sqrt{n\Omega_j}\}\big]
		\le\frac1{\epsilon^2n^2\Omega_j^2}\sum_i\E W_i^4
		\le\frac C{\epsilon^2n\Omega_j^2}\to0,
	\end{equation*}
	so that the conditional Lindeberg condition holds in
	probability, by Markov's inequality. Dividing
	\eqref{eq:conditional-var} by $\Omega_j$,
	\begin{equation*}
		\frac1{n\Omega_j}\sum_i\E(W_i^2\mid\Gcal_{i-1})\pto1.
	\end{equation*}
	The central limit theorem for martingale difference arrays
	\citep[Chapter~3]{hall1980} gives the first assertion, and the
	second follows from \eqref{eq:oracle-square-rate}.
\end{proof}

\begin{lemmaA}[Consistency of the variance estimator]\label{lem:variance}
Under the assumptions of Theorem~\ref{thm:debias},
\begin{equation*}
 \frac1n\sum_i(\widehat W_i-W_i)^2=o_p(1),\qquad
 \widehat\Omega_j-\Omega_j=o_p(1).
\end{equation*}
\end{lemmaA}
\begin{proof}
	We work on the event $\{(\hth,\hgam)\in\mathcal U_n\}$ of the
	proof of Lemma~\ref{lem:block}, and write
	\begin{equation*}
		\Delta\log g_i=\log g_i(\hth,\hgam)-\log g_i(\theta,\gamma),
		\qquad\delta=(\dt^\top,\dg^\top)^\top,\qquad
		\|\delta\|_1\le\sqrt3\|\dt\|_2+\|\dg\|_1.
	\end{equation*}
	For $f_i\in\{\log g_i,\phi_{i,1},\phi_{i,2},\phi_{i,3}\}$, the
	mean value theorem and Cauchy--Schwarz give
	\begin{equation*}
		\{f_i(\hth,\hgam)-f_i(\theta,\gamma)\}^2
		\le\Big\{\sum_a|\delta_a|\sup_{\mathcal U_n}
		|\partial_af_i|\Big\}^2
		\le\|\delta\|_1\sum_a|\delta_a|
		\sup_{\mathcal U_n}|\partial_af_i|^2.
	\end{equation*}
	By the definition \eqref{eq:weighted-smooth} and
	Lemma~\ref{lem:local-K2},
	\begin{align}
		\max_l\frac1n\sum_i(1+z_{i-1,l}^2)(\Delta\log g_i)^2
		&\le\|\delta\|_1^2K_{2,n}=O_p(D_n^2),\label{eq:weighted-log}\\
		\frac1n\sum_i\|\widehat\phi_i-\phi_i\|_2^2
		&\le3\|\delta\|_1^2K_{2,n}=O_p(D_n^2).\label{eq:score-square}
	\end{align}

	By \eqref{eq:est} and \eqref{eq:logmodel2},
	\begin{equation*}
		\widehat m_2-m_2
		=\bar\nu-\bar z^\top\dg-\frac1n\sum_i\Delta\log g_i,\qquad
		\widehat\nu_i-\nu_i
		=-(\widehat m_2-m_2)-z_{i-1}^\top\dg-\Delta\log g_i.
	\end{equation*}
	By Lemma~\ref{lem:fuknagaev} and \eqref{eq:weighted-log},
	\begin{equation}\label{eq:intercept-rate}
		|\widehat m_2-m_2|
		\le|\bar\nu|+\|\bar z\|_\infty\|\dg\|_1
		+\Big\{\frac1n\sum_i(\Delta\log g_i)^2\Big\}^{1/2}
		=O_p(n^{-1/2}+D_n).
	\end{equation}
	Moreover, by the Cauchy--Schwarz inequality and
	\eqref{eq:finite-square},
	\begin{equation*}
		\max_l\frac1n\sum_i(1+z_{i-1,l}^2)(z_{i-1}^\top\dg)^2
		\le\|\dg\|_1^2\max_{l,k}\frac1n\sum_i
		(1+z_{i-1,l}^2)z_{i-1,k}^2=O_p(D_n^2).
	\end{equation*}
	Together with \eqref{eq:weighted-log} and
	\eqref{eq:intercept-rate},
	\begin{equation*}
		\max_l\frac1n\sum_i(1+z_{i-1,l}^2)(\widehat\nu_i-\nu_i)^2
		=O_p\{(n^{-1/2}+D_n)^2\}=o_p(1).
	\end{equation*}

	Put $\widehat Q_j=\hw_j^\top\hGt\hJ^{-1}$. By
	Lemmas~\ref{lem:block} and~\ref{lem:direction},
	\begin{equation*}
		\|\widehat Q_j-Q_j\|_2=O_p(s_j\mu_n+\rho_n)=o_p(1),\qquad
		\|\widehat Q_j\|_2=O_p(1).
	\end{equation*}
	By the definitions \eqref{eq:varest} and \eqref{eq:influence},
	\begin{equation*}
		\widehat W_i-W_i
		=(\hw_j-w_j)^\top z_{i-1}\nu_i
		+\hw_j^\top z_{i-1}(\widehat\nu_i-\nu_i)
		-(\widehat Q_j-Q_j)\phi_i
		-\widehat Q_j(\widehat\phi_i-\phi_i).
	\end{equation*}
	Since $(v^\top z_{i-1})^2\le\|v\|_1\sum_l|v_l|z_{i-1,l}^2$ for
	$v\in\R^p$, the mean squares of the four terms satisfy
	\begin{equation*}
		\begin{aligned}
			\frac1n\sum_i\{(\hw_j-w_j)^\top z_{i-1}\nu_i\}^2
			&\le\|\hw_j-w_j\|_1^2\max_l\frac1n\sum_iz_{i-1,l}^2\nu_i^2
			=O_p(s_j^2\mu_n^2),\\
			\frac1n\sum_i\{\hw_j^\top z_{i-1}(\widehat\nu_i-\nu_i)\}^2
			&\le\|\hw_j\|_1^2\max_l\frac1n\sum_i
			z_{i-1,l}^2(\widehat\nu_i-\nu_i)^2=o_p(1),\\
			\frac1n\sum_i\{(\widehat Q_j-Q_j)\phi_i\}^2
			&\le\|\widehat Q_j-Q_j\|_2^2\frac1n\sum_i\|\phi_i\|_2^2
			=o_p(1),\\
			\frac1n\sum_i\{\widehat Q_j(\widehat\phi_i-\phi_i)\}^2
			&\le\|\widehat Q_j\|_2^2\frac1n\sum_i
			\|\widehat\phi_i-\phi_i\|_2^2=O_p(D_n^2),
		\end{aligned}
	\end{equation*}
	by \eqref{eq:finite-square}, Lemma~\ref{lem:direction},
	$\E\|\phi_i\|_2^2\le C$ and \eqref{eq:score-square}. Since
	$s_j\mu_n\to0$ and $D_n\to0$, this proves the first part of the
	lemma. Finally, by Cauchy--Schwarz,
	\begin{equation*}
		\left|\frac1n\sum_i\widehat W_i^2-\frac1n\sum_iW_i^2\right|
		\le\frac1n\sum_i(\widehat W_i-W_i)^2
		+2\Big\{\frac1n\sum_i(\widehat W_i-W_i)^2\,
		\frac1n\sum_iW_i^2\Big\}^{1/2}=o_p(1),
	\end{equation*}
	and $n^{-1}\sum_iW_i^2-\Omega_j=o_p(1)$ by
	Lemma~\ref{lem:martingale}, which proves the second part.
\end{proof}

\subsection*{Proof of Theorem~\ref{thm:debias}}
\begin{proof}
	By Lemmas~\ref{lem:direction} and~\ref{lem:block}, with
	probability tending to one the programme in \eqref{eq:Ahat} is
	feasible, and
	\begin{equation*}
		\|\hw_j\|_1\le2C_w,\qquad
		\|\hA^\top\hw_j-e_j\|_\infty\le\mu_n,\qquad
		\maxnorm{A_n-\hA}=O_p(\rho_n).
	\end{equation*}
	Hence, in \eqref{eq:master},
	\begin{equation*}
		\left|\{A_n^\top\hw_j-e_j\}^\top\dg\right|
		\le\{\mu_n+2C_w\maxnorm{A_n-\hA}\}\|\dg\|_1
		=O_p(\mu_nr_{\gamma,n})=o_p(n^{-1/2}),
	\end{equation*}
	by Assumption~\ref{ass:rate2}\textup{(iii)}. By
	Assumption~\ref{ass:rate2}\textup{(ii)} and \textup{(iii)},
	\begin{equation*}
		|R_n|=O_p(D_n^2)+O_p(1)\|\widehat s_\theta\|_2=o_p(n^{-1/2}).
	\end{equation*}
	By \eqref{eq:finite-score} and \eqref{eq:intercept-rate},
	\begin{equation*}
		|(\widehat m_2-m_2)\hw_j^\top\bar z|
		\le2C_w\|\bar z\|_\infty|\widehat m_2-m_2|
		=O_p\{a_n(n^{-1/2}+D_n)\}.
	\end{equation*}
	Since $a_n\le\mu_n$ and $r_{\theta,n}\le\mu_n$ for all
	sufficiently large $n$, and $a_n\to0$,
	\begin{equation*}
		\sqrt n\,a_nD_n
		\le\sqrt n\mu_nr_{\gamma,n}+\sqrt n\,s_j\mu_na_n\to0,\qquad
		|(\widehat m_2-m_2)\hw_j^\top\bar z|=o_p(n^{-1/2}).
	\end{equation*}
	Next, by Lemma~\ref{lem:direction} and \eqref{eq:finite-score},
	\begin{equation*}
		\sqrt n\left|(\hw_j-w_j)^\top\frac1n\sum_iz_{i-1}\nu_i\right|
		\le\sqrt n\|\hw_j-w_j\|_1
		\left\|\frac1n\sum_iz_{i-1}\nu_i\right\|_\infty
		=O_p(\sqrt n\,s_j\mu_na_n)=o_p(1),
	\end{equation*}
	and, by Lemmas~\ref{lem:block}, \ref{lem:direction}
	and~\ref{lem:fuknagaev},
	\begin{equation*}
		\|\hw_j^\top G_{\theta,n}J_{\theta,n}^{-1}-Q_j\|_2
		=O_p(s_j\mu_n+b_n)=o_p(1),\qquad
		\left\|\frac1n\sum_i\phi_i\right\|_2=O_p(n^{-1/2}).
	\end{equation*}
	Substituting these bounds into \eqref{eq:master} gives
	\begin{equation*}
		\sqrt n(\check\gamma_j-\gamma_j)
		=\frac1{\sqrt n}\sum_i\{w_j^\top z_{i-1}\nu_i-Q_j\phi_i\}
		+o_p(1)
		=\frac1{\sqrt n}\sum_iW_i+o_p(1).
	\end{equation*}
	By Assumption~\ref{ass:clt} and Lemmas~\ref{lem:martingale}
	and~\ref{lem:variance},
	\begin{equation*}
		\sqrt{\frac n{\Omega_j}}(\check\gamma_j-\gamma_j)
		=\frac1{\sqrt{n\Omega_j}}\sum_iW_i+o_p(1)\dto N(0,1),
		\qquad
		\frac{\widehat\Omega_j}{\Omega_j}\pto1,
	\end{equation*}
	and Slutsky's theorem gives the coverage statement.

	Next, suppose that
	\begin{equation*}
		C_{\mu,n}S_n^2\sqrt n\lambda_n^2\to0,\qquad
		r_{\gamma,n}=s\lambda_n,\qquad
		r_{\theta,n}=n^{-1/2}+s\lambda_n,
	\end{equation*}
	as in the condition stated after Assumption~\ref{ass:rate2}.
	Since $\lambda_n\ge C_{\lambda}a_n\ge cn^{-1/2}$ and $b_n\le
	S_n\lambda_n$,
	\begin{equation*}
		D_n\le CS_n\lambda_n,\qquad\rho_n\le CS_n\lambda_n,\qquad
		\mu_n\le CC_{\mu,n}S_n\lambda_n.
	\end{equation*}
	Consequently,
	\begin{equation*}
		\sqrt n\mu_nr_{\gamma,n}+\sqrt n\,s_j\mu_na_n+\sqrt nD_n^2
		\le CC_{\mu,n}S_n^2\sqrt n\lambda_n^2\to0,\qquad
		\rho_n\le s_j\mu_n
		\le\frac{CC_{\mu,n}S_n^2\sqrt n\lambda_n^2}{\sqrt n\lambda_n}
		\to0.
	\end{equation*}
	Hence the rate conditions of
	Assumption~\ref{ass:rate2}\textup{(iii)} hold.

	Finally, if the recursion is started from a fixed initial value,
	the last assertion of Lemma~\ref{lem:initialize} shows that the moments,
	the matrices \eqref{eq:sample-G}--\eqref{eq:info-H}, the score
	and the averages \eqref{eq:weighted-smooth} change by
	$o_p(n^{-1/2})$, so that the expansion is unchanged.
\end{proof}

\subsection{Proofs for Section~\ref{sec:calendar}}\label{app:calendar-inference}

We use the notation of Section~\ref{sec:calendar}. For $m\ge1$, $K_{1,m}$ and $K_{2,m}$ denote \eqref{eq:empirical-smooth} and \eqref{eq:weighted-smooth} computed from the first $m$ events, with the set $\mathcal U_m$ of Assumption~\ref{i:rates}\textup{(iii)} in place of $\mathcal U_n$, and $G_{\theta,m}$, $G_{\gamma,m}$, $J_{\theta,m}$, $H_m$ and $H_m^{\rm I}$ denote the matrices \eqref{eq:sample-G}--\eqref{eq:info-H} computed from the first $m$ events.
\begin{lemmaA}[Local bounds, uniformly in the sample size]\label{i:local}
Suppose Assumptions~\ref{e:base} and~\ref{e:reg} and Assumption~\ref{i:rates}\textup{(iii)} hold, $\delta_T\to0$ and $\sup_{m\ge m_T}(a_m+b_m)\to0$. Then
\begin{equation*}
\sup_{m\ge m_T}K_{1,m}=O_p(1),\qquad\sup_{m\ge m_T}K_{2,m}=O_p(1).
\end{equation*}
\end{lemmaA}
\begin{proof}
	Throughout, $C,c>0$ denote constants independent of $i,m,p$ and
	$T$. We follow the proofs of Lemmas~\ref{lem:local-K1}
	and~\ref{lem:local-K2} on each block $2^j\le m<n_j=2^{j+1}$,
	$j\ge0$, with
	\begin{equation*}
		N_j=\frac{en_jp}{\delta_T\varpi_{2^j}},\qquad
		L_j=\lceil C_L\log N_j\rceil
	\end{equation*}
	in place of $enp$ and $L_n$. In the proof of
	Lemma~\ref{lem:uniform-window}, with $n_j$ in place of $n$, the
	union bounds give, for fixed $b_1,b_2>0$,
	\begin{equation*}
		\Prob\Big(\max_{i\le n_j}T_{i,L_j}>N_j^{-b_2}\Big)
		+\Prob\Big(\max_{i\le n_j}(\bar D_i+\bar\varepsilon_i)
		>N_j^{b_1}\Big)
		\le Cn_jp^C\big\{N_j^{b_2r}e^{-cL_j}+N_j^{-b_1r}\big\}
		\le\frac{\delta_T\varpi_{2^j}}{16},
	\end{equation*}
	when $b_1$ and then, given $b_1$ and $b_2$, the constant $C_L$
	are sufficiently large. Taking $b_2$ sufficiently large relative
	to $b_1$, and using coordinatewise sub-Gaussianity and a union
	bound for the second display, we obtain events $\Omega_j$,
	$j\ge0$, with
	\begin{equation*}
		\Prob(\Omega_j)\ge1-\frac{\delta_T\varpi_{2^j}}8
	\end{equation*}
	on which
	\begin{align}
		\max_{i\le n_j}\sup_{(t,d)\in\Ncal}\max_{\zeta,f,a}
		\big\{|g_i-g_i^{[L_j]}|
		+|\partial_a\zeta_i-\partial_a\zeta_i^{[L_j]}|
		+|\partial_af_i-\partial_af_i^{[L_j]}|\big\}
		&\le(n_jp)^{-2},\label{i:window-error}\\
		\max_{-L_j\le v\le n_j-1}\max_{l\le p}|z_{v,l}|
		&\le C_z'\sqrt{\log N_j}.\label{i:design-maximum}
	\end{align}
	For $2^j\le m<n_j$ we have $\log N_j\le C\log(emp/\delta_T)$,
	and the radii in \eqref{i:localradius} are constant on this
	block. On $\Omega_j$, for $(t,d)\in\mathcal U_m$, $i\le m$ and
	$0\le h<L_j$, \eqref{i:localradius} therefore gives
	\begin{equation*}
		\left|\log\frac{t_1t_2^h\varepsilon_{i-1-h}(d)}
		{\theta_1\theta_2^h\varepsilon_{i-1-h}}\right|
		\le C(1+L_j)\bar r_{\theta,m}
		+C_z'\sqrt{\log N_j}\,\bar r_{\gamma,m}\le C,
	\end{equation*}
	and, as in the proof of Lemma~\ref{lem:local-K1},
	\begin{equation*}
		\pi_{i,0}^{[L_j]}(t,d)\le C\pi_{i,0},\qquad
		\omega_{i,h}^{[L_j]}(t,d)\le C\omega_{i,h}\quad(0\le h<L_j),
		\qquad a_i^{[L_j]}(t,d)\le C\eta_i.
	\end{equation*}
	The proofs of \eqref{eq:cubic-domination} and
	\eqref{eq:sextic-domination} use the events of those lemmas only
	through these three inequalities. With $F_{i,l}=F_{i,l}^{3,1}$
	and $E_{i,k}=F_{i,k}^{6,2}$ as in \eqref{eq:cubic-envelope}, on
	$\Omega_j$ and for $2^j\le m<n_j$ and $i\le m$,
	\begin{equation}\label{i:domination}
		\sup_{\mathcal U_m}|\partial_a\zeta_i^{[L_j]}|
		\le C\sum_{l\in I\cup\{1\}}F_{i,l},\qquad
		(1+z_{i-1,l}^2)\sup_{\mathcal U_m}|\partial_af_i^{[L_j]}|^2
		\le C\sum_{k\in I}E_{i,k},
	\end{equation}
	with sets $I$ of at most three and two elements, respectively.
	By the proof of Lemma~\ref{lem:local-K1}, the $2p\le C_*(p+3)$
	centred variables $F_{i,l}-\E F_{i,l}$ and $E_{i,l}-\E E_{i,l}$
	satisfy \eqref{e:fninput}, and Corollary~\ref{e:anyfn} with
	$\delta=\delta_T/8$ gives an event $\Omega_T'$ with
	$\Prob(\Omega_T')\ge1-\delta_T/8$ on which, for every $m\ge1$,
	\begin{equation*}
		\max_{l\le p}\frac1m\sum_{i\le m}F_{i,l}
		+\max_{l\le p}\frac1m\sum_{i\le m}E_{i,l}\le C+2a_m.
	\end{equation*}
	Since $\sum_{j\ge0}\varpi_{2^j}=1$,
	\begin{equation*}
		\Prob\Big(\Omega_T'\cap\bigcap_{j\ge0}\Omega_j\Big)
		\ge1-\frac{\delta_T}4.
	\end{equation*}
	On this event, for $m\ge m_T$ and $2^j\le m<n_j$,
	\eqref{i:window-error}, \eqref{i:domination} and, as in
	\eqref{eq:K2-transfer}, \eqref{i:design-maximum} give
	\begin{equation*}
		\begin{aligned}
			K_{1,m}&\le\sqrt3\max_{\zeta\in\mathcal Z}\max_a
			\frac1m\sum_{i\le m}\sup_{\mathcal U_m}|\partial_a\zeta_i|
			\le C\max_{l\le p}\frac1m\sum_{i\le m}F_{i,l}+C(n_jp)^{-2}
			\le C(1+a_m),\\
			K_{2,m}&\le C\max_{k\le p}\frac1m\sum_{i\le m}E_{i,k}
			+2(1+C_z'^2\log N_j)(n_jp)^{-4}\le C(1+a_m).
		\end{aligned}
	\end{equation*}
	Since $\delta_T\to0$ and $\sup_{m\ge m_T}a_m\to0$, this proves the lemma.
\end{proof}

\begin{lemmaA}[Matrices and direction]\label{i:blocks}
Under the assumptions of Theorem~\ref{i:linear},
\begin{equation*}
\maxnorm{A_m-A}=O_p^{\mathrm u}(b_m),\qquad \maxnorm{\widehat A_m-A}=O_p^{\mathrm u}(\rho_m),\qquad \maxnorm{\widehat A_m-A_m}=O_p^{\mathrm u}(\rho_m),
\end{equation*}
where $A_m=\widehat\Sigma_m+G_{\gamma,m}-G_{\theta,m}J_{\theta,m}^{-1}H_m$ and $\widehat\Sigma_m=m^{-1}\sum_{i\le m}z_{i-1}z_{i-1}^\top$. With probability tending to one, the programme in \eqref{eq:Ahat} is feasible for all $m\ge m_T$ simultaneously, and
\begin{equation*}
\|\widehat w_{j,m}\|_1\le2C_w,\qquad \|\widehat w_{j,m}-w_j\|_\infty=O_p^{\mathrm u}(\mu_m),\qquad \|\widehat w_{j,m}-w_j\|_1=O_p^{\mathrm u}(s_j\mu_m).
\end{equation*}
\end{lemmaA}
\begin{proof}
	As in the proofs of Lemmas~\ref{lem:block} and~\ref{e:event},
	Corollary~\ref{e:anyfn} applies to the centred entries of
	$z_{i-1}z_{i-1}^\top$ and of the summands of
	\eqref{eq:sample-G}--\eqref{eq:info-H} at $(\theta,\gamma)$, which
	have at most $C_*(p+3)^2$ coordinates, and to the $3p$ entries
	of $(\eta_i-1)\{h_i(z_{i-1}+q_i)^\top-\nabla_d\nabla_t\log g_i\}$.
	With probability at least $1-\delta_T/4$, for every $m\ge1$,
	\begin{equation*}
		\begin{aligned}
			&\maxnorm{\widehat\Sigma_m-\Sigma}
			+\maxnorm{G_{\theta,m}-G_\theta}
			+\maxnorm{G_{\gamma,m}-G_\gamma}
			+\maxnorm{J_{\theta,m}-J_\theta}\\
			&\qquad+\maxnorm{H_m-H}+\maxnorm{H_m^{\rm I}-H}\le Cb_m,
			\qquad\maxnorm{H_m-H_m^{\rm I}}\le a_m.
		\end{aligned}
	\end{equation*}
	Write $\delta_{\gamma,m}=\hgam_m-\gamma$ and
	$\delta_{\theta,m}=\hth_m-\theta$. By
	Assumption~\ref{i:rates}\textup{(iii)} and Lemma~\ref{i:local},
	\begin{equation*}
		\Prob\{(\hth_m,\hgam_m)\in\mathcal U_m\text{ for all }m\ge m_T\}\to1,
		\qquad\sup_{m\ge m_T}K_{1,m}=O_p(1).
	\end{equation*}
	As in the proof of Lemma~\ref{lem:block}, for $\zeta\in\mathcal
	Z$,
	\begin{equation*}
		\left|\frac1m\sum_{i\le m}\{\zeta_i(\hth_m,\hgam_m)
		-\zeta_i(\theta,\gamma)\}\right|
		\le K_{1,m}(\|\delta_{\theta,m}\|_2+\|\delta_{\gamma,m}\|_1)
		=O_p^{\mathrm u}(D_m).
	\end{equation*}
	Since $\sup_{m\ge m_T}(b_m+D_m)\to0$ by \eqref{i:rates1}, the
	bounds for the inverses and for the products in the proof of
	Lemma~\ref{lem:block} apply for all $m\ge m_T$ simultaneously
	and give
	\begin{equation*}
		\maxnorm{A_m-A}=O_p^{\mathrm u}(b_m),\qquad
		\maxnorm{\widehat A_m-A_m}=O_p^{\mathrm u}(\rho_m),\qquad
		\maxnorm{\widehat A_m-A}=O_p^{\mathrm u}(\rho_m).
	\end{equation*}

	Since $A^\top w_j=e_j$,
	\begin{equation*}
		\|\widehat A_m^\top w_j-e_j\|_\infty
		\le C_w\maxnorm{\widehat A_m-A}=O_p^{\mathrm u}(\rho_m),
	\end{equation*}
	and $\mu_m=C_{\mu,T}\rho_m$ with $C_{\mu,T}\to\infty$. Put
	$\widetilde\mu_m=\mu_m/(1+\mu_m)$. Since
	$\sup_{m\ge m_T}\mu_m\to0$ by \eqref{i:rates1}, we have
	$\widetilde\mu_m\ge\mu_m/2$ for every $m\ge m_T$ and all
	sufficiently large $T$, so that
	\begin{equation*}
		\Prob\{\|\widehat A_m^\top w_j-e_j\|_\infty\le\widetilde\mu_m
		\text{ for every }m\ge m_T\}\to1.
	\end{equation*}
	On this event, Lemma~\ref{lem:direction}\textup{(i)} with
	$M=\widehat A_m$ and the argument of the proof of
	Lemma~\ref{lem:direction}\textup{(ii)} apply to every
	$m\ge m_T$, with $\widetilde\mu_m$ and $\mu_m$ in place of
	$\widetilde\mu_n$ and $\mu_n$. With
	$\widetilde w_{j,m}=\widehat w_{j,m}/(1+\mu_m)$,
	$\Delta_m=\widetilde w_{j,m}-w_j$ and $S_j=\supp(w_j)$, they give
	\begin{equation*}
		\|\widetilde w_{j,m}\|_1\le C_w,\qquad
		\|A^\top\Delta_m\|_\infty
		\le2\mu_m+2C_w\maxnorm{\widehat A_m-A}
		=O_p^{\mathrm u}(\mu_m),
	\end{equation*}
	and
	\begin{equation*}
		\|\Delta_m\|_\infty\le C_A\|A^\top\Delta_m\|_\infty
		=O_p^{\mathrm u}(\mu_m),\qquad
		\|\Delta_m\|_1\le2s_j\|\Delta_m\|_\infty
		=O_p^{\mathrm u}(s_j\mu_m).
	\end{equation*}
	Since $\widehat w_{j,m}-w_j=(1+\mu_m)\Delta_m+\mu_mw_j$ and
	$\mu_m\le1$ for every $m\ge m_T$ and all sufficiently large $T$,
	\begin{equation*}
		\|\widehat w_{j,m}\|_1\le2C_w,\qquad
		\|\widehat w_{j,m}-w_j\|_\infty
		\le2\|\Delta_m\|_\infty+C_w\mu_m,\qquad
		\|\widehat w_{j,m}-w_j\|_1
		\le2\|\Delta_m\|_1+C_w\mu_m,
	\end{equation*}
	which gives the assertions on $\widehat w_{j,m}$, because
	$s_j\ge1$.
\end{proof}

\subsubsection*{Proof of Theorem~\ref{i:linear}}
\begin{proof}
	Put
	\begin{equation*}
		\begin{gathered}
			\delta_{\gamma,m}=\hgam_m-\gamma,\qquad
			\delta_{\theta,m}=\hth_m-\theta,\qquad
			\bar z_m=\frac1m\sum_{i\le m}z_{i-1},\\
			\widehat s_{\theta,m}
			=\frac1m\sum_{i\le m}\phi_i(\hth_m,\hgam_m),\\
			\widehat s_{\gamma,m}=\frac1m\sum_{i\le m}z_{i-1}
			\{y_i-m_2-z_{i-1}^\top\hgam_m-\log g_i(\hth_m,\hgam_m)\}.
		\end{gathered}
	\end{equation*}
	By Assumption~\ref{i:rates}\textup{(iii)},
	\begin{equation*}
		\Prob\{(\hth_m,\hgam_m)\in\mathcal U_m\text{ for all }m\ge m_T\}\to1.
	\end{equation*}
	On this event, the proof of Lemma~\ref{lem:linear} applies for
	every $m\ge m_T$, with $\mathcal U_m$ and $K_{1,m}$ in place of
	$\mathcal U_n$ and $K_{1,n}$, and gives
	\begin{equation*}
		\begin{aligned}
			\widehat s_{\theta,m}
			&=\frac1m\sum_{i\le m}\phi_i-J_{\theta,m}\delta_{\theta,m}
			-H_m\delta_{\gamma,m}+R_{\theta,m},\\
			\widehat s_{\gamma,m}
			&=\frac1m\sum_{i\le m}z_{i-1}\nu_i
			-G_{\theta,m}\delta_{\theta,m}
			-(\widehat\Sigma_m+G_{\gamma,m})\delta_{\gamma,m}
			+R_{\gamma,m},
		\end{aligned}
	\end{equation*}
	where, by Lemma~\ref{i:local},
	\begin{equation*}
		\|R_{\theta,m}\|_2+\|R_{\gamma,m}\|_\infty
		\le5K_{1,m}(\|\delta_{\theta,m}\|_2+\|\delta_{\gamma,m}\|_1)^2
		=O_p^{\mathrm u}(D_m^2).
	\end{equation*}
	Eliminating $\delta_{\theta,m}$ as in that proof, and using
	Lemma~\ref{i:blocks} and
	\begin{equation*}
		\frac1m\sum_{i\le m}z_{i-1}\widehat\nu_{i,m}
		=\widehat s_{\gamma,m}-(\widehat m_{2,m}-m_2)\bar z_m,
	\end{equation*}
	we obtain
	\begin{equation*}
		\begin{aligned}
			\check\gamma_{j,m}-\gamma_j
			&=\widehat w_{j,m}^\top\frac1m\sum_{i\le m}z_{i-1}\nu_i
			-\widehat w_{j,m}^\top G_{\theta,m}J_{\theta,m}^{-1}
			\frac1m\sum_{i\le m}\phi_i
			-\{A_m^\top\widehat w_{j,m}-e_j\}^\top\delta_{\gamma,m}\\
			&\quad-(\widehat m_{2,m}-m_2)\widehat w_{j,m}^\top\bar z_m
			+R_m,\qquad
			|R_m|=O_p^{\mathrm u}(D_m^2)
			+O_p^{\mathrm u}(1)\|\widehat s_{\theta,m}\|_2.
		\end{aligned}
	\end{equation*}
	By Lemma~\ref{i:blocks},
	\begin{equation*}
		\left|\{A_m^\top\widehat w_{j,m}-e_j\}^\top
		\delta_{\gamma,m}\right|
		\le\{\mu_m+2C_w\maxnorm{\widehat A_m-A_m}\}
		\|\delta_{\gamma,m}\|_1
		=O_p^{\mathrm u}(\mu_mr_{\gamma,m}),
	\end{equation*}
	and, by Lemmas~\ref{i:blocks} and~\ref{e:event},
	\begin{equation*}
		\left|(\widehat w_{j,m}-w_j)^\top
		\frac1m\sum_{i\le m}z_{i-1}\nu_i\right|
		\le\|\widehat w_{j,m}-w_j\|_1
		\left\|\frac1m\sum_{i\le m}z_{i-1}\nu_i\right\|_\infty
		=O_p^{\mathrm u}(s_j\mu_ma_m).
	\end{equation*}
	As in the proof of Lemma~\ref{lem:variance}, with
	$\Delta_m\log g_i=\log g_i(\hth_m,\hgam_m)-\log g_i(\theta,\gamma)$,
	\begin{equation*}
		\widehat m_{2,m}-m_2
		=\bar\nu_m-\bar z_m^\top\delta_{\gamma,m}
		-\frac1m\sum_{i\le m}\Delta_m\log g_i
		=O_p^{\mathrm u}(c_m+D_m),
	\end{equation*}
	by Lemmas~\ref{e:event} and~\ref{i:local}, so that
	\begin{equation*}
		|(\widehat m_{2,m}-m_2)\widehat w_{j,m}^\top\bar z_m|
		\le2C_w\|\bar z_m\|_\infty|\widehat m_{2,m}-m_2|
		=O_p^{\mathrm u}\{a_m(c_m+D_m)\},
	\end{equation*}
	and $a_mD_m\le\mu_mr_{\gamma,m}+s_j\mu_ma_m$ for all sufficiently
	large $T$. Finally, by Lemmas~\ref{i:blocks}
	and~\ref{e:event},
	\begin{equation*}
		\|\widehat w_{j,m}^\top G_{\theta,m}J_{\theta,m}^{-1}-Q_j\|_2
		=O_p^{\mathrm u}(s_j\mu_m+b_m),\qquad
		\left\|\frac1m\sum_{i\le m}\phi_i\right\|_2\le c_m
		\quad\text{on }\Ecal_T.
	\end{equation*}
	Combining these bounds,
	\begin{equation*}
		\begin{aligned}
			\left|\check\gamma_{j,m}-\gamma_j
			-\frac1m\sum_{i\le m}W_i\right|
			&=O_p^{\mathrm u}\big\{D_m^2+\mu_mr_{\gamma,m}
			+s_j\mu_ma_m+(s_j\mu_m+b_m)c_m+a_mc_m\big\}\\
			&\quad+O_p^{\mathrm u}(1)\|\widehat s_{\theta,m}\|_2.
		\end{aligned}
	\end{equation*}
	Multiplying by $\sqrt m$ and using \eqref{i:rates1} and
	\eqref{i:rates2} proves \eqref{i:uniformlinear}. Since
	$\Prob(n(T)<m_T)\to0$, \eqref{i:uniformlinear} holds with $m$
	replaced by $n(T)$.
\end{proof}

\begin{lemmaA}[Second moments of the influence function, uniformly in the sample size]\label{i:oraclevar}
Suppose Assumptions~\ref{e:base} and~\ref{e:reg} hold and Assumption~\ref{ass:ident2} holds with constants that do not depend on $T$. Then, for all $h\ge0$ and $b\ge1$,
\begin{equation*}
\tnorm{\sum_{i=h+1}^{h+b}(W_i^2-\Omega_j)}_{2}\le C\sqrt b,\qquad \tnorm{\sum_{i=h+1}^{h+b}\{\E(W_i^2\mid\Gcal_{i-1})-\Omega_j\}}_{2}\le C\sqrt b.
\end{equation*}
Consequently, for $\underline m\ge2$ and $\epsilon>0$,
\begin{equation*}
\Prob\left(\sup_{m\ge \underline m}\left|m^{-1}\sum_{i\le m}W_i^2-\Omega_j\right|>\epsilon\right)\le\frac{C\{\log(e\underline m)\}^2}{\epsilon^2\underline m}.
\end{equation*}
The same bound holds with $\E(W_i^2\mid\Gcal_{i-1})$ in place of $W_i^2$.
\end{lemmaA}
\begin{proof}
	With $U_i$ and $c_j$ as in the proof of
	Lemma~\ref{lem:oracle-variance-law},
	\begin{equation*}
		W_i=c_j^\top U_i,\qquad\|c_j\|_1\le C,
	\end{equation*}
	with constants that do not depend on $T$. By stationarity and
	\eqref{eq:product-mean-square} with $b$ in place of $n$,
	\begin{equation*}
		\tnorm{\sum_{i=h+1}^{h+b}(W_i^2-\Omega_j)}_2
		\le\sum_{k,l}|c_{j,k}c_{j,l}|
		\tnorm{\sum_{i=h+1}^{h+b}
		\{U_{i,k}U_{i,l}-\E(U_{i,k}U_{i,l})\}}_2
		\le C\sqrt b.
	\end{equation*}
	The variables $D_i=W_i^2-\E(W_i^2\mid\Gcal_{i-1})$ form a
	martingale difference sequence with $\E D_i^2\le\E W_i^4\le C$,
	so that
	\begin{equation*}
		\tnorm{\sum_{i=h+1}^{h+b}D_i}_2^2
		=\sum_{i=h+1}^{h+b}\E D_i^2\le Cb,
	\end{equation*}
	and the triangle inequality gives
	\begin{equation*}
		\tnorm{\sum_{i=h+1}^{h+b}
		\{\E(W_i^2\mid\Gcal_{i-1})-\Omega_j\}}_2\le C\sqrt b.
	\end{equation*}

	Let $Y_i$ denote $W_i^2-\Omega_j$ or
	$\E(W_i^2\mid\Gcal_{i-1})-\Omega_j$, and let $n=2^J$. As in the
	proof of Lemma~\ref{e:maxfn}, every
	set $\{1,\ldots,k\}$ with $k\le n$ is a disjoint union of at
	most $J+1$ dyadic intervals $I_{l,r}$, $0\le l\le J$,
	$0\le r<n2^{-l}$, with at most one of each length.
	Cauchy--Schwarz and the bounds just proved give
	\begin{equation*}
		\E\max_{k\le n}\Big|\sum_{i\le k}Y_i\Big|^2
		\le(J+1)\sum_{l=0}^J\sum_{r<n2^{-l}}
		\E\Big|\sum_{i\in I_{l,r}}Y_i\Big|^2
		\le(J+1)\sum_{l=0}^Jn2^{-l}C2^l
		\le Cn\{\log(en)\}^2.
	\end{equation*}
	For $2^l\le m<2^{l+1}$,
	\begin{equation*}
		\Big|\frac1m\sum_{i\le m}Y_i\Big|
		\le2^{-l}\max_{k\le2^{l+1}}\Big|\sum_{i\le k}Y_i\Big|,
	\end{equation*}
	and Chebyshev's inequality gives
	\begin{equation*}
		\Prob\Big(\max_{2^l\le m<2^{l+1}}
		\Big|\frac1m\sum_{i\le m}Y_i\Big|>\epsilon\Big)
		\le\frac{C2^{l+1}(l+2)^2}{\epsilon^22^{2l}}
		\le\frac{C(l+1)^2}{\epsilon^22^l}.
	\end{equation*}
	Summing over $l\ge\lfloor\log_2\underline m\rfloor$,
	\begin{equation*}
		\Prob\Big(\sup_{m\ge\underline m}
		\Big|\frac1m\sum_{i\le m}Y_i\Big|>\epsilon\Big)
		\le\frac C{\epsilon^2}\sum_{l\ge\lfloor\log_2\underline m\rfloor}
		\frac{(l+1)^2}{2^l}
		\le\frac{C\{\log(e\underline m)\}^2}{\epsilon^2\underline m},
	\end{equation*}
	which proves the last two assertions.
\end{proof}

\subsubsection*{Proof of Theorem~\ref{i:fittedvar}}
\begin{proof}
	We use the notation of the proof of Theorem~\ref{i:linear} and
	work on the event that $(\hth_m,\hgam_m)\in\mathcal U_m$ for all
	$m\ge m_T$. Let
	\begin{equation*}
		\delta_m=(\delta_{\theta,m}^\top,\delta_{\gamma,m}^\top)^\top,
		\qquad\text{so that}\qquad
		\|\delta_m\|_1\le\sqrt3\|\delta_{\theta,m}\|_2
		+\|\delta_{\gamma,m}\|_1.
	\end{equation*}
	As in the proof of Lemma~\ref{lem:variance}, with $K_{2,m}$ in
	place of $K_{2,n}$, Lemma~\ref{i:local} gives
	\begin{equation*}
		\begin{aligned}
			\max_l\frac1m\sum_{i\le m}(1+z_{i-1,l}^2)
			(\Delta_m\log g_i)^2
			&\le\|\delta_m\|_1^2K_{2,m}=O_p^{\mathrm u}(D_m^2),\\
			\frac1m\sum_{i\le m}\|\widehat\phi_{i,m}-\phi_i\|_2^2
			&\le3\|\delta_m\|_1^2K_{2,m}=O_p^{\mathrm u}(D_m^2).
		\end{aligned}
	\end{equation*}
	Since
	\begin{equation*}
		\widehat\nu_{i,m}-\nu_i=-(\widehat m_{2,m}-m_2)
		-z_{i-1}^\top\delta_{\gamma,m}-\Delta_m\log g_i,\qquad
		\widehat m_{2,m}-m_2=O_p^{\mathrm u}(c_m+D_m),
	\end{equation*}
	the bounds for the averages of $z_{i-1,l}^4$ in
	Lemma~\ref{e:event} and Cauchy--Schwarz give
	\begin{equation*}
		\max_l\frac1m\sum_{i\le m}(1+z_{i-1,l}^2)
		(\widehat\nu_{i,m}-\nu_i)^2
		=O_p^{\mathrm u}\{(c_m+D_m)^2\}.
	\end{equation*}
	Put
	$\widehat Q_{j,m}=\widehat w_{j,m}^\top\widehat G_{\theta,m}
	\widehat J_{\theta,m}^{-1}$. By Lemma~\ref{i:blocks},
	\begin{equation*}
		\|\widehat Q_{j,m}-Q_j\|_2
		=O_p^{\mathrm u}(s_j\mu_m+\rho_m),\qquad
		\|\widehat Q_{j,m}\|_2=O_p^{\mathrm u}(1).
	\end{equation*}
	As in the proof of Lemma~\ref{lem:variance},
	\begin{equation*}
		\widehat W_{i,m}-W_i
		=(\widehat w_{j,m}-w_j)^\top z_{i-1}\nu_i
		+\widehat w_{j,m}^\top z_{i-1}(\widehat\nu_{i,m}-\nu_i)
		-(\widehat Q_{j,m}-Q_j)\phi_i
		-\widehat Q_{j,m}(\widehat\phi_{i,m}-\phi_i).
	\end{equation*}
	By Lemma~\ref{e:event}, and by the maximal inequality in the
	proof of Lemma~\ref{i:oraclevar} applied to the centred squares
	of the coordinates of $\phi_i$,
	\begin{equation*}
		\max_l\frac1m\sum_{i\le m}z_{i-1,l}^2\nu_i^2
		=O_p^{\mathrm u}(1),\qquad
		\frac1m\sum_{i\le m}\|\phi_i\|_2^2=O_p^{\mathrm u}(1).
	\end{equation*}
	As in that proof, the mean squares of the four terms satisfy
	\begin{equation*}
		\begin{aligned}
			\frac1m\sum_{i\le m}\{(\widehat w_{j,m}-w_j)^\top
			z_{i-1}\nu_i\}^2
			&\le\|\widehat w_{j,m}-w_j\|_1^2
			\max_l\frac1m\sum_{i\le m}z_{i-1,l}^2\nu_i^2
			=O_p^{\mathrm u}(s_j^2\mu_m^2),\\
			\frac1m\sum_{i\le m}\{\widehat w_{j,m}^\top
			z_{i-1}(\widehat\nu_{i,m}-\nu_i)\}^2
			&\le\|\widehat w_{j,m}\|_1^2
			\max_l\frac1m\sum_{i\le m}z_{i-1,l}^2
			(\widehat\nu_{i,m}-\nu_i)^2
			=O_p^{\mathrm u}\{(c_m+D_m)^2\},\\
			\frac1m\sum_{i\le m}\{(\widehat Q_{j,m}-Q_j)\phi_i\}^2
			&\le\|\widehat Q_{j,m}-Q_j\|_2^2
			\frac1m\sum_{i\le m}\|\phi_i\|_2^2
			=O_p^{\mathrm u}\{(s_j\mu_m+\rho_m)^2\},\\
			\frac1m\sum_{i\le m}\{\widehat Q_{j,m}
			(\widehat\phi_{i,m}-\phi_i)\}^2
			&\le\|\widehat Q_{j,m}\|_2^2
			\frac1m\sum_{i\le m}\|\widehat\phi_{i,m}-\phi_i\|_2^2
			=O_p^{\mathrm u}(D_m^2),
		\end{aligned}
	\end{equation*}
	and \eqref{i:rates1} proves the first assertion. Next, by
	Cauchy--Schwarz,
	\begin{equation*}
		\left|\frac1m\sum_{i\le m}\widehat W_{i,m}^2
		-\frac1m\sum_{i\le m}W_i^2\right|
		\le\frac1m\sum_{i\le m}(\widehat W_{i,m}-W_i)^2
		+2\Big\{\frac1m\sum_{i\le m}(\widehat W_{i,m}-W_i)^2\Big\}^{1/2}
		\Big\{\frac1m\sum_{i\le m}W_i^2\Big\}^{1/2}.
	\end{equation*}
	By Lemma~\ref{i:oraclevar} with $\underline m=m_T$,
	\begin{equation*}
		\sup_{m\ge m_T}\left|\frac1m\sum_{i\le m}W_i^2-\Omega_j\right|
		\pto0,
	\end{equation*}
	and $\inf_T\Omega_j>0$, which gives the second assertion. Since
	$\Prob(n(T)<m_T)\to0$, the last assertion follows.
\end{proof}

\subsubsection*{Proof of Theorem~\ref{i:robust}}
\begin{proof}
	The partial sums $M_m=\sum_{i\le m}W_i$ satisfy
	\begin{equation*}
		\E(M_m\mid\Gcal_{m-1})=M_{m-1},\qquad\E M_m^2=m\Omega_j,
	\end{equation*}
	and, for $a\in(0,1)$ and $l\ge0$, Doob's inequality gives
	\begin{equation*}
		\Prob\left(\max_{k\le2^{l+1}}|M_k|
		>\sqrt{\frac{2^{l+1}\Omega_j}{a\varpi_{2^l}}}\right)
		\le a\varpi_{2^l}.
	\end{equation*}
	For $2^l\le m<2^{l+1}$ we have $2^{l+1}\le2m$ and
	$\varpi_m=\varpi_{2^l}$, and $\sum_{l\ge0}\varpi_{2^l}=1$. Hence
	\begin{equation}\label{i:lil}
		\Prob\left\{\frac{|M_m|}{\sqrt{m\Omega_j}}
		\le\mathrm{cv}_m(a)\text{ for every }m\ge1\right\}\ge1-a.
	\end{equation}
	Fix $\alpha''\in(\alpha',1)$ and put
	\begin{equation*}
		\vartheta=(\alpha'/\alpha'')^{1/2}<1,\qquad
		\mathrm{cv}_m(\alpha'')=\vartheta\,\mathrm{cv}_m(\alpha'),
		\qquad\mathrm{cv}_m(\alpha')\ge\sqrt2.
	\end{equation*}
	By
	Theorems~\ref{i:linear} and~\ref{i:fittedvar} and
	$\inf_T\Omega_j>0$, for every $\epsilon>0$, with probability
	tending to one, for all $m\ge m_T$,
	\begin{equation*}
		\left|\frac{\sqrt m(\check\gamma_{j,m}-\gamma_j)}
		{\sqrt{\Omega_j}}-\frac{M_m}{\sqrt{m\Omega_j}}\right|
		\le\epsilon,\qquad
		\sqrt{\frac{\widehat\Omega_{j,m}}{\Omega_j}}\ge1-\epsilon.
	\end{equation*}
	Choose $\epsilon>0$ with $\vartheta+\epsilon/\sqrt2\le1-\epsilon$.
	On the intersection of this event with the event in
	\eqref{i:lil} for $a=\alpha''$, for all $m\ge m_T$,
	\begin{equation*}
		\frac{\sqrt m|\check\gamma_{j,m}-\gamma_j|}{\sqrt{\Omega_j}}
		\le\vartheta\,\mathrm{cv}_m(\alpha')+\epsilon
		\le(1-\epsilon)\mathrm{cv}_m(\alpha')
		\le\mathrm{cv}_m(\alpha')
		\sqrt{\frac{\widehat\Omega_{j,m}}{\Omega_j}},
	\end{equation*}
	that is, $\gamma_j\in\mathrm{CI}_m(\alpha')$. Therefore,
	\begin{equation*}
		\liminf_{T\to\infty}\Prob\{\gamma_j\in\mathrm{CI}_m(\alpha')
		\text{ for every }m\ge m_T\}\ge1-\alpha'',
	\end{equation*}
	and letting $\alpha''\downarrow\alpha'$ proves the first
	assertion. Since $\Prob(n(T)<m_T)\to0$, the interval
	$\mathrm{CI}_{n(T)}(\alpha')$ has asymptotic coverage at least
	$1-\alpha'$. Its length is
	\begin{equation*}
		2\,\mathrm{cv}_{n(T)}(\alpha')
		\Big\{\frac{\widehat\Omega_{j,n(T)}}{n(T)}\Big\}^{1/2},
	\end{equation*}
	where
	\begin{equation*}
		\mathrm{cv}_m(\alpha')
		=\Big\{\frac{2(\lfloor\log_2m\rfloor+1)
		(\lfloor\log_2m\rfloor+2)}{\alpha'}\Big\}^{1/2}
		\le C\log(em),\qquad
		\widehat\Omega_{j,n(T)}=O_p(1),
	\end{equation*}
	by Theorem~\ref{i:fittedvar}, which proves the last assertion.
\end{proof}

\begin{lemmaA}[Functional central limit theorem]\label{i:fclt}
Suppose \textup{(A2)} and Assumptions~\ref{e:base} and~\ref{e:reg} hold, Assumption~\ref{ass:ident2} holds with constants that do not depend on $T$, and $\inf_T\Omega_j>0$. Then, for every deterministic sequence $g(T)\to\infty$, the process $\mathcal M_T$ of Section~\ref{sec:calendar} satisfies
\begin{equation*}
\mathcal M_T\ \Rightarrow\ \mathbb B
\end{equation*}
in $D[0,K]$ with the $J_1$ topology, for every $K>0$, where $\mathbb B$ is a standard Brownian motion.
\end{lemmaA}
\begin{proof}
	Fix $K>0$ and put
	\begin{equation*}
		[\mathcal M_T](u)=\frac1{g(T)\Omega_j}
		\sum_{i\le\lfloor g(T)u\rfloor}W_i^2,\qquad
		\mathcal J_T=\max_{i\le Kg(T)}\frac{|W_i|}{\sqrt{g(T)\Omega_j}}.
	\end{equation*}
	Under \textup{(A2)} and Assumption~\ref{ass:norm}\textup{(ii)},
	\begin{equation*}
		\E(W_i\mid\Gcal_{i-1})=0,
	\end{equation*}
	so that $\mathcal M_T$ is a martingale with quadratic variation
	$[\mathcal M_T]$ and largest jump $\mathcal J_T$ on $[0,K]$. By
	Lemma~\ref{i:oraclevar}, \eqref{eq:oracle-fourth-uniform} and
	$\inf_T\Omega_j>0$, for every $u\in[0,K]$,
	\begin{equation*}
		\begin{aligned}
			\tnorm{[\mathcal M_T](u)-\frac{\lfloor g(T)u\rfloor}{g(T)}}_2
			&\le\frac{C\sqrt{g(T)K}}{g(T)\Omega_j}\to0,\\
			\E\mathcal J_T
			&\le\frac{\big(\sum_{i\le Kg(T)}\E W_i^4\big)^{1/4}}
			{\sqrt{g(T)\Omega_j}}
			\le C_Kg(T)^{-1/4}\to0.
		\end{aligned}
	\end{equation*}
	Since $[\mathcal M_T]$ is non-decreasing and the limit is
	continuous,
	\begin{equation*}
		\sup_{u\le K}\big|[\mathcal M_T](u)-u\big|\pto0,
	\end{equation*}
	and the functional central limit theorem for martingales
	\citep[Theorem~2.1(i)]{whitt2007} gives
	$\mathcal M_T\Rightarrow\mathbb B$ in $D[0,K]$.
\end{proof}

\subsubsection*{Proof of Theorem~\ref{i:wald}}
\begin{proof}
	By the definition of $\mathcal M_T$, Theorem~\ref{i:linear} with
	$m=n(T)$ and $\inf_T\Omega_j>0$,
	\begin{equation}\label{i:wald-rep}
		\frac{\sqrt{n(T)}(\check\gamma_{j,n(T)}-\gamma_j)}
		{\sqrt{\Omega_j}}
		=\frac{\sum_{i\le n(T)}W_i}{\sqrt{n(T)\Omega_j}}+o_p(1)
		=\frac{\mathcal M_T(n(T)/g(T))}{\sqrt{n(T)/g(T)}}+o_p(1).
	\end{equation}
	Under part (i) of Assumption~\ref{i:clock} and by
	Lemma~\ref{i:fclt},
	\begin{equation*}
		\frac{n(T)}{g(T)}\pto1,\qquad
		\mathcal M_T\Rightarrow\mathbb B\quad\text{in }D[0,2],
	\end{equation*}
	with continuous limit paths, so that
	\begin{equation*}
		\frac{\mathcal M_T(n(T)/g(T))}{\sqrt{n(T)/g(T)}}
		\dto\mathbb B(1),
	\end{equation*}
	which is standard normal. Under \eqref{i:clockjoint}, for
	$0<c<C<\infty$, the map $(x,\lambda)\mapsto x(\lambda)/\sqrt\lambda$
	on $D[0,C]\times[c,C]$ is continuous at every $(x,\lambda)$ with
	$x$ continuous, and $\Prob(c\le\Lambda\le C)$ can be made
	arbitrarily close to one. The continuous mapping theorem
	therefore gives
	\begin{equation*}
		\frac{\mathcal M_T(n(T)/g(T))}{\sqrt{n(T)/g(T)}}
		\dto\frac{\mathbb B(\Lambda)}{\sqrt\Lambda}.
	\end{equation*}
	Since $\mathbb B$ and $\Lambda$ are independent,
	\begin{equation*}
		\Prob\Big\{\frac{\mathbb B(\Lambda)}{\sqrt\Lambda}\le x
		\ \Big|\ \Lambda\Big\}=\Prob\{N(0,1)\le x\},\qquad x\in\R,
	\end{equation*}
	so that the limit is standard normal. In both cases, \eqref{i:wald-rep},
	Theorem~\ref{i:fittedvar} and Slutsky's theorem give
	\begin{equation*}
		\frac{\sqrt{n(T)}(\check\gamma_{j,n(T)}-\gamma_j)}
		{\sqrt{\widehat\Omega_{j,n(T)}}}\dto N(0,1),
	\end{equation*}
	and the coverage statement follows. Finally, under
	\eqref{i:clockjoint}, $g(T)/n(T)=O_p(1)$, and multiplying
	\eqref{i:wald-rep} by $\{g(T)/n(T)\}^{1/2}$ gives
	\begin{equation*}
		\frac{\sqrt{g(T)}(\check\gamma_{j,n(T)}-\gamma_j)}
		{\sqrt{\Omega_j}}
		=\frac{\mathcal M_T(n(T)/g(T))}{n(T)/g(T)}+o_p(1).
	\end{equation*}
	The continuous mapping theorem, applied to
	$(x,\lambda)\mapsto(x(\lambda)/\lambda,\lambda)$, gives the last
	display of the theorem.
\end{proof}

\subsubsection{Sufficient conditions for Assumption~\ref{i:clock}}
\begin{propositionA}[Stable limit for the durations]\label{i:stable}
Suppose that, for some $\kappa\in(0,1)$ and a deterministic sequence $g(T)\to\infty$,
\begin{equation*}
\left(\mathcal M_T(u),\ T^{-1}\sum_{i\le\lfloor g(T)u\rfloor}x_i\right)_{u\ge0}\Rightarrow (\mathbb B(u),D_\kappa(u))_{u\ge0},
\end{equation*}
where $D_\kappa$ is a strictly $\kappa$-stable subordinator that is independent of the standard Brownian motion $\mathbb B$, and the convergence is in the $J_1$ topology for the first component and in the $M_1$ topology for the second. Then \eqref{i:clockjoint} holds with
\begin{equation*}
\Lambda=E_\kappa(1),\qquad E_\kappa(v)=\inf\{u:D_\kappa(u)>v\}.
\end{equation*}
\end{propositionA}
\begin{proof}
	Put
	\begin{equation*}
		S_T(u)=\frac1T\sum_{i\le\lfloor g(T)u\rfloor}x_i,\qquad
		E_T(1)=\inf\{u:S_T(u)>1\}.
	\end{equation*}
	Since $S_T$ is non-decreasing and $T_m\le T$ if and only if
	$S_T(m/g(T))\le1$,
	\begin{equation*}
		E_T(1)=\frac{n(T)+1}{g(T)},\qquad
		\left|\frac{n(T)}{g(T)}-E_T(1)\right|=\frac1{g(T)}\to0,
	\end{equation*}
	and, for every $u>0$,
	\begin{equation*}
		\{S_T(u)>1\}\subseteq\{E_T(1)\le u\}\subseteq\{S_T(u)\ge1\}.
	\end{equation*}
	The subordinator $D_\kappa$ is strictly increasing and
	unbounded, and $\Prob\{D_\kappa(u)=1\}=0$ for every $u>0$, so that
	$0<E_\kappa(1)<\infty$ almost surely and
	\begin{equation*}
		\Prob\{E_\kappa(1)\le u\}=\Prob\{D_\kappa(u)\ge1\}
		=\Prob\{D_\kappa(u)>1\},\qquad u>0.
	\end{equation*}
	Since $D_\kappa$ is almost surely continuous at every fixed $u$,
	the assumed convergence gives
	\begin{equation*}
		(\mathcal M_T,S_T(u))\Rightarrow(\mathbb B,D_\kappa(u)),
	\end{equation*}
	and the two inclusions give, for every continuity set
	$\mathcal B$ of the law of $\mathbb B$,
	\begin{equation*}
		\Prob\{\mathcal M_T\in\mathcal B,\ E_T(1)\le u\}
		\to\Prob\{\mathbb B\in\mathcal B,\ D_\kappa(u)>1\}
		=\Prob\{\mathbb B\in\mathcal B,\ E_\kappa(1)\le u\}.
	\end{equation*}
	Therefore,
	\begin{equation*}
		(\mathcal M_T,E_T(1))\Rightarrow(\mathbb B,E_\kappa(1)),
		\qquad
		(\mathcal M_T,n(T)/g(T))\Rightarrow(\mathbb B,E_\kappa(1)).
	\end{equation*}
	The variable $E_\kappa(1)$ is a function of $D_\kappa$ and hence
	independent of $\mathbb B$, which proves \eqref{i:clockjoint}
	with $\Lambda=E_\kappa(1)$. Convergence in the $M_1$ topology
	suffices for this argument. See \citet{meerschaert2004} for
	limit theorems of this type.
\end{proof}

Proposition~\ref{i:stable} assumes joint convergence to independent limits. The next result gives conditions on regenerative cycles under which this independence holds. The regenerative structure is an additional assumption, which is not implied by Assumption~\ref{e:base}.

\begin{theoremA}[Regenerative cycles]\label{i:regen}
Suppose that $\inf_T\Omega_j>0$ and that, for each $T$, after a possibly delayed initial segment the sequence of events consists of independent and identically distributed regenerative cycles. Let $L_{k,T}$ denote the number of events in cycle $k$, $A_{k,T}$ the sum of its durations, $Y_{k,T}$ the sum of $W_i$ over the cycle, and $K_{k,T}$ the maximum absolute partial sum of $W_i$ within the cycle. Assume, for some $\epsilon>0$,
\begin{equation}\label{i:regmom}
\begin{gathered}
\ell_T=\E L_{1,T}\to\ell\in(0,\infty),\quad \E Y_{1,T}=0,\quad \E Y_{1,T}^2=\ell_T\Omega_j,\\
\sup_T\E\{L_{1,T}^{2+\epsilon}+|Y_{1,T}|^{2+\epsilon}+K_{1,T}^{2+\epsilon}\}<\infty,
\end{gathered}
\end{equation}
and, for a deterministic sequence $r_T\to\infty$,
\begin{equation}\label{i:regtail}
r_T\E(1-e^{-v A_{1,T}/T})\longrightarrow c_\kappa v^\kappa\quad(v>0),\qquad c_\kappa>0,\quad0<\kappa<1.
\end{equation}
Assume further that the initial segment has total duration $o_p(T)$, contains $o_p(r_T)$ events, and has maximum absolute partial sum of $W_i$ of order $o_p(\sqrt{r_T})$. Then \eqref{i:clockjoint} holds with $g(T)=\ell_T r_T$ and $\Lambda=E_\kappa(1)$, where $E_\kappa$ is the inverse of a subordinator with Laplace exponent $c_\kappa v^\kappa$. No restriction is placed on the dependence between $A_{k,T}$, $Y_{k,T}$ and $L_{k,T}$ within a cycle.
\end{theoremA}
\begin{proof}
	By Lyapunov's inequality, \eqref{i:regmom} holds with every
	smaller $\epsilon$, so that we may assume $\epsilon\le1$. Put
	\begin{equation*}
		q=2+\epsilon,\qquad q'=\frac q{q-1},\qquad
		\sigma_T=(r_T\ell_T\Omega_j)^{1/2},
	\end{equation*}
	so that $\sigma_T\ge c\sqrt{r_T}$ for a constant $c>0$ and all
	sufficiently large $T$, because $\ell_T\to\ell>0$ and
	$\inf_T\Omega_j>0$. Let $v>0$ and $\omega\in\R$. Since
	\begin{equation*}
		|e^{ix}-1|\le|x|\quad(x\in\R),\qquad
		(1-e^{-x})^{q'}\le1-e^{-x}\quad(x\ge0),
	\end{equation*}
	H\"older's inequality, \eqref{i:regmom} and \eqref{i:regtail}
	give
	\begin{equation*}
		\begin{aligned}
			&r_T\left|\E\big[(e^{i\omega Y_{1,T}/\sigma_T}-1)
			(e^{-vA_{1,T}/T}-1)\big]\right|\\
			&\qquad\le\frac{r_T|\omega|}{\sigma_T}\tnorm{Y_{1,T}}_q
			\{\E(1-e^{-vA_{1,T}/T})\}^{1/q'}
			\le Cr_T^{1/q-1/2}\to0.
		\end{aligned}
	\end{equation*}
	Moreover,
	\begin{equation*}
		\Big|e^{ix}-1-ix+\frac{x^2}2\Big|\le|x|^q\quad(x\in\R),\qquad
		\E Y_{1,T}=0,\qquad\E Y_{1,T}^2=\ell_T\Omega_j,
	\end{equation*}
	so that
	\begin{equation*}
		\left|r_T\{\E e^{i\omega Y_{1,T}/\sigma_T}-1\}
		+\frac{\omega^2}2\right|
		\le\frac{r_T|\omega|^q\E|Y_{1,T}|^q}{\sigma_T^q}
		\le Cr_T^{1-q/2}\to0.
	\end{equation*}
	Since
	\begin{equation*}
		e^{i\omega y-va}-1=(e^{i\omega y}-1)+(e^{-va}-1)
		+(e^{i\omega y}-1)(e^{-va}-1),
	\end{equation*}
	using \eqref{i:regtail} once more,
	\begin{equation*}
		r_T\left\{\E e^{i\omega Y_{1,T}/\sigma_T-vA_{1,T}/T}-1\right\}
		\to-\frac{\omega^2}2-c_\kappa v^\kappa.
	\end{equation*}
	Define the partial-sum processes of the cycles,
	\begin{equation*}
		\mathcal Y_T(u)=\frac1{\sigma_T}
		\sum_{k\le\lfloor r_Tu\rfloor}Y_{k,T},\qquad
		\mathcal A_T(u)=\frac1T\sum_{k\le\lfloor r_Tu\rfloor}A_{k,T},
		\qquad u\ge0.
	\end{equation*}
	Since the cycles are independent and identically distributed,
	\begin{equation*}
		\E\exp\{i\omega\mathcal Y_T(u)-v\mathcal A_T(u)\}
		=\big\{\E e^{i\omega Y_{1,T}/\sigma_T-vA_{1,T}/T}
		\big\}^{\lfloor r_Tu\rfloor}
		\to\exp\Big\{-u\Big(\frac{\omega^2}2+c_\kappa v^\kappa\Big)
		\Big\},
	\end{equation*}
	which is the joint transform of $(\mathbb B(u),D_\kappa(u))$ for
	independent $\mathbb B$ and $D_\kappa$. Since both processes
	have independent increments, for all $0\le u_1<\cdots<u_k$,
	\begin{equation*}
		\big(\mathcal Y_T(u_l),\mathcal A_T(u_l)\big)_{l\le k}
		\dto\big(\mathbb B(u_l),D_\kappa(u_l)\big)_{l\le k}.
	\end{equation*}
	The process $\mathcal Y_T$ is tight by the functional central
	limit theorem for triangular arrays of independent and
	identically distributed variables, and $\mathcal A_T$ is tight
	because it is non-decreasing and its Laplace exponent converges.
	Hence
	\begin{equation*}
		(\mathcal Y_T,\mathcal A_T)\Rightarrow(\mathbb B,D_\kappa),
	\end{equation*}
	with independent components.

	Let $A_{0,T}$, $L_{0,T}$ and $K_{0,T}$ denote the total duration,
	the number of events and the maximum absolute partial sum of
	$W_i$ of the initial segment, and let
	\begin{equation*}
		C_T=\max\Big\{k:A_{0,T}+\sum_{h\le k}A_{h,T}\le T\Big\}
	\end{equation*}
	be the number of cycles completed by time $T$. Since
	$A_{0,T}/T\pto0$, the argument in the proof of
	Proposition~\ref{i:stable}, with $A_{0,T}/T+\mathcal A_T(u)$ in
	place of $S_T(u)$, gives
	\begin{equation*}
		(\mathcal Y_T,C_T/r_T)\Rightarrow(\mathbb B,E_\kappa(1)).
	\end{equation*}
	By Doob's inequality, a union bound, Markov's inequality and
	\eqref{i:regmom}, for all fixed $C$ and $b>0$,
	\begin{equation*}
		\begin{aligned}
			\E\max_{k\le Cr_T}\Big|\sum_{h\le k}(L_{h,T}-\ell_T)\Big|^2
			&\le4Cr_T\Var(L_{1,T})\le Cr_T,\\
			\Prob\Big(\max_{k\le Cr_T}L_{k,T}>br_T\Big)
			+\Prob\Big(\max_{k\le Cr_T}K_{k,T}>b\sqrt{r_T}\Big)
			&\le C'\{r_T^{1-q}+r_T^{-\epsilon/2}\}\to0,
		\end{aligned}
	\end{equation*}
	so that
	\begin{equation*}
		\sup_{k\le Cr_T}\left|\frac{\sum_{h\le k}L_{h,T}-\ell_Tk}{r_T}
		\right|\pto0,\qquad
		\frac{\max_{k\le Cr_T}L_{k,T}}{r_T}\pto0,\qquad
		\frac{\max_{k\le Cr_T}K_{k,T}}{\sqrt{r_T}}\pto0.
	\end{equation*}
	Put
	\begin{equation*}
		g(T)=\ell_Tr_T,\qquad\{g(T)\Omega_j\}^{1/2}=\sigma_T,
	\end{equation*}
	and let $N_T(u)$ denote the number of cycles completed by the
	event $\lfloor g(T)u\rfloor$. On $\{A_{0,T}\le T\}$ and for
	$u\ge0$,
	\begin{equation*}
		\begin{aligned}
			0\le n(T)-\sum_{h\le C_T}L_{h,T}
			&\le L_{0,T}+L_{C_T+1,T},\\
			\Big|\sum_{i\le\lfloor g(T)u\rfloor}W_i
			-\sigma_T\mathcal Y_T\big(N_T(u)/r_T\big)\Big|
			&\le K_{0,T}+K_{N_T(u)+1,T}.
		\end{aligned}
	\end{equation*}
	On $\{C_T<Cr_T\}$, whose probability tends to one as
	$C\to\infty$, the three limits, $L_{0,T}=o_p(r_T)$ and
	$K_{0,T}=o_p(\sqrt{r_T})$ therefore give, for every $K>0$,
	\begin{equation*}
		\frac{n(T)}{g(T)}-\frac{C_T}{r_T}\pto0,\qquad
		\sup_{u\le K}\Big|\frac{N_T(u)}{r_T}-u\Big|\pto0,\qquad
		\sup_{u\le K}\big|\mathcal M_T(u)
		-\mathcal Y_T\big(N_T(u)/r_T\big)\big|\pto0.
	\end{equation*}
	Since the paths of $\mathbb B$ are continuous, it follows that
	\begin{equation*}
		(\mathcal M_T,n(T)/g(T))\Rightarrow(\mathbb B,E_\kappa(1)),
	\end{equation*}
	which is \eqref{i:clockjoint} with $\Lambda=E_\kappa(1)$,
	independent of $\mathbb B$.
\end{proof}
\begin{remark}
If the law of the cycles does not depend on $T$ and $\Prob(A_1>x)$ is regularly varying with index $-\kappa$, $0<\kappa<1$, then \eqref{i:regtail} holds with $r_T=1/\Prob(A_1>T)$ and $c_\kappa=\Gamma(1-\kappa)$. Thus the durations of the cycles may have an infinite mean, while the number of events in a cycle and the sum of the influence function over a cycle have finite moments. The identity $\E Y_{1,T}^2=\ell_T\Omega_j$ in \eqref{i:regmom} holds for regenerative cycles of a martingale under integrability conditions, by optional stopping. We state it as an assumption. When the law of the cycles depends on $T$, \eqref{i:regtail} is a condition on the sequence of laws. Whether the model \eqref{eq:duration}--\eqref{eq:acd} has regenerative cycles with these properties has to be verified for a given specification of the covariates.
\end{remark}

\begin{propositionA}[An example]\label{i:mark}
Suppose $\gamma_j=0$, the covariates $\{z_{i-1,j}\}$ are i.i.d.\ $N(0,1)$ and independent of the remaining covariates and of the innovations, and the effective Jacobian for the remaining coordinates is invertible. Then $w_j=e_j$, $Q_j=0$ and $W_i=z_{i-1,j}\nu_i$, and, conditionally on the remaining covariates and the innovations,
\begin{equation*}
\frac{\sum_{i\le n(T)}W_i}{\{\sum_{i\le n(T)}\nu_i^2\}^{1/2}}\sim N(0,1)
\end{equation*}
whenever the denominator is positive. Consequently, if $n(T)\to\infty$ in probability, $\E\nu_i^2$ is bounded away from zero and
\begin{equation*}
\frac1{n(T)\,\E\nu_i^2}\sum_{i\le n(T)}\nu_i^2\pto1,
\end{equation*}
then $\sum_{i\le n(T)}W_i/\{n(T)\Omega_j\}^{1/2}\dto N(0,1)$, whether or not the mean duration is finite.
\end{propositionA}
\begin{proof}
	Put
	\begin{equation*}
		\mathcal C=\sigma\big(\eta_i,\ z_{i,l}:i\in\mathbb Z,\ l\ne j\big).
	\end{equation*}
	Since $\gamma_j=0$, the variables $g_i$, $h_i$, $\nu_i$,
	$\omega_{i,h}$, $q_{i,l}$ $(l\ne j)$ and $n(T)$ are $\mathcal
	C$-measurable, and the variables $z_{i,j}$ are independent
	standard normal and independent of $\mathcal C$. By
	Lemma~\ref{lem:weights},
	\begin{equation*}
		q_{i,j}=-\sum_{h\ge0}\omega_{i,h}z_{i-2-h,j},\qquad
		\E(q_{i,j}\mid\mathcal C)=0,\qquad
		\E[z_{i-1,j}q_{i,j}]=0.
	\end{equation*}
	Hence, for $l\ne j$,
	\begin{equation*}
		\Sigma_{jl}=0,\qquad\Sigma_{jj}=1,\qquad
		(G_\gamma)_{jl}=(G_\gamma)_{lj}=(G_\gamma)_{jj}=0,\qquad
		(G_\theta)_{j\cdot}=0,\qquad H_{\cdot j}=0,
	\end{equation*}
	so that the $j$th row and the $j$th column of
	$A=\Sigma+G_\gamma-G_\theta J_\theta^{-1}H$ are $e_j^\top$ and
	$e_j$, and
	\begin{equation*}
		w_j=A^{-\top}e_j=e_j,\qquad
		Q_j=w_j^\top G_\theta J_\theta^{-1}=0,\qquad
		W_i=z_{i-1,j}\nu_i,\qquad\Omega_j=\E\nu_i^2.
	\end{equation*}
	Conditionally on $\mathcal C$, the variables $n(T)$ and
	$\{\nu_i\}$ are fixed, so that
	\begin{equation*}
		\sum_{i\le n(T)}W_i\ \Big|\ \mathcal C
		\ \sim\ N\Big(0,\sum_{i\le n(T)}\nu_i^2\Big),
	\end{equation*}
	which is the conditional distribution in the statement.
	Moreover,
	\begin{equation*}
		\frac{\sum_{i\le n(T)}W_i}{\{n(T)\Omega_j\}^{1/2}}
		=\frac{\sum_{i\le n(T)}W_i}
		{\{\sum_{i\le n(T)}\nu_i^2\}^{1/2}}
		\Big\{\frac1{n(T)\,\E\nu_i^2}\sum_{i\le n(T)}\nu_i^2
		\Big\}^{1/2},
	\end{equation*}
	where the first factor is standard normal and, by assumption,
	\begin{equation*}
		\frac1{n(T)\,\E\nu_i^2}\sum_{i\le n(T)}\nu_i^2\pto1,
	\end{equation*}
	so that Slutsky's theorem gives the last assertion. Under
	Assumptions~\ref{e:base} and~\ref{e:reg} and
	$\Prob(n(T)<m_T)\to0$, this convergence follows as in the proof
	of Lemma~\ref{i:oraclevar}, applied to $\nu_i^2-\E\nu_i^2$.
\end{proof}
In Proposition~\ref{i:mark} the other coefficients may be non-zero, and the mean duration may be infinite: for i.i.d.\ non-degenerate innovations with unit mean, $\theta_0>0$ and $\theta_1+\theta_2=1$, Jensen's inequality gives $\E\log(\theta_1\eta_i+\theta_2)<0$, whereas $\E g_i<\infty$ would imply $\E g_i=\theta_0+\E g_i$. The proposition does not extend to coordinates with $\gamma_j\ne0$, for which the covariate affects the durations and hence $n(T)$.

\subsubsection{Remarks}
\begin{remark}
The convergence of the martingale $\sum_{i\le m}W_i$ and of the variance estimator at deterministic sample sizes does not imply the conclusion of Theorem~\ref{i:wald}. For example, let $Z_i$ be i.i.d.\ $N(0,1)$, $S_m=\sum_{i\le m}Z_i$, and let $\tau_n=n$ if $S_n\ge0$ and $\tau_n=2n$ otherwise. Then $\tau_n$ is a stopping time with $\tau_n\to\infty$, but
\begin{equation*}
\frac{S_{\tau_n}}{\sqrt{\tau_n}}\ \stackrel d=\ Z\mathbf 1_{\{Z\ge0\}}+\frac{Z+Z'}{\sqrt2}\mathbf 1_{\{Z<0\}},\qquad \E\frac{S_{\tau_n}}{\sqrt{\tau_n}}=\frac{1-1/\sqrt2}{\sqrt{2\pi}}>0,
\end{equation*}
where $Z$ and $Z'$ are independent standard normal variables, so that the limit is not standard normal. Moreover, $n(T)$ is in general not a stopping time with respect to $\{\Gcal_m\}$, because $\{n(T)\le m\}=\{T_{m+1}>T\}$ need not belong to $\Gcal_m$. The index $n(T)+1$ is a stopping time, and if $n(T)/g(T)$ is tight, then $\max_{i\le Cg(T)}|W_i|/\sqrt{g(T)}\pto0$, so that replacing $n(T)$ by $n(T)+1$ is asymptotically negligible. The dependence between the partial sums and the sample size, however, remains.
\end{remark}

\begin{remark}
For Theorem~\ref{i:wald}, uniformity over all $m\ge m_T$ is stronger than necessary: under Assumption~\ref{i:clock} it suffices to control the remainders uniformly over $cg(T)\le m\le Cg(T)$, for all fixed $0<c<C<\infty$. On this range, Doob's inequality gives
\begin{equation*}
\sup_{cg(T)\le m\le Cg(T)}\left\|m^{-1}\sum_{i\le m}\phi_i\right\|_2+\sup_{cg(T)\le m\le Cg(T)}|\bar\nu_m|=O_p(g(T)^{-1/2}),
\end{equation*}
so that $c_m$ can be replaced by $g(T)^{-1/2}$. If $a_T$, $b_T$, $r_{\gamma,T}$ and $r_{\theta,T}$ denote levels and rates that are valid uniformly over this range, $D_T=r_{\gamma,T}+r_{\theta,T}$, $\rho_T=b_T+D_T$ and $\mu_T=C_{\mu,T}\rho_T$, then \eqref{i:rates1}--\eqref{i:rates2} can be replaced by the analogues of the rate conditions of Assumption~\ref{ass:rate2}\textup{(iii)},
\begin{equation*}
\rho_T\to0,\quad s_j\mu_T\to0,\quad \sqrt{g(T)}\,D_T^2\to0,\quad \sqrt{g(T)}\mu_Tr_{\gamma,T}\to0,\quad \sqrt{g(T)}s_j\mu_Ta_T\to0,
\end{equation*}
and $\log(emp/\delta_T)$ in \eqref{i:localradius} by $\log(eg(T)p)$. The conclusions of Theorems~\ref{i:linear} and~\ref{i:fittedvar} at $m=n(T)$ then follow by restricting to the event $\{cg(T)\le n(T)\le Cg(T)\}$ and letting $c\downarrow0$ and $C\uparrow\infty$.
\end{remark}

\begin{remark}
If the recursion is started from a fixed initial value, the estimators are computed after discarding the first $b_{j(m)}$ events, as in Remark~\ref{e:burn}. If
\begin{equation*}
\frac{\log(e m_Tp/\delta_T)+\log\log(e m_T)}{m_T}\to0,
\end{equation*}
then $b_{j(m)}/m\to0$ uniformly over $m\ge m_T$, and by Doob's inequality, for every $\epsilon>0$,
\begin{equation*}
\Prob\left(\sup_{m\ge m_T}\frac{|\sum_{i\le b_{j(m)}}W_i|}{\sqrt m}>\epsilon\right)\le\frac{C}{\epsilon^2}\sum_{l\ge j(m_T)}\frac{b_l}{2^l}\to0,
\end{equation*}
with an analogous bound for the sums of $W_i^2$. Hence discarding these events affects neither the limit distribution nor the variance estimator. The exponent in Remark~\ref{e:burn} has to be so large that the errors due to the initialisation are negligible in \eqref{i:rates1}--\eqref{i:rates2}, and the condition on the score in \eqref{i:rates1} has to hold for the criterion that is used. These statements concern durations counted from an event. If the observation window starts at an arbitrary calendar time, the first duration is left-censored, which requires a separate treatment.
\end{remark}

\begin{remark}
Assumption~\ref{i:rates} can hold when the mean duration is infinite. If $p$, $s$ and $s_j$ are fixed, $m_T$ grows polynomially in $T$, as in Lemma~\ref{e:clocklemma}, and $\delta_T$ and $C_{\mu,T}^{-1}$ decrease logarithmically in $T$, then the penalty is of order $m^{-\vartheta_a}$ up to logarithmic factors, with $\vartheta_a>1/4$, so that $\sqrt m\,D_m^2$ and the other terms in \eqref{i:rates2} tend to zero uniformly over $m\ge m_T$. When $p$, $s$ and $s_j$ grow with $T$, \eqref{i:rates1}--\eqref{i:rates2} restrict their growth.
\end{remark}

\end{document}